\documentclass[11pt, a4paper, twoside, BCOR10mm, english]{book}

\usepackage{amsmath}
\usepackage{amsfonts}
\usepackage{amssymb}
\usepackage{amsthm}
\usepackage[utf8]{inputenc}
\usepackage[all, cmtip]{xy}
\usepackage{leftidx}
\usepackage[backend=biber]{biblatex}
\usepackage{mathtools}
\usepackage{fancyhdr}
\usepackage{nomencl}
\usepackage{enumitem}
\usepackage[new]{old-arrows}
\usepackage{amsmath}
\usepackage{xcolor}
\usepackage{tikz}
\usepackage[nottoc,numbib]{tocbibind}
\usepackage{titlesec}
\usepackage{emptypage}
\usepackage{extarrows}
\titleformat{\chapter}[display]
{\normalfont\huge\bfseries}
{}
{0pt}
{\huge\thechapter\hspace{0.5em}\hangindent=1em\hangafter=1}

\titleformat{name=\chapter, numberless}[display]
{\normalfont\huge\bfseries}
{}
{0pt}
{\huge}

\newtheorem{theorem}{Theorem}[chapter]
\newtheorem{proposition}[theorem]{Proposition}
\newtheorem{lemma}[theorem]{Lemma}
\newtheorem{corollary}[theorem]{Corollary}

\theoremstyle{definition}
\newtheorem{definition}[theorem]{Definition}
\newtheorem{example}[theorem]{Example}
\newtheorem{remark}[theorem]{Remark}

\newcommand{\Q}{\mathbb{Q}}
\newcommand{\Z}{\mathbb{Z}}
\newcommand{\N}{\mathbb{N}}
\newcommand{\affine}{\mathbb{A}}
\newcommand{\proj}{\mathbb{P}}
\newcommand{\Hom}{\mathrm{Hom}}
\newcommand{\ShHom}{\mathcal{H}om}
\newcommand{\sheafext}{\mathcal{E}xt}
\newcommand{\rk}{\mathrm{rk}}
\newcommand{\sheafo}{\mathcal{O}}
\newcommand{\sheaff}{\mathcal{F}}
\newcommand{\sheafg}{\mathcal{G}}
\newcommand{\sheafh}{\mathcal{H}}
\newcommand{\sheafl}{\mathcal{L}}

\newcommand{\sheafe}{\mathcal{E}}
\newcommand{\sheafu}{\mathcal{U}}
\newcommand{\sheafi}{\mathcal{I}}
\newcommand{\sheafs}{\mathcal{S}}
\newcommand{\sheafgr}{\mathfrak{gr}}
\newcommand{\Syz}{\mathrm{Syz}}
\newcommand{\sheafSyz}{\mathcal{S}yz}

\newcommand{\idm}{\mathfrak{m}}
\newcommand{\idp}{\mathfrak{p}}

\newcommand{\len}{\mathrm{len}}
\newcommand{\gr}{\mathrm{gr}}
\newcommand{\spec}{\mathrm{Spec}}
\newcommand{\im}{\mathrm{im}}
\newcommand{\coim}{\mathrm{coim}}
\newcommand{\coker}{\mathrm{coker}}
\newcommand{\Proj}{\mathrm{Proj}}

\newcommand{\h}{\mathrm{ht}}

\newcommand{\Supp}{\mathrm{Supp}}
\newcommand{\Ext}{\mathrm{Ext}}
\newcommand{\depth}{\mathrm{depth}}
\newcommand{\form}{\mathrm{in}}
\newcommand{\QCoh}{\mathrm{QCoh}}
\newcommand{\Hilb}{\mathrm{Hilb}}
\newcommand{\pdim}{\mathrm{pdim}}
\newcommand{\sheafAnn}{\mathcal{A}\mathrm{nn}}
\newcommand{\Ann}{\mathrm{Ann}}
\newcommand{\longto}{\longrightarrow}





\setlist[enumerate, 1]{label = (\arabic*)}

\makenomenclature

\author{Christian Ahring}

\begin{document}
	
	\pagestyle{plain}
	
	\begin{titlepage}
		\begin{center}
			\large
			Dissertation\\
			zur Erlangung des Doktorgrades (Dr. rer. nat.)\\
			des Fachbereichs Mathematik/Informatik/Physik\\
			der Universität Osnabrück\\

			\vspace{1.5cm}
			\Huge
			\textbf{Semistability for Filtered Modules over Local Rings and Their Quasi-Coherent Sheaves on the Blow-Up}
			
			\vspace{1.5cm}
			\Large
			vorgelegt von\\
			
			\LARGE
			Christian Ahring\\
			\Large
			im\\
			\LARGE
			Mai 2026\\
			\vspace{1.5cm}
			Betreuer: Prof. Dr. Holger Brenner
		\end{center}
		
	\end{titlepage}

	\tableofcontents
	
	\newpage
	
	\nomenclature[01]{$\N$}{The natural numbers (including $0$).}
	\nomenclature[02]{$\Z$}{The integers.}
	\nomenclature[03]{$\Gamma_{\ast}$}{The graded module functor.}
	\nomenclature[04]{$\widetilde{(\rule{0.25cm}{0.4pt})}$}{The sheafification functor.}
	\nomenclature[05]{$(R, \idm)$}{A noetherian local ring with maximal ideal $\idm$.}
	\nomenclature[06]{$\gr(R)$}{The associated graded ring of $R$.}
	\nomenclature[07]{$(M, \{M_n\})$}{An $R$-module $M$ with a decreasing $\idm$-filtration $\dots \supseteq M_{-1} \supseteq M_0 \supseteq M_1 \supseteq \dots$.}
	\nomenclature[08]{$\gr(M)$}{The associated graded module of the filtered module $M$.}
	\nomenclature[09]{$M(l)$}{The shifted filtered module, i.e. $M(l)_n = M_{l+n}$.}
	\nomenclature[10]{$S$}{The Rees algebra $S = R[\idm t]$.}
	\nomenclature[11]{$S(M)$}{The Rees module $S(M) = \bigoplus_{n \geq 0} M_n$ of the filtered module $(M, \{M_n\})$.}
	\nomenclature[12]{$T$}{The extended Rees algebra $T = R[\idm t, t^{-1}]$.}
	\nomenclature[13]{$T(M)$}{The extended  Rees module $T(M) = \bigoplus_{n \in \Z} M_n$ of the filtered module $M$.}
	\nomenclature[14]{$U$}{The graded $T$-module $U = \bigoplus_{n \in \Z} R/\idm^n$.}
	\nomenclature[15]{$U(M)$}{The graded $T$-module $U(M) = \bigoplus_{n \in \Z} M/M_n$ associated to the filtered module $M$.}
	\nomenclature[16]{$X$}{A projective scheme. Later the blow-up of $\spec(R)$ at $\idm$, which is $\Proj(S)$.}
	\nomenclature[17]{$E$}{The exceptional fiber of the blow-up, defined by the ideal sheaf $\widetilde{\idm S}$.}
	\nomenclature[18]{$\sheafo_E$}{The structure sheaf of the exceptional fiber.}
	\nomenclature[19]{$E^{(n)}$}{The $n$-th thickening of the exceptional fiber, defined by the ideal sheaf $\widetilde{\idm^n S}$.}	
	\nomenclature[20]{$\sheafo_E^{(n)}$}{The structure sheaf of the thickened exceptional fiber.}
	\nomenclature[21]{$\sheafs(M)$}{The quasi-coherent $\sheafo_X$-module defined by $S(M)$.}
	\nomenclature[22]{$\sheafu(M)$}{The quasi-coherent $\sheafo_X$-module defined by $U(M)$.}
	\nomenclature[23]{$\sheafgr(M)$}{The quasi-coherent $\sheafo_X$-module defined by $\gr(M)$.}
	\nomenclature[24]{$K_{\sheaff}$}{The kernel of the natural homomorphism $\sheaff(1) \to \sheaff$ of a quasi-coherent sheaf on the blow-up of $\spec(R)$ at $\idm$.}
	\nomenclature[25]{$Q_{\sheaff}$}{The cokernel of the natural homomorphism $\sheaff(1) \to \sheaff$ of a quasi-coherent sheaf on the blow-up of $\spec(R)$ at $\idm$.}
	\nomenclature[26]{$h_{\sheaff}^E$}{The usual Hilbert polynomial of a coherent sheaf $\sheaff$ on the projective scheme $E$ over an artinian ring $k$.}
	\nomenclature[27]{$h_{\sheaff}$}{The Hilbert polynomial of a Hilbert sheaf $\sheaff$, defined by $h_{\sheaff} = h_{K_{\sheaff}}^E - h_{Q_{\sheaff}}^E$.}
	\nomenclature[28]{$\sheaff_Z$}{The subsheaf of $\sheaff$ defined by sections that are supported on the closed subset $Z$. Later, usually $Z = E$.}
	\nomenclature[29]{$\mathfrak{L}(\sheaff)$}{The inverse limit of the system $\sheaff \leftarrow \sheaff(1) \leftarrow \dots $ defined by the natural homomorphisms.}

	\renewcommand{\nomname}{Notations}
	\printnomenclature
	
	\newpage
	
	\pagestyle{fancy}
	
	\chapter*{Introduction}
	\addcontentsline{toc}{chapter}{Introduction}
	\markboth{Introduction}{Introduction}
	
	The concept of semistability was introduced by David Mumford in \cite{Mumford} and \cite{GIT} in the context of geometric invariant theory. Motivation comes from the solution of moduli problems. Given a set of objects of interest $S$, a moduli space for $S$ is a geometric object $M(S)$ such that the points of $M(S)$ are in one-to-one correspondence with the elements of $S$. Here, the term ``geometric'' refers to an additional structure on $M(S)$, e.g. a topology or a scheme structure. This way, it is possible to have a meaningful notion of two points of $S$ ``being near to each other'', or to ``lie on some curve'', etc. One of the most basic examples of a moduli space is the projective space $\proj_k^n$ over a field $k$. It is by definition the (moduli) space of lines through the origin in $\affine_k^{n+1}$. Often, moduli spaces can be naturally constructed as quotients of some larger space by a group action. For example, each line $L$ through the origin in $\affine_k^{n+1}$ can be represented by a non-zero point $P$ lying on $L$. Two non-zero points $P, Q \in \affine_k^{n+1}$ represent the same line through the origin if and only if $P = eQ$ for some unit $e \in k^{\ast}$. Thus, $\proj_k^n$ is the quotient of $\affine_k^{n+1} \setminus \{0\}$ modulo the natural action of the multiplicative group $k^{\ast}$ on $\affine_k^{n+1}$. With his geometric invariant theory, Mumford addresses the question: When is the quotient of a scheme $X$ by a suitable group action again a scheme? The short answer is that one has to restrict to the points of $X$ which are stable under the given group action. 
	
	Using the techniques of geometric invariant theory, Mumford was able to construct a moduli scheme of (semi-) stable vector bundles over a smooth curve $C$. A vector bundle $V$ over $C$ turns out to be (semi-) stable if and only if for every proper non-zero subbundle $0 \neq W \subset V$ the inequality
	\begin{equation*}
		\frac{\deg(W)}{\rk(W)} (\leq) \frac{\deg(V)}{\rk(V)}
	\end{equation*}
	holds. The quantity $\mu(V) = \frac{\deg(V)}{\rk(V)}$ is called the slope of $V$. Hence, a vector bundle $V$ is (semi-) stable if and only if every proper subbundle $W \subset V$ has lower slope than $V$ itself. Semistability of vector bundles has later been generalized in various directions by Takemoto \cite{Takemoto}, Gieseker \cite{Gieseker}, Maruyama \cite{Maruyama}, and Simpson \cite{Simpson}.
	In the most general form, semistability is defined for purely $d$-dimensional coherent sheaves $\sheaff$ over a polarized projective scheme $(X, \sheafl)$ of dimension $d$ over a field $k$. The definition of semistability essentially is the same as before, but the definitions of rank and degree have to be extended to this more general context. This can be done by setting $\rk(\sheaff)$ to be the leading coefficient of the Hilbert polynomial $h_{\sheaff, \sheafl}$ of $\sheaff$ with respect to the ample line bundle $\sheafl$. The degree $\deg(\sheaff)$ is defined to be full Hilbert polynomial $h_{\sheaff, \sheafl}$. Therefore, the slope $\mu(\sheaff) = \frac{\deg(\sheaff)}{\rk(\sheaff)}$ is the normalized Hilbert polynomial of $\sheaff$ with respect to $\sheafl$. A good source for this and the construction of the corresponding moduli spaces is \cite{HuybrechtsLehn}. In general, it is difficult to decide whether a given sheaf is semistable. This problem has been studied in \cite{Brenner} for syzygy bundles on $\proj^n$ defined by monomials. In this case, the semistability is determined by a purely combinatorial criterion. Further, an algorithm for deciding the semistability for syzygy bundles on a smooth curve is given in \cite{BrennerSteinbuch}.
	
	A very useful aspect of the semistability theory for coherent sheaves is the Harder-Narasimhan filtration. It was discovered by Günter Harder and Mudumbai Narasimhan in \cite{HarderNarasimhan} in the case of vector bundles over a smooth curve. It states that every purely $d$-dimensional coherent sheaf $\sheaff$ over $X$ has a unique finite filtration
	\begin{equation*}
		0 = \sheaff_0 \subset \sheaff_1 \subset \dots \subset \sheaff_n = \sheaff
	\end{equation*}
	such that the graded pieces $\sheaff_i / \sheaff_{i-1}$ are semistable of slope $\mu_i$ for every $i=1, \dots, n$, and such that the sequence $\mu_1 > \mu_2 > \dots > \mu_n$ is strictly decreasing, see e.g. \cite[Theorem 1.3.4]{HuybrechtsLehn}.
	
	The semistability theory for coherent sheaves on projective schemes has inspired several similar theories in other areas of mathematics. Examples include semistability for euclidean normed lattices \cite{Stuhler}, filtered $k$-vector spaces \cite{Faltings}, representation of quivers \cite{King}, and graded modules over an artinian base ring \cite{Rudakov}.
	More examples can be found in \cite{Andree}. In all of these semistability theories, the definition of semistability of an object stays the same, while the definition of the slope varies with the context. Usually, it is defined as the ratio of two additive functions called degree and rank. Alexei Rudakov in \cite{Rudakov}, and later Yves André in \cite{Andree} developed categorical frameworks for these semistability theories. In Rudakov's treatment, the only condition on the slope function is the so-called seesaw property, saying that in a short exact sequence
	\begin{equation*}
		0 \longto A \longto B \longto C \longto 0,
	\end{equation*}
	the slope of the middle term $B$ always lies in between the slopes of $A$ and $C$. In principle, this allows slope functions that are not defined as a ratio of two additive functions. However, most examples are of this form. In his article \cite{Andree}, André studies semistability theories with slopes given by a ratio of two additive functions in detail, and develops a very general categorical framework for them. For this purpose, he defines proto-abelian categories, which are a non-additive version of quasi-abelian categories. In particular, every quasi-abelian category is proto-abelian. For proto-abelian categories, André gives a satisfactory list of properties for the rank and degree such that the corresponding slope function gives rise to a reasonable semistability theory. Here, reasonable means the existence of a unique Harder-Narasimhan filtration for every object of the category. Moreover, if $A$ and $B$ are semistable objects of the underlying category with $\mu(A) > \mu(B)$, then there does not exist a non-zero homomorphism $A \to B$. As a consequence of this result, Harder-Narasimhan filtrations are functorial, which makes them much more useful.
	
	Using the strong connection between the categories of coherent sheaves on a polarized projective $k$-scheme $(X, \sheafl)$ and the category of finitely generated graded modules over the graded $k$-algebra $S = \bigoplus_{n \geq 0} \Gamma(X, \sheafl^{\otimes n})$, the classical semistability theory for coherent sheaves translates directly into one for graded modules. More precisely, this semistability theory is defined for the quasi-abelian category of finitely generated purely $d$-dimensional graded $S$-modules, where $2 \leq d = \dim(S)$. The rank of such a graded module $M$ is defined to be the leading coefficient of the Hilbert polynomial $h_M$ of $M$. The degree of $M$ can defined to be the second highest coefficient of $h_M$ with a normalization such that $\deg(S) = 0$. Alternatively, the degree can also be defined to be the whole Hilbert polynomial $h_M$. It is worth mentioning that, using the cumulative Hilbert polynomial (or Hilbert-Samuel polynomial)
	\begin{equation*}
		l_M(n) = \sum_{i=-\infty}^n \dim_k(M_i/M_{i+1}),
	\end{equation*}
	Rudakov's framework gives a semistability theory for the whole abelian category of all finitely generated graded $S$-modules. A purely $d$-dimensional module is semistable in this theory if and only if it was in the former theory. Furthermore, semistable graded modules in this theory are necessarily of pure dimension, i.e. every non-zero graded submodule must have the same dimension, see \cite[Sect. 2]{Rudakov}. 
	
	It is a general theme in commutative algebra that theories for local rings on the one side, and graded $k$-algebras on the other side, go hand in hand. Many statements involving a local ring $(R, \idm)$ are, suitably modified, also true for graded $k$-algebras and vice versa, e.g. the Hilbert syzygy theorem, or the duality theorem. It is thus natural to ask whether there exists a semistability theory for finitely generated modules over a local ring $(R, \idm)$ similar to the one for graded modules. It is the aim of this dissertation to address this question. Already in the graded situation, the module structure alone does not determine semistability. The actual grading matters, as the examples $M = S \oplus S$ and $N = S(-1) \oplus S(1)$ with $S = k[x,y]$ show. Forgetting the grading, $M$ and $N$ are the same $S$-modules. But they are not isomorphic as graded $S$-modules, and $M$ is semistable while $N$ is not. This indicates that the module structure alone might not be enough in the local case as well. The $\idm$-adic filtration ${R \supset \idm \supset \idm^2 \supset \dots}$ makes $R$ into a filtered ring, and the closest thing to a grading which is available for modules over a local ring is arguably an $\idm$-filtration. If the $\idm$-filtration $M \supset \dots \supset M_i \supset M_{i+1} \supset \dots$ is good, i.e. if $M_{i+1} = \idm M_i$ for $i \gg 0$, then the associated graded module $\gr(M)$ is a finitely generated graded module over the associated graded ring $\gr(R)$, and hence it has a Hilbert polynomial $h_M := h_{\gr(M)}$. The obvious way to define semistability for good $\idm$-filtered $R$-modules is to make the same definition of rank, degree, and hence slope as for graded modules using the Hilbert polynomial. Indeed, the category of finitely generated good $\idm$-filtered $R$-modules is quasi-abelian, and rank and degree are additive. However, the resulting slope function does not satisfy all the conditions of \cite[Definition 1.3.1]{Andree}. André requires that for every homomorphism $M \to N$, which is both a monomorphism and an epimorphism, one has $\mu(M) \leq \mu(N)$. This condition fails in the category of filtered $R$-modules with the slope as defined above because for every filtered $R$-module $M$, the identity on $M$ defines a filtered morphism 
	\begin{equation*}
		M(1) \longto M,
	\end{equation*}
	where $M(1)$ is $M$ with the shifted filtration $M(1)_n = M_{n+1}$. This morphism is a monomorphism and an epimorphism in the category of filtered $R$-modules. But $\mu(M(1))$ is always strictly bigger than $\mu(M)$ if $M$ is purely $d$-dimensional. This shows that André's framework can not be applied in this setting. Even worse, it shows that with the usual definition of semistability, there is no non-zero semistable filtered $R$-module. The morphism $M(1) \to M$ defined by the identity is a monomorphism in the category of filtered $R$-modules. This means that $M(1)$ is a subobject of $M$ with a bigger slope. Hence, $M$ is not semistable. However, it turns out that if we restrict ourselves to strict subobjects, i.e. submodules with the induced filtration, in the definition of semistability, then we do get a meaningful definition with a lot of examples of semistable filtered modules. The theory is already non-trivial for free modules over regular local rings. In Chapter \ref{section:Semistability} of this thesis, we study this semistability concept with a focus on filtered syzygy modules over a regular local ring. A filtered syzygy module is the kernel of a filtered morphism of the form
	\begin{equation*}
		\bigoplus_{i=1}^r R(-d_i) \longto R,
	\end{equation*} 
	which is defined by elements $f_1, \dots, f_r$ with $f_i \in \idm^{d_i} \setminus \idm^{d_i+1}$. By analyzing semistability of filtered modules $(M, \{M_n\})$ where the underlying module $M$ is free, we can completely characterize the semistable filtered syzygy modules for a two-dimensional regular local ring. Furthermore, we address the question whether a Harder-Narasimhan filtration for filtered modules exists. We give examples to show that such a filtration is usually not unique if it exists. Although we do not include this result in this thesis, it can be shown that a non-unique Harder-Narasimhan filtration by strict filtered submodules always exists for a filtered module. For this, we refer to work in progress by Fynn Pörtner, Holger Brenner, and the author \cite{FynnHolger}. 
	
	The functor $\gr(\rule{0.25cm}{0.4pt})$, which sends a filtered $R$-module to its associated graded module is an exact functor from the category of finitely generated good $\idm$-filtered $R$-modules into the abelian category of finitely generated graded $\gr(R)$-modules. The latter category comes with a ready made semistability theory, and the slope of a filtered module is by definition the same as the slope of its associated graded module. Thus the unique Harder-Narasimhan filtration of $\gr(M)$ could be declared to be the Harder-Narasimhan filtration of $M$. However, the functor $\gr(\rule{0.25cm}{0.4pt})$ is neither full nor faithful, meaning a lot of information is lost by passing from a filtered module to its associated graded module. The second part of this dissertation is motivated by the idea to enlarge the category of filtered modules in order to get a unique Harder-Narasimhan filtration in this larger category, similar as for the associated graded module. More precisely, we want to have a faithful functor $F: \mathrm{Mod}_R^{\text{flt}} \to \mathcal{A}$ from the category of filtered $R$-modules into some nice, e.g. abelian, category $\mathcal{A}$. Beyond that, we would like to have a nice slope function $\mu_{\mathcal{A}}$ for the objects of $\mathcal{A}$, which coincides with the one for filtered modules, i.e. $\mu_{\mathcal{A}}(F(M)) = \mu(M)$. This should then give us a unique Harder-Narasimhan filtration in $\mathcal{A}$. In particular, we get a unique Harder-Narasimhan filtration of $F(M)$ in $\mathcal{A}$. Retrospectively, it is clear that this approach is limited in the following sense: If $M$ is a filtered $R$-module and $M(1) \to M$ the filtered morphism induced by the identity, then this also defines a non-zero homomorphism $F(M(1)) \to F(M)$ because $F$ is faithful. Since $F$ respects the slope, we still have $\mu_{\mathcal{A}}(F(M(1))) > \mu_{\mathcal{A}}(F(M))$. But this means that $F(M(1))$ and $F(M)$ can not be both semistable. Inductively, it can be shown that $F(M(i))$ can be semistable for at most one $i \in \Z$. So basically all semistable filtered modules have to be sent to unstable objects in $\mathcal{A}$. For the functor $\sheafu$, which is described below, and is studied extensively in this thesis, we will see that all filtered modules will be sent to unstable objects. Despite this limitation, which became apparent to us during the studies, the investigations upon the category of Hilbert sheaves with support in $E$, which we define in Chapter \ref{section:HilbertSheaves}, have been very fruitful. 
	
	The most common, and best studied functor from the category of filtered modules to an abelian category is the one which sends a filtered module $(M, \{M_n\})$ to its Rees-module $S(M) = \bigoplus_{n \in \Z} M_n t^n$. The Rees-module is finitely generated over the extended Rees algebra if and only if the filtration is a good $\idm$-filtration. Another, less studied, functor is the one sending $(M, \{M_n\})$ to the graded module 
	\begin{equation*}
		U(M) = \bigoplus_{n \in \Z} M / M_n t^n.
	\end{equation*}
	It has the disadvantage of not being finitely generated, which is the reason why it is usually not considered. But its graded pieces have finite length, and hence it naturally comes with a Hilbert-Samuel polynomial, which can be used for the definition of the slope. Compare this to the Rees-module: The graded pieces do not have finite length, and the only way to define a Hilbert polynomial for $S(M)$ is to take the Hilbert polynomial of $\gr(M)$. But an abelian subcategory of the graded $S$-modules which contains $S(M)$ must also contain $\gr(M)$ because $\gr(M)$ is the cokernel of the homomorphism $S(M(1)) \to S(M)$. As a consequence of the short exact sequence
	\begin{equation*}
		0 \longto S(M(1)) \longto S(M) \longto \gr(M) \longto 0,
	\end{equation*}
	we get that $\gr(M)$ must have a negative Hilbert polynomial. For this reason, we study the modules $U(M)$ in greater detail. To give our theory a more geometric flavor, we usually do not consider the graded modules $U(M)$ or $S(M)$, but rather the quasi-coherent $\sheafo_X$-modules $\sheafs(M)$ and $\sheafu(M)$ they define on the blow-up $X$ of $\spec(R)$ at the maximal ideal $\idm$. In this way, we identify a filtered module $(M, \{M_n\})$ with any strict filtered submodule $L \subseteq M$ of finite colength. In particular, $\idm$, with the filtration $\{\idm \cap \idm^n\}$ is identified with $R$ equipped with the $\idm$-adic filtration. Our candidate for the category $\mathcal{A}$ is the category of Hilbert sheaves which we define in Chapter \ref{section:HilbertSheaves}. It is a certain abelian subcategory of the category $\mathrm{QCoh}_X$ of quasi-coherent sheaves on the blow-up $X$. Hilbert sheaves are those quasi-coherent $\sheafo_X$-modules that possess a Hilbert polynomial. It includes all coherent $\sheafo_X$-modules, in particular $\sheafs(M)$ and $\sheafgr(M)$, as well as those of the form $\sheafu(M)$. The leading coefficient of the Hilbert polynomial of $\sheafs(M)$ will be negative, while $\sheafgr(M)$ and $\sheafu(M)$ will get a non-negative Hilbert polynomial. To exclude the Hilbert sheaves with a negative Hilbert polynomial, we later impose the condition of having support contained in the exceptional fiber $E \subset X$. The dissertation focuses on getting a general understanding of the sheaves $\sheafu(M)$, and of the category of Hilbert sheaves with support in $E$. 
	
	The thesis is organized as follows: Chapter \ref{section:Preliminaries} mostly recalls some well-known basic facts from the theory of quasi-coherent sheaves of $\sheafo_X$-modules on a (projective) scheme $X$ which are frequently used throughout the dissertation. Most importantly, the connection between quasi-coherent $\sheafo_X$-modules and graded $S$-modules is described in detail. \\
	In Chapter \ref{section:filteredModules}, we give the basic definitions related to filtered modules. It is also shown that they form a quasi-abelian category. Furthermore, we define filtered syzygy modules, and consider the problem of calculating some of the coefficients of their Hilbert polynomials. We show that under mild conditions, the two highest coefficients of a filtered syzygy module can be easily computed from the corresponding coefficients of the underlying ring $R$, see Proposition \ref{proposition:leadingCoefficientOfSyz} and Proposition \ref{proposition:degreeOfSyz}. Beyond that, we describe the relation between the associated graded module of the filtered syzygy module and the syzygy module of the associated graded homomorphism. \\
	Chapter \ref{section:Semistability} contains the definition of semistability for good $\idm$-filtered $R$-modules. Some examples of semistable filtered modules are given, and we give examples for the general non-uniqueness of Harder-Narasimhan filtrations for filtered modules. Furthermore, we consider free $R$-modules where $R$ is a regular local ring. We characterize the filtrations which give semistable filtered modules in Theorem \ref{theorem:semistableFreeModules}. This characterizes which filtered syzygy modules over a regular two-dimensional local ring $R$ are semistable. \\
	The rest of the dissertation deals with quasi-coherent sheaves on the blow-up $X$, motivated by those coming from filtered modules via the functors $\sheafs$, $\sheafu$, and $\sheafgr$. In Chapter \ref{section:SheavesOnBlowUp}, we introduce the natural homomorphism $\sheaff(1) \to \sheaff$, which is defined for any quasi-coherent $\sheafo_X$-module. We describe it on affine open subsets, and show that it makes $\bigoplus_{n \in \Z} \Gamma(X, \sheaff(n))$ into a graded module over the extended Rees algebra. We further introduce the kernel and cokernel of this homomorphism, and give descriptions for them and their global section modules. Furthermore, we show that the cokernel $Q_{\sheaff}$ can detect surjectivity of homomorphisms of coherent $\sheafo_X$-modules in Lemma \ref{lemma:coherentSurjective}. \\
	In Chapter \ref{section:theSheavesU(M)}, we study the sheaves of the form $\sheafu(M)$ in more detail. The main result here is the natural isomorphism $\sheafu(M) \cong \sheafs(M) \otimes_{\sheafo_X} \sheafu(R)$ for good $\idm$-filtered modules, see Proposition \ref{proposition:U(M)isS(M)TensorU}. We further study the sheaf $\sheafu = \sheafu(R)$ for some nice classes of rings. In particular, we see that in general, the global section modules $\Gamma(X, \sheafu(n))$ do not need to be finite length $R$-modules. We also see that for regular local rings of dimension $\geq 2$, the global sections of $\sheafu(n)$ are equal to $R/\idm^n$ as expected. The last part of the chapter is devoted to the $\sheafu$-version of the filtered syzygy modules studied earlier. \\
	Next, we introduce the category of Hilbert sheaves in Chapter \ref{section:HilbertSheaves}. We show that they form an abelian subcategory of the category of quasi-coherent $\sheafo_X$-modules in Proposition \ref{proposition:HilbXIsAbelian}. We introduce the Hilbert polynomial for Hilbert sheaves and show its additivity. In the end of the chapter, we consider Hilbert sheaves for which the leading coefficient of the Hilbert polynomial is positive, and show in Theorem \ref{theorem: strictlyPositiveAndSupport} that the Hilbert sheaves with support contained in $E$ are exactly those for which the Hilbert polynomial behaves well. \\
	In Chapter \ref{section:ATorsionTheory}, we introduce the notion of thick $\sheafo_X$-modules, and characterize the thick Hilbert sheaves as those for which the natural homomorphism $\sheaff(1) \to \sheaff$ is surjective, see Proposition \ref{proposition:pureCharHilbert}. We show that thick Hilbert sheaves with support in $E$ are essentially the same as good $\idm$-filtered $R$-modules via the $\sheafu$-construction, see Theorem \ref{theorem:thickHilbertSheavesAndFilteredModules}. The main result of the chapter is Theorem \ref{theorem:charCoherent} and its Corollary \ref{corollary:TorsionTheory}, which states that the classes of thick Hilbert sheaves on the one hand, and coherent Hilbert sheaves on the other hand, form a torsion theory for the category of Hilbert sheaves. Beyond that, we characterize those Hilbert sheaves which are locally isomorphic to a dirct sum of copies of $\sheafu$ in Theorem \ref{theorem:charLocallyU}. \\
	The last Chapter \ref{section:FiniteLength} addresses the question of determining those filtered modules $M$ such that $\sheafu(M)$ has finite length global sections, and higher cohomologies. Theorem \ref{theorem:finiteLengthCohomology} states that $H^i(X, \sheafu(M))$ has finite length if and only if the local cohomology module $H^{i+1}_{\idm}(M)$ has finite length. In particular, this property does only depend on the underlying module $M$, not on the specific filtration. Finally, we relate the property of $\sheafu$ having no global sections in high negative twists to a geometric property of $E$, namely to Serre's property $S_1$.

	\newpage
	
	\chapter{Preliminaries from Algebraic Geometry}\label{section:Preliminaries}
	
	In this section, we will consider quasi-coherent sheaves on a scheme of the form ${X = \Proj(S)}$, where $S$ is standard graded, i.e. $\N$-graded and finitely generated by $S_1$ over $R = S_0$ with $R$ a noetherian ring. Note that then also $S$ and hence $X$ are noetherian. Moreover, $X$ is projective over $\spec(R)$. 
	
	\section{Quasi-Coherent Sheaves on $\Proj(S)$ and Graded $S$-Modules}
	
	Recall the relation between quasi-coherent sheaves on $X$ and graded $S$-modules, see \cite[Chapitre III, \S 2]{FAC}:
	A graded $S$-module $M$ gives rise to a quasi-coherent sheaf $\widetilde{M}$ on $X$, and this construction gives a functor
	\begin{equation*}
		\widetilde{(\rule{0.25cm}{0.4pt})}: \mathrm{grMod}_S \longto \mathrm{QCoh}_X
	\end{equation*}
	from the category of graded $S$-modules to the category of quasi-coherent sheaves on $X$. This functor is exact, meaning that if
	\begin{equation*}
		0 \longto  N \longto  M \longto  L \longto  0
	\end{equation*}
	is a short exact sequence of graded $S$-modules, then the corresponding sequence of quasi-coherent sheaves
	\begin{equation*}
		0 \longto  \widetilde{N} \longto \widetilde{M} \longto \widetilde{L} \longto 0
	\end{equation*}
	is also exact. 
	
	In the other direction, a quasi-coherent sheaf $\sheaff$ on $X$ defines a graded $S$-module 
	\begin{equation*}
		\Gamma_{\ast}(\sheaff) := \bigoplus_{n \geq 0} \Gamma(X, \sheaff(n)).
	\end{equation*}
	The corresponding functor $\Gamma_{\ast}: \mathrm{QCoh}_X \rightarrow \mathrm{grMod}_S$ is left exact, meaning that if
	\begin{equation*}
		0 \longto \sheaff \longto \sheafg \longto \sheafh \longto 0
	\end{equation*}
	is a short exact sequence of quasi-coherent sheaves on $X$, then the sequence 
	\begin{equation*}
		0 \longto \Gamma_{\ast}(\sheaff) \longto \Gamma_{\ast}(\sheafg) \longto \Gamma_{\ast}(\sheafh)
	\end{equation*}
	is exact. The two functors ${(\rule{0.25cm}{0.4pt})}$ and $\Gamma_{\ast}$ form an adjoint pair, i.e. for each $M \in \mathrm{grMod}_S$ and $\sheaff \in \mathrm{QCoh}_X$ there is a natural isomorphism
	\begin{equation*}
		\Hom_{\mathrm{QCoh}_X}(\widetilde{M}, \sheaff) \cong \Hom_{\mathrm{grMod}_S}(M, \Gamma_{\ast}(\sheaff)).
	\end{equation*}
	In particular, for any quasi-coherent sheaf $\sheaff$ there is a natural homomorphism $\widetilde{\Gamma_{\ast}(\sheaff)} \rightarrow \sheaff$, which is always an isomorphism, see \cite[Proposition II, 5.15]{Hart}. Furthermore, for any graded $S$-module $M$, there is a natural homomorphism $M \rightarrow \Gamma_{\ast}(\widetilde{M})$, which fits into an exact sequence of graded $S$-modules
	\begin{equation*}
		0 \longto H^0_{S_+}(M) \longto M \longto \Gamma_{\ast}(\widetilde{M}) \longto H^1_{S_+}(M) \longto 0,
	\end{equation*}
	where $H^i_{S_+}(M)$ denotes the $i$-th local cohomology module with respect to the irrelevant ideal $S_+$.
	
	For a graded $S$-module $M$, the associated sheaf $\widetilde{M}$ is zero if and only if $M$ has the following property: For every (homogeneous) element $u \in M$, there exists a positive integer $k$, such that $fu = 0$ for every $f \in S_k$. Note that this is equivalent to the condition $H^0_{S_+}(M) = M$. The full subcategory of graded modules satisfying this property forms a Serre subcategory $\mathcal{C}$ of $\mathrm{grMod}_S$, and the functors $\widetilde{(\rule{0.25cm}{0.4pt})}$ and $\Gamma_{\ast}$ induce an equivalence of categories
	\begin{equation*}
		\mathrm{grMod}_S / \mathcal{C} \longleftrightarrow \mathrm{QCoh}_X.
	\end{equation*}
	If $M$ is a finitely generated graded $S$-module, then $\widetilde{M}$ is a coherent sheaf on $X$, and if $\sheaff$ is a coherent sheaf, then $\Gamma_{\ast}(\sheaff)$ is a finitely generated graded $S$-module. Hence the two functors restrict to an adjoint pair
	\begin{equation*}
		\widetilde{(\rule{0.25cm}{0.4pt})}: \mathrm{grMod}_S^{\mathrm{fg}} \xrightleftharpoons{\hspace{0.5cm}}  \mathrm{Coh}_X : \Gamma_{\ast}
	\end{equation*}
	between the category of finitely generated graded $S$-modules and the category of coherent sheaves on $X$. The condition $H^0_{S_+}(M) = M$ for $M$ finitely generated, is equivalent to the condition $M_n = 0$ for all $n \gg 0$. The modules satisfying this condition form a Serre subcategory $\mathcal{C}^{\prime}$ of $\mathrm{grMod}_S^{\mathrm{fg}}$, and the restricted functors $\widetilde{(\rule{0.25cm}{0.4pt})}$ and $\Gamma_{\ast}$ induce an equivalence of categories
	\begin{equation*}
		\mathrm{grMod}_S^{\mathrm{fg}} / \mathcal{C}^{\prime} \longleftrightarrow \mathrm{Coh}_X.
	\end{equation*}
	A morphism of (finitely generated) $S$-modules $\varphi: M \rightarrow N$ becomes an isomorphism of (quasi-)coherent sheaves $\widetilde{\varphi}: \widetilde{M} \rightarrow \widetilde{N}$ if and only if $\ker \varphi$ and $\coker \varphi$ lie in $\mathcal{C}^{\prime}$ or $\mathcal{C}$ respectively. We fix this result in the following lemma.
	\begin{lemma}\label{lemma:charGradedHomomorphismIsIsomorphism}
		Let $\varphi: N \to M$ be a homomorphism of finitely generated $S$-modules. Then $\widetilde{\varphi}: \widetilde{N} \to \widetilde{M}$ is an isomorphism if and only if $\varphi_n: N_n \to M_n$ is an isomorphism for all $n \gg 0$.
	\end{lemma} 
	\begin{proof}
		If $\widetilde{N} \cong \widetilde{M}$, then $\ker(\varphi)$ and $\coker(\varphi)$ lie in the Serre subcategory $\mathcal{C}^{\prime}$, which means that they vanish in all large degrees. But this exactly means that $\varphi$ induces isomorphisms $N_n \cong M_n$ for all $n \gg 0$. On the other hand, if $\varphi$ induces isomorphisms in all large degrees, then $\ker(\varphi)$ and $\coker(\varphi)$ belong to $\mathcal{C}^{\prime}$. Thus $\widetilde{\varphi}$ becomes an isomorphism by exactness of the functor $\widetilde{(\rule{0.25cm}{0.4pt})}$.
	\end{proof}

	If $N \subseteq M$ is a graded submodule, and $M$ is finitely generated, then Lemma \ref{lemma:charGradedHomomorphismIsIsomorphism} states that $\widetilde{N} = \widetilde{M}$ if and only if $N_n = M_n$ for all $n \gg 0$.
	
	\begin{lemma}\label{lemma:globalSectionsOfCoherent}
		Let $M = \bigoplus_{n \in \Z} M_n$ be a finitely generated graded $S$-module. Then 
		\begin{equation*}
			\Gamma(X, \widetilde{M}(n)) = M_n
		\end{equation*}
		for all $n \gg 0$.
	\end{lemma}
	\begin{proof}
		The natural homomorphism between the finitely generated graded $S$-modules $M \to \Gamma_{\ast}(\widetilde{M})$ becomes an isomorphism after applying the functor $\widetilde{(\rule{0.25cm}{0.4pt})}$. Now the assertion follows from Lemma \ref{lemma:charGradedHomomorphismIsIsomorphism}.
	\end{proof}

	If $\varphi: \sheaff \to \sheafg$ is a surjective homomorphism of quasi-coherent $\sheafo_X$-modules, the induced maps $\Gamma(X, \sheaff(n)) \to \Gamma(X, \sheafg(n))$ do not have to be surjective for any $n \in \Z$ in general. However, we have the following result in the other direction.
	
	\begin{lemma}\label{lemma:globalSurjectiveImpliesSurjective}
		Let $\varphi: \sheaff \to \sheafg$ be a homomorphism of quasi-coherent $\sheafo_X$-modules and suppose that the induced maps $\Gamma(X, \sheaff(n)) \to \Gamma(X, \sheafg(n))$ are surjective for every $n \gg 0$. Then $\varphi$ is surjective.
	\end{lemma}
	\begin{proof}
		The cokernel $Q$ of the induced homomorphism $\Gamma_{\ast}(\sheaff) \to \Gamma_{\ast}(\sheafg)$ satisfies $Q_n = 0$ for $n \gg 0$ by the hypothesis. From this we conclude that $\widetilde{Q} = 0$. Applying the exact functor $\widetilde{(\rule{0.25cm}{0.4pt})}$ to the sequence 
		\begin{equation*}
			\Gamma_{\ast}(\sheaff) \longto \Gamma_{\ast}(\sheafg) \longto Q,
		\end{equation*}
		we get a sequence of quasi-coherent $\sheafo_X$-modules
		\begin{equation*}
			\widetilde{\Gamma_{\ast}(\sheaff)} \longto \widetilde{\Gamma_{\ast}(\sheafg)} \longto \widetilde{Q} = 0,
		\end{equation*}
		which is exact in the middle. It follows that $\widetilde{\Gamma_{\ast}(\varphi)}$ is surjective. But then already $\varphi$ was surjective because of the natural isomorphisms $\sheaff \cong \widetilde{\Gamma_{\ast}(\sheaff)}$ and $\sheafg \cong \widetilde{\Gamma_{\ast}(\sheafg)}$.
	\end{proof}
	
	It is also well known that for a coherent sheaf $\sheaff$ on $X$, the cohomology modules $H^i(X, \sheaff)$ are finitely generated $R$-modules for every $i \geq 0$. Furthermore, the vanishing theorem of Serre, see \cite[Theorem III.5.2]{Hart}, says that $H^i(X, \sheaff(n)) = 0$ for each $i \geq 1$ and $n \gg 0$. The vanishing theorem can be used to prove that if
	\begin{equation*}
		0 \longto \sheaff \longto \sheafg \longto \sheafh \longto 0
	\end{equation*}
	is a short exact sequence of coherent $\sheafo_X$-modules, then for $n \gg 0$ the sequence
	\begin{equation*}
		0 \longto \Gamma(X, \sheaff(n)) \longto \Gamma(X, \sheafg(n)) \longto \Gamma(X, \sheafh(n)) \longto 0
	\end{equation*}
	is also short exact. Actually, for this statement one does not need the full Serre vanishing theorem. The properties of the functors $\Gamma_{\ast}$ and $\widetilde{(\rule{0.25cm}{0.4pt})}$ described above suffice to establish this fact. This alternative proof then can be used to get the same result even in the case where $\sheaff$ and $\sheafg$ are not coherent as we will show in Lemma \ref{surjectiveGlobalSections}. The key ingredient for this and for some of our results is the following.
	
	\begin{lemma}\label{coherentSubsheaf}
		Let $\varphi: \sheaff \twoheadrightarrow \sheafg$ be a surjective homomorphism of quasi-coherent $\sheafo_X$-modules. Let $\sheafh \subseteq \sheafg$ be a coherent subsheaf. Then there exists a coherent subsheaf $\sheafe \subseteq \sheaff$ such that $\varphi(\sheafe) = \sheafh$.
	\end{lemma}
	\begin{proof}
		Let $\mathcal{K} = \ker \varphi$. Then we get an exact sequence of graded $S$-modules
		\begin{equation*}
			0 \longto \Gamma_{\ast}(\mathcal{K}) \longto \Gamma_{\ast}(\sheaff) \longto \Gamma_{\ast}(\sheafg).
		\end{equation*}
		Denote the image $\Gamma_{\ast}(\varphi)(\Gamma_{\ast}(\sheaff)) \subseteq \Gamma_{\ast}(\sheafg)$ by $N$ and consider the following commutative diagram:
		\begin{equation*}
			\xymatrix{	0 \ar[r] & \widetilde{\Gamma_{\ast}(\mathcal{K})} \ar[r] \ar[d]^-{\cong} & \widetilde{\Gamma_{\ast}(\sheaff)} \ar[d]^-{\cong} \ar[r] & \widetilde{N} \ar[r] \ar[d] & 0 \\
				0 \ar[r] & \mathcal{K} \ar[r] & \ar[r] \sheaff \ar[r] & \sheafg \ar[r] & 0.}
		\end{equation*}
		From this we can deduce that the homomorphism $\widetilde{N} \rightarrow \sheafg$ is an isomorphism. Since $\sheafh$ is coherent, $\Gamma_{\ast}(\sheafh) \subseteq \Gamma_{\ast}(\sheafg)$ is a finitely generated graded submodule. We define
		\begin{equation*}
			L := N \cap \Gamma_{\ast}(\sheafh).
		\end{equation*}
		Consider the exact sequence of graded $S$-modules
		\begin{equation*}
			0 \longto L \longto \Gamma_{\ast}(\sheafh) \longto \Gamma_{\ast}(\sheafh)/L \longto 0.
		\end{equation*}
		The module on the right is canonically isomorphic to $(\Gamma_{\ast}(\sheafh) + N) / N$, and the quasi-coherent sheaf associated to this module is equal to zero because it is a submodule of $\Gamma_{\ast}(\sheafg) / N$ and $\widetilde{\Gamma_{\ast}(\sheafg) / N} = 0$. From this we conclude that $\widetilde{L} \cong \sheafh$. Now let $y_1, \dots, y_r$ be a finite set of homogeneous generators for $L$. Since $L \subseteq N$, we can find preimages $x_i \in \Gamma_{\ast}(\sheaff)$ of $y_i$ for each $i = 1, \dots, r$. Let $E \subseteq \Gamma_{\ast}(\sheaff)$ be the submodule generated by the $x_i$. Then $\Gamma_{\ast}(\varphi)$ induces a surjective homomorphism of finitely generated graded $S$-modules $E \twoheadrightarrow L$. The corresponding homomorphism of quasi-coherent $\sheafo_X$-modules $\widetilde{E} =: \sheafe \twoheadrightarrow \sheafh$ is also surjective.
	\end{proof}
	
	\begin{corollary}
		Let $\varphi: \sheaff \twoheadrightarrow \sheafg$ be a surjective homomorphism of quasi-coherent $\sheafo_X$-modules. Suppose $\sheafg$ is coherent. Then there exists a coherent subsheaf $\sheafe \subseteq \sheaff$ such that the restriction of $\varphi$ to $\sheafe$ is surjective.
	\end{corollary}
	\begin{proof}
		This is just the case $\sheafh = \sheafg$ of Lemma \ref{coherentSubsheaf}.
	\end{proof}
	
	\begin{lemma}\label{surjectiveGlobalSections}
		Let $\varphi: \sheaff \twoheadrightarrow \sheafg$ be a surjective homomorphism of quasi-coherent sheaves on $X$ and suppose $\sheafg$ is coherent. Then for all $n \gg 0$, the map on global sections
		\begin{equation*}
			\Gamma(X, \sheaff(n)) \longto \Gamma(X, \sheafg(n))
		\end{equation*} 
		is surjective.
	\end{lemma}
	\begin{proof}
		Again, denote by $N \subseteq \Gamma_{\ast}(\sheafg)$ the image of $\Gamma_{\ast}(\varphi)$. Then as in the proof of Lemma \ref{coherentSubsheaf}, we see that $N_n = \Gamma_{\ast}(\sheafg)_n = \Gamma(X, \sheafg(n))$ for all $n \gg 0$, which is the assertion.
	\end{proof}

	As a corollary of this, we get:
	\begin{corollary}
		Let
		\begin{equation*}
			0 \longto \sheaff \longto \sheafg \longto \sheafh \longto 0
		\end{equation*}
		be a short exact sequence of $\sheafo_X$-modules and suppose $\sheafh$ is coherent. Then for $n \gg 0$, the sequence
		\begin{equation*}
			0 \longto \Gamma(X, \sheaff(n)) \longto \Gamma(X, \sheafg(n)) \longto \Gamma(X, \sheafh(n)) \longto 0
		\end{equation*}
		is short exact.
	\end{corollary}
	
	The following lemma is a well known result, which we give here for future reference. A proof can be found for example in \cite[Theorème 2.5.3]{EGAIII}.
	\begin{lemma}\label{lemma:classicalHilbertPolynomial}
		Let $R$ be a standard graded algebra such that $R_0$ is artinian. Let $\sheaff$ be a coherent sheaf on $E = \Proj(R)$. Then $\Gamma_{\ast}(\sheaff)$ is a finitely generated graded $R$-module. In particular, every $\Gamma(E, \sheaff(n))$ has finite length. The \emph{Hilbert function} and the \emph{Hilbert polynomial} of $\sheaff$ are defined to be the Hilbert function and Hilbert polynomial of $\Gamma_{\ast}(\sheaff)$, i.e.
		\begin{equation*}
			H^E_{\sheaff}(n) = H_{\Gamma_{\ast}(\sheaff)}(n) = \len(\Gamma(E, \sheaff(n)))
		\end{equation*}
		and
		\begin{equation*}
			h^E_{\sheaff}(n) = h_{\Gamma_{\ast}(\sheaff)}(n).
		\end{equation*}
		For $n \gg 0$ we have $H^E_{\sheaff}(n) = h^E_{\sheaff}(n)$.
	\end{lemma}
	
	The Hilbert polynomial is additive in short exact sequences.
	\begin{lemma}
		Let $R$ be a standard graded algebra, such that $R_0$ is artinian and $E = \Proj(R)$. If
		\begin{equation*}
			0 \longto \sheafg \longto \sheaff \longto \sheafh \longto 0
		\end{equation*}
		is a short exact sequence of coherent $\sheafo_E$-modules, then 
		\begin{equation*}
			h^E_{\sheaff}(n) = h^E_{\sheafg}(n) + h^E_{\sheafh}(n).
		\end{equation*}
	\end{lemma}
	
	\section{Closed Subschemes and Annihilator Sheaves}
	
	\begin{definition}
		Let $\sheaff$ be a quasi-coherent sheaf on $X = \Proj(S)$. Then the \emph{annihilator sheaf} $\mathcal{A}\mathrm{nn}(\sheaff) \subseteq \sheafo_X$ is the kernel of the homomorphism 
		\begin{equation*}
			\sheafo_X \longto \ShHom_{\sheafo_X}(\sheaff, \sheaff),
		\end{equation*}
		which sends a section $f \in \Gamma(U, \sheafo_X)$ to the homomorphism
		\begin{equation*}
			\sheaff|_U \longto \sheaff|_U, \quad s \longmapsto f \cdot s.
		\end{equation*}
	\end{definition}
	We note here, that even if $\sheaff$ is quasi-coherent, the sheaf $\ShHom_{\sheafo_X}(\sheaff, \sheaff)$ need not be quasi-coherent. As a consequence it is not guaranteed that the annihilator sheaf $\mathcal{A}\mathrm{nn}(\sheaff)$ is coherent and there are indeed examples, where this is not true. 
	
	\begin{example}
		Consider the quasi-coherent sheaf on $\spec(\Z)$ defined by the $\Z$-module $M = \Z[\frac{1}{2}]/\Z \subseteq \Q/\Z$. Every element of $M$ is annihilated by some power of $2$, while multiplication with any odd integer $l$ is an automorphism of $M$. Now at $\idp = (2) \in \spec(\Z)$ the stalk $\mathcal{A}\mathrm{nn}(M)_{\idp}$ is equal to zero, because no element of $\Z_{(2)}$ annihilates all of $M$. But if $\idp \neq (2)$, then $\mathcal{A}\mathrm{nn}(M)_{\idp} = \Z_{\idp}$, because $M_{\idp} = 0$. But then $\mathcal{A}\mathrm{nn}(M)$ can not be coherent, because its support is equal to $\spec(\Z) \setminus \{(2)\}$, which is not closed.
	\end{example}

	As we have seen, the annihilator sheaf does not need to be coherent and hence does not define a closed subscheme of $X$ in general. On the other hand, if $\sheaff$ is coherent, then so is $\ShHom_{\sheafo_X}(\sheaff, \sheaff)$, and hence also $\mathcal{A}\mathrm{nn}(\sheaff)$ is coherent and hence defines a closed subscheme of $X$, whose underlying topological space is the support of $\sheaff$. Furthermore, in this case the natural homomorphism $\sheafAnn(\sheaff)_{\idp} \to \Ann_{\sheafo_{X, \idp}}(\sheaff_{\idp})$ is an isomorphism, see \cite[Lemma 17.23.2]{Sta}.
	
	We cite the following lemma from the stacks project:
	\begin{lemma}\cite[Lemma 17.23.3]{Sta}
		Let $\sheaff$ be a quasi-coherent sheaf on $X$ and $\sheafi \subseteq \mathcal{A}\mathrm{nn}(\sheaff)$ an ideal sheaf contained in the annihilator sheaf of $\sheaff$. Then $\sheaff$ has a natural $\sheafo_X/\sheafi$-module structure.
	\end{lemma}
	
	\begin{corollary}\label{corollary:natHomIsIsomAnnihilators}
		Let $\sheaff$ be a quasi-coherent sheaf on $X$ and $\sheafi \subseteq \mathcal{A}\mathrm{nn}(\sheaff)$ a quasi-coherent ideal sheaf contained in the annihilator sheaf of $\sheaff$. Denote by 
		\begin{equation*}
			j: V(\sheafi) \longhookrightarrow X
		\end{equation*}
		the inclusion of the closed subscheme defined by $\sheafi$. Then the natural map $\sheaff \rightarrow j_{\ast}j^{\ast}\sheaff$ is an isomorphism.
	\end{corollary}
	
	\begin{proof}
		For the annihilator sheaf $\mathcal{A}\mathrm{nn}(\sheaff)$ we have the inclusion
		\begin{equation*}
			\mathcal{A}\mathrm{nn}(\sheaff)_p \subseteq \mathrm{Ann}(\sheaff_p).
		\end{equation*}
		Hence, if $\sheafi \subseteq \mathcal{A}\mathrm{nn}(\sheaff)$ is a quasi-coherent subsheaf, we have $\sheafi_p \subseteq \mathrm{Ann}(\sheaff_p)$. To see that the natural homomorphism $\sheaff \rightarrow j_{\ast}j^{\ast}\sheaff$ is an isomorphism, it is enough to see that it is an isomorphism on stalks. The stalk of $j_{\ast}j^{\ast}\sheaff$ at a point $p \in X$ is
		\begin{equation*}
			(j_{\ast}j^{\ast}\sheaff)_p = \sheaff_p \otimes_{\sheafo_{X,p}} \sheafo_{X,p}/\sheafi_p \cong \sheaff_p/\sheafi_p \cdot \sheaff_p.
		\end{equation*}
		But $\sheafi_p \cdot \sheaff_p = 0$, so the assertion follows.
	\end{proof}
	
	\begin{definition}
		Let $Z \subseteq X$ be a closed subscheme with corresponding ideal sheaf $\sheafi = \sheafi(Z)$. A quasi-coherent $\sheafo_X$-module $\sheaff$ is \emph{coherent on $Z$}, if $\sheaff$ is coherent and $\sheafi \subseteq \mathcal{A}\mathrm{nn}(\sheaff)$.
	\end{definition}
	
	\begin{remark}
		If $j: Z \hookrightarrow X$ is a closed subscheme with corresponding quasi-coherent sheaf of ideals $\sheafi(Z) \subseteq \sheafo_X$, then $j_{\ast} j^{\ast}\sheaff$ is naturally isomorphic to $\sheaff \otimes_{\sheafo_X} \sheafo_X / \sheafi(Z)$.
	\end{remark}

	\begin{lemma}
		Let $\sheaff$ be a coherent $\sheafo_X$-module and $j: Z \hookrightarrow X$ a closed subscheme. Then $\sheaff$ is coherent on $Z$ if and only if the natural homomorphism $\sheaff \to j_{\ast}j^{\ast} \sheaff$ is an isomorphism.
	\end{lemma}
	\begin{proof}
		If $\sheaff$ is coherent on $Z$, then the natural homomorphism is an isomorphism by Corollary \ref{corollary:natHomIsIsomAnnihilators}. Now denote by $\sheafi$ the ideal sheaf of $Z$. If the natural homomorphism is not an isomorphism, then for some $\idp \in X$ the natural map $\sheaff_{\idp} \to \sheaff_{\idp}/(\sheafi_{\idp} \cdot \sheaff_{\idp})$ is not an isomorphism, hence $\sheafi_{\idp} \cdot \sheaff_{\idp} \neq 0$. But then $\sheafi_{\idp} \nsubseteq \Ann_{\sheafo_{X, \idp}}(\sheaff_{\idp}) = \sheafAnn(\sheaff)_{\idp}$.
	\end{proof}
	
	\begin{lemma}
		If $\sheaff$ is coherent on $Z$, then every quasi-coherent subsheaf ${\sheafg \subseteq \sheaff}$ and every quasi-coherent quotient sheaf $\sheaff/\sheafg$ is also coherent on $Z$. 
	\end{lemma}
	
	\begin{proof}
		Clearly any quasi-coherent subsheaf and quotient sheaf of $\sheaff$ are again coherent. Furthermore, we have $\sheafAnn(\sheaff) \subseteq \sheafAnn(\sheafg) \cap \sheafAnn(\sheaff/\sheafg)$, which shows the assertion.
	\end{proof}
	
	\begin{example}\label{example:coherentOnZExtenstion}
		Coherent sheaves on $Z$ are not closed under extensions. This can already be seen in the affine situation. Consider the short exact sequence of $\Z$-modules
		\begin{equation*}
			0 \longto \Z/(3) \xlongrightarrow{\cdot 3} \Z/(9) \longto \Z/(3) \longto 0.
		\end{equation*}
		The outer two are $\Z/(3)$-modules, but the one in the middle is not.
	\end{example}
	
	If $\sheaff$ is coherent on $Z$, then necessarily $\Supp(\sheaff) \subseteq Z$. Example \ref{example:coherentOnZExtenstion} shows that the converse is not true, i.e. $\sheaff$ coherent and $\Supp(\sheaff) \subseteq Z$ does not imply $\sheaff$ is coherent on $Z$. If $\sheafi$ is the ideal sheaf corresponding to the closed subscheme $Z \subseteq X$, we denote by $Z^{(k)}$ the closed subscheme corresponding to the quasi-coherent ideal sheaf $\sheafi^k$ and call it the $k$-th neighborhood of $Z$ in $X$ With this we have the following result.
	
	\begin{lemma}\label{lemma:coherentWithSupp}
		Let $X$ be a noetherian scheme and $\sheaff$ be a coherent $\sheafo_X$-module with $\Supp(\sheaff) \subseteq Z$. Then there exists $k \in \N$ such that $\sheaff$ is coherent on $Z^{(k)}$.
	\end{lemma}
	\begin{proof}
		Let $X = \bigcup_{i=1}^m U_i$ be a covering of $X$ by open affine subsets. On each $U_i$, we have an isomorphism $\sheaff|_{U_i} \cong \widetilde{M_i}$ with a finitely generated $\sheafo_X(U_i)$-module $M_i$. Let $\sheafi$ be the coherent ideal sheaf of $Z$ and $I_i = \sheafi|_{U_i}$. Since $\Supp(\sheaff) \subseteq Z$, there exists for each $i = 1, \dots, m$ an integer $k_i \in \N$ such that $I_i^k$ annihilates $M_i$. Set $k = \max_i(k_i)$, then $I_i^k$ annihilates $M_i$ for each $i = 1, \dots, m$. But this means that $\sheafi_k$ annihilates $\sheaff$ and so $\sheaff$ is coherent on $Z^{(k)}$.
	\end{proof}

	In the last part of this section, we want to mention a torsion theory for quasi-coherent $\sheafo_X$-modules, which is defined for any closed subset $V \subseteq X$. We make the following definition:
	
	\begin{definition}\label{definition:sectionsWithSupport}
		Let $X$ be a scheme, $V \subseteq X$ a closed subset, and $\sheaff$ a quasi-coherent $\sheafo_X$-module. Then the presheaf defined by
		\begin{equation*}
			U \longmapsto \{ s \in \Gamma(U, \sheaff) \ | \ \Supp(s) \subseteq V \cap U \}
		\end{equation*}
		is a quasi-coherent subsheaf of $\sheaff$, which we denote by $\sheaff_V \subseteq \sheaff$. It is called the \emph{sheaf of sections with support in $V$} of $\sheaff$.
	\end{definition}
	A quasi-coherent $\sheafo_X$-module $\sheaff$ has support in $V$ if and only if $\sheaff_V = \sheaff$. If $\sheafi$ is a sheaf of ideals defining $V$, then over an open affine subset $U \subseteq X$ a section $s \in \sheaff(U)$ has support in $U \cap V$ if and only if $\sheafi(U)^k \cdot s = 0$ for some $k \in \N$. On the other hand, if $\sheaff_V = 0$, then we call $\sheaff$ a \emph{$V$-torsion-free} sheaf. Now for any quasi-coherent $\sheafo_X$-module $\sheaff$ we can consider the short exact sequence.
	\begin{equation*}
		0 \longto \sheaff_V \longto \sheaff \longto \sheaff / \sheaff_V \longto 0.
	\end{equation*}
	The quotient $\sheaff / \sheaff_V$ will then always be $V$-torsion-free as the following lemma shows.
	\begin{lemma}\label{lemma:supportTorsionTheory}
		Let $\sheaff$ be a quasi-coherent $\sheafo_X$-module and $V \subseteq X$ a closed subset. Then the quotient $\sheafg = \sheaff / \sheaff_V$ is $V$-torsion-free.
	\end{lemma}
	\begin{proof}
		We have to see that no section of $\sheafg$ over some open affine subset $U \subseteq X$ has support contained in $E$. Over such an open affine subset we have
		\begin{equation*}
			\sheafg(U) = \sheaff(U) / \sheaff_V(U)
		\end{equation*}
		Now let $I$ be an ideal defining $V$ in $U$ and let $[s] \in \sheafg(U)$ be a section with support in $U \cap V$ represented by a section $s \in \sheaff(U)$. Then $I^k \cdot [s] = 0$ if and only if $I^k \cdot s \in \sheaff_V(U)$, but then there exists $l \in \N$ such that $I^{k+l} \cdot s = 0$ by definition of $\sheaff_V$ and hence $s \in \sheaff_V(U)$ already. This shows that $\sheafg_V(U) = 0$ for any open affine $U \subseteq X$ and hence $\sheafg$ is $V$-torsion-free.
	\end{proof}

	\chapter{Filtered Modules}\label{section:filteredModules}
		
	This chapter deals with basic aspects of filtered modules over a noetherian local ring. Most of the motivation and examples of the later chapters arise from filtered modules. Unless otherwise stated, all rings are assumed to be commutative with identity. Throughout the text, $R$ will denote a local noetherian ring with maximal ideal $\idm$. The $\idm$-adic filtration $R_n := \idm^n$ makes $R$ into a \emph{filtered ring}. We note here that almost every result in this thesis is also valid if we replace good $\idm$-filtrations by good $I$-filtrations for any $\idm$-primary ideal $I$, i.e. an ideal with the property that $R/I$ is artinian. The only exception to this are the results in Section \ref{section:geometricProperties}.
		
	\section{The Category of Filtered Modules}
	
	\begin{definition}\label{definition:filteredModOld}
		Let $M$ be an $R$-module together with a decreasing filtration $\{M_n\}_{n \in \Z}$ such that $M_n = M$ for all $n \ll 0$. We call it an \emph{$\idm$-filtration}, if 
		\begin{equation*}
			\idm M_n \subseteq M_{n+1}
		\end{equation*}
		for every integer $n \in \Z$. Furthermore, we call the filtration a \emph{good $\idm$-filtration}, if in addition
		\begin{equation*}
			\idm M_n = M_{n+1}
		\end{equation*}
		for all $n \gg 0$.
	\end{definition}
	
	Whenever we say that $M$ is a filtered $R$-module, we mean that $M$ carries an $\idm$-filtration $\{M_n\}_{n \in \Z}$. A \emph{morphism of filtered $R$-modules} $\varphi: M \rightarrow N$ is a homomorphism of the underlying $R$-modules such that $\varphi(M_n) \subseteq N_n$ for every $n \in \Z$. 
	
	\begin{example}
		\begin{enumerate}
			\item If $M$ is an $R$-module, then the $\idm$-adic filtration
			\begin{equation*}
				M_n = \idm^n M
			\end{equation*}
			defines a good $\idm$-filtration on $M$.
			\item If $(M, \{M_n\}_{n \in \Z})$ is any filtered $R$-module, then for an integer $k \in \Z$, we define the $k$-th shift $M(k)$ of $M$ to be the filtered $R$-module
			\begin{equation*}
			 	M(k) := (M, \{M_{n+k}\}_{n \in \Z}).
			\end{equation*}
			If $\{M_n\}_{n \in \Z}$ is a good $\idm$-filtration, then the shifted filtration $\{M_{n+k}\}_{n \in \Z}$ is also good.
		\end{enumerate}
	\end{example}

	\begin{remark}
		In Section \ref{subsection:ThickAndFiltered} we will work with a slightly more general definition of a filtered module, see Definition \ref{definition:filteredModNew}. We only use this more general definition to make the construction in Definition \ref{definition:filteredModuleOfHilbertSheaf} more natural, i.e. independent of some arbitrary choice. The two definitions agree for noetherian modules.
	\end{remark}

	\begin{definition}
		Let $(M, \{M_n\}_{n \in \Z})$ be a filtered $R$-module and $u \in M$ an element. The \emph{order} $\nu_M(u)$ of $u$ with respect to the filtration $\{M_n\}_{n \in \Z}$ is the largest integer $d \in \Z$ such that $u \in M_d$. 
	\end{definition}

	\begin{remark}
		Let $(M, \{M_n\}_{n \in \Z})$ be a filtered $R$-module and $u \in M$. Then $\nu_M(u) = d$ if and only if $u \in M_d \setminus M_{d+1}$. Furthermore, since the filtration is an $\idm$-filtration, we have for any $f \in R$ that $\nu_M(fu) \geq \nu_M(u) + \nu_R(f)$, where $\nu_R(f)$ denotes the order of $f$ with respect to the $\idm$-adic filtration on $R$.
	\end{remark}

	\begin{lemma}
		Let $\varphi: (M, \{M_n\}_{n \in Z}) \to (N, \{N_n\}_{n \in \Z})$ be a filtered morphism. Then for every $u \in M$ we have $\nu_N(\varphi(u)) \geq \nu_M(u)$.
	\end{lemma}
	\begin{proof}
		Let $d = \nu_M(u)$. Then we have $u \in M_d$ and thus $\varphi(u) \in N_d$ because $\varphi$ is a filtered morphism. But this implies $\nu_N(\varphi(u)) \geq d$.
	\end{proof}

	Let $(M, \{M_n\}_{n \in \Z})$ be a filtered module and $N \subseteq M$ a submodule. The filtration of $M$ induces the filtration
	\begin{equation*}
		N_n = N \cap M_n.
	\end{equation*}
	of $N$. This is an $\idm$-filtration on $N$, because we have
	\begin{equation*}
		\idm N_n = \idm (N \cap M_n) \subseteq (\idm N) \cap (\idm M_n) \subseteq N \cap M_{n+1}. 
	\end{equation*} 
	We call it the \emph{induced filtration} on $N$. Moreover, if $\varphi: M \rightarrow Q$ is a surjective homomorphism of $R$-modules, i.e. $Q$ is a quotient of $M$, then we define
	\begin{equation*}
		Q_n = \varphi(M_n).
	\end{equation*}
	Since $\varphi(\idm M_n) = \idm \varphi(M_n)$, this defines an $\idm$-filtration on $Q$, which we call the \emph{quotient filtration} on $Q$. If we identify $Q$ with $M/N$, where $N = \ker(\varphi)$, then the $n$-th module in the filtration is given by $(M_n + N)/N$.
	
	\begin{lemma}
		Let $(M, \{M_n\}_{n \in \Z})$ be a finitely generated good filtered $R$-module and let $N \subseteq M$ be a submodule of $M$ and $Q = M/N$ the corresponding quotient. Then the induced filtration on $N$ and the quotient filtration on $Q$ are good $\idm$-filtrations.
	\end{lemma}
	\begin{proof}
		The assertion about the induced filtration is the lemma of Artin-Rees, see \cite[Lemma 5.1]{Eis}. The goodness of the quotient filtration follows from the fact that $\varphi(\idm M) = \idm \varphi(M)$ for any $R$-module homomorphism ${\varphi: M \rightarrow Q}$.
	\end{proof}	

	\begin{remark}
		If $(M, \{M_n\}_{n \in \Z})$ is a filtered $R$-module and $k \in \Z$ is a fixed integer, we can consider $M_k \subseteq M$ as a filtered submodule of $M$ by giving it the induced filtration. We then have
		\begin{equation*}
			(M_k)_n = \begin{cases}
				M_k, \quad n \leq k \\
				M_n, \quad n > k.
			\end{cases}
		\end{equation*}
		In particular, we have $(M_k)_n = M_n$ for $n \gg 0$.
	\end{remark}
	
	The category of filtered $R$-modules and filtered morphisms is additive and has kernels and cokernels. Thus, it is pre-abelian in the terminology of \cite[p. 24]{Popescu}. The kernel of a filtered morphism $\varphi: M \rightarrow N$ is the kernel of the underlying $R$-module homomorphism $\varphi$, together with the induced filtration. Similarly, the cokernel of the filtered morphism is the cokernel of  the underlying $R$-module homomorphism $\varphi$ with the quotient filtration. The category of filtered $R$-modules is not abelian as the following example shows.
	\begin{example}
		It is easily seen that a filtered morphism is a monomorphism (resp. epimorphism) in the categorical sense, if and only if the underlying homomorphism of $R$-modules is a monomorphism (resp. epimorphism). Consider the filtered morphism
		\begin{equation*}
			\varphi: R(1) \longrightarrow R,
		\end{equation*}
		where the underlying homomorphism of $R$-modules is the identity on $R$. Then $\varphi$ is both mono and epi, but it does not have an inverse in the category of filtered modules.
	\end{example}

	In a pre-abelian category, all pullbacks and pushouts can be constructed in the same way as in an abelian category. Given two morphisms $\varphi$ and $\psi$
	\begin{equation*}
		\xymatrix{ 	& V \ar[d]^-{\varphi} \\
					W \ar[r]_-{\psi} & Z,}
	\end{equation*} 
	their pullback is given by the kernel of the morphism $(\varphi, -\psi): V \oplus W \rightarrow Z$. In the category of filtered $R$-modules, we can identify this pullback to be the submodule
	\begin{equation*}
		U = \{(x, y) \in V \oplus W \ | \ \varphi(v) = \psi(w)\} \subseteq V \oplus W,
	\end{equation*}
	together with the induced filtration.
	Similarly, the pushout of two morphisms
	\begin{equation*}
		\xymatrix{U \ar[r]^-{\varphi} \ar[d]_-{\psi} & V \\
					W}
	\end{equation*}
	in an arbitrary pre-abelian category is given by the cokernel of the morphism $(\varphi, -\psi): U \rightarrow V \oplus W$. In the case of filtered $R$-modules, we can identify this with the quotient 
	\begin{equation*}
		Z = \frac{V \oplus W}{\{(\varphi(u), -\psi(u)) \ | \ u \in U\}},
	\end{equation*}
	together with the quotient filtration.
	
	\section{Strict Morphisms and Exact Sequences}
	
	Although the category of filtered $R$-modules is not abelian, it is possible to speak about exact sequences of filtered $R$-modules. The right framework in which to formulate this, is the one of exact categories in sense of Quillen, see \cite[\S 2]{Quillen}.
	
	\begin{definition}
		A morphism of filtered $R$-modules $\varphi: (M, \{M_n\}) \rightarrow (N, \{N_n\})$ is called \emph{strict}, if 
		\begin{equation*}
			\varphi(M_n) = N_n \cap \varphi(M)
		\end{equation*}
		for every $n \geq 0$. A sequence of morphisms 
		\begin{equation*}
			0 \longto (M, \{M_n\}) \longto (N, \{N_n\}) \longto (L, \{L_n\}) \longto 0
		\end{equation*}
		will be called a \emph{short exact sequence} of filtered $R$-modules, if the underlying sequence of $R$-modules is exact and the morphisms are strict.
	\end{definition}
	A morphism $\varphi$ appearing as the first morphism in a short exact sequence is called a \emph{strict monomorphism}. Similarly, a morphism $\psi$ appearing as the second morphism of a short exact sequence is called a \emph{strict epimorphism}.

	\begin{remark}
		If the filtered morphism ${\psi: (M, \{M_n\}) \rightarrow (N, \{N_n\})}$ is injective, we may identify $M$ with $\im(\psi)$. Then $\psi$ is strict if and only if the filtration on $M$ is the induced filtration from $(N, \{N_n\})$. A surjective filtered morphism $\varphi: (N, \{N_n\}) \rightarrow (L, \{L_n\})$ is strict if and only if $L_n = \varphi(N_n)$. In other words, $\{L_n\}$ is the quotient filtration on $L$ with respect to $\varphi$ and $\{N_n\}$.  In particular, a sequence of filtered morphisms
		\begin{equation*}
			(M, \{M_n\}) \xlongrightarrow{\varphi} (N, \{N_n\}) \xlongrightarrow{\psi} (L, \{L_n\})
		\end{equation*}
		is exact if and only if $\varphi$ is the kernel of $\psi$ and $\psi$ is the cokernel of $\varphi$. Thus, a morphism $\varphi$ of filtered $R$-modules is a strict monomorphism if and only if it is a kernel, and a morphism $\psi$ is a strict epimorphism if and only if it is a cokernel.
	\end{remark}

	\begin{remark}\label{remark:ses}
		If 
		\begin{equation*}
			0 \longto U \longto M \longto N \longto 0
		\end{equation*}
		is a short exact sequence of filtered $R$-modules, then for every integer $n \in \Z$, the sequences
		\begin{equation*}
			0 \longto U_n \longto M_n \longto N_n \longto 0
		\end{equation*}
		and
		\begin{equation*}
			0 \longto U/U_n \longto M/M_n \longto N/N_n \longto 0
		\end{equation*}
		are short exact sequences of $R$-modules.
	\end{remark}

	\begin{lemma}\label{lemma:filteredModIsExact}
		The category of filtered $R$-modules, together with the exact sequences of filtered $R$-modules, is an exact category in the sense of Quillen.
	\end{lemma}

	\begin{proof}
		We have to see that a pushout of a strict monomorphism is again a strict monomorphism, and dually, the pullback of a strict epimorphism is an epimorphism. We only prove the statement about pushouts here and leave the one for pullbacks to the reader. For the part concerning pushouts of strict monomorphisms, we have to show that in a pushout square of filtered $R$-modules
		\begin{equation*}
			\xymatrix{	U \ar[r]^-{\mu} \ar[d]_-{\varphi} & V \ar[d]^-{\psi} \\
						W \ar[r]_-{\nu} & Z,}
		\end{equation*}
		if $\mu$ is a strict monomorphism, then so is $\nu$. It is clear, that $\nu$ is a monomorphism by considering the underlying homomorphisms of $R$-modules. We have to prove the identity $\nu(W_n) = \nu(W) \cap Z_n$, where the inclusion $\subseteq$ is clear. By the explicit description of $Z$ as
		\begin{equation*}
			Z = \frac{V \oplus W}{\{(\varphi(u), -\psi(u)) \ | \ u \in U\}} = \frac{V \oplus W}{Y},
		\end{equation*} 
		we see that the filtration on $Z$ is given by
		\begin{equation*}
			Z_n = \frac{(V_n \oplus W_n) + Y}{Y}.
		\end{equation*}
		Let $z \in \nu(W) \cap Z_n$. Then $z = [(0, w)]$ for some $w \in W$ and we have to see that $w \in W_n$. The condition $z \in Z_n$ states that $z$ can also be represented by a pair $z = [(v, w^{\prime})]$ with $v \in V_n$ and $w^{\prime} \in W_n$. From this, we get the equation
		\begin{equation*}
			(v, w - w^{\prime}) = (\mu(u), \varphi(u))
		\end{equation*}
		for some $u \in U$. But since $\mu$ is a strict monomorphism and $v \in V_n$, it follows that $u \in U_n$. Hence $\varphi(u) = w^{\prime} - w \in W_n$. From this we can conclude that $w \in W_n$.
	\end{proof}
	
	\begin{remark}
		A pre-abelian category $\mathcal{A}$ with the property that all kernel-cokernel sequences define an exact structure on $\mathcal{A}$ is called \emph{quasi-abelian} in the literature. Hence, Lemma \ref{lemma:filteredModIsExact} states that the category of filtered $R$-modules is quasi-abelian.
	\end{remark}

	We also consider the following weakening of strictness of a morphism:
	
	\begin{definition}
		A morphism ${\varphi: (M, \{M_n\}) \rightarrow (N, \{N_n\})}$ of filtered $R$-modules is called \emph{asymptotically strict}, if 
		\begin{equation*}
			\varphi(M_n) = N_n \cap \varphi(M)
		\end{equation*}
		for every $n \gg 0$.
	\end{definition}

	\begin{definition}
		A sequence of morphisms of filtered modules
		\begin{equation*}
			0 \longto M \xlongrightarrow{\varphi} N \xlongrightarrow{\psi} L \longto 0
		\end{equation*}
		is called an \emph{asymptotically short exact sequence} if the corresponding sequences
		\begin{equation*}
			0 \longto M_n \longto N_n \longto L_n \longto 0
		\end{equation*}
		are short exact sequences of $R$-modules for every $n \gg 0$. In this situation, $\varphi$ is called an \emph{asymptotically strict monomorphism} and $\psi$ is called an \emph{asymptotically strict epimorphism}.
	\end{definition}

	\begin{lemma}\label{lemma:charAsymStrict}
		Let 
		\begin{equation*}
			0 \longto M \longto N \longto L \longto 0
		\end{equation*}
		be a sequence of morphisms of filtered modules. The sequence is asymptotically strict exact if and only if there exists $n \in \N$ such that the induced sequence of filtered submodules
		\begin{equation*}
			0 \longto M_n \longto N_n \longto L_n \longto 0
		\end{equation*}
		is a short exact sequence of filtered modules.
	\end{lemma}

	\begin{proof}
		The sequence is asymptotically short exact if and only if there exists $n \in \N$ such that the sequences
		\begin{equation*}
			0 \longto M_k \longto N_k \longto L_k \longto 0
		\end{equation*}
		are short exact for every $k \geq n$. But this is clearly equivalent to the statement that 
		\begin{equation*}
			0 \longto M_n \longto N_n \longto L_n \longto 0
		\end{equation*}
		is a strict short exact sequence by Remark \ref{remark:ses}.
	\end{proof}

	\begin{lemma}
		For an asymptotically strict exact sequence of filtered modules
		\begin{equation*}
			0 \longto M \longto N \longto L \longto 0,
		\end{equation*}
		there exists $n \in \N$ such that the corresponding sequences of $R$-modules
		\begin{equation*}
			0 \longto M_n / M_k \longto N_n / N_k \longto L_n / L_k \longto 0
		\end{equation*}
		are short exact for every $k \geq n$.
	\end{lemma}
	\begin{proof}
		This follows immediately from Lemma \ref{lemma:charAsymStrict} and Remark \ref{remark:ses}.
	\end{proof}

	\section{Graded Modules Associated to a Filtered Module}
	
	We first introduce the different graded rings associated to a local ring $(R, \idm)$.
	
	\begin{definition}
		The \emph{Rees algebra} of a local ring $(R, \idm)$ is defined to be the standard graded $R$-algebra
		\begin{equation*}
			S(R) := \bigoplus_{n \geq 0} \idm^n t^n = R[\idm t].
		\end{equation*} 
		The \emph{extended Rees algebra} of $R$ is the $\Z$-graded $R$-algebra
		\begin{equation*}
			T(R) := \bigoplus_{n \in \Z} \idm^n t^n = R[\idm t, t^{-1}].
		\end{equation*}
		Here, $\idm^n$ has to be interpreted as $R$ if $n \leq 0$. 
		The \emph{associated graded ring} $\gr(R)$ of $R$ is the graded $k$-algebra
		\begin{equation*}
			\gr(R) := \bigoplus_{n \in \Z} \idm^n/\idm^{n+1}.
		\end{equation*}
	\end{definition}
	
	We usually fix the local ring $R$ and set $S = S(R)$ and $T = T(R)$. The associated graded ring is the quotient of the Rees algebra
	\begin{equation*}
		\gr(R) = S / \idm S.
	\end{equation*}
	Geometrically, the Rees algebra corresponds via the $\Proj$-construction to the blow-up $X = \Proj(S)$ of $\spec(R)$ at the ideal $\idm$. The associated graded ring corresponds to the fiber $E$ over $\idm$ of the morphism of schemes $X \rightarrow \spec(R)$. We have $E = \Proj(\gr(R))$, and for the coherent sheaf associated to the graded $S$-module $\gr(R)$ we have $\widetilde{\gr(R)} = j_{\ast} \sheafo_E$, where $j: E \hookrightarrow X$ is the inclusion of the closed subscheme $E$. By a common abuse of notation, we often write $\sheafo_E$ instead of $j_{\ast}\sheafo_E$. 
	
	Furthermore, $S \subset T$ is a graded subalgebra and hence $T$ is a graded $S$-module. The quasi-coherent $\sheafo_X$-module defined by $T$ is the structure sheaf $\sheafo_X$ as the following lemma shows. 
	\begin{lemma}\label{lemma:sheafAssocToT}
		The quasi-coherent $\sheafo_X$-module defined by the graded $S$-module $T$ is the structure sheaf $\sheafo_X$, i.e.
		\begin{equation*}
			\widetilde{T} = \sheafo_X.
		\end{equation*}
	\end{lemma}
	\begin{proof}
		This follows by applying the functor $\widetilde{(\rule{0.25cm}{0.4pt})}$ to the short exact sequence of graded $S$-modules
		\begin{equation*}
			0 \longto S \longto T \longto T/S \longto 0.
		\end{equation*}
		Since $(T/S)_n = 0$ for $n \geq 0$, we have $\widetilde{T/S} = 0$ and hence $\widetilde{S} = \sheafo_X = \widetilde{T}$.
	\end{proof}
	The ideal $\idm T \subset T$ is contained in the principal ideal $(t^{-1}) \subset T$ and we can write $\gr(R)$ also as a quotient of $T$. We have the short exact sequence of graded $T$-modules (and hence also of graded $S$-modules)
	\begin{equation*}
		0 \longto T(1) \xlongrightarrow{\cdot t^{-1}} T \longto \gr(R) \longto 0.
	\end{equation*}
	Using that $\widetilde{T} = \sheafo_X$, we get a corresponding short exact sequence of coherent $\sheafo_X$-modules
	\begin{equation*}
		0 \longto \sheafo_X(1) \longto \sheafo_X \longto \sheafo_E \longto 0.
	\end{equation*}
	
	Similar constructions can be done for every filtered $R$-module.
	
	\begin{definition}\label{definition:quasi-coherentModulesFromFiltered}
		Let $(M, \{M_n\}_{n \in \Z})$ be a filtered $R$-module. The \emph{Rees module} of $M$ is defined as
		\begin{equation*}
			S(M) := \bigoplus_{n \geq 0} M_n t^n.
		\end{equation*}
		The \emph{extended Rees module} is defined as
		\begin{equation*}
			T(M) := \bigoplus_{n \in \Z} M_n t^n
		\end{equation*}
		and the \emph{associated graded module} of $M$ is defined as
		\begin{equation*}
			\gr(M) := \bigoplus_{n \in \Z} M_n/M_{n+1}.
		\end{equation*}
		$S(M)$ is a graded $S$-module, $T(M)$ is a graded $T$-module, and $\gr(M)$ is a graded $\gr(R)$-module in the natural ways. These graded modules give rise to quasi-coherent $\sheafo_X$-modules
		\begin{equation*}
			\sheafs(M) := \widetilde{S(M)} = \widetilde{T(M)}
		\end{equation*}
		and 
		\begin{equation*}
			\sheafu(M) := \widetilde{U(M)}
		\end{equation*}
		and
		\begin{equation*}
			\sheafgr(M) := \widetilde{\gr(M)}.
		\end{equation*}
	\end{definition}
	
	The constructions $S(M)$, $T(M)$ and $\gr(M)$ are functorial, i.e. for any morphism of filtered $R$-modules $\varphi: (M, \{M_n\}) \rightarrow (N, \{N_n\})$, we get induced homomorphisms of graded modules 
	\begin{equation*}
		S(\varphi): S(M) \longrightarrow S(N), \quad ut^n \longmapsto \varphi(u)t^n,
	\end{equation*}
	and
	\begin{equation*}
		T(\varphi): T(M) \longrightarrow T(N), \quad ut^n \longmapsto \varphi(u)t^n,
	\end{equation*}
	and
	\begin{equation*}
		\gr(\varphi): \gr(M) \longrightarrow \gr(N), \quad [u] \longmapsto [\varphi(u)].
	\end{equation*}
	Furthermore, they are compatible with composition of filtered morphisms, i.e. if $\varphi: (M, \{M_n\}) \to (N, \{N_n\})$ and $\psi: (N, \{N_n\}) \to (L, \{L_n\})$ are filtered morphisms, then $S(\psi \circ \varphi) = S(\psi) \circ S(\varphi)$ and similar for $T$ and $\gr$.

	\begin{example}
		Let $f \in \idm^d$ be an element of $R$. This defines a filtered morphism $\cdot f: R(-d) \to R$. The corresponding graded homomorphisms are multiplication with $ft^d$ for $T(\rule{0.25cm}{0.4pt})$ and $S(\rule{0.25cm}{0.4pt})$ and multiplication with $[f] \in \idm^d/\idm^{d+1}$ for $\gr(\rule{0.25cm}{0.4pt})$, i.e.
		\begin{equation*}
			T(-d) \longto T, \quad gt^k \longmapsto (ft^d) \cdot (gt^k) = fgt^{d+k}
		\end{equation*}
		and
		\begin{equation*}
			\gr(R)(-d) \longto \gr(R), \quad [g] \longmapsto [f] \cdot [g].
		\end{equation*}
		In particular, if $f \in \idm^{d+1}$, then the induced map $\gr(R)(-d) \to \gr(R)$ is zero. If $f \in \idm^d \setminus \idm^{d+1}$, then the map $\gr(R)(-d) \to \gr(R)$ is multiplication with the initial form $\form(f) \in \gr(R)_d$.
	\end{example}
	
	The functors $S(\rule{0.25cm}{0.4pt})$, $T(\rule{0.25cm}{0.4pt})$ and $\gr(\rule{0.25cm}{0.4pt})$ are additive and exact in the following sense. 
	
	\begin{lemma}
		If $(M, \{M_n\}) \xlongrightarrow{\varphi} (N, \{N_n\}) \xlongrightarrow{\psi} (L, \{L_n\})$ is a short exact sequence of filtered $R$-modules, then the corresponding sequences of graded modules
		\begin{equation*}
			0 \longto S(M) \longto S(N) \longto S(L) \longto 0
		\end{equation*}
		and
		\begin{equation*}
			0 \longto T(M) \longto T(N) \longto T(L) \longto 0
		\end{equation*}
		and
		\begin{equation*}
			0 \longto \gr(M) \longto \gr(N) \longto \gr(L) \longto 0
		\end{equation*}
		are short exact.
	\end{lemma}
	\begin{proof}
		The exactness of the sequences for $S(\rule{0.25cm}{0.4pt})$ and $T(\rule{0.25cm}{0.4pt})$ follows directly from Remark \ref{remark:ses}. The exactness of the associated graded sequence follows from the snake lemma applied to the following diagram
		\begin{equation*}
			\xymatrix{ 	& 0 \ar[d] & 0 \ar[d] & 0 \ar[d] &  \\
						0 \ar[r] & M_{n+1} \ar[r] \ar[d] & N_{n+1} \ar[r] \ar[d] & L_{n+1} \ar[r] \ar[d] & 0 \\
						0 \ar[r] & M_n \ar[d] \ar[r] & N_n \ar[r] \ar[d] & L_n \ar[r] \ar[d] & 0 \\
						& M_n / M_{n+1} \ar[r] & N_n/N_{n+1} \ar[r] & L_n/L_{n+1} \ar[r] & 0.}
		\end{equation*}
	\end{proof}

	\begin{lemma}\label{lemma:TpreservesKernels}
		The functors $T(\rule{0.25cm}{0.4pt})$ and $S(\rule{0.25cm}{0.4pt})$ preserve kernels, i.e. if $\varphi: M \to N$ is a morphism of filtered $R$-modules, then $T(\ker(\varphi)) = \ker(T(\varphi))$ and similar for $S(\rule{0.25cm}{0.4pt})$.
	\end{lemma}
	\begin{proof}
		We prove the statement for $T(\rule{0.25cm}{0.4pt})$, the proof for $S(\rule{0.25cm}{0.4pt})$ is basically identical. In degree $d$, the morphism $T(\varphi)$ is given by
		\begin{equation*}
			T(\varphi)_d: M_d \longto N_d, \quad u \longmapsto \varphi(u).
		\end{equation*}
		Hence, we see that $\ker(T(\varphi))_d = \ker(\varphi) \cap M_d = T(\ker(\varphi))_d$.
	\end{proof}

	Similar as for $\gr(R)$ we can write $\gr(M)$ as a quotient of $T(M)$ for every $\idm$-filtered $R$-module $M$. We have an exact sequence of graded $T$-modules
	\begin{equation*}
		0 \longto T(M)(1) \xlongrightarrow{\cdot t^{-1}} T(M) \longto \gr(M) \longto 0.
	\end{equation*}

	At the level of graded pieces, the homomorphism $T(M)(1) \to T(M)$ is induced by the inclusions $M_{n+1} \subseteq M_n$. At this point we introduce another graded $T$-module, which is not found in the literature. The module $M_n / M_{n+1}$ is the cokernel of the inclusion $M_{n+1} \subseteq M_n$, but it is also the kernel of the natural projection $M/M_{n+1} \to M/M_n$. This leads to the following definition:
	\begin{definition}\label{def:U(M)}
		Let $(M, \{M_n\}_{n \in \Z})$ be a filtered $R$-module. We define a graded $T$-module $U(M)$ as follows:
		\begin{equation*}
			U(M) := \bigoplus_{n \in \Z} (M/M_n)t^n
		\end{equation*}
		If $[u]t^n \in U(M)$ is homogeneous of degree $n$, then multiplication with a homogeneous element $ft^k \in T$ is defined as
		\begin{equation*}
			ft^k \cdotp [u]t^n = [fu]t^{n+k} \in M/M_{n+k}.
		\end{equation*}
		This is well defined, because $f \in \idm^k$ and $\idm^k M_n \subseteq M_{n+k}$.
	\end{definition}
	
	The modules $U(M)$ are typically not finitely generated over $T$.
	\begin{example}\label{example: U(M) not f.-g.}
		If $M = R$ with the $\idm$-adic filtration, then 
		\begin{equation*}
			U(R)_n = R / \idm^n R.
		\end{equation*}
		$U(R)$ is generated over $T$ by the elements $\{[1]t^n \ | \ n \in \N\}$. It can not be generated by a finite number of elements: If $\{[s_1]t^{n_1}, \dots, [s_m]t^{n_m}\}$ are finitely many homogeneous elements of $U(R)$, let $d = \max{n_i}$ be the maximal degree. Then $[1]t^{d+1}$ is not contained in the submodule generated by the $[s_i]t^{n_i}$.
	\end{example}
	
	\begin{lemma}\label{lemma:U(M)(1) onto U(M)}
		Multiplication with $t^{-1}$ is a surjective homomorphism of graded $T$-modules $t^{-1}: U(M)(1) \to U(M)$. It fits into the short exact sequence of graded $T$-modules
		\begin{equation*}
			0 \longto \gr(M) \longto U(M)(1) \longto U(M) \longto 0. 
		\end{equation*}
	\end{lemma}
	\begin{proof}
		On the $n$-th graded component, multiplication with $t^{-1}$ is given by 
		\begin{equation*}
			M/M_{n+1} \longto M/M_n, \quad [u]t^{n+1} \longmapsto [u]t^n.
		\end{equation*}  
		Hence, it is the natural projection $M/M_{n+1} \rightarrow M/M_n$. It is therefore surjective and the kernel is equal to $\bigoplus_{n \in \N} M_n / M_{n+1}$, which is the associated graded module.
	\end{proof}

	\begin{lemma}
		The assignment $(M, \{M_n\}) \mapsto U(M)$ defines an exact functor from the category of filtered $R$-modules to the category of graded $T$-modules. If $\varphi: M \rightarrow N$ is a morphism of filtered $R$-modules, then the corresponding homomorphism $U(\varphi): U(M) \rightarrow U(N)$ is defined in degree $n$ as 
		\begin{equation*}
			U(\varphi): M/M_n \longto N/N_n, \quad [u]t^n \longmapsto [\varphi(u)]t^n.
		\end{equation*}
		Furthermore, for any filtered $R$-module $(M, \{M_n\})$, we have the equality $U(M(1)) = U(M)(1)$ .
	\end{lemma}
	\begin{proof}
		We have to show that the maps defined really give homomorphisms of graded $T$-modules. The maps on the graded pieces $M/M_n \to N/N_n$ are well-defined, because $\varphi$ is a filtered morphism. Now let $ft^n \in T$ be a homogeneous element and $[u]t^k \in U(M)_k$ homogeneous. Then we have
		\begin{align*}
			U(\varphi)((ft^n)([u]t^k)) 	&= U(\varphi)([fu]t^{n+k}) = [\varphi(fu)]t^{n+k} \\
			&= [f \varphi(u)]t^{n+k} = (ft^n) [\varphi(u)]t^k \\
			&= (ft^n) U(\varphi)([u]t^k)
		\end{align*}
		The equality $U(\varphi \circ \psi) = U(\varphi) \circ U(\psi)$ is obvious. The additivity of the functor is also clear. The exactness follows from Remark \ref{remark:ses}.
	\end{proof}

	Given a filtered morphism $\varphi: M \to N$, we want to understand the image of the homomorphisms $T(\varphi)$ and $U(\varphi)$.
	\begin{lemma}\label{lemma:imagesOfMorphismsUnderTAndU}
		Let $\varphi: (M, \{M_n\}) \to (N, \{N_n\})$ be a filtered morphism and let $L = \varphi(M)$ be the image of the underlying homomorphism of $R$-modules. Then
		\begin{equation*}
			\im(T(\varphi)) = T(L, \{\varphi(M_n)\})
		\end{equation*}
		and
		\begin{equation*}
			\im(U(\varphi)) = U(L, \{L \cap N_n \}).
		\end{equation*}
	\end{lemma}
	\begin{proof}
		The image of $T(\varphi)$ in the $n$-th graded component is equal to the image of the restriction $M_n \to N_n$. Hence,
		\begin{equation*}
			\im(T(\varphi)) = \bigoplus_{n \in \Z} \varphi(M_n) = T(L, \{\varphi(M_n)\}).
		\end{equation*}
		Similarly, the image of $U(\varphi)$ in the $n$-th graded component is equal to the image of $M/M_n \to N/N_n$, which is equal to $L/(L \cap N_n)$.
	\end{proof}
	Lemma \ref{lemma:imagesOfMorphismsUnderTAndU} fits into the following more general result.
	\begin{lemma}
		Let $\mathcal{A}$ be a quasi-abelian category and $F: \mathcal{A} \to \mathcal{B}$ an additive functor respecting kernels and cokernels into an abelian category $\mathcal{B}$. Let $\varphi: A \to B$ be a morphism in $\mathcal{A}$. Then the following hold:
		\begin{enumerate}
			\item If $F$ respects all monomorphisms, then $\im(F(\varphi)) = F(\coim(\varphi))$.
			\item If $F$ respects all epimorphisms, then $\im(F(\varphi)) = F(\im(\varphi))$.
		\end{enumerate}
	\end{lemma}
	\begin{proof}
		In $\mathcal{A}$, $\varphi$ factors as
		\begin{equation*}
			A \longto \coim(\varphi) \longto \im(\varphi) \longto B,
		\end{equation*}
		where the morphism $\coim(\varphi) \to \im(\varphi)$ is mono and epi, the left morphism is a strict epi, and the right one is a strict mono. This factorization leads to the factorization
		\begin{equation*}
			F(A) \longto F(\coim(\varphi)) \longto F(\im(\varphi)) \longto F(B)
		\end{equation*}
		of $F(\varphi)$. The outer morphisms are now epi, respectively mono, because $F$ respects kernels and cokernels. Depending on whether $F$ respects all monos or all epis, we get the epi-mono factorization
		\begin{equation*}
			F(A) \longto F(\coim(\varphi)) \longto F(B)
		\end{equation*}
		respectively
		\begin{equation*}
			F(A) \longto F(\im(\varphi)) \longto F(B).
		\end{equation*}
	 in $\mathcal{B}$.
	\end{proof}
	If the good $\idm$-filtered module $M$ is $\idm$-torsion, e.g. a module of finite length, then the corresponding graded module $U(M)$ is an $S_+$-torsion module.
	\begin{lemma}\label{lemma:UofTorsionModule}
		Let $M$ be an $\idm$-torsion module with an $\idm$-filtration $\{M_n\}_{n \in \Z}$. Then every element $[u]t^n$ is annihilated by some power of $S_+$.
	\end{lemma}
	\begin{proof} 
		Let $[u]t^n \in M/M_n$ be a homogeneous element. Since $M$ is $\idm$-torsion, there exists $k \in \N$ such that $u$ is annihilated by $\idm^k$. But then $[u]t^n$ is annihilated by $(S_+)^k$ because $(S_+)^k$ is generated by the elements $ft^k$ with $f \in \idm^k$ and $ft^k[u]t^n = [fu]t^{k+n} = 0$.
	\end{proof}

	\begin{corollary}
		Let $M$ be an $\idm$-torsion module together with an $\idm$-filtration $\{M_n\}_{n \in \Z}$. Then $\sheafu(M) = 0$.
	\end{corollary}
	\begin{proof}
		This follows directly from Lemma \ref{lemma:UofTorsionModule} and the fact that the quasi-coherent sheaf associated to graded $S_+$-torsion modules is zero. 
	\end{proof}

	\begin{example}
		Let $M = R/\idm$ with the $\idm$-adic filtration $M_n = \idm^n M$. Then $M_n = 0$ for $n \geq 1$ and we have
		\begin{equation*}
			U(M) = \bigoplus_{n \geq 1} (R/\idm) t^n.
		\end{equation*}
		Then $\sheafu(M) = 0$, because $U(M)$ is annihilated by $S_+$. Note that even in this case, $U(M)$ is not a finitely generated $T$-module.
	\end{example}

	Let $M$ be a filtered $R$-module. Then each of the graded $S$-modules $S(M), T(M), U(M)$, and $\gr(M)$ gives rise to a quasi-coherent sheaf on the blow-up $X = \Proj(S)$. The sheaves associated to $S(M)$ and $T(M)$ will always be the same, because $S(M)_n = T(M)_n$ for all $n \geq 0$. For a short exact sequence of filtered $R$-modules, the corresponding exact sequences of the $\sheafo_X$-modules will be short exact by the exactness of the functors $S(\rule{0.25cm}{0.4pt}), U(\rule{0.25cm}{0.4pt}), \gr(\rule{0.25cm}{0.4pt})$ and $\widetilde{(\rule{0.25cm}{0.4pt})}$. The vanishing of $\idm$-torsion modules during the sheafification process, see Lemma \ref{lemma:UofTorsionModule}, suggests that exactness of the associated sequence of quasi-coherent $\sheafo_X$-modules holds under weaker exactness properties of the filtered sequence. After all, this was our motivation to introduce the asymptotically short exact sequences of filtered modules.
	
	\begin{lemma}\label{lemma:exactnessOfFunctors}
		Let
		\begin{equation*}
			0 \longto M \longto N \longto L \longto 0
		\end{equation*}
		be an asymptotically short exact sequence of filtered $R$-modules. Then the sequences
		\begin{equation*}
			0 \longto \sheafs(M) \longto \sheafs(N) \longto \sheafs(L) \longto 0,
		\end{equation*} 
		and
		\begin{equation*}
			0 \longto \sheafgr(M) \longto \sheafgr(N) \longto \sheafgr(L) \longto 0,
		\end{equation*}
		and
		\begin{equation*}
			0 \longto \sheafu(M) \longto \sheafu(N) \longto \sheafu(L) \longto 0
		\end{equation*}
		are short exact sequences of quasi-coherent $\sheafo_X$-modules.
	\end{lemma}
	\begin{proof}
		From Lemma \ref{lemma:charAsymStrict} it follows that there exists $n \in \N$ such that the sequence
		\begin{equation*}
			0 \longto M_n \longto N_n \longto L_n \longto 0
		\end{equation*}
		is a short exact sequence of filtered $R$-modules. Hence, applying any of the functors $S(\rule{0.25cm}{0.4pt}), U(\rule{0.25cm}{0.4pt})$ or $\gr(\rule{0.25cm}{0.4pt})$ to this sequence gives a short exact sequence of graded $S$-modules, and applying $\widetilde{(\rule{0.25cm}{0.4pt})}$ gives short exact sequences of quasi-coherent $\sheafo_X$-modules. We are left to show that these sequences agree with those coming from the original asymptotically strict exact sequence. For a filtered submodule $M_n \subseteq M$, we have
		\begin{equation*}
			S(M_n)_k = M_n \cap M_k = M_n = S(M)_k
		\end{equation*}
		and 
		\begin{equation*}
			\gr(M_n)_k = (M_n \cap M_k) / (M_n \cap M_{k+1}) = M_k / M_{k+1} = \gr(M)_k
		\end{equation*}
		for all degrees $k \geq n$.
		This implies that the corresponding $\sheafo_X$-modules $\sheafs(M_n)$ and $\sheafs(M)$ are isomorphic and the same is true for $\sheafgr(M_n)$ and $\sheafgr(M)$. This shows the exactness of the sequences for $\sheafs(\rule{0.25cm}{0.4pt})$ and $\sheafgr(\rule{0.25cm}{0.4pt})$. For $\sheafu(\rule{0.25cm}{0.4pt})$, we also want to see that $\sheafu(M_n) \cong \sheafu(M)$. To see this, we consider the quotient
		\begin{equation*}
			U(M) / U(M_n) = \bigoplus_{k \in Z} M/(M_n + M_k).
		\end{equation*}
		For $k \geq n$ the graded pieces of this quotient are all equal to $M/M_n$, which is $\idm$-torsion, because the filtration is an $\idm$-filtration. This implies that the quotient module $U(M) / U(M_n)$ is $S_+$-torsion and thus the associated quasi-coherent $\sheafo_X$-module $\sheafu(M) / \sheafu(M_n)$ is equal to $0$. Applying the functor $\widetilde{(\rule{0.25cm}{0.4pt})}$ to the short exact sequence of graded $S$-modules
		\begin{equation*}
			0 \longto U(M_n) \longto U(M) \longto U(M) / U(M_n) \longto 0
		\end{equation*}
		now gives that $\sheafu(M_n) \to \sheafu(M)$ is an isomorphism. 
	\end{proof}

	The goodness of an $\idm$-filtration $\{M_n\}$ of a finitely generated $R$-module $M$ translates into finiteness properties of the associated graded modules. 
	
	\begin{lemma}[\cite{Eis}, Proposition 5.3]
		If $M$ is a finitely generated $R$-module and $\{M_n\}_{n \in \Z}$ is an $\idm$-filtration of $M$, then the following are equivalent:
		\begin{enumerate}
			\item The filtration is a good $\idm$-filtration.
			\item The Rees-module $S(M)$ is a finitely generated graded $S$-module.
		\end{enumerate}
	\end{lemma}

	\begin{lemma}[\cite{Eis}, Proposition 5.2]
		Let $M$ be a finitely generated $R$-module with a good $\idm$-filtration $\{M_n\}$. Then the associated graded module $\gr(M)$ is a finitely generated graded $\gr(R)$-module.
	\end{lemma}

	\begin{remark}
		The preceeding lemma is not an if and only if. For example, take $M = R \oplus R$ with the filtration $M_n = R \oplus \idm^n$. This is an $\idm$-filtration which is not good, but the associated graded module is equal to $\gr(R)$.
	\end{remark}

	\section{Hilbert (-Samuel) Function and Polynomial}

	Next, we define the Hilbert function and Hilbert-Samuel function of a filtered $R$-module.
	
	\begin{definition}
		Let $(M, \{M_n\}_{n \in \Z})$ be a filtered $R$-module and suppose that 
		\begin{equation*}
			\len_R(M/M_n) < \infty	
		\end{equation*} 
		for every $n \in \Z$. This is equivalent to $\len_R(M_n/M_{n+1}) < \infty$ for every ${n \in \Z}$. In this case, the \emph{Hilbert function} $H_M$ and the \emph{Hilbert-Samuel function} $L_M$ are defined as
		\begin{align*}
		L_M(n) &:= \len_R(M/M_n) \\
		H_M(n) &:= \Delta L_M(n) = \len_R(M_n/M_{n+1}).
		\end{align*}
	\end{definition}

	The Hilbert(-Samuel) function is additive with respect to strict short exact sequences of filtered $R$-modules.

	\begin{lemma}
		If 
		\begin{equation*}
			(M, \{M_n\}) \xlongrightarrow{\psi} (N, \{N_n\}) \xlongrightarrow{\varphi} (L, \{L_n\})
		\end{equation*}
		is a short exact sequence of filtered $R$-modules, then 
		\begin{equation*}
			L_N = L_M + L_L, \quad H_N = H_M + H_L.
		\end{equation*}
	\end{lemma}

	\begin{proof}
		This follows from the exactness of the induced sequences
		\begin{equation*}
			0 \longto M/M_n \longto N/N_n \longto L/L_n \longto 0,
		\end{equation*}
		and the additivity of length.
	\end{proof}

	Exactness on the level of $R$-modules is not enough to get additivity of the Hilbert(-Samuel) functions. This can be seen in the example 
	\begin{equation*}
		0 \longto R(1) \longto R \longto 0.
	\end{equation*}

	\begin{lemma}[{\cite[Proposition 12.2 and Theorem 12.4]{Eis}}]\label{lemma:hilbert(-samuel)Poly}
		If $M$ is a finitely generated $R$-module with a good $\idm$-filtration. Then there exist polynomials $l_M(n), h_M(n) \in \Q[n]$, such that for all $n \gg 0$
		\begin{align*}
			L_M(n) &= l_M(n) \\
			H_M(n) &= h_M(n).
		\end{align*}
		Furthermore, $h_M(n) = \Delta l_M(n)$, and the degrees of $l$ and $h$ are $d$ and $d-1$ respectively, where $d = \dim(M)$ denotes the Krull dimension of $M$.
	\end{lemma}
	
	\begin{remark}
		The proof of Lemma \ref{lemma:hilbert(-samuel)Poly} relies on the following fact: If $G$ is a finitely generated graded algebra over an artinian ring $G_0$, and $M$ is a finitely generated graded $G$-module, then the Hilbert function $H_M(n) = \len_{G_0} (M_n)$ agrees with a polynomial $h_M(n)$ of degree $\dim(M)$ for all $n \gg 0$. In particular, the conclusion of Lemma \ref{lemma:hilbert(-samuel)Poly} always holds if the associated graded module $\gr(M)$ is a finitely generated graded $\gr(R)$-module.
	\end{remark}

	\begin{definition}
		Let $(M, \{M_n\})$ be a finitely generated $d$-dimensional good $\idm$-filtered $R$-module. Then the polynomial $h_M$ (resp. $l_M$) of Lemma \ref{lemma:hilbert(-samuel)Poly} is called the Hilbert polynomial (resp. Hilbert-Samuel polynomial) of $M$. For $i \geq 0$ we denote the coefficient in front of $n^i$ in the Hilbert polynomial $h_M(n)$ by $\alpha_i(M)$. This means we have
		\begin{equation*}
			h_M(n) = \sum_{i=0}^{d-1} \alpha_i(M) n^i.
		\end{equation*}
	\end{definition}

	By definition, the Hilbert polynomial of a good $\idm$-filtered $R$-module $M$ is the same as the Hilbert polynomial of its associated graded module $\gr(M)$. Because this only depends on the quasi-coherent sheaf defined by $\gr(M)$, we have the following stronger result for the additivity of the Hilbert polynomial.
	
	\begin{lemma}
		Let
		\begin{equation*}
			0 \longto M \longto N \longto L \longto 0
		\end{equation*}
		be an asymptotically strict exact sequence of good $\idm$-filtered $R$-modules. Then we have the identity of Hilbert polynomials
		\begin{equation*}
			h_N = h_M + h_L.
		\end{equation*} 
	\end{lemma}
	\begin{proof}
		This follows immediately from the additivity of the Hilbert polynomial for coherent sheaves on $E = \Proj(\gr(R))$ and the exactness of the corresponding sequence
		\begin{equation*}
			0 \longto \sheafgr(M) \longto \sheafgr(N) \longto \sheafgr(L) \longto 0,
		\end{equation*}
		see Lemma \ref{lemma:exactnessOfFunctors}.
	\end{proof}

	\section{Filtered Syzygy Modules}\label{section:filteredSyzygyModules}
	
	For elements $f_1, \dots, f_r \in R$ in a ring $R$, we can define the corresponding syzygy module.
	
	\begin{definition}
		Let $f_1, \dots, f_r \in R$ be elements. We define the \emph{syzygy module} of the $f_i$'s to be the kernel of the homomorphism $\bigoplus_{i=1}^r R \to R$ defined by the matrix $\begin{pmatrix} f_1 & \dots & f_r \end{pmatrix}$. Hence, we have an exact sequence
		\begin{equation*}
			0 \longto \Syz(f_1, \dots, f_r) \longto \bigoplus_{i=1}^r R \longto R.
		\end{equation*}
		If $R$ is graded and the $f_i$'s are homogeneous elements of degree $d_i$, we define $\Syz(f_1, \dots, f_r)$ to be the kernel of the graded homomorphism
		\begin{equation*}
			0 \longto \Syz(f_1, \dots, f_r) \longto \bigoplus_{i=1}^r R(-d_i) \longto R.
		\end{equation*}
	\end{definition}
	
	If the ring $R$ is local or a standard graded $k$-algebra, we have the following well-known fact.
	\begin{proposition}
		Let $R$ be local or a standard graded $k$-algebra and $M$ a finitely generated (graded) $R$-module. Let $u_1, \dots, u_r \in M$ be (homogeneous) elements that minimally generate $M$. Then the syzygy module $\Syz(u_1, \dots, u_r)$ does not depend on the chosen minimal generating set for $M$.
	\end{proposition}
	\begin{proof}
		We only prove the statement in the local case. The graded case is completely analogous. Let $v_1, \dots, v_r \in R$ be another minimal generating set for $M$. By expressing each $u_i$ as a linear combination of the $v_i$'s, we get a homomorphism $\varphi: \bigoplus_{i=1}^r R \to \bigoplus_{i=1}^r R$ such that the following diagram commutes:
		\begin{equation*}
			\xymatrix@C+2pc{0 \ar[r] & \Syz(u_1, \dots, u_r) \ar[r] \ar[d] & \bigoplus_{i=1}^r R \ar[r]^-{e_i \mapsto u_i} \ar[d]_-{\varphi} & M \ar[r] \ar[d]^-{\mathrm{id_M}} & 0 \\
				0 \ar[r] & \Syz(v_1, \dots, v_r) \ar[r] & \bigoplus_{i=1}^r R \ar[r]^-{e_i \mapsto v_i} & M \ar[r] & 0.}
		\end{equation*}
		Modulo $\idm$ the induced homomorphism $\bigoplus_{i=1}^r R/\idm \to \bigoplus_{i=1}^r R/\idm$ is an isomorphism since it is a base change between the two bases $[u_1], \dots, [u_r]$ and $[v_1], \dots, [v_r]$ of $M/\idm M$. This shows that the image of $\det(\varphi)$ in $R/\idm$ is non-zero and hence $\det(\varphi)$ is a unit in $R$, so $\varphi$ is an isomorphism. But then also the induced homomorphism $\Syz(u_1, \dots, u_r) \to \Syz(v_1, \dots, v_r)$ is an isomorphism.
	\end{proof}

	In particular, we have the following:
	\begin{corollary}
		Let $R$ be local or standard graded. Let $f_1, \dots, f_r \in R$ be (homogeneous) elements that minimally generate $I = (f_1, \dots, f_r)$. Then the syzygy module $\Syz(f_1, \dots, f_r)$ does only depend on $I$ in the sense that any other minimal generating set $(g_1, \dots, g_r)$ of $I$ will give the same syzygy module up to isomorphism.
	\end{corollary}

	As a special case of this, if $S$ is a standard graded ring and $X = \Proj(S)$, we can define the syzygy module of a set of global sections $f_1, \dots, f_r \in \Gamma_{\ast}(\sheafo_X)$. Here, the fact that $\deg(f_i) = d_i$ means that $f_i \in \Gamma(X, \sheafo_X(d_i))$. These global sections give rise to an exact sequence of graded $S$-modules
	\begin{equation*}
		0 \longto \Syz(f_1, \dots, f_r) \longto \bigoplus_{i=1}^r \Gamma_{\ast}(\sheafo_X)(-d_i) \longto \Gamma_{\ast}(\sheafo_X).
	\end{equation*}

	As before, if the $f_1, \dots, f_r$ generate the ideal $I = (f_1, \dots, f_r)$ minimally, then the graded module $\Syz(f_1, \dots, f_r)$ does only depend on the ideal $I \subseteq \Gamma_{\ast}(\sheafo_X)$. By applying the functor $\widetilde{(\rule{0.25cm}{0.4pt})}$ to this sequence, we get an exact sequence of quasi-coherent $\sheafo_X$-modules
	\begin{equation*}
		0 \longto \sheafSyz(f_1, \dots, f_r) \longto \bigoplus_{i=1}^r \sheafo_X(-d_i) \longto \sheafo_X.
	\end{equation*}
	We can conclude that also the syzygy sheaf $\sheafSyz(f_1, \dots, f_r)$ only depends on the ideal in $\Gamma_{\ast}(\sheafo_X)$ generated by the $f_1, \dots, f_r$. 
	
	The situation gets more complicated, when we want to define filtered syzygy modules. In this setting, if $f_1, \dots, f_r$ are elements of the local ring $R$, the most natural definition of the syzygy module of the $f_i$'s is the following: 
	
	\begin{definition}
		Let $f_1, \dots, f_r$ be elements in the local ring $R$. Denote by $d_i = \nu_R(f_i)$ the $\idm$-adic order of $f_i$, i.e. $f_i \in \idm^{d_i} \setminus \idm^{d_i + 1}$. Then the $f_i$'s define a filtered morphism
		\begin{equation*}
			\bigoplus_{i=1}^r R(-d_i) \longto R,
		\end{equation*}
		and we define the \emph{filtered syzygy module} $\Syz(f_1, \dots, f_r)$ to be the kernel of this filtered morphism.
	\end{definition}

	As an $R$-module, the filtered syzygy module does not differ from the non-filtered one. But the filtration depends on the chosen generators:
	
	\begin{example}
		Let $R = k[[x,y]]$ and $I = (x, y^2) = (x, x+y^2)$. The two sets of generators give rise to morphisms of filtered $R$-modules
		\begin{equation*}
			0 \longto \Syz(x, y^2) \longto R(-1) \oplus R(-2) \longto R
		\end{equation*}
		and
		\begin{equation*}
			0 \longto \Syz(x, x+y^2) \longto R(-1) \oplus R(-1) \longto R
		\end{equation*} 
		respectively. For both sets of generators the syzygy module is isomorphic to $R$, but the isomorphism of the two given by
		\begin{equation*}
			\begin{pmatrix} y^2 \\ -x \end{pmatrix} \longmapsto \begin{pmatrix} x+y^2 \\ -x \end{pmatrix}
		\end{equation*}
		is not a filtered isomorphism. The syzygy $\begin{pmatrix} y^2 \\ -x \end{pmatrix} \in R(-1) \oplus R(-2)$ has order $3$, while the syzygy $\begin{pmatrix} x+y^2 \\ -x \end{pmatrix} \in R(-1) \oplus R(-1)$ has order $2$.
	\end{example}

	By applying any of the functors $T(\rule{0.25cm}{0.4pt})$or $\gr(\rule{0.25cm}{0.4pt})$ to the filtered morphism $\bigoplus R(-d_i) \to R$, we get corresponding graded syzygy modules
	\begin{equation*}
		0 \longto \Syz(f_1t^{d_1}, \dots, f_rt^{d_r}) \longto \bigoplus_{i=1}^r T(-d_i) \longto T
	\end{equation*}
	and
	\begin{equation*}
		0 \longto \Syz(\form(f_1), \dots, \form(f_r)) \longto \bigoplus_{i=1}^r \gr(R)(-d_i) \longto \gr(R).
	\end{equation*}
	We want to compare these graded syzygy modules with $T(\Syz(f_1, \dots, f_r))$ and $\gr(\Syz(f_1, \dots, f_r))$.
	
	\begin{lemma}\label{lemma:gradedSyzInSyzOfGraded}
		Let $f_1, \dots, f_r \in R$ be elements with $f_i \in \idm^{d_i} \setminus \idm^{d_i + 1}$ and let $\Syz(f_1, \dots, f_r)$ be the corresponding filtered syzygy module. Then we have
		\begin{equation*}
			T(\Syz(f_1, \dots, f_r)) = \Syz(f_1t^{d_1}, \dots, f_rt^{d_r})
		\end{equation*}
		and
		\begin{equation*}
			\gr(\Syz(f_1, \dots, f_r)) \subseteq \Syz(\form(f_1), \dots, \form(f_r)).
		\end{equation*}
	\end{lemma}
	\begin{proof}
		The first equality follows directly from Lemma \ref{lemma:TpreservesKernels}. The second one follows from the additivity of the functor $\gr(\rule{0.25cm}{0.4pt})$ and the fact that strict monomorphisms are sent to monomorphisms.
	\end{proof}

	\begin{remark}
		The inclusion $\gr(\Syz(f_1, \dots, f_r)) \subseteq \Syz(\form(f_1), \dots, \form(f_r))$ can be strict. For $(f_1, f_2) = (x, x+y^2) \subseteq k[[x,y]]$ we have
		\begin{equation*}
			\gr(\Syz(f_1, f_2)) = \gr(R) \cdot \begin{pmatrix} x+y^2 \\ -x \end{pmatrix},
		\end{equation*}
		while
		\begin{equation*}
			\Syz(\form(f_1), \form(f_2)) = \gr(R) \cdot \begin{pmatrix} 1 \\ -1 \end{pmatrix}.
		\end{equation*}
		The inclusion is given by $\begin{pmatrix} x+y^2 \\ -x \end{pmatrix} \mapsto \begin{pmatrix} x \\ -x \end{pmatrix}$. In general, it is given by taking componentwise initial forms, i.e. an element 
		\begin{equation*}
			\begin{pmatrix} s_1 \\ \vdots \\ s_r \end{pmatrix} \in \gr(\Syz(f_1, \dots, f_r))_d
		\end{equation*}
		is sent to 
		\begin{equation*}
			\begin{pmatrix} [s_1] \\ \vdots \\ [s_r] \end{pmatrix} \in \bigoplus_{i=1}^r (\idm^{d-d_i} / \idm^{d-d_i+1}).
		\end{equation*}
	\end{remark}

	The graded modules $\Syz(f_1t^{d_1}, \dots, f_rt^{d_r})$ and $\Syz(\form(f_1), \dots, \form(f_r))$ only depend on the ideals $(f_1t^{d_1}, \dots, f_rt^{d_r}) \subseteq T$ and $(\form(f_1), \dots, \form(f_r)) \subseteq \gr(R)$. On the other hand, different sets of generators for the same ideal of $R$ can lead to different filtered syzygy modules. This is due to the fact that the equality $(f_1, \dots, f_r) = (g_1, \dots, g_r)$ in $R$ does not imply the equality ${(f_1t^{d_1}, \dots, f_rt^{d_r}) = (g_1t^{e_1}, \dots, g_rt^{e_r})}$ in $T$.
	
	If the ideal $(f_1t^{d_1}, \dots, f_rt^{d_r}) \subseteq T$ is $T_+$-primary, then the associated coherent sheaf on $X = \Proj(S)$ is equal to the structure sheaf $\sheafo_X$. In this case, we have a short exact sequence of coherent $\sheafo_X$-modules
	\begin{equation*}
		0 \longto \sheafs(\Syz(f_1, \dots, f_r)) \longto \bigoplus_{i=1}^r \sheafo_X(-d_i) \longto \sheafo_X \longto 0.
	\end{equation*}
	From this we can deduce that $\sheafs(\Syz(f_1, \dots, f_r))$ is a locally free sheaf of $\sheafo_X$-modules.
	
	\begin{example}\label{example:TheExample}
		Let $R = k[[x,y]]$ and $I = (x^3, y^4, x^2 - y^3)$. Then the corresponding filtered syzygy module $M = \Syz(x^3, y^4, x^2-y^3)$ is a free $R$-module with basis
		\begin{equation*}
			s_1 = \begin{pmatrix} -x \\ y^2 \\ x^2 + y^3 \end{pmatrix}, \quad s_2 = \begin{pmatrix} -y \\ x \\ xy \end{pmatrix}.
		\end{equation*}
		The filtration is the induced filtration of $R(-3) \oplus R(-4) \oplus R(-2)$. Note that $(x^3, y^4, x^2-y^3)$ is not a standard basis for $I$, i.e. the image filtration $Q_n = \sum_{i=1}^3 \idm^{n-d_i} f_i$ does not agree with the induced filtration $I_n = I \cap \idm^n$. The element
		\begin{equation*}
			xy^3 = x^3 - x \cdot (x^2 - y^3)
		\end{equation*}
		is in $Q_3 \setminus Q_4$, but it is in $I_4$. But still the corresponding coherent $\sheafo_X$-module $\sheafs(M)$ on $X = \Proj(S)$ is locally free, because the graded ideal ${(x^3t^3, y^4t^4, (x^2-y^3)t^2) \subseteq S}$ is $S_+$-primary.
	\end{example}
	
	We would like to compute (part of) the Hilbert polynomial of the syzygy module $\Syz(f_1, \dots, f_r)$. The case of main interest is when $I = (f_1, \dots, f_r)$ is an $\idm$-primary ideal. The next statements will have the hypothesis that $\dim(R/I) < \dim(R)$. This is not a big limitation for us, as if $\dim(R) \geq 1$ and $I$ is $\idm$-primary, this condition is satisfied. First, we compute the leading coefficient of the Hilbert polynomial of $\Syz(f_1, \dots, f_r)$.
	
	\begin{proposition}\label{proposition:leadingCoefficientOfSyz}
		Let $R$ be a local ring of dimension $d \geq 1$ and let $I = (f_1, \dots, f_r)$ be an ideal with the property $\dim(R/I) < \dim(R)$. Then the leading coefficient of the Hilbert polynomial of the filtered syzygy module $M = \Syz(f_1, \dots, f_r)$ is equal to
		\begin{equation*}
			\alpha_{d-1}(M) = (r-1)\alpha_{d-1}(R).
		\end{equation*}
	\end{proposition}
	\begin{proof}
		We have a strict exact sequence of filtered $R$-modules
		\begin{equation*}
			0 \longto M \longto \bigoplus_{i=1}^r R(-d_i) \longto (I, \{Q_n\}) \longto 0
		\end{equation*}
		where $Q_n$ is the quotient filtration on $I$. The highest coefficient of the Hilbert polynomial does only depend on $I$ and not on the chosen good $\idm$-filtration. Since $\dim(R/I) < d$ we get that $\alpha_{d-1}(I) = \alpha_{d-1}(R)$. The assertion now follows from the additivity of the Hilbert polynomial in strict short exact sequences. 
	\end{proof}

	For further computation, we need some lemmas:
	
	\begin{lemma}\label{lemma:dimensionOfgr(R)ModInitials}
		Let $R$ be a local ring of dimension $d \geq 1$, $I = (f_1, \dots, f_r) \subseteq R$ an ideal with $\dim(R/I) < \dim(R)$, and $M = \Syz(f_1, \dots, f_r)$ the corresponding filtered syzygy module. Furthermore, let $N = \Syz(\form(f_1), \dots \form(f_r))$ be the syzygy module of the initial forms and $J = (\form(f_1), \dots, \form(f_r)) \subseteq \gr(R)$ the ideal generated by the initial forms. Then $\alpha_{d-1}(M) = \alpha_{d-1}(N)$ if and only if $\dim(\gr(R) / J) < \dim(\gr(R))$.
	\end{lemma}

	\begin{proof}
		We have a strict short exact sequence of filtered $R$-modules
		\begin{equation*}
			0 \longto M \longto \bigoplus_{i=1}^r R(-d_i) \longto (I, \{Q_n\}) \longto 0
		\end{equation*}
		where $Q_n$ is the quotient filtration on $I$. Because this sequence is strict exact, the associated graded sequence is short exact and we get the following commutative diagram with exact rows
		\begin{equation*}
			\xymatrix{ 		& 0 \ar[d] & 0 \ar[d] & K \ar[d] &  \\
						0 \ar[r] & \gr(M) \ar[r] \ar[d] & \bigoplus_{i=1}^r \gr(R)(-d_i) \ar[r] \ar[d] & \gr(I) \ar[r] \ar[d] & 0 \\
						0 \ar[r] & N \ar[r] \ar[d] & \bigoplus_{i=1}^r \gr(R)(-d_i) \ar[r] \ar[d] & J \ar[r] \ar[d] & 0 \\
							& L & 0 & 0 & ,}
		\end{equation*}
		where the map $\gr(M) \to N$ is the one from Lemma \ref{lemma:gradedSyzInSyzOfGraded}. From this we can deduce that $K \cong L$ and $\alpha_{d-1}(M) = \alpha_{d-1}(N)$ if and only if 
		\begin{equation*}
			\alpha_{d-1}(L) = 0 = \alpha_{d-1}(K).
		\end{equation*}
		Now this is equivalent to $\alpha_{d-1}(I) = \alpha_{d-1}(J)$. But $\alpha_{d-1}(I) = \alpha_{d-1}(R)$ because $I$ is $\idm$-primary. So we see that $\alpha_{d-1}(J) = \alpha_{d-1}(R)$, which is equivalent to ${\alpha_{d-1}(\gr(R)/J) = 0}$. But this means that $\gr(R)/J$ has lower dimension than $R$.
	\end{proof}

	In particular, Lemma \ref{lemma:dimensionOfgr(R)ModInitials} gives a condition under which the filtered syzygy module has the same rank as the syzygy module of the initial forms. If this condition is satisfied, we can even compute the second Hilbert coefficient of the filtered syzygy module.
	
	\begin{proposition}\label{proposition:degreeOfSyz}
		Let $I = (f_1, \dots, f_r) \subseteq R$ be an ideal and denote by $J = (\form(f_1), \dots, \form(f_r)) \subseteq \gr(R)$ the ideal generated by the initial forms. Suppose that $\dim(\gr(R)/J) < \dim(\gr(R))$, then for $M = \Syz(f_1, \dots, f_r)$ we get
		\begin{equation*}
			\alpha_{d-2}(M) = (r-1)\alpha_{d-2}(R) - (d-1) \alpha_{d-1}(R) \cdot \sum_{i=1}^r d_i. 
		\end{equation*}
	\end{proposition} 
	\begin{proof}
		First, note that the condition $\dim(\gr(R)/ J) < \dim(\gr(R))$ implies $\dim(R/I) < \dim(R)$, so that Proposition \ref{proposition:leadingCoefficientOfSyz} and Lemma \ref{lemma:dimensionOfgr(R)ModInitials} can be applied. Consider the non-strict sequence of filtered $R$-modules
		\begin{equation*}
			0 \longto M \longto \bigoplus_{i=1}^r R(-d_i) \longto (I, \{ I \cap \idm^n \}) \longto 0.
		\end{equation*}
		The associated graded sequence 
		\begin{equation*}
			0 \longto \gr(M) \longto \bigoplus_{i=1}^r \gr(R)(-d_i) \longto \gr(I, \{ I \cap \idm^n \}) \longto 0
		\end{equation*}
		is not exact in the middle and on the right. The homology in the middle is exactly $N/\gr(M)$ with $N = \Syz(\form(f_1), \dots, \form(f_r))$. The homology on the right is equal to 
		\begin{equation*}
			\bigoplus_{n \geq 0} (I \cap \idm^n) / (I \cap \idm^{n+1} + (\sum \idm^{n-d_i}f_i)) \subseteq \gr(R)/J.
		\end{equation*}
		By Lemma \ref{lemma:dimensionOfgr(R)ModInitials}, both homology modules have dimension $\leq d-1$. Hence, by \cite[Theorem 2.3]{FlennerVogel} the polynomial
		\begin{equation*}
			P(n) = h_M(n) - \sum_{i=1}^r h_R(n-d_i) + h_R(n)
		\end{equation*}
		has degree $\leq d-3$. In particular, we get
		\begin{align*}
			\alpha_{d-2}(M) &= \sum_{i=1}^r \alpha_{d-2}(R(-d_i)) - \alpha_{d-2}(R) \\
							&= \sum_{i=1}^r (\alpha_{d-2}(R) - d_i (d-1) \alpha_{d-1}(R)) - \alpha_{d-2}(R) \\
							&= (r-1) \alpha_{d-2}(R) - (d-1) \alpha_{d-1}(R) \sum_{i=1}^r d_i. 
		\end{align*}
	\end{proof}

	If we know $\alpha_{d-1}(R)$ and $\alpha_{d-2}(R)$, Proposition \ref{proposition:degreeOfSyz} allows to compute the two highest Hilbert coefficients of a filtered syzygy module very efficiently under mild assumptions on the generators $f_i$. If $\gr(R)$ is a domain, then this condition is always satisfied.
	
	\begin{example}\label{example:hilbertPolynomialOfTheExample}
		As in Example \ref{example:TheExample}, we consider the filtered syzygy module $M = \Syz(x^3, y^4, x^2-y^3)$. Since $R = k[[x,y]]$, we know that $h_R(n) = n+1$. Since the conditions of Proposition \ref{proposition:degreeOfSyz} are satisfied, we can compute the full Hilbert polynomial of $M$ as
		\begin{equation*}
			h_M(n) = h_R(n-3) + h_R(n-4) + h_R(n-2) - h_R(n) = 2n - 7.
		\end{equation*}
	\end{example}

	The following lemma gives another sufficient condition for the assumption of Proposition \ref{proposition:degreeOfSyz} to hold. It uses the notion of superficial element for a given filtration. The notion of superficial elements has its origin in \cite[p. 285]{ZariskiSamuelII}. The definition for general $\idm$-filtered modules can be found in \cite[Definition 1.1]{RossiValla}.
	\begin{definition}
		Let $(M, \{M_n\})$ be an $R$-module with an $\idm$-filtration. An element $f \in \idm^d \setminus \idm^{d+1}$ is called \emph{superficial} of degree $d$, if there exists $c \in \N$ such that for $n \gg 0$ the equality
		\begin{equation*}
			(M_n : (f)) \cap M_c = M_{n-d}
		\end{equation*}
		holds.
	\end{definition}

	The following characterization of superficial elements is a reformulation of a characterization due to Kirby, see \cite[Theorem 3]{Kirby} and \cite[Lemma 3.3]{Bondil}.
	
	\begin{lemma}
		An element $f \in \idm^d \setminus \idm^{d+1}$ is superficial for the filtered module $(M, \{M_n\})$ if and only if the homomorphism of coherent sheaves on $E = \Proj(\gr(R))$
		\begin{equation*}
			\sheafgr(M)(-d) \longto \sheafgr(M)
		\end{equation*}
		defined by multiplication with $\form(f)$ is injective.
	\end{lemma}

	We now have the following lemma.
	
	\begin{lemma}
		Let $(f_1, \dots, f_r) \in R$ be elements and $J = (\form(f_1), \dots, \form(f_r))$ the ideal generated by the initial forms. Then if one of the $f_i$ is a superficial element, then $\dim(\gr(R)/J) < \dim(\gr(R))$.
	\end{lemma}
	\begin{proof}
		Without loss of generality, we may assume that $f_1$ is superficial. Then $\gr(R)/(\form(f_1))$ is lower dimensional. But then also $\gr(R)/J$ has to be lower dimensional, because $(\form(f_1)) \subseteq J$.
	\end{proof}

	\chapter{Semistability}\label{section:Semistability}
	
	\section{Semistability for Filtered Modules}
	
	Semistability for coherent sheaves on projective schemes can be defined in terms of coefficients of the Hilbert polynomial. Thus it is natural to make the same definitions for filtered modules. We start by defining the rank and the degree of a filtered module. In order to do this, the Hilbert polynomial must have at least two coefficients, one for the rank and one for the degree. Thus, we always assume that $R$ is a local ring of dimension $d \geq 2$ in this section. In order to get a similar theory for one-dimensional local rings, one could work with the Hilbert-Samuel polynomial $l_M$ instead. This would lead to a different, less geometric theory as for example $R$ and $\idm \subset R$ with the induced filtration would have different Hilbert-Samuel polynomials and hence different slopes.
	
	\begin{definition}
		Let $(M, \{M_n\})$ be a good $\idm$-filtered module over the local ring $R$. The \emph{rank} of $M$ is defined as
		\begin{equation*}
			\rk(M) := \frac{\alpha_{d-1}(M)}{\alpha_{d-1}(R)}.
		\end{equation*}
	\end{definition}

	\begin{remark}
		The rank of a filtered module does only depend on the underlying module $M$ and not on the chosen $\idm$-good filtration. The rank of $M$ is zero if and only if $\dim(M) \leq d-1$. The rank is always a rational number, but it does not have to be an integer. If however the ring $R$ is a domain, then the rank of any $R$-module $M$ is an integer and it agrees with the usual definition of the rank, i.e. $\rk(M) = \dim_{Q(R)} (M \otimes_R Q(R))$, where $Q(R)$ is the quotient field of $R$.
	\end{remark}

	\begin{definition}
		Let $(M, \{M_n\})$ be a finitely generated good $\idm$-filtered $R$-module. We define the \emph{degree} of $M$ to be 
		\begin{equation*}
			\deg(M) := \alpha_{d-2}(M) - \rk(M) \alpha_{d-2}(R).
		\end{equation*}
	\end{definition}

	\begin{remark}
		The degree does depend on the chosen filtration. It is normalized such that $\deg(R) = 0$. If $\dim(M) \leq d-1$, the definition still makes sense and we always have $\deg(M) = \alpha_{d-2}(M) \geq 0$ in this situation.
	\end{remark}

	\begin{proposition}
		Rank and degree of filtered modules are additive in short exact sequences of filtered modules.
	\end{proposition}
	\begin{proof}
		This is true because the coefficients of the Hilbert polynomial are additive in short exact sequences, and rank and degree are linear functions in the coefficients $\alpha_{d-1}$ and $\alpha_{d-2}$. 
	\end{proof}

	\begin{definition}
		Let $(M, \{M_n\})$ be a finitely generated good $\idm$-filtered $R$-module. The \emph{slope} $\mu$ of $M$ is defined as
		\begin{equation*}
			\mu(M) := \frac{\deg(M)}{\rk(M)}.
		\end{equation*} 
		If $\rk(M) = 0$ we set $\mu(M) = \infty$.
	\end{definition}

	Usually, semistability is defined by the condition $\mu(N) \leq \mu(M)$ for every subobject $0 \neq N \subseteq M$ as in \cite[Definition 1.3.6]{Andree}. In the category of filtered modules with the slope defined here we get the following problem: If $M$ is a filtered module, then the identity on $M$ defines a monomorphism $M(1) \to M$. So $M(1)$ is a subobject of $M$, but $\mu(M(1)) > \mu(M)$ if $\dim(M) = d$. One way to fix this issue is to consider only strict subobjects in the definition of semistability. After all, in the theory developed by é, this makes no difference, see \cite[Lemma 1.3.7]{Andree}. The strict subobjects of a filtered module $M$ are the submodules $N \subseteq M$ with the induced filtration. Hence, we make the following definition.
	
	\begin{definition}\label{definition:semistability}
		A finitely generated good $\idm$-filtered $R$-module $(M, \{M_n\})$ is \emph{semistable} if for every filtered submodule $(N, \{N \cap M_n\})$ we have
		\begin{equation*}
			\mu(N) \leq \mu(M).
		\end{equation*}
	\end{definition}

	Clearly, as in the case of coherent sheaves, a filtered module can only be semistable if all its submodules have the same dimension. We make the following definition. 
	
	\begin{definition}
		An $R$-module $M$ is called \emph{purely $e$-dimensional} or \emph{pure of dimension $e$} if $\dim(N) = e$ for every $0 \neq N \subseteq M$. We simply say that $M$ is pure if $M$ is purely $d$-dimensional, where $d = \dim(R)$.
	\end{definition}

	\begin{remark}
		Pureness of $R$-modules can be seen as a generalization of torsion-freeness. If $R$ is a domain, then an $R$-module $M$ is pure if and only if it is torsion-free.
	\end{remark}

	With Definition \ref{definition:semistability}, we already get a lot of examples of semistable filtered modules. 
	
	\begin{example}
		\begin{enumerate}
			\item If the associated graded module $\gr(M)$ is semistable, then $M$ is a semistable filtered module. This is due to the fact that $\mu(M) = \mu(\gr(M))$ and any filtered submodule $N \subseteq M$ defines a graded submodule $\gr(N) \subseteq \gr(M)$.
			\item If $R$ is a domain, then every torsion-free module $M$ of rank one is semistable. If $N \subseteq M$ is a non-zero filtered submodule, then $\rk(N) = 1$ and hence $\rk(M/N) = 0$. Thus $\dim(M/N) \leq d-2$ and $\deg(M/N) \geq 0$. This implies that $\mu(N) \leq \mu(M)$.
		\end{enumerate}
	\end{example}

	The slope of filtered modules also satisfies the following seesaw-property, which is the basis for the semistability concept for abelian categories given in \cite{Rudakov}.
	
	\begin{lemma}
		Let 
		\begin{equation*}
			0 \longto M \longto N \longto L \longto 0
		\end{equation*}
		be a short exact sequence of good $\idm$-filtered $R$-modules. Then the following hold:
		\begin{enumerate}
			\item $\mu(M) \geq \mu(N)$ if and only if $\mu(N) \geq \mu(L)$.
			\item $\mu(M) \leq \mu(N)$ if and only if $\mu(N) \leq \mu(L)$.
		\end{enumerate}
	\end{lemma}
	\begin{proof}
		If all the modules are $d$-dimensional, the assertion follows as in the proof of \cite[Lemma 2.5]{Rudakov}. If $\dim(N) \leq d-1$, then we have $\mu(M) = \mu(N) = \mu(L) = \infty$. Now suppose $\dim(N) = d$ and $\dim(M) \leq d-1$. Then $\rk(L) = \rk(N)$ and $\deg(M) \geq 0$. This implies $\deg(L) \leq \deg(N)$ and hence we have
		\begin{equation*}
			\mu(M) = \infty > \mu(N) \geq \mu(L).
		\end{equation*}
		The case $\dim(N) = d$ and $\dim(L) \leq d-1$ is analogous.
	\end{proof}
	Note that the seesaw-property does not hold in general, if we replace $\geq$ (resp. $\leq$) by $>$ (resp. $<$). However, this stays true if all the modules are full-dimensional. The semistability concept developed by Rudakov in \cite{Rudakov} can not be applied to the category of filtered modules because it is not abelian.

	In \cite{Andree}, André gave a categorical treatment of semistability which also applies for certain slope functions on quasi-abelian categories. The slope functions considered by André are defined as a ratio $\mu(A) = \frac{\deg(A)}{\rk(A)}$ of a degree function $\deg$ and a rank function $\rk$. These have to satisfy the following properties, see \cite[Definition 1.3.1]{Andree}:
	\begin{enumerate}
		\item $\rk$ and $\deg$ are additive in short exact sequences.
		\item $\rk(A) \geq 0$ for every object $A$ and $\rk(A) = 0$ implies $A = 0$.
		\item For every mono-epi $\varphi: M \to N$ we have $\mu(M) \leq \mu(N)$.
	\end{enumerate} 
	Under these assumptions, André can show the existence of a unique Harder-Narasimhan filtration as well as several other results. In particular, he can show the following, \cite[Lemma 1.3.7]{Andree}: $\mu(N) \leq \mu(M)$ for every subobject $N \subseteq M$ if and only if $\mu(N) \leq \mu(M)$ for every strict subobject of $M$. Since in our situation, this is not true, our slope for filtered modules must violate some of the above conditions. The rank and degree of filtered modules are both additive in short exact sequences. The second condition is already violated because $\rk(M) = 0$ means $\dim(M) \leq d-1$. But this can be solved by passing to the still quasi-abelian category of purely $d$-dimensional good $\idm$-filtered $R$-modules. The problematic condition is the one about mono-epis, and the standard counterexample also works here. For any filtered module $M$, the morphism $M(1) \to M$ given by the identity is a mono-epi in the category of filtered modules. But if $\rk(M) > 0$, then $\mu(M(1)) > \mu(M)$. There is no way around this problem. As a consequence, also the following statement fails for filtered modules.
	
	\begin{lemma}[{\cite[Lemma 1.3.8]{Andree}}] \label{lemma:homOfSemistables}
		Let $\mathcal{A}$ be a quasi-abelian category with a slope satisfying the conditions of \cite[Definition 1.3.1]{Andree}. If $A$ and $B$ are semistable objects in $\mathcal{A}$ and $\mu(A) > \mu(B)$, then 
		\begin{equation*}
			\Hom_{\mathcal{A}}(A, B) = 0.
		\end{equation*}
	\end{lemma}

	Again, a counterexample is given by $R(1) \to R$ for a domain $R$. Since multiplication with some non-zero element $x \in \idm$ also gives a non-zero filtered morphism $R \to R(1)$, we can conclude the following:
	
	\begin{proposition}\label{proposition:semistabilityImpossible}
		Let $R$ be a local domain. Then on the category of filtered $R$-modules, there does not exist a slope function $\mu$, such that all of the following hold:
		\begin{enumerate}
			\item $R(n)$ is semistable with respect to $\mu$ for all $n \in \Z$.
			\item $\mu(R(i)) \neq \mu(R(j))$ for some $i, j \in \Z$.
			\item Lemma \ref{lemma:homOfSemistables} holds.
		\end{enumerate}
	\end{proposition}

	In view of our goal to generalize semistability for coherent sheaves on projective schemes, we need to have the first two properties of Proposition \ref{proposition:semistabilityImpossible} to hold. Thus, we have to accept that Lemma \ref{lemma:homOfSemistables} can not hold in general for any possible semistability concept on the category of filtered modules. 
	
	Another important feature of semistability concepts is the existence and uniqueness of a Harder-Narasimhan filtration. 
	
	\begin{definition}
		Let $\mathcal{A}$ be a quasi-abelian category with a slope function $\mu$ and let $A$ be an object of $\mathcal{A}$. A Harder-Narasimhan filtration of $A$ is a filtration
		\begin{equation*}
			0 \subset A_1 \subset A_2 \subset \dots \subset A_r = A
		\end{equation*}
		of $A$ by strict subobjects, such that the graded pieces $A_i / A_{i-1}$ are semistable of slope $\mu_i$ and $\mu_1 > \mu_2 > \dots > \mu_r$.
	\end{definition}

	The existence and uniqueness of the Harder-Narasimhan filtration is usually proven by showing that each object $A$ has a unique maximal destabilizing subobject $D \subseteq A$ with $D=A$ if and only if $A$ is semistable. In the category of filtered modules, the usual proof, see \cite[Lemma 1.3.12]{Andree}, does not work because of the violated mono-epi condition. In fact, a unique maximal destabilizing subobject does not need to exist as the following examples show.
	
	\begin{example}\label{example:nonUniquenessTrivial}
		Let $R = k[[x,y]]$ be a power series ring in two variables, and consider the filtered module $M = R(1) \oplus R$. The associated graded module is equal to $\gr(M) = \gr(R)(1) \oplus \gr(R)$, and clearly the maximal destabilizing submodule of $\gr(M)$ is the summand $\gr(R)(1)$. Hence, it is also clear that the filtered submodule $R(1) \subset M$ is maximal destabilizing in the sense that it has maximal possible slope, and $\mu(N) < \mu(R(1))$ for every $R(1) \subset N \subseteq M$. However, we can also take the filtered submodule $U = R \cdot \begin{pmatrix} 1 \\ 1 \end{pmatrix} \subset M$. Passing to the associated graded module gives $\gr(U) = \gr(R)(1)$ because the $1$ in the second coordinate gets killed in the associated graded module. Hence, $0 \subset R(1) \subset M$, and $0 \subset U \subset M$ both define Harder-Narasimhan filtrations for $M$. 
	\end{example}
	
	The reason for the non-uniqueness of the maximal destabilizing submodule in Example \ref{example:nonUniquenessTrivial} is that the maximal destabilizing graded submodule can come from different filtered submodules. Example \ref{example:nonUniquenessSyz} is of a different kind. Here, the non-uniqueness of the maximal destabilizing submodule results from the non-existence of a filtered submodule whose associated graded module is equal to the maximal destabilizing submodule of the associated graded module. 
	
	\begin{example}\label{example:nonUniquenessSyz}
		As in Example \ref{example:TheExample} we consider the filtered syzygy module ${M = \Syz(x^3, y^4, x^2-y^3)}$ over $R = k[[x,y]]$. $M$ is a free $R$-module with basis 
		\begin{equation*}
			s_1 = \begin{pmatrix} -x \\ y^2 \\ x^2 + y^3 \end{pmatrix}, \quad s_2 = \begin{pmatrix} -y \\ x \\ xy \end{pmatrix}.
		\end{equation*}
		The filtration on $\Syz$ is the induced filtration of ${R(-3) \oplus R(-4) \oplus R(-2)}$. In particular, $s_1, s_2 \in \Syz_4 \setminus \Syz_5$. The Hilbert polynomial of $\Syz$ is
		\begin{equation*}
			h_{\Syz}(n) = 2n - 7,
		\end{equation*}
		as computed in Example \ref{example:hilbertPolynomialOfTheExample}, and from this we get
		\begin{equation*}
			\mu(\Syz) = \frac{-9}{2}.
		\end{equation*}
		Each of the basis syzygies $s_1, s_2$ defines a filtered submodule of $\Syz$ which is isomorphic to $R(-4)$ and hence has slope $-4 > \frac{-9}{2}$. This shows that $\Syz$ is not semistable. We want to show that $\langle s_1 \rangle$ and $\langle s_2 \rangle$ are both maximal destabilizing in the sense that there is no submodule with slope $> -4$. Since $R$ is a domain and $\Syz$ is free, there are no submodules of rank zero, which is the same as submodules of dimension $\leq 1$. Furthermore, $\rk(\Syz) = 2$, so only rank one submodules can be destabilizing. (Submodules of full rank can never be destabilizing.) So let $V \subset \Syz$ be a filtered submodule with $\rk(V) = 1$. We have to show that $\mu(V) \leq -4$. If $V = R \cdot v$ is generated by one element $v \in R \oplus R$, then $V \cong R(-\nu)$ as filtered $R$-module, where $\nu$ is the order of $v$ in $\mathrm{Syz}$, i.e. $v \in \mathrm{Syz_{\nu}} \setminus \mathrm{Syz}_{\nu+1}$. Clearly, we must have $\nu \geq 4$, because the basis syzygies $s_1$ and $s_2$ have order $4$. But then, we already have $\mu(V) \leq -4$. Now let $V \subseteq R \oplus R$ be any rank one submodule. We claim that there exists $v \in R \oplus R$ such that $V \subseteq R \cdot v$, and the assertion follows from the previous argument. Since $V$ is torsion-free, so is $V_{\idp}$ for every $\idp \in \spec(R)$. Now for every $\idp$ of height one, i.e. every point in $U = \spec(R) \setminus \{ \idm \}$, the local ring $R_{\idp}$ is a PID and hence torsion-free implies free. So $V_{\idp}$ is a free $R_{\idp}$-module of rank one for every $\idp$ of height one. This shows that the coherent sheaf $\widetilde{V}$ on $\spec(R)$ corresponding to $V$ is locally free on the punctured spectrum $U = \spec(R) \setminus \{ \idm \}$. By a result of Horrocks \cite[Corollary 4.1.1]{Horrocks}, $W := \Gamma(U, \widetilde{V})$ is a free $R$-module of rank one. By the left exactness of the section functor, we have $W = R \cdot v \subset \Gamma(U, \widetilde{R \oplus R}) = R \oplus R$ for some $v \in R \oplus R$. The restriction map then gives an injective morphism $V = \Gamma(\spec(R), \widetilde{V}) \rightarrow W$.
	\end{example}
	
	\section{Semistability of Free Filtered Modules}
	
	In this section, we address the problem to decide whether a free $R$-module $M = \bigoplus_{i=1}^r R$ with a good $\idm$-filtration $\{M_k\}$ is semistable or not. This problem arises when we want to decide whether a filtered syzygy module $M = \Syz(f_1, \dots, f_r)$ is semistable in the case where $R$ is two-dimensional and regular. Thus, we restrict ourselves to the case where $R$ is regular and we will make another assumption on the filtration in order to get our main result. 
	
	First, we need to understand how the Hilbert polynomial behaves under a small change to the $\idm$-adic filtration.
	
	\begin{lemma}\label{lemma:smallDefectFiltration}
		Let $R$ be a regular local ring of dimension $d$ and $M = \bigoplus_{i=1}^r R$ a free $R$-module. Let $u \in \idm^l M \setminus \idm^{l+1} M$ be an element of $M$, and consider the filtration
		\begin{equation*}
			U_n = (\idm^n M) + (\idm^{n-k} u)
		\end{equation*}
		with $k > l$. Then $\deg(M, \{U_n\}) < \deg(M, \{ \idm^n M \}) = 0$.
	\end{lemma}
	
	\begin{proof}
		First, the filtration $\{U_n\}$ is clearly a good $\idm$-filtration and we have $\idm^n M \subseteq U_n$ for every $n \in \Z$. In particular, we have $U_0 = M$. For the associated graded module $\gr(M, \{U_n\})$, we have the following free resolution:
		\begin{equation*}
			0 \longto \gr(R)(-l) \longto \bigl( \bigoplus_{i=1}^r \gr(R) \bigr) \oplus \gr(R)(-k) \longto \gr(M, \{U_n\}) \longto 0.
		\end{equation*}
		From this we get that
		\begin{equation*}
			h_{(M, \{U_n\})}(n) = h_{(M, \idm^nM)}(n) + h_{R(-k)}(n) - h_{R(-l)}(n).
		\end{equation*}
		Now $\alpha_{d-2}(h_{R(-k)}(n) - h_{R(-l)}(n)) = d(l-k) < 0$, because $k > l$. Hence, we get that
		\begin{align*}
			\alpha_{d-2}(M, \{U_n\}) &= \alpha_{d-2}(M, \{\idm^n M\}) + \alpha_{d-2}(h_{R(-k)}(n) - h_{R(-l)}(n)) \\
			&< \alpha_{d-2}(M, \{\idm^n M\}).
		\end{align*}
		From this, the inequality $\deg(M, \{U_n\}) < \deg(M, \{ \idm^n M \}) = 0$ follows directly.
	\end{proof}
	
	We can now prove the following result.
	
	\begin{proposition}\label{proposition:negativeSlope}
		Let $R$ be a regular local ring and $M = \bigoplus_{i=1}^r R$ a free $R$-module with a good $\idm$-filtration $\{M_n\}$ satisfying $\idm^n M \subseteq M_n$ for every $n \in \Z$, but not $M_n = \idm^n M$ for every $n \in \Z$. Then $\mu(M, \{M_n\}) < 0$.
	\end{proposition}
	\begin{proof}
		First, the condition implies $M_0 = M$. Because $\{M_n\}$ is not the $\idm$-adic filtration, there exists $k \in \N_{+}$ such that $\idm^k M \subseteq M_k$ is a strict inclusion. Let $u \in M_k \setminus \idm^k M$ and let $l$ be the $\idm$-adic order of $u$, i.e. $u \in \idm^l M \setminus \idm^{l+1} M$. Then we have 
		\begin{equation*}
			U_n = (\idm^n M) + (\idm^{n-k} u) \subseteq M_n
		\end{equation*}
		for every $n \in \Z$. Hence, the identity on $M$ induces a filtered morphism $(M, \{U_n\}) \to (M, \{M_n\})$, and we have 
		\begin{equation*}
			\deg(M, \{M_n\}) \leq \deg(M, \{U_n\}) < 0,
		\end{equation*}
		where the last inequality is Lemma \ref{lemma:smallDefectFiltration}. This implies the assertion.
	\end{proof}
	
	From this we can conclude the following semistability criterion for certain filtrations of free modules.
	
	\begin{theorem}\label{theorem:semistableFreeModules}
		Let $R$ be a regular local ring and $M = \bigoplus_{i=1}^r R$ a free $R$-module with a good $\idm$-filtration $\{M_n\}$ such that $\gr(M, \{M_n\})$ is a pure $\gr(R)$-module. Then $(M, \{M_n\})$ is semistable if and only if there exists $e \in \Z$ with $M_n = \idm^{n-e} M$ for every $n \in \Z$.
	\end{theorem}
	\begin{proof}
		If $M_n = \idm^{n-e} M$ is a shifted $\idm$-adic filtration, then $(M, \{M_n\})$ is clearly semistable, because $\gr(R)$ is semistable. We are left to show the other implication. Suppose $(M, \{M_n\})$ is semistable. Since semistability is unaffected by shifting the filtration, we shift the filtration by the unique $e \in \Z$ with $M_e = M$ and $M_{e+1} \neq M$. After shifting the filtration by $e$, we can assume that $M_0 = M$ and $M_1 \neq M$. It is enough to show that in this situation, $\{M_n\}$ must be the $\idm$-adic filtration. If this is not the case, then by Proposition \ref{proposition:negativeSlope} $(M, \{M_n\})$ has slope $< 0$. On the other hand, if $M_1 \neq M$ then at least one of the basis syzygies $e_i$ is not contained in $M_1$. We claim that the filtered submodule $U$ generated by $e_i$ is destabilizing. Since $e_i \notin M_1$, the class $[e_i] \in \gr(M, \{M_n\})$ of degree $0$ is non-zero and we have 
		\begin{equation*}
			0 \neq \gr(R) \cdot [e_i] \subseteq \gr(U) \subseteq \gr(M, \{M_n\}).
		\end{equation*}
		Now $\gr(M, \{M\})$ is pure by hypothesis, which is equivalent to being torsion-free, because $\gr(R)$ is a domain. Hence, the submodule $\gr(R) \cdot [e_i]$ is actually isomorphic to $\gr(R)$ and hence has slope $0$. Now
		\begin{equation*}
			\mu(U) \geq \mu(\gr(R) \cdot [e_i]) = 0,
		\end{equation*}
		because both $U$ and $\gr(R) \cdot [e_i]$ have rank $1$. It follows that $U$ is a destabilizing filtered submodule of $(M, \{M_n\})$, but this contradicts the assumption that $(M, \{M_n\})$ is semistable and hence $\{M_n\}$ has to be the $\idm$-adic filtration. 
	\end{proof}
	
	The condition that $\gr(M, \{M_n\})$ is pure is in particular satisfied if $M$ is a filtered submodule of a free filtered module of the form $\bigoplus_{i=1}^r R(-d_i)$. Hence, we get the following corollary.
	
	\begin{corollary}\label{corollary:semistabilityOfFreeSyz}
		Let $f_1, \dots, f_r \in R$ be elements in the regular local ring $R$ and let $M = \Syz(f_1, \dots, f_r)$ be the corresponding filtered syzygy module. Suppose $M$ is a free $R$-module. Then the following are equivalent:
		\begin{enumerate}
			\item $M$ is a semistable filtered $R$-module.
			\item $M \cong \bigoplus_{i=1}^{r-1} R(-e)$ for some positive integer $e$.
			\item $\gr(M)$ is a semistable graded $\gr(R)$-module.
		\end{enumerate}
	\end{corollary}
	\begin{proof}
		Since $M$ is a filtered submodule of $\bigoplus_{i=1}^r R(-d_i)$ it is clear that $\gr(M)$ is a pure $\gr(R)$-module. So if $M$ is free, then by Proposition \ref{theorem:semistableFreeModules} we know that (1) and (2) are equivalent. (2) implies (3), because $\gr(R)(-e)$ is semistable and the implication (3) $\Rightarrow$ (1) always holds.
	\end{proof}

	Corollary \ref{corollary:semistabilityOfFreeSyz} applies when $R$ is regular of dimension $2$, because in this case
	\begin{equation*}
		0 \longto M \longto \bigoplus_{i=1}^r R \longto R \longto R/I \longto 0
	\end{equation*}
	is a free resolution of $R/I$. So in this situation, $M$ is semistable if and only if $\gr(M)$ is semistable. We can further ask, whether there is a connection between semistability of $M$ (or $\gr(M)$) and the semistability of $N = \Syz(\form(f_1), \dots, \form(f_r))$. Since $R$ is regular, we always have $\rk(M) = \rk(N)$, but the degree can be different. In general, we only know $\deg(M) \leq \deg(N)$ and hence $\mu(M) \leq \mu(N)$. The following example shows that $M$ can be semistable although $N$ is not.
	
	\begin{example}\label{example:Syz(in)notSemistable}
		Let $R = \mathbb{F}_2[x,y]$ be the polynomial ring in two variables over the field with two elements. (The example also works over $\Q$, but is a little simpler this way.) Let $I = (x^3 + x^4 + y^4, x^2y + x^4, xy^3 + x^5)$. This is $\idm$-primary. The ideal generated by the initial forms is $J = (x^3, x^2y, xy^3)$ and the syzygy module of the initial forms $N$ is the free module generated by the syzygies $(y, x, 0)$ and $(0, y^2, x)$, which have degree $4$ and $5$ respectively. Hence, it is not semistable. The syzygy module $M = \Syz(I)$ is free with a basis given by the following syzygies:
		\begin{align*}
			&s_1 = \begin{pmatrix}
				x^3 + xy^2 \\
				y^2 + xy^2 + xy^3 \\
				x + x^2 + y^3
			\end{pmatrix}, \quad 
			s_2 = \begin{pmatrix}
				xy + x^3 \\
				x^2 + x^3 + x^3y \\
				y^2 + x^2y
			\end{pmatrix}
		\end{align*}
		Since these basis syzygies both have order $5$ in $M$, and 
		\begin{equation*}
			\deg(M) = \deg(R(-5) \oplus R(-5)) = -10,
		\end{equation*} 
		we must already have $M \cong R(-5) \oplus R(-5)$ because of Proposition \ref{proposition:negativeSlope}. In particular, $M$ is semistable.
	\end{example}
	
	Note that in Example \ref{example:Syz(in)notSemistable} the ideal generated by the initial forms is not $\idm$-primary in $\mathbb{F}_2[x,y]$ anymore. This is necessary for any example of this kind. This is implied by the following criterion for when the semistability of a filtered syzygy module is already detected by the semistability of the syzygy module of the corresponding initial forms. 
	
	\begin{proposition}
		Let $f_1, \dots, f_r \in R$ be elements in the regular local ring $R$ and suppose that the ideal $J = (\form(f_1), \dots, \form(f_r)) \subseteq \gr(R)$ is $\gr(R)_+$-primary. Suppose that the filtered syzygy module $M = \Syz(f_1, \dots, f_r)$ is free. Then $M$ is semistable if and only if the syzygy module of the initial forms ${N = \Syz(\form(f_1), \dots, \form(f_r))}$ is semistable.
	\end{proposition}
	\begin{proof}
		In this situation we know that $\gr(M) \cong N$ in all large enough degrees by Corollary \ref{corollary:gr(Syz)EqualsSyz(gr)}. This implies that $N$ is semistable if and only if $\gr(M)$ is semistable. Now by Corollary \ref{corollary:semistabilityOfFreeSyz}, $\gr(M)$ is semistable if and only if $M$ is a semistable filtered $R$-module.
	\end{proof}

	\chapter[Quasi-Coherent Sheaves on the Blow-Up]{Quasi-Coherent Sheaves \\ on the Blow-Up}\label{section:SheavesOnBlowUp}
	
	In this chapter we begin the study of quasi-coherent sheaves on the blow-up $X$ of $\spec(R)$ at the maximal ideal $\idm$. The motivation comes from the various exact functors from the category of filtered modules to the category $\QCoh_X$ of quasi-coherent $\sheafo_X$-modules. The underlying idea is to find an abelian (sub-)category $\mathcal{A}$ of $\QCoh_X$, whose objects have a Hilbert polynomial and to have a nice (e.g. faithful) functor $\mathrm{Mod}_R \rightarrow \mathcal{A}$ respecting the Hilbert polynomials. Then, starting with a filtered module $M$, we consider its image in $\mathcal{A}$, and maybe we can get a unique Harder-Narasimhan filtration for $M$ in $\mathcal{A}$. Although this approach does not work in this way, the study of the categories $\QCoh_X$ and its subcategories $\Hilb_X$ and $\Hilb_X^E$ defined later has been very fruitful. In the first section we begin the study of all quasi-coherent sheaves on $X$ with a focus on the natural homomorphism $\sheaff(1) \to \sheaff$ that every $\sheaff \in \QCoh_X$ admits - a special feature of sheaves on the blow-up.
	
	\section{The Natural Homomorphism $\sheaff(1) \to \sheaff$}
	
	In this section, $R$ will denote a noetherian local ring with maximal ideal $\idm$ and $S = R[\idm t]$ the Rees algebra over $R$. The projective spectrum $\Proj(S)$ of $S$ is called the blow-up of $\spec(R)$ at $\idm$. It will be denoted by $X$. The natural projection $p: X \rightarrow \spec(R)$ induces an isomorphism of schemes $p^{-1}(\spec(R) \setminus \{ \idm\}) \rightarrow \spec(R) \setminus \{\idm\}$. The fiber over $\idm$ along $p$ is the closed subscheme $E \subseteq X$ defined by the homogeneous ideal
	\begin{equation*}
		\idm S = \idm \oplus \idm^2 t \oplus \idm^3 t^2 \oplus \dots
	\end{equation*}
	We call $E$ the \emph{exceptional fiber}. It can be described as
	\begin{equation*}
		E = \Proj(S/\idm S) = \Proj(\gr(R)).
	\end{equation*}
	The exceptional fiber $E$ intersects every non-empty closed subset of $X$.
	\begin{lemma}\label{lemma:EIntersectsEveryClosedSubset}
		Let $(R, \idm)$ be a local ring, $X$ the blow-up of $\spec(R)$ at $\idm$, and $E \subset X$ the exceptional fiber. If $V \subseteq X$ is a non-empty closed subset of $X$, then $V \cap E \neq \emptyset$.
	\end{lemma}
	\begin{proof}
		The natural projection $\pi: X \to \spec(R)$ is a proper morphism, see \cite[Proposition II.7.10]{Hart}. In particular, it is closed. This implies that $\pi(V) \subseteq \spec(R)$ is a non-empty closed subset. Since $R$ is a local ring, $\pi(V)$ contains the point $\idm$. But this means that $V$ must contain a point in the preimage of $\idm$, which is the exceptional fiber $E$.
	\end{proof}
	To any homogeneous element $xt^n \in S_n$, we can associate the open affine subset
	\begin{equation*}
		D_+(xt^n) = \{\idp \in \Proj(S) \ | \ xt^n \notin \idp \} = \spec(S_{(xt^n)}).
	\end{equation*}
	If $\idm = (x_1, \dots, x_n)$ is a generating set of $\idm$, then the open sets $D_+(x_it) \subseteq X$ cover $X$. It is also true that if $[x_1t^{d_1}], \dots, [x_nt^{d_n}] \in \gr(R)$ define a $\gr(R)_+$-primary ideal, then $X = \bigcup_{i=1}^n D_+(x_it^{d_i})$. \\
	It is well known that the invertible sheaf $\sheafo_X(1)$ is isomorphic to the ideal sheaf $\widetilde{\idm S}$, compare to \cite[Proposition II, 7.13]{Hart}. This fact gives an injective homomorphism of $\sheafo_X$-modules
	\begin{equation*}
		\sheafo_X(1) \longrightarrow \sheafo_X,
	\end{equation*}
	whose cokernel is the structure sheaf of the exceptional fiber $\sheafo_E = \sheafgr(R)$. This homomorphism is the one induced by the injective homogeneous homomorphism ${S(1) \rightarrow S}$ with the inclusion $\idm^{n+1} \subset \idm^n$ in degree $n$. 
	
	\begin{lemma}\label{naturalHomForStSh}
		The natural homomorphism $\sheafo_X(1) \rightarrow \sheafo_X$ can be described locally on an affine open subset of the form $D_+(xt) \subseteq X$ as 
		\begin{align*}
			\Gamma(D_+(xt), \sheafo_X(1)) &\longrightarrow \Gamma(D_+(xt), \sheafo_X), \\
			\frac{ft^{n+1}}{x^nt^n} &\longmapsto \frac{ft^n}{x^nt^n},
		\end{align*}
		where $f \in \idm^{n+1}$ is considered in $\idm^n$ on the right hand side.
	\end{lemma}
	
	\begin{proof}
		The natural homomorphism $\sheafo_X(1) \rightarrow \sheafo_X$ is induced by the homomorphism of graded $S$-modules $S(1) \rightarrow S$. The $n$-th degree of this graded homomorphism is the inclusion $\idm^{n+1} \subset \idm^n$, so an element $ft^{n+1}$ with $f \in \idm^{n+1}$ is mapped to $ft^n$, where $f$ is considered in $\idm^n$. The description of the natural homomorphism over $D_+(xt)$ now follows from the description of the functor $\widetilde{(\rule{0.25cm}{0.4pt})}$.
	\end{proof}
	
	If $\sheaff$ is any quasi-coherent sheaf on $X$, we get a homomorphism $\sheaff(1) \to \sheaff$ by tensoring the homomorphism $\sheafo_X(1) \rightarrow \sheafo_X$ with $\sheaff$.
	
	\begin{definition}
		Let $\sheaff$ be a quasi-coherent $\sheafo_X$-module. The homomorphism 
		\begin{equation*}
			\sheaff(1) \longrightarrow \sheaff
		\end{equation*}
		obtained by tensoring the homomorphism $\sheafo_X(1) \to \sheafo_X$ with $\sheaff$ is called the \emph{natural homomorphism} of $\sheaff$.
	\end{definition}
	
	The next proposition gives a description of the natural homomorphism $\sheaff(1) \rightarrow \sheaff$ over an affine open subset of the form $D_+(xt)$.

	\begin{proposition}\label{naturalHomLocalDescrptn}
		Let $\sheaff \in \QCoh_X$ and let ${U_x = D_+(xt) \subseteq X}$ be an affine open subset. After identifying $\sheaff(1) \cong \sheaff$ over $U_x$ via multiplication with $\frac{1}{xt}$, the natural homomorphism is given by multiplication with $x = \frac{xt^0}{1t^0} \in S_{(xt)}$, i.e. there is a commutative diagram
		\begin{equation*}
			\xymatrix{\sheaff(1)|_{U_x} \ar[d]_-{\cong} \ar[r] & \sheaff|_{U_x} \\
						\sheaff|_{U_x} \ar[ur]^-{\cdot x}}.
		\end{equation*}
	\end{proposition}

	\begin{proof}
		The isomorphism $\sheaff|_{U_x} \cong \sheaff(1)|_{U_x}$ is induced by the isomorphism $\sheafo_X \cong \sheafo_X(1)$, where a section $s \in \Gamma(U_x, \sheafo_X)$ is sent to $\frac{xt}{1}s \in \Gamma(U_x, \sheafo_X(1))$. Thus, if $F = \Gamma(U_x, \sheaff)$, then over $U_x$, $\sheaff$ is the quasi-coherent sheaf associated to the $S_{(xt)}$-module $F$ and the isomorphism $\sheaff(1)|_{U_x} \cong \sheaff|_{U_x}$ is given by
		\begin{align*}
			F \otimes_{S_{(xt)}} (S_{(xt)})_1 &\longrightarrow F \\
			f \otimes \frac{xt}{1} &\longmapsto f.
		\end{align*}
		On the other hand, by Lemma \ref{naturalHomForStSh}, we see that the natural homomorphism $\sheaff(1) \rightarrow \sheaff$ is locally on $U_x$ given by
		\begin{align*}
			F \otimes_{S_{(xt)}} (S_{(xt)})_1 &\longrightarrow F \\ 
			f \otimes \frac{xt}{1} &\longmapsto f \otimes x = xf.
		\end{align*}
		Hence, the above diagram commutes.
	\end{proof}

	The next lemma justifies the terminology ``natural homomorphism of $\sheaff$''.
	
	\begin{lemma}
		Let $\varphi: \sheaff \rightarrow \sheafg$ be a homomorphism of quasi-coherent $\sheafo_X$-modules. Then there is a commutative diagram
		\begin{equation*}
			\xymatrix{\sheaff(1) \ar[r]^-{\varphi(1)} \ar[d] & \sheafg(1) \ar[d] \\
				\sheaff \ar[r]^-{\varphi} & \sheafg,}
		\end{equation*}
		where the left and the right arrow are the natural homomorphisms of $\sheaff$ and $\sheafg$ respectively.
	\end{lemma}

	\section{Modules over the Extended Rees Algebra}
	
	The extended Rees algebra of the local ring $R$ is the $\Z$-graded $R$-algebra
	\begin{equation*}
		T := S[t^{-1}] = \bigoplus_{n \in \Z} \idm^n t^n.
	\end{equation*}
	The inclusion $S \subseteq T$ is a homomorphism of graded $R$-algebras. In particular, every graded $T$-module $M$ is also a graded $S$-module and it defines a corresponding quasi-coherent $\sheafo_X$-module $\widetilde{M}$. Recall that $\widetilde{T} = \sheafo_X$ by Lemma \ref{lemma:sheafAssocToT}. We want to see that for every quasi-coherent $\sheafo_X$-module $\sheaff$, the graded $S$-module $\Gamma_{\ast}(\sheaff)$ is in fact a graded $T$-module. The action of the element $t^{-1} \in T_{-1}$ is given by the maps $\Gamma(X, \sheaff(n+1)) \to \Gamma(X, \sheaff(n))$ induced by the natural homomorphism of $\sheaff$. ·
	
	\begin{proposition}
		Let $\sheaff$ be a quasi-coherent $\sheafo_X$-module. Then $\Gamma_{\ast}(\sheaff)$ is a graded $T$-module and the action of $t^{-1}$ is given by the natural homomorphism $\Gamma(X, \sheaff(n+1)) \to \Gamma(X, \sheaff(n))$.
	\end{proposition}
	\begin{proof}
		Since $\widetilde{T} = \sheafo_X$ by Lemma \ref{lemma:sheafAssocToT} and multiplication with $t^{-1}: T(1) \to T$ is given by the inclusion $\idm^{n+1} \subseteq \idm^n$ at the level of graded pieces, we know that the homomorphism $\sheafo_X(1) \to \sheafo_X$ induced by multiplication with $t^{-1}$ is the natural homomorphism. Let $\Gamma = \bigoplus_{n \in \Z} \Gamma(X, \sheafo_X(n))$. Then $\Gamma$ is a $\Z$-graded ring, where multiplication is defined by the tensor product. Note that in general we do not have $\Gamma = T$, but there is always a canonical homomorphism of graded rings $T \to \Gamma$. For any quasi-coherent $\sheafo_X$-module $\sheaff$, the direct sum of global section modules $\bigoplus_{n \in \Z} \Gamma(X, \sheaff(n))$ is a graded $\Gamma$-module with scalar multiplication defined by the tensor product. But then it is also a graded $T$-module and the action of $t^{-1}$ is given by the natural homomorphism $\Gamma(X, \sheaff(n+1)) \to \Gamma(X, \sheaff(n))$ because $t^{-1}$ induces the natural homomorphism on $\sheafo_X$, and hence on $\Gamma$. 
	\end{proof}
	
	On the other hand, if we start with a graded $T$-module $M = \bigoplus_{n \in \Z} M_n$, we can regard it as a graded $S$-module and consider the quasi-coherent sheaf $\widetilde{M}$. Multiplication with $t^{-1}$ then defines a graded homomorphism $M(1) \to M$ and hence a homomorphism of $\sheafo_X$-modules $\widetilde{M}(1) \to \widetilde{M}$. This is then the natural homomorphism.
	
	\begin{proposition}\label{proposition:natHomIsMultiplication}
		If $M$ is a graded $T$-module, then the homomorphism $\widetilde{M}(1) \to \widetilde{M}$ induced by multiplication with $t^{-1}$ is the natural homomorphism.
	\end{proposition}
	\begin{proof}
		It is enough to check the equality on an open affine subset of the form $D_+(xt)$. On such an open set, the natural isomorphism $\widetilde{M(1)} \to \widetilde{M}(1)$ is defined by
		\begin{equation*}
			\frac{ut^{n+1}}{x^nt^n} \longmapsto \frac{ut^{n+1}}{x^{n+1}t^{n+1}} \otimes xt.
		\end{equation*}
		This is then sent to $\frac{xut^{n+1}}{x^{n+1}t^{n+1}}$ by the natural homomorphism. On the other hand, multiplication with $t^{-1}$ acts as follows:
		\begin{equation*}
			\frac{ut^{n+1}}{x^nt^n} \longmapsto \frac{t^{-1}(ut^{n+1})}{x^nt^n} = \frac{xt(t^{-1}(ut^{n+1}))}{x^{n+1}t^{n+1}} = \frac{xut^{n+1}}{x^{n+1}t^{n+1}}.
		\end{equation*}
	\end{proof}
	
	We can apply this in particular in the setting of filtered $R$-modules.
	
	\begin{example}\label{example:natHomForUandS}
		Let $M$ be an $\idm$-filtered $R$-module. Then the graded $T$-modules $T(M)$ and $U(M)$ give rise to quasi-coherent $\sheafo_X$-modules $\sheafs(M)$ and $\sheafu(M)$. Using the short exact sequences of graded $T$-modules
		\begin{equation*}
			0 \longto T(M)(1) \xlongrightarrow{\cdot t^{-1}} T(M) \longto \gr(M) \longto 0
		\end{equation*}
		and
		\begin{equation*}
			0 \longto \gr(M) \longto U(M)(1) \xlongrightarrow{\cdot t^{-1}} U(M) \longto 0,
		\end{equation*}
		we see that the natural homomorphisms of $\sheafs(M)$ and $\sheafu(M)$ respectively fit into short exact sequences
		\begin{equation*}
			0 \longto \sheafs(M)(1) \longto \sheafs(M) \longto \sheafgr(M) \longto 0
		\end{equation*}
		and
		\begin{equation*}
			0 \longto \sheafgr(M) \longto \sheafu(M)(1) \longto \sheafu(M) \longto 0.		
		\end{equation*}
	In particular, the natural homomorphism is injective for $\sheafo_X$-modules of the form $\sheafs(M)$, and surjective for $\sheafo_X$-modules of the form $\sheafu(M)$.
	\end{example}

	\section{$K_{\sheaff}$ and $Q_{\sheaff}$}

	The kernel and the cokernel of the natural homomorphism will play an important role.
	
	\begin{definition}
		Let $\sheaff$ be a quasi-coherent sheaf on $X$. We denote by $K_{\sheaff} \subseteq \sheaff(1)$ the kernel, and by $Q_{\sheaff}$ the cokernel of the natural homomorphism $\sheaff(1) \to \sheaff$.
	\end{definition}

	\begin{example}\label{example:K}
		We have
		\begin{enumerate}
			\item $K_{\sheafo_X} = 0$ and $Q_{\sheafo_X} = \sheafo_E$.
			\item $K_{\sheafu} = \sheafo_E$ and $Q_{\sheafu} = 0$.
		\end{enumerate}
		More generally, for an $\idm$-filtered $R$-module $M$ we get from Example \ref{example:natHomForUandS}:
		\begin{enumerate}
			\item For $\sheaff = \sheafs(M)$ we have $K_{\sheaff} = 0$ and $Q_{\sheaff} = \sheafgr(M)$.
			\item For $\sheaff = \sheafu(M)$ we have $K_{\sheaff} = \sheafgr(M)$ and $Q_{\sheaff} = 0$.
		\end{enumerate}
	\end{example}

	We can describe $Q_{\sheaff}$ using the right-exactness of the tensor product.
	
	\begin{lemma}\label{lemma:Q_FAsTensorProduct}
		Let $\sheaff$ be a quasi-coherent $\sheafo_X$-module. Then 
		\begin{equation*}
			Q_{\sheaff} = \sheaff \otimes_{\sheafo_X} \sheafo_E.
		\end{equation*}
	\end{lemma}
	\begin{proof}
		By tensoring the short exact sequence 
		\begin{equation*}
			0 \longto \sheafo_X(1) \longto \sheafo_X \longto \sheafo_E \longto 0
		\end{equation*}
		with $\sheaff$ we get the right exact sequence
		\begin{equation*}
			\sheaff(1) \longto \sheaff \longto \sheaff \otimes_{\sheafo_X} \sheafo_E \longto 0,
		\end{equation*}
		which gives the assertion.
	\end{proof}

	$K_{\sheaff}$ and $Q_{\sheaff}$ are functorial, and they even form a pair of connected $\delta$-functors.
	
	\begin{proposition}\label{proposition:K_FandQ_FDeltaFunctor}
		Let 
		\begin{equation*}
			0 \longto \sheaff \longto \sheafg \longto \sheafh \longto 0
		\end{equation*}
		be a short exact sequence of quasi-coherent $\sheafo_X$-modules. Then there is an exact sequence
		\begin{equation*}
			0 \longto K_{\sheaff} \longto K_{\sheafg} \longto K_{\sheafh} \longto Q_{\sheaff} \longto Q_{\sheafg} \longto Q_{\sheafh} \longto 0.
		\end{equation*}
	\end{proposition}
	\begin{proof}
		This follows from the snake lemma applied to the situation
		\begin{equation*}
			\xymatrix{	0 \ar[r] & K_{\sheaff} \ar[r] \ar[d] & K_{\sheafg} \ar[r] \ar[d] & K_{\sheafh} \ar[d] &   \\
						0 \ar[r] & \sheaff(1) \ar[r] \ar[d] & \sheafg(1) \ar[r] \ar[d] & \sheafh(1) \ar[r] \ar[d] & 0 \\
						0 \ar[r] & \sheaff \ar[r] \ar[d] & \sheafg \ar[r] \ar[d] & \sheafh \ar[r] \ar[d] & 0 \\
						& Q_{\sheaff} \ar[r] & Q_{\sheafg} \ar[r] & Q_{\sheafh} \ar[r] & 0.}
		\end{equation*}
	\end{proof}

	\begin{lemma}\label{lemma:K_FAndQ_FAnnihilated}
		Let $\sheaff$ be a quasi-coherent $\sheafo_X$-module. Then $K_{\sheaff}$ and $Q_{\sheaff}$ are both annihilated by the ideal sheaf $\widetilde{\idm S}$.
	\end{lemma}
	\begin{proof}
		On an affine open subset of the form $U_x = D_+(xt)$, the ideal 
		\begin{equation*}
			\Gamma(U_x, \widetilde{\idm S}) \subseteq S_{(xt)}
		\end{equation*}
		is the principal ideal generated by $x$. By Proposition \ref{naturalHomLocalDescrptn}, after identifying $\sheaff(1)$ and $\sheaff$ over $U_x$, the natural homomorphism is given by multiplication with $x$ on $\Gamma(U_x, \sheaff)$. So $K|_{U_x}$ can be identified with the sections of $\sheaff$ over $U_x$, which are annihilated by $x$. This shows the assertion for $K$. The image of $\sheaff(1) \rightarrow \sheaff$ over $U_x$ consists of all sections of $\sheaff$, that are multiples of $x$. Hence the cokernel $Q|_{U_x}$ is also annihilated by $x$.
	\end{proof}

	We can also consider iterations of the natural homomorphism of $\sheaff$. For the structure sheaf $\sheafo_X$, these fit into short exact sequences
	\begin{equation*}
		0 \longto \sheafo_X(n) \longto \sheafo_X \longto \sheafo_E^{(n)} \longto 0,
	\end{equation*} 
	where $\sheafo_E^{(n)}$ is the structure sheaf of the $n$-th thickened exceptional fiber $E^{(n)}$, which can be described as the projective spectrum of
	\begin{equation*}
		\gr^{(n)}(R) := \bigoplus_{k \geq 0} \idm^k / \idm^{k+n}.
	\end{equation*}
	In this setting, it is also natural to look at the homomorphism with domain $\sheaff$, i.e. to consider the natural homomorphism $\sheaff \to \sheaff(-n)$ for $n \in \N$. We also introduce the kernels and cokernels of this homomorphism.
	
	\begin{definition}
		Let $\sheaff$ be a quasi-coherent $\sheafo_X$-module. Then we denote by $K_{\sheaff}^{(n)}$ the kernel, and by $Q_{\sheaff}^{(n)}$ the cokernel of the natural homomorphism $\sheaff \to \sheaff(-n)$.
	\end{definition}

	Note that with our definitions, $K_{\sheaff}$ is the kernel of $\sheaff(1) \to \sheaff$, while $K_{\sheaff}^{(1)}$ is the kernel of $\sheaff \to \sheaff(-1)$, i.e. we have $K_{\sheaff}(-1) = K_{\sheaff}^{(1)}$. Similarly, $Q_{\sheaff}(-1) = Q_{\sheaff}^{(1)}$.
	
	\begin{example}
		For any $n \in \N$ we have
		\begin{enumerate}
			\item $K_{\sheafo_X}^{(n)} = 0$ and $Q_{\sheafo_X}^{(n)} = \sheafo_E^{(n)}(-n)$.
			\item $K_{\sheafu}^{(n)} = \sheafo_E^{(n)}(-n)$ and $Q_{\sheafu}^{(n)} = 0$.
		\end{enumerate}
		More generally, we have for any quasi-coherent $\sheafo_X$-module $\sheaff$
		\begin{equation*}
			Q_{\sheaff}^{(n)} = \sheaff \otimes_{\sheafo_X} \sheafo_E^{(n)}(-n)
		\end{equation*}
		by the same argument as in Lemma \ref{lemma:Q_FAsTensorProduct}.
	\end{example}
	
	The proof of the following is basically the same as the one for Lemma \ref{lemma:K_FAndQ_FAnnihilated}.
	
	\begin{lemma}
		Let $\sheaff$ be a quasi-coherent $\sheafo_X$-module. Then for each $n \in \N$, the sheaves $K_{\sheaff}^{(n)}$ and $Q_{\sheaff}^{(n)}$ are annihilated by the ideal sheaf $\widetilde{\idm^n S}$.
	\end{lemma}

	It is immediate from the defintion that $K_{\sheaff}^{(n)} \subseteq K_{\sheaff}^{(n+1)}$ for every $n \in \N$. For $K_{\sheaff}^{(n)} \subseteq \sheaff$, we can give the following characterization.
	
	\begin{lemma}\label{lemma:charOfK_F^n}
		Let $\sheaff$ be a quasi-coherent $\sheafo_X$-module. Then $K_{\sheaff}^{(n)} \subseteq \sheaff$ is the subsheaf whose sections over an open subset $U \subseteq X$ are exactly the ones that are annihilated by the ideal $(\widetilde{\idm^n S})(U) \subseteq \sheafo_X(U)$.
	\end{lemma}
	\begin{proof}
		The presheaf $\sheafg$ defined by
		\begin{equation*}
			\sheafg(U) = \{ s \in \Gamma(U, \sheaff) \ | \ (\widetilde{\idm^n S})(U) \cdot s = 0\}
		\end{equation*}
		for $U \subseteq X$ open is a sheaf. Furthermore, on the open affine subsets of the form $U = D_+(xt)$ it coincides with $K_{\sheaff}^{(n)}$, because on such an open affine subset $\widetilde{\idm^n S}$ is the principal ideal generated by $x^n$ and $K_{\sheaff}^{(n)}$ is the kernel of multiplication by $x^n$ in $\sheaff(U)$. This shows that $K_{\sheaff}^{(n)}$ and $\sheafg$ agree on an open affine cover of $X$ and hence are already equal.  
	\end{proof}

	In particular, we get a description of the union $\bigcup_{i=1}^{\infty} K_{\sheaff}^{(i)}$.
	
	\begin{proposition}\label{proposition:F_EisUnionOfK_F^ns}
		Let $\sheaff$ be a quasi-coherent $\sheafo_X$-module. Then we have
		\begin{equation*}
			\bigcup_{i=1}^{\infty} K_{\sheaff}^{(i)} = \sheaff_E
		\end{equation*}
		where $\sheaff_E \subseteq \sheaff$ is the subsheaf with support in $E$, i.e. for an open subset $U \subset X$ we have
		\begin{equation*}
			\Gamma(U, \sheaff_E) = \{ s \in \Gamma(U, \sheaff) \ | \ \Supp(s) \subseteq U \cap E \}.
		\end{equation*} 
	\end{proposition}
	\begin{proof}
		Since $\widetilde{\idm S}$ is an ideal defining the closed subset $E \subset X$, a section $s \in \Gamma(U, \sheaff)$ has support contained in $U \cap E$ if and only if it is annihilated by some power of $\widetilde{\idm S}$. Now the assertion follows from Lemma \ref{lemma:charOfK_F^n}.
	\end{proof}

	We also get a nice characterization of the $E$-torsion-free $\sheafo_X$-modules, cf. Lemma \ref{lemma:supportTorsionTheory}.
	
	\begin{corollary}\label{corollary:E-torsionFreeChar}
		Let $\sheaff$ be a quasi-coherent $\sheafo_X$-module. Then $\sheaff$ is $E$-torsion-free if and only if $K_{\sheaff} = 0$.
	\end{corollary}
	
	The next lemma gives a nice description of the global sections of $K_{\sheaff}^{(1)}$ as a submodule $\Gamma(X, K_{\sheaff}^{(1)}) \subseteq \Gamma(X, \sheaff)$. We recall the $R$-module structure of the global section modules: An element $f \in R = S_0$ defines a global section of the structure sheaf $\sheafo_X$, which we will also denote by $f$. Now, if $s \in \Gamma(X, \sheaff)$ is a global section of some quasi-coherent sheaf $\sheaff$ on $X$, then $f \cdot s$ is the global section, which is locally on any open subset $U \subseteq X$ given by 
	\begin{equation*}
		(f \cdot s)|_U = f|_U \cdot s|_U.
	\end{equation*}
	We now have the following lemma.
	\begin{lemma}\label{lemma:globalSectionsOfK_F}
		Let $\sheaff$ be a quasi-coherent $\sheafo_X$-module and $K_{\sheaff}^{(1)}$ the kernel of the natural homomorphism $\sheaff \to \sheaff(-1)$. Then 
		\begin{equation*}
			\Gamma(X, K_{\sheaff}^{(1)}) = \{ s \in \Gamma(X, \sheaff) \ | \ \idm \cdot s = \{0\} \}.
		\end{equation*}
	\end{lemma}
	\begin{proof}
		The fact that $\idm \cdot s = \{0\}$ for every $s \in \Gamma(X, K_{\sheaff}^{(1)})$ follows from Lemma \ref{lemma:K_FAndQ_FAnnihilated}. For the other inclusion, let $s \in \Gamma(X, \sheaff)$ be a global section with $\idm \cdot s = \{0\}$. We have to show that its image in $\Gamma(X, \sheaff(-1))$ under the natural homomorphism is $0$. This can be checked locally. On an affine subset of the form $U = D_+(xt)$, we may identify $\sheaff$ and $\sheaff(-1)$ in the usual way. The natural homomorphism then sends $s$ to $x \cdot s = 0$. This shows the assertion.
	\end{proof}

	To end this section, we show that for a non-zero coherent $\sheafo_X$-module $\sheaff$, the cokernel $Q_{\sheaff}$ is also non-zero.
	
	\begin{proposition}\label{proposition:coherentZeroIfQZero}
		Let $\sheaff$ be a coherent $\sheafo_X$-module. Then $Q_{\sheaff} = 0$ implies $\sheaff = 0$.
	\end{proposition}
	\begin{proof}
		Let $\idp \in E \subset X$ be a point of $X$ lying on the exceptional fiber $E$. Since $X$ is covered by open affine subsets of the form $D_+(xt)$, there exists $x \in \idm$, such that $\idp \in D_+(xt)$. Over $D_+(xt)$, we can identify $\sheaff(1)$ with $\sheaff$, and after this identification the natural homomorphism is given by multiplication with $x$. The assumption that $Q_{\sheaff} = 0$ means that this homomorphism is surjective. Thus, in the stalk $\sheaff_{\idp}$ multiplication with $x$ is a surjective homomorphism of $\sheafo_{X, \idp}$-modules
		\begin{equation*}
			\sheaff_{\idp} \xlongrightarrow{\cdot x} \sheaff_{\idp}.
		\end{equation*}
		Now over the affine open subset $D_+(xt)$ we have $E \cap D_+(xt) = V(x) \subset D_+(xt)$, and hence $\idp \in E$ means that $x \in \idp$. So $x$ is contained in the maximal ideal $\idp \sheafo_{X, \idp}$ of the local ring $\sheafo_{X, \idp}$. By Nakayama's lemma, the surjectivity of multiplication with $x$ implies that $\sheaff_{\idp} = 0$. Thus we have shown that $\Supp(\sheaff) \cap E = \emptyset$. But $\Supp(\sheaff) \subseteq X$ is a closed subset, and by Lemma \ref{lemma:EIntersectsEveryClosedSubset} we can conclude that $\Supp(\sheaff) = \emptyset$, which shows the assertion.
	\end{proof}

	\section{Sheaves with Support in $E$}
	
	We can apply the results obtained this far to get a better understanding of quasi-coherent $\sheafo_X$-modules with support in $E$. First, we have a direct corollary of Proposition \ref{proposition:F_EisUnionOfK_F^ns}.
	
	\begin{corollary}
		Let $\sheaff$ be a quasi-coherent $\sheafo_X$-module with $\Supp(\sheaff) \subseteq E$. Then $\sheaff = \bigcup_{i=1}^{\infty} K_{\sheaff}^{(i)}$.
	\end{corollary}
	
	We also get the following characterization of the zero sheaf among all $\sheafo_X$-modules with support in $E$.
	
	\begin{lemma}\label{lemma:sheafIsZero}
		Let $\sheaff$ be a quasi-coherent $\sheafo_X$-module with $\Supp(\sheaff) \subseteq E$. Then $\sheaff = 0$ if and only if $K_{\sheaff} = 0$.
	\end{lemma}
	\begin{proof}
		One implication is trivial. For the other one, assume $\sheaff \neq 0$. Then there exists an open affine subset of the form $U = D_+(xt)$, such that $\Gamma(U, \sheaff) \neq 0$. On such an open affine subset, the natural homomorphism is given by multiplication with $x$ and the support condition implies that for every $s \in \Gamma(U, \sheaff)$, there exists $k \in \N$ with $x^k s = 0$. Now take any $s \neq 0$ and let $l$ be the maximal integer such that $x^l s \neq 0$. Then $x^l s \in \Gamma(U, K_{\sheaff})$ is non-zero and hence $K_{\sheaff} \neq 0$. 
	\end{proof}

	By combining Lemma \ref{lemma:sheafIsZero} and Proposition \ref{proposition:coherentZeroIfQZero} we get the following corollary.

	\begin{corollary}\label{corollary:coherentSupportInEIsZero}
		Let $\sheaff$ be a coherent $\sheafo_X$-module with support in $E$. Then the following are equivalent:
		\begin{enumerate}
			\item $\sheaff = 0$.
			\item $K_{\sheaff} = 0$.
			\item $Q_{\sheaff} = 0$.
		\end{enumerate}
	\end{corollary}
	\begin{proof}
		This follows immediately from Lemma \ref{lemma:sheafIsZero} and Proposition \ref{proposition:coherentZeroIfQZero}.
	\end{proof}

	We can apply Corollary \ref{corollary:coherentSupportInEIsZero} to see that surjectivity of a homomorphism $\sheaff \to \sheafg$ of coherent $\sheafo_X$-modules can be determined by surjectivity of the induced homomorphism $Q_{\sheaff} \to Q_{\sheafg}$. 
	
	\begin{lemma}\label{lemma:coherentSurjective}
		Let $\varphi: \sheaff \to \sheafg$ be homomorphism between coherent $\sheafo_X$-modules. Then if $Q_{\sheaff} \to Q_{\sheafg}$ is surjective, $\varphi$ is surjective.
	\end{lemma}
	\begin{proof}
		Denote the cokernel of $\varphi$ by $\sheafh$. Since $\sheaff$ and $\sheafg$ are coherent, $\sheafh$ is coherent, too. Now, if $Q_{\sheaff} \to Q_{\sheafg}$ is surjective, then $Q_{\sheafh} = 0$. But then $\sheafh = 0$ by Proposition \ref{proposition:coherentZeroIfQZero}.
	\end{proof}
	
	A case where Lemma \ref{lemma:coherentSurjective} can be applied is the following: Let $M$ be a finitely generated $R$-module and let $\{M_n\}, \{N_n\}$ be two good $\idm$-filtrations on $M$ with $M_n \subseteq N_n$ for every $n \in \Z$. Then we have an inclusion of coherent $\sheafo_X$-modules $\sheafs(M, \{M_n\}) \subseteq \sheafs(M, \{N_n\})$. Now Lemma \ref{lemma:coherentSurjective} asserts that if the induced homomorphism ${\sheafgr(M, \{M_n\}) \to \sheafgr(M, \{N_n\})}$ is surjective, then it is an isomorphism and so is $\sheafs(M, \{M_n\}) \to \sheafs(M, \{N_n\})$. This in turn already implies $M_n = N_n$ for all $n \gg 0$. We can apply this to get the following result:
	
	\begin{theorem}\label{theorem:gr(R)primaryImpliesReesprimary}
		Let $(R, \idm)$ be a local ring and let $f_1, \dots, f_r \in R$ be elements. The ideal $J = (\form(f_1), \dots, \form(f_r)) \subseteq \gr(R)$ generated by the initial forms is $\gr(R)_+$-primary if and only if the ideal $I = (f_1t^{d_1}, \dots, f_rt^{d_r}) \subseteq S$ is $S_+$-primary.
	\end{theorem}
	\begin{proof}
		If $I$ is $S_+$-primary, then $J$ is $\gr(R)_+$-primary, because $\gr(R)$ is a quotient of $S$ and $J$ is the image of $I$ under the natural projection. We have to show the other implication. Denote by $\sheafi = \widetilde{I} \subseteq \sheafo_X$ the coherent ideal sheaf defined by $I$. Then we have the following commutative diagram with exact rows and columns.
		\begin{equation*}
			\xymatrix{	\bigoplus_{i=1}^r \sheafo_X(-d_i+1) \ar[rr]^-{(f_1t^{d_1}, \dots, f_rt^{d_r})} \ar[d] & & \sheafi(1) \ar[r] \ar[d] & 0 \\
				\bigoplus_{i=1}^r \sheafo_X(-d_i) \ar[rr]^-{(f_1t^{d_1}, \dots, f_rt^{d_r})}  \ar[d] & & \sheafi \ar[r] \ar[d] & 0 \\
				\bigoplus_{i=1}^r \sheafo_E(-d_i) \ar[rr]^-{(\form(f_1), \dots, \form(f_r))} \ar[d] & & Q_{\sheafi} \ar[r] \ar[d] & 0 \\
				0 & & 0. }
		\end{equation*} 
		On the other hand, since $\sheafi \subseteq \sheafo_X$, we have the natural homomorphism $Q_{\sheafi} \to \sheafo_E = Q_{\sheafo_X}$ and the image of the composition
		\begin{equation*}
			\bigoplus_{i=1}^r \sheafo_E(-d_i) \xlongrightarrow{(\form(f_1), \dots, \form(f_r))} Q_{\sheafi} \longto \sheafo_E
		\end{equation*}
		is equal to $\widetilde{J}$, which is isomorphic to $\sheafo_E$, because $J$ is $\gr(R)_+$-primary. Hence $Q_{\sheafi} \to \sheafo_E$ is an isomorphism and by Lemma \ref{lemma:coherentSurjective} we get that $\sheafi = \sheafo_X$. This implies that $I$ is $S_+$-primary.
	\end{proof}
	
	\begin{corollary}\label{corollary:gr(Syz)EqualsSyz(gr)}
		Let $(f_1, \dots, f_r) \in R$, and let $M = \Syz(f_1, \dots, f_r)$ be the filtered syzygy module. Suppose that $J = (\form(f_1), \dots, \form(f_r)) \subseteq \gr(R)$ is $\gr(R)_+$-primary and set $N = \Syz(\form(f_1), \dots, \form(f_r))$. Then the natural map $\sheafgr(M) \to \widetilde{N}$ is an isomorphism of coherent $\sheafo_X$-modules. 
	\end{corollary}
	\begin{proof}
		By Theorem \ref{theorem:gr(R)primaryImpliesReesprimary} the following diagram with exact columns also has exact rows
		\begin{equation*}
			\xymatrix{			 & 0 \ar[d] & 0 \ar[d] & 0 \ar[d] & \\
				0 \ar[r] & \sheafs(M)(1) \ar[r] \ar[d] & \bigoplus_{i=1}^r \sheafo_X(-d_i+1) \ar[r] \ar[d] & \sheafo_X(1) \ar[r] \ar[d] & 0 \\
				0 \ar[r] & \sheafs(M) \ar[r] \ar[d] & \bigoplus_{i=1}^r \sheafo_X(-d_i) \ar[r] \ar[d] & \sheafo_X \ar[r] \ar[d] & 0 \\
				& \sheafgr(M) \ar[r] & \bigoplus_{i=1}^r \sheafo_E(-d_i) \ar[r] & \sheafo_E \ar[r] & 0.}
		\end{equation*}
		By the snake lemma, the bottom row of the diagram is a short exact sequence, which implies $\sheafgr(M) \cong \widetilde{N}$.
	\end{proof}

	As an application of Lemma \ref{lemma:globalSectionsOfK_F}, for $\sheaff$ with support in $E$, we can see the existence of non-zero global sections in $\Gamma(X, \sheaff)$ by looking at $\Gamma(X, K_{\sheaff}^{(1)})$.
	
	\begin{corollary}\label{corollary:noGlobalSectionsCriterion}
		Let $\sheaff$ be a quasi-coherent $\sheafo_X$-module with $\Supp(\sheaff) \subseteq E$. Then $\Gamma(X, \sheaff) = 0$ if and only if $\Gamma(X, K_{\sheaff}^{(1)}) = 0$.
	\end{corollary}
	\begin{proof}
		Clearly, $\Gamma(X, \sheaff) = 0$ implies $\Gamma(X, K_{\sheaff}^{(1)}) = 0$. If $\Supp(\sheaff) \subseteq E$, then every global section of $\sheaff$ is annihilated by some power of $\idm$. So if $\sheaff$ has some non-zero global section, then it also must have some non-zero global section that is annihilated by $\idm$. Hence, $\Gamma(X, K_{\sheaff}^{(1)}) \neq 0$ in this case by Lemma \ref{lemma:globalSectionsOfK_F}.
	\end{proof}

	For coherent $\sheafo_X$-modules with support in $E$, we also have the following:
	
	\begin{lemma}\label{lemma:coherentSupportInE}
		Let $\sheaff$ be a coherent $\sheafo_X$-module with $\Supp(\sheaff) \subseteq E$. Then there exists $n \in \N$ such that the natural homomorphism $\sheaff \to \sheaff(-n)$ is zero.
	\end{lemma}
	\begin{proof}
		Since $\sheaff$ is coherent, the chain of subsheaves $K_{\sheaff}^{(1)} \subseteq K_{\sheaff}^{(2)} \subseteq \dots$ has to become stationary. On the other hand, because $\Supp(\sheaff) \subseteq E$, we have $\sheaff = \bigcup_{i=1}^{\infty} K_{\sheaff}^{(i)}$. This implies $\sheaff = K_{\sheaff}^{(n)}$ for $n \gg 0$, which means that the natural homomorphism $\sheaff \to \sheaff(-n)$ is equal to zero.
	\end{proof}

	\chapter{The Sheaves $\sheafu(M)$}\label{section:theSheavesU(M)}
	
	\section{First Observations}
	
	For a filtered module $(M, \{M_n\})$, we have defined a quasi-coherent $\sheafo_X$-module $\sheafu(M)$ in Definition \ref{definition:quasi-coherentModulesFromFiltered} by $\sheafu(M) = \widetilde{U(M)}$. If $M = R$ with the $\idm$-adic filtration, we simply write $\sheafu$ instead of $\sheafu(R)$. Similarly, we only write $U$ for the graded $T$-module $U(R)$. In this section, we want to study some basic properties of $\sheafo_X$-modules of the form $\sheafu(M)$. We recall how the sections of $\sheafu(M)$ over an open affine subset of the form $U = D_+(xt)$ are defined.

	\begin{remark}
		If $U_x = D_+(xt)$ is an open affine subset of $X$, then every section of $\sheafu(M)$ over $U_x$ can be written in the form $\frac{[u]t^n}{x^nt^n}$ with $[u] \in M/M_n$. If $\{ u_i | i \in I\}$ is a set of generators for $M$, then the elements $\{\frac{[u_i]t^n}{x^nt^n} \ | \ i \in I, n \in \N \}$ generate $\Gamma(U_x, \sheafu(M))$. For example, if $M = R$ with the $\idm$-adic filtration, then the elements $\{ \frac{[1]t^n}{x^nt^n} \ | \ n \in \N\}$ form a generating set of $\Gamma(U_x, \sheafu)$. In particular, $\sheafu$ is not coherent. Compare also to Example \ref{example: U(M) not f.-g.}.
	\end{remark}

	\begin{lemma}\label{lemma:supportOfU(M)}
		Let $(M, \{M_n\})$ be a filtered $R$-module. Then 
		\begin{equation*}
			\Supp(\sheafu(M)) \subseteq E.
		\end{equation*}
	\end{lemma}
	\begin{proof}
		Over an affine open subset of the form $U_x = D_+(xt)$, the exceptional fiber $E$ is the vanishing set of $x \in S_{(xt)}$. Hence, it is enough to see that every section of $\sheafu(M)$ over $U_x$ is annihilated by some power of $x$. Such a section has the form $\frac{[u]t^n}{x^nt^n}$ with $[u] \in M/M_n$. Since $\idm^n \cdot M \subseteq M_n$, we have
		\begin{equation*}
			x^n \cdot \frac{[u]t^n}{x^nt^n} = \frac{[x^nu]t^n}{x^nt^n} = 0.
		\end{equation*}
	\end{proof}

	Let $(M, \{M_n\}_{n \in \Z})$ be a filtered $R$-module. The identity on $M$ defines a filtered morphism $M(1) \to M$ and by applying the functors $\sheafu$ or $\sheafs$ we get induced homomorphisms of quasi-coherent $\sheafo_X$-modules
	\begin{equation*}
		\mu: \sheafs(M)(1) \longto \sheafs(M)
	\end{equation*}
	and
	\begin{equation*}
		\pi: \sheafu(M)(1) \longto \sheafu(M).
	\end{equation*}

	The homomorphisms of graded $T$-modules induced by this filtered morphism is multiplication with $t^{-1}$ in both cases, i.e. $T(M)(1) \to T(M)$ and $U(M)(1) \to U(M)$. Hence, we directly get the following result.
	
	\begin{proposition}\label{prop: naturalHomForFiltered}
		The homomorphisms $\mu$ and $\pi$ agree with the natural homomorphisms $\sheafs(M)(1) \rightarrow \sheafs(M)$ and $\sheafu(M)(1) \rightarrow \sheafu(M)$ respectively. 
	\end{proposition}

	\begin{proof}
		This follows immediately from Proposition \ref{proposition:natHomIsMultiplication}.
	\end{proof}

	To motivate the following two propositions, let $M$ be an $R$-module with the $\idm$-adic filtration $M_n = \idm^n M$. Then we have the following equality:
	\begin{equation*}
		U(M)_n = M / M_n = M / \idm^n M = M \otimes_R R / \idm^n = S(M)_0 \otimes_R U_n
	\end{equation*}
	An element $ut^0 \otimes [f]t^n \in S(M)_0 \otimes_R U_n$ defines an element of degree $n$ in $S(M) \otimes_S U$. On the other hand, the $n$-th degree component of $S(M) \otimes_S U$ is generated by elements of the form $ut^l \otimes [f]t^k$ with $u \in M_l$, $[f] \in R/\idm^k$ and $l+k = n$. Since $M_l = \idm^l M$, there exist $g_1, \dots, g_s \in \idm^l$ and $v_1, \dots, v_s \in M$ with $ut^l = \sum_{i=1}^s (g_it^l)(v_it^0)$. Hence, in $S(M) \otimes_S U$ we have the equality
	\begin{equation*}
		ut^l \otimes [f]t^k = \bigl( \sum_{i=1}^s (g_it^l) (v_it^0) \bigr) \otimes [f]t^k = \sum_{i=1}^s v_it^0 \otimes [g_if]t^n.
	\end{equation*}
	This shows that 
	\begin{equation*}
		\bigl( S(M) \otimes_S U \bigr)_n = M \otimes_R R / \idm^n = U(M)_n.
	\end{equation*}
	Indeed, we get an isomorphism of graded $S$-modules $U(M) \cong S(M) \otimes_S U$. The following two propositions generalize this observation.
	
	\begin{proposition}
		Let $(M, \{M_n\}_{n \in \Z})$ be a filtered $R$-module. There is a natural homomorphism of graded $S$-modules
		\begin{equation*}
			\varphi: S(M) \otimes_S U \longto U(M).
		\end{equation*}
		For $ut^n \in S(M)_n$ and $[f]t^k \in U_k$, this homomorphism is defined by
		\begin{equation*}
			ut^n \otimes [f]t^k \longmapsto [fu]t^{n+k}.
		\end{equation*}
		This induces a natural homomorphism of quasi-coherent $\sheafo_X$-modules
		\begin{equation*}
			\varphi: \sheafs(M) \otimes_{\sheafo_X} \sheafu \longto \sheafu(M).
		\end{equation*}
	\end{proposition}

	\begin{proof}
		A homomorphism of graded $S$-modules $S(M) \otimes_S U \rightarrow U(M)$ induces a corresponding homomorphism of quasi-coherent $\sheafo_X$-modules by applying the functor $\widetilde{(\rule{0.25cm}{0.4pt})}$ and using the natural isomorphism
		\begin{equation*}
			\widetilde{S(M) \otimes_S U} \cong \sheafs(M) \otimes_{\sheafo_X} \sheafu.
		\end{equation*}
		Thus, we have to show that $\varphi$ really is a graded homomorphism. Using the universal property of the tensor product, we have to see that the map
		\begin{equation*}
			\widetilde{\varphi}: S(M) \times U \longto U(M), \quad (ut^n, [f]t^k) \longmapsto [fu]t^{k+n}
		\end{equation*}
		is $S$-bilinear. First, we show that $\widetilde{\varphi}$ is well-defined, i.e. it does not depend on the choice of the representative $f$. Now $[f]t^k = [g]t^k$ in $U_k$ if and only if $f-g \in \idm^k$. For $u \in M_n$ this implies $(f-g)u \in M_{n+k}$ because the filtration $\{M_n\}$ is an $\idm$-filtration. Hence, $[fu]t^{n+k} = [gu]t^{n+k}$ in $U(M)_{n+k} = M/M_{n+k}$, which shows that $\widetilde{\varphi}$ is well-defined. To see that $\widetilde{\varphi}$ is $S$-bilinear, let $ht^l \in S$ and $[f]t^k, [g]t^k \in S(M)$ be homogeneous elements. Then we have
		\begin{align*}
			\widetilde{\varphi}(ut^n, ht^l([f] + [g])t^k) 	&= \widetilde{\varphi}(ut^n, [h(f+g)]t^{l+k}) \\
													&= [h(f+g)u]t^{n+k+l} \\
													&= ht^l([fu] + [gu])t^{n+k} \\
													&= ht^l (\widetilde{\varphi}(ut^n, [f]t^k) + \widetilde{\varphi}(ut^n, [g]t^k)),
		\end{align*}
		and for $ut^n, vt^n \in S(M)$ we have
		\begin{align*}
			\widetilde{\varphi}(ht^l(u+v)t^n, [f]t^k) 	&= \widetilde{\varphi}(h(u+v)t^{n+l}, [f]t^k) \\
													&= [hf(u+v)]t^{n+k+l} \\
													&= ht^l([fu] + [fv])t^{n+k} \\
													&= ht^l( \widetilde{\varphi}(ut^n, [f]t^k) + \widetilde{\varphi}(vt^n, [f]t^k) ).
		\end{align*}
		Thus, $\widetilde{\varphi}$ is indeed $S$-bilinear and the claim follows from the universal property of the tensor product.
	\end{proof}

	 \begin{remark}
	 	The homomorphism $\varphi: \sheafs(M) \otimes_{\sheafo_X} \sheafu \rightarrow \sheafu(M)$ of quasi-coherent $\sheafo_X$-modules can be described on an open affine subset of the form $U_x = D_+(xt)$ as follows:
	 	\begin{equation*}
	 		\frac{ut^n}{x^nt^n} \otimes \frac{[f]t^k}{x^kt^k} \longmapsto \frac{[fu]t^{n+k}}{x^{n+k}t^{n+k}},
	 	\end{equation*}
	 		where $u \in M_n$ and $[f] \in R/\idm^k$.
	 \end{remark}
 
 	\begin{remark}
 		The naturality of the homomorphism $\sheafs(M) \otimes_{\sheafo_X} \sheafu \rightarrow \sheafu(M)$ means that it defines a natural transformation between the pair of functors $M \mapsto \sheafs(M) \otimes_{\sheafo_X} \sheafu$ and $M \mapsto \sheafu(M)$ between the category of filtered $R$-modules and the category of quasi-coherent $\sheafo_X$-modules. This means that for every morphism of filtered $R$-modules $M \rightarrow N$, we have a commutative diagram
 		\begin{equation*}
 			\xymatrix{
 				\sheafs(M) \otimes_{\sheafo_X} \sheafu \ar[d] \ar[r] & \sheafs(N) \otimes_{\sheafo_X} \sheafu \ar[d] \\
 				\sheafu(M) \ar[r] & \sheafu(N).}
 		\end{equation*}
 	\end{remark}
 
 	If the filtration on $M$ is the $\idm$-adic filtration, we have already seen that the natural homomorphism $\sheafs(M) \otimes_{\sheafo_X} \sheafu \rightarrow \sheafu(M)$ is an isomorphism. This is true more generally if the filtration is $\idm$-good.
	
	\begin{proposition}\label{proposition:U(M)isS(M)TensorU}
		If $M$ is an $R$-module with a good $\idm$-filtration $\{M_n\}$, then the natural homomorphism
		\begin{equation*}
			\varphi: \sheafs(M) \otimes_{\sheafo_X} \sheafu \longto \sheafu(M)
		\end{equation*}
		is an isomorphism of quasi-coherent $\sheafo_X$-modules.
	\end{proposition}

	\begin{proof}
		Since the filtration $\{M_n\}$ is a good $\idm$-filtration, there is an integer $n_0 \in \N$ such that $M_{n} = \idm^{n-n_0} M_{n_0}$ for every $n \geq n_0$. Consider $M_{n_0} \subseteq M$ together with the induced filtration. Then we have the inclusion of graded $S$-modules $U(M_{n_0}) \subseteq U(M)$ and the quotient is equal to
		\begin{equation*}
			Q := U(M) / U(M_{n_0}) = \bigoplus_{n \geq 0} M/(M_n + M_{n_0})t^n.
		\end{equation*} 
		Because the filtration $\{M_n\}$ is an $\idm$-filtration, there exists an integer $k \in \N$ such that $\idm^k M \subseteq M_{n_0}$. Hence, $Q$ is annihilated by $(S_+)^k$ and this implies that the corresponding quasi-coherent $\sheafo_X$-module $\widetilde{Q}$ is $0$. By the exactness of the functor $\widetilde{(\rule{0.25cm}{0.4pt})}$, we get an isomorphism
		\begin{equation*}
			\sheafu(M_{n_0}) \cong \sheafu(M).
		\end{equation*}
		Define a homomorphism of graded $S$-modules as follows
		\begin{equation*}
			\psi: U(M_{n_0}) \longto S(M) \otimes_S U, \ \quad [u]t^n \longmapsto ut^{n_0} \otimes [1]t^{n-n_0}.
		\end{equation*}
		Note that $U(M_{n_0})_n = 0$ for $n \leq n_0$, so we may suppose $n > n_0$ in the definition of $\psi$. We check that $\psi$ really is a homomorphism of graded $S$-modules. $\psi$ is well-defined because the identity $[v] = [u]$ in $M_{n_0}/M_n$ implies that ${v-u \in M_n = \idm^{n-n_0}M_{n_0}}$. Hence, there are a finite number of elements $w_i \in M_{n_0}$ and $h_i \in \idm^{n-n_0}$ such that
		\begin{equation*}
			v-u = \sum_i h_i w_i.
		\end{equation*}
		Consequently, in $S(M) \otimes_S U$ we get
		\begin{align*}
			(v-u)t^{n_0} \otimes [1]t^{n-n_0} &= \biggl( \sum_i h_i w_i \biggr)t^{n_0} \otimes [1]t^{n-n_0} \\
				&= \sum_i \bigl( w_it^{n_0} \otimes [h_i]t^{n-n_0} \bigr) \\
				&= 0.
		\end{align*}
		Hence,
		\begin{align*}
			\psi \bigl( [u]t^n \bigr) &= ut^{n_0} \otimes [1]t^{n-n_0} \\
				&= ut^{n_0} \otimes [1]t^{n-n_0} + (v-u)t^{n_0} \otimes [1]t^{n-n_0} \\
				&= vt^{n_0} \otimes [1]t^{n-n_0} \\
				&= \psi \bigl( [v]t^n \bigr).
		\end{align*}
		The additivity of $\psi$ is obvious. To show the compatibility of $\psi$ with scalar multiplication, let $g \in \idm^l$. Then we get
		\begin{align*}
			\psi \bigl( (gt^l)[u]t^n \bigr) &= \psi \bigl( [gu]t^{n+l} \bigr) \\
				&= gut^{n_0} \otimes [1]t^{n+l-n_0} \\
				&= ut^{n_0} \otimes [g]t^{n+l-n_0} \\
				&= ut^{n_0} \otimes (gt^l)[1]t^{n-n_0} \\
				&= (gt^l) \psi \bigl( [u]t^n \bigr).
		\end{align*}
		Note that the image of $\varphi \circ \psi$ is equal to $U(M_{n_0}) \subseteq U(M)$. Hence $\varphi \circ \psi$ is an endomorphism of $U(M_{n_0})$ and it is immediate that it is the identity. We are left to show that $\psi \circ \varphi$ is the identity of the quasi-coherent $\sheafo_X$-module $\sheafs(M) \otimes_{\sheafo_X} \sheafu$. It is enough to see this for any open affine subset of the form $U_x = D_+(xt)$. Let $\frac{ut^n}{x^nt^n} \otimes \frac{[1]t^k}{x^kt^k}$ with $u \in M_n$ be a section of $\sheafs(M) \otimes_{\sheafo_X} \sheafu$ over $U_x$. We consider the two cases $n \geq n_0$ and $n < n_0$ separately.
		
		If $n \geq n_0$, then $u \in M_{n_0}$ and we have
		\begin{equation*}
			\frac{ut^n}{x^nt^n} \otimes \frac{[1]t^k}{x^kt^k} \xmapsto{\ \varphi \ } \frac{[u]t^{n+k}}{x^{n+k}{t^{n+k}}} \xmapsto{\ \psi \ } \frac{ut^{n_0}}{x^{n_0}t^{n_0}} \otimes \frac{[1]t^{n+k-n_0}}{x^{n+k-n_0}t^{n+k-n_0}}. 
		\end{equation*}
		We have to see that the outer two elements in this equation agree. This is true, because
		\begin{align*}
			\frac{ut^{n_0}}{x^{n_0}t^{n_0}} \otimes \frac{[1]t^{n+k-n_0}}{x^{n+k-n_0}t^{n+k-n_0}} 
				&= \frac{x^{n-n_0}ut^{n}}{x^{n}t^{n}} \otimes \frac{[1]t^{n+k-n_0}}{x^{n+k-n_0}t^{n+k-n_0}} \\
				&= \frac{ut^{n}}{x^{n}t^{n}} \otimes \frac{x^{n-n_0}[1]t^{n+k-n_0}}{x^{n+k-n_0}t^{n+k-n_0}} \\
				&= \frac{ut^{n}}{x^{n}t^{n}} \otimes \frac{[1]t^{k}}{x^{k}t^{k}}.
		\end{align*}
		
		If $n < n_0$, then $x^{n_0 - n}u \in M_{n_0}$ and hence we get
		\begin{align*}
			(\psi \circ \varphi) \bigl( \frac{ut^n}{x^nt^n} \otimes \frac{[1]t^k}{x^kt^k} \bigr) &= \psi \bigl( \frac{[u]t^{n+k}}{x^{n+k}{t^{n+k}}} \bigr) = \psi \bigl( \frac{[x^{n_0-n}u]t^{n_0+k}}{x^{n_0+k}{t^{n_0+k}}} \bigr) \\
			&= \frac{x^{n_0-n}ut^{n_0}}{x^{n_0}t^{n_0}} \otimes \frac{[1]t^k}{x^kt^k} = \frac{ut^n}{x^nt^n} \otimes \frac{[1]t^k}{x^kt^k}.
		\end{align*}
	\end{proof}

	We have seen that, for a good $\idm$-filtered module $M$, we can obtain the sheaf $\sheafu(M)$ by tensoring $\sheafs(M)$ with $\sheafu$. It is a natural question, what happens if tensor a sheaf of the form $\sheafu(M)$ with $\sheafu$ again. The following lemma answers this question.
	
	\begin{lemma}\label{lemma:vanishingTensorProduct}
		Let $\sheaff$ be a quasi-coherent $\sheafo_X$-module with $\Supp(\sheaff) \subseteq E$ and let $\sheafg$ be another quasi-coherent $\sheafo_X$-module such that the natural homomorphism $\sheafg(1) \to \sheafg$ is surjective. Then $\sheaff \otimes_{\sheafo_X} \sheafg = 0$.
	\end{lemma}
	\begin{proof}
		It is enough to see that the tensor product $\sheaff \otimes_{\sheafo_X} \sheafg$ vanishes on every open affine subset of the form $U = D_+(xt)$ for $x \in \idm$. On such an affine subset, the tensor product of $\sheaff$ and $\sheafg$ is given by the tensor product of the corresponding $S_{(xt)}$-modules $F = \Gamma(U, \sheaff)$ and $G = \Gamma(U, \sheafg)$. Hence, we have to show that any element of the form $s \otimes v \in F \otimes_{S_{(xt)}} G$ is equal to zero. Since $\Supp(\sheaff) \subseteq E$, for any $s \in F$ there exists $n \in \N$ such that $x^n s = 0$. Furthermore, the surjectivity of the natural homomorphism of $\sheafg$ implies that multiplication with $x^k$ is a surjective endomorphism of $G$ for every $k \in \N$. Thus, we may choose $w \in G$ with $x^n w = v$ and we get
		\begin{equation*}
			s \otimes v = s \otimes x^n w = x^n s \otimes w = 0.
		\end{equation*}
	\end{proof}

	\begin{corollary}
		Let $M$ and $N$ be two $\idm$-filtered $R$-modules. Then the tensor product $\sheafu(M) \otimes_{\sheafo_X} \sheafu(N)$ is equal to zero. 
	\end{corollary}
	\begin{proof}
		This follows directly from Lemma \ref{lemma:vanishingTensorProduct}, because $\sheafu(M)$ and $\sheafu(N)$ both have support in $E$ and have surjective natural homomorphisms.
	\end{proof}

	\section{$\sheafu$ for Nice Rings}
	
	In this section we want to get a better understanding of the sheaf $\sheafu$ for some specific nice rings $R$, e.g. $R$ regular. We start with a general result that can help to understand the sheaf $\sheafu$ better over an open affine subset of the form $D_+(xt)$ with $x \in \idm$.
	\begin{lemma}\label{lemma:surjHomToU(M)}
		Let $M$ be a good filtered $R$-module and $\sheafu(M)$ the corresponding quasi-coherent $\sheafo_X$-module. Let $x \in \idm$ and $U = D_+(xt)$ the corresponding open affine subset. Then we have a surjective homomorphism of $S_{(xt)}$-modules
		\begin{equation*}
			M_x \longto \Gamma(U, \sheafu(M)), \quad \frac{u}{x^n} \longmapsto \frac{[u]t^n}{x^nt^n}.
		\end{equation*}
		Moreover, $M \subseteq M_x$ is in the kernel, so there is an induced surjective homomorphism $M_x/M \to \Gamma(U, \sheafu(M))$.
	\end{lemma}
	\begin{proof}
		To see that this map is well-defined, let $\frac{u}{x^n} = \frac{v}{x^m}$. Then there exists $k \in \N$ such that $x^k(x^m u - x^n v) = 0$ in $M$. But this gives the relation
		\begin{equation*}
			x^kt^k(x^mt^m [u]t^n - x^nt^n [v]t^m) = 0
		\end{equation*}
		in $U(M)$, which shows that $\frac{[u]t^n}{x^nt^n} = \frac{[v]t^m}{x^mt^m}$. The map is clearly $S_{(xt)}$-linear.
	\end{proof}
	
	\begin{example}\label{example:xy-z^3}
		The map $M_x/M \rightarrow U(M)_{(xt)}$ from Lemma \ref{lemma:surjHomToU(M)} is in general not injective. For example, if $R = k[x,y,z]/(xy-z^3)$, then the nonzero element $\frac{y}{x^2} \in R_x/R$ is mapped to $\frac{[y]t^2}{x^2t^2}$, which is zero, since $xt[y]t^2 = [xy]t^3 = [z^3]t^3 = 0$ in $R/\idm^3 t^3$.
	\end{example}

	 First, we consider the case of a discrete valuation ring, i.e. $R$ is regular and one-dimensional. This case can be understood very good, but it also shows some "pathological" behavior. \\
	
	\begin{example}
		Let $(R, \idm)$ be a discrete valuation ring and let $\idm = (\pi)$ be a generator for $\idm$. First, observe that the blow-up $X = \Proj(R[\pi t])$ is covered by the single open affine set $D_+(\pi t) = \spec(S_{(\pi t)})$. In fact, $X \cong \spec(R)$. In particular, all the sheaves $\sheafo_X(n)$ are isomorphic to each other. They are trivial line bundles. Hence, also the sheaves $\sheafu(n)$ are all isomorphic to each other. Since $X = D_+(\pi t)$ in this case, we can use the homomorphism of Lemma \ref{lemma:surjHomToU(M)} to get an understanding of the global sections $\Gamma(X, \sheafu)$. In fact, if $R$ is a DVR, then the homomorphism $R_x/R \to \Gamma(X, \sheafu)$ is an isomorphism of $R$-modules. Hence, $\Gamma(X, \sheafu(n)) \cong R_x/R$ for every $n \in \N$, and under this identification, the map $R_x/R \to R_x/R$ induced by the natural homomorphism $\sheafu(1) \to \sheafu$ is multiplication with $x$. Note in particular, that $\Gamma(X, \sheafu)$ is not a finitely generated $R$-module.
	\end{example}
	
	Next, we consider regular local rings of dimension $\geq 2$. In this situation, $\Gamma(X, \sheafu(n))$ behaves as nicely as one could expect.
	
	\begin{proposition}
		Let $R$ be a regular local ring of dimension $d \geq 2$. Then $\Gamma(X, \sheafu(n)) = R/\idm^n$ for every $n \in \Z$.
	\end{proposition} 
	\begin{proof}
		An element $[f]t^k \in U_k$ is annihilated by some power $S_+^l$ of the irrelevant ideal of $S$ if and only if $\idm^l \cdot f \subseteq \idm^{l+k}$. But in a regular local ring, this already implies $f \in \idm^k$ and so $[f]t^k = 0$. This shows that $H^0_{S_+}(U) = 0$ and hence the natural homomorphism $U \to \Gamma_{\ast}(\sheafu)$ is injective. This gives us an inclusion $R/\idm^n \subseteq \Gamma(X, \sheafu(n))$ for every $n \in \Z$. We have to see that this is already surjective. If $R$ is regular, then $E = \proj^{d-1}$ is projective $d-1$-space over the residue field $R/\idm$. Hence, we know that $\Gamma(X, \sheafo_E(n)) = 0$ for every $n < 0$. Since $\sheafo_E = K_{\sheafu}$ by Example \ref{example:K} and $\Supp(\sheafu) \subseteq E$, we can use Corollary \ref{corollary:noGlobalSectionsCriterion} to get $\Gamma(X, \sheafu(n)) = 0$ for $n \leq 0$. We use induction on $n$ to get the result for $n \geq 0$. We already know the result is true for $n = 0$. Now consider the short exact sequence
		\begin{equation*}
			0 \longto \sheafo_E(n-1) \longto \sheafu(n) \longto \sheafu(n-1) \longto 0.
		\end{equation*}
		Since $H^1(X, \sheafo_E(n)) = 0$ for all $n \geq 0$, this induces a short exact sequence on global sections
		\begin{equation*}
			0 \longto \Gamma(X, \sheafo(n-1)) \longto \Gamma(X, \sheafu(n)) \longto \Gamma(X, \sheafu(n-1)) \longto 0.
		\end{equation*}
		Since $\Gamma(X, \sheafo_E(n-1)) = \idm^{n-1}/\idm^n$ and $\Gamma(X, \sheafu(n-1)) = R/\idm^{n-1}$ by the induction hypothesis, we know that $\Gamma(X, \sheafu(n))$ has finite length and its length is equal to the length of $R/\idm^n$. But then the natural map $R/\idm^n \to \Gamma(X, \sheafu(n))$ must be an isomorphism.
	\end{proof}

	Some part of this result can be generalized with a weaker condition on $E$. We first prove the following lemma, which is \cite[Exercise III.7.1]{Hart}.
	
	\begin{lemma}\label{lemma:globalSectionsAmpleSheafIntegralScheme}
		Let $X$ be an integral projective scheme of dimension $\geq 1$ over a field $k$ and $\sheafl$ an ample invertible sheaf on $X$. Then
		\begin{equation*}
			\Gamma(X, \sheafl^{-1}) = 0.
		\end{equation*}
	\end{lemma}
	\begin{proof}
		Assume there exists a non-zero global section $s \in \Gamma(X, \sheafl^{-1})$. This is the same as a homomorphism $\sheafo_X \to \sheafl^{-1}$. Since $X$ is integral, this homomorphism has to be injective, because locally at a point $x \in X$, it is given by multiplication with some $f \in \sheafo_{X,x}$, which is a domain. By tensoring this homomorphism with $\sheafl^{\otimes n}$, we get for every $n \in \N$ an injective homomorphism
		\begin{equation*}
			\sheafl^{\otimes n} \longto \sheafl^{\otimes n-1}.
		\end{equation*}
		This induces an injective map of global sections $\Gamma(X, \sheafl^{\otimes n}) \to \Gamma(X, \sheafl^{\otimes n-1})$ for every $n \in \N$. But for large $n \in \N$ the Hilbert function
		\begin{equation*}
			H_{X, \sheafl}(n) = \dim_k \bigl( \Gamma(X, \sheafl^{\otimes n}) \bigr)
		\end{equation*}
		is a polynomial of degree $\dim(X) \geq 1$ with positive leading coefficient and hence is strictly increasing for $n \gg 0$. This contradicts the injection of the global section modules.
	\end{proof}

	We can strengthen this result a little bit further by using the following lemma.
	
	\begin{lemma}\label{lemma:noGlobalSectionsOnReducedScheme}
		Let $X$ be a noetherian reduced scheme and $\sheafl$ an invertible sheaf on $X$. Let $X = \bigcup_{i=1}^r Y_i$ be the irreducible components of $X$. Then $\Gamma(Y_i, j^{\ast}_i \sheafl) = 0$ for every $i = 1, \dots, r$ implies $\Gamma(X, \sheafl) = 0$.
	\end{lemma}
	\begin{proof}
		Assume that there exists a non-zero global section $s \in \Gamma(X, \sheafl)$. Then there exists an open affine subset $X \supset U = \spec(R)$ such that $\sheafl|_U \cong R$ and $s \neq 0$ over $U$. Hence, $s$ corresponds to a non-zero element of $R$. Since $R$ is reduced, the natural homomorphism
		\begin{equation*}
			R \longto \bigoplus_{\idp \in \mathrm{Min}(R)} R/\idp
		\end{equation*}
		is injective and hence there exists a minimal prime $\idp \subset R$ such that $[s] \in R/\idp$ is non-zero. But $V(\idp) = U \cap Y_i$ for some irreducible component $Y_i$ of $X$. Hence, the restriction of $s$ to $Y_i$ is a non-zero global section of $j^{\ast}_i\sheafl$.
	\end{proof}

	This now gives the following corollary.
	
	\begin{corollary}\label{corollary:globalSectionsAmpleSheafOverReducedScheme}
		Let $X$ be a reduced projective scheme of dimension $\geq 1$ over a field $k$ and $\sheafl$ an ample invertible sheaf. Then
		\begin{equation*}
			\Gamma(X, \sheafl^{-1}) = 0.
		\end{equation*}
	\end{corollary}
	\begin{proof}
		This follows directly from the Lemmas \ref{lemma:globalSectionsAmpleSheafIntegralScheme} and \ref{lemma:noGlobalSectionsOnReducedScheme}, because the restriction $j^{\ast}\sheafl$ to any irreducible component $Y \subseteq X$ is again an ample invertible sheaf.
	\end{proof}
	
	We can apply Corollary \ref{corollary:globalSectionsAmpleSheafOverReducedScheme} to get a result on $\Gamma(X, \sheafu(n))$ for $n \leq 0$.
	
	\begin{proposition}
		Let $R$ be a local ring of dimension $\geq 2$ such that the exceptional fiber $E = \Proj(\gr(R))$ is reduced. Then $\Gamma(X, \sheafu(n)) = 0$ for every $n \leq 0$.
	\end{proposition}
	\begin{proof}
		We apply Corollary \ref{corollary:globalSectionsAmpleSheafOverReducedScheme} to get $\Gamma(X, \sheafo_E(n)) = 0$ for $n \leq -1$. This then implies $\Gamma(X, \sheafu(n)) = 0$ for $n \leq 0$ by Corollary \ref{corollary:noGlobalSectionsCriterion}.
	\end{proof}

	\section{$\sheafu$ for Filtered Syzygies}
	
	In this section, we will study the $\sheafu$-versions of the filtered syzygy modules of Section \ref{section:filteredSyzygyModules}. We will describe three different ways of defining a $\sheafu$-like syzygy object from a filtered syzygy module, and we will see how these are related. Recall that elements $f_1, \dots, f_r \in R$ with $\idm$-adic orders $\nu(f_i) = d_i$ define a filtered morphism
	\begin{equation*}
		\bigoplus_{i=1}^r R(-d_i) \longto R,
	\end{equation*}
	and that the filtered syzygy module $\Syz(f_1, \dots, f_r)$ is defined as the kernel of this filtered morphism. The first way of getting a $\sheafu$-version of $\Syz(f_1, \dots, f_r)$ is by applying the functor $\sheafu$. This gives a quasi-coherent $\sheafo_X$-module $\sheafu(\Syz(f_1, \dots, f_r))$ with the property that the natural homomorphism is surjective. \\
	On the other hand, another natural way of getting a $\sheafu$-like object is to first apply the functor $\sheafs$. This gives a left-exact sequence
	\begin{equation*}
		0 \longto \sheafs(\Syz(f_1, \dots, f_r)) \longto \bigoplus_{i=1}^r \sheafo_X(-d_i) \longto \sheafo_X,
	\end{equation*}
	and by tensoring this exact sequence with $\sheafu$ we get a sequence
	\begin{equation*}
		\sheafs(\Syz(f_1, \dots, f_r)) \otimes_{\sheafo_X} \sheafu \longto \bigoplus_{i=1}^r \sheafu(-d_i) \longto \sheafu.
	\end{equation*}
	Because the tensor product is only right exact, it is not clear whether this sequence is exact anywhere. However, these two procedures lead to the same result.
	
	\begin{lemma}\label{lemma:equalityUSyzygy}
		Let $f_1, \dots, f_r \in R$ be elements and $M = \Syz(f_1, \dots, f_r)$ the corresponding filtered syzygy module. Then 
		\begin{equation*}
			\sheafu(M) \cong \sheafs(M) \otimes_{\sheafo_X} \sheafu.
		\end{equation*}
	\end{lemma}
	\begin{proof}
		The filtration on $M$ is a good $\idm$-filtration and hence this follows from Proposition \ref{proposition:U(M)isS(M)TensorU}.
	\end{proof}

	\begin{corollary}
		With the same notation as in Lemma \ref{lemma:equalityUSyzygy}, the homomorphism 
		\begin{equation*}
			\sheafs(M) \otimes_{\sheafo_X} \sheafu \longto \bigoplus_{i=1}^r \sheafu(-d_i)
		\end{equation*}
		is injective.
	\end{corollary}
	
	\begin{proof}
		The homomorphism $\sheafu(M) \to \bigoplus_{i=1}^r \sheafu(-d_i)$ is injective because $M \to \bigoplus_{i=1}^r R(-d_i)$ is a strict inclusion of filtered modules. Now, the following diagram commutes
		\begin{equation*}
			\xymatrix{\sheafs(M) \otimes_{\sheafo_X} \sheafu \ar[r] \ar[d]^-{\cong} & \bigoplus_{i=1}^r \sheafu(-d_i) \ar[d]^-{\mathrm{id}} \\
						\sheafu(M) \ar[r] & \bigoplus_{i=1}^r \sheafu(-d_i),}
		\end{equation*}
		which shows the assertion.
	\end{proof}

	We now come to the third way of defining a $\sheafu$-like syzygy object. As shown above, $\sheafu(M)$ fits into a (non-exact) sequence
	\begin{equation*}
		0 \longto \sheafu(\Syz(f_1, \dots, f_r)) \longto \bigoplus_{i=1}^r \sheafu(-d_i) \longto \sheafu,
	\end{equation*}
	where the first map is injective. The map on the right is the result of applying $\sheafu$ to the filtered morphism $\bigoplus_{i=1}^r R(-d_i) \to R$ defined by the elements $f_i$. On the level of graded $T$-modules, we can describe this homomorphism by looking at each summand. On the $n$-th graded component of the $i$-th summand, the map is given by
	\begin{equation*}
		U(-d_i)_n \longto U_n, \quad [1]t^{n-d_i} \longmapsto [f_i]t^n.
	\end{equation*}
	We may define a syzygy object of the $f_i$ as the kernel of this homomorphism.
	\begin{definition}
		Let $f_1, \dots f_r \in R$ be elements and $\bigoplus_{i=1}^r \sheafu(-d_i) \to \sheafu$ the corresponding homomorphism of quasi-coherent $\sheafo_X$-modules. We denote the kernel of this homomorphism by $\sheafu_{\Syz}(f_1, \dots, f_r)$.
	\end{definition}
	The kernel of the natural homomorphism of $\sheafu_{\Syz}(f_1, \dots, f_r)$ is equal to the syzygy module of the initial forms $\form(f_1), \dots, \form(f_r)$, as the following lemma shows.
	
	\begin{lemma}\label{lemma:KOfSyzU}
		Let $I = (f_1, \dots, f_r) \subseteq R$ and let $\sheaff = \sheafu_{\Syz}(f_1, \dots, f_r)$. Then
		\begin{equation*}
			K_{\sheaff} = \widetilde{\Syz(\form(f_1), \dots, \form(f_r))}.
		\end{equation*}
	\end{lemma}
	\begin{proof}
		Consider the following commutative diagram, where the two lower rows and all columns are left-exact:
		\begin{equation*}
			\xymatrix{	 & 0 \ar[d] & 0 \ar[d] & 0 \ar[d]  \\
						0 \ar[r] & K_{\sheaff} \ar[r] \ar[d] & \bigoplus_{i=1}^r \sheafo_E(-d_i) \ar[r] \ar[d] & \sheafo_E \ar[d] \\
						0 \ar[r] & \sheaff(1) \ar[r] \ar[d] & \bigoplus_{i=1}^r \sheafu(-d_i + 1) \ar[r] \ar[d] & \sheafu(1) \ar[d] \\
						0 \ar[r] & \sheaff \ar[r] & \bigoplus_{i=1}^r \sheafu(-d_i) \ar[r] & \sheafu.}
		\end{equation*}
		Then the upper row in this diagram is also left-exact and hence $K_{\sheaff}$ is the kernel of the homomorphism $\bigoplus_{i=1}^r \sheafo_E(-d_i) \to \sheafo_E$, which is the one defined by the initial forms.
	\end{proof}
	Next, we want to understand the relation between $\sheafu(\Syz(f_1, \dots f_r))$ and ${\sheafu_{\Syz}(f_1, \dots, f_r)}$.
	\begin{lemma}
		Let $f_1, \dots, f_r \in R$ be elements. Then we have an inclusion of quasi-coherent $\sheafo_X$-modules
		\begin{equation*}
			\sheafu(\Syz(f_1, \dots, f_r)) \subseteq \sheafu_{\Syz}(f_1, \dots, f_r).
		\end{equation*}
	\end{lemma}

	\begin{proof}
		The composition of filtered morphisms
		\begin{equation*}
			\Syz(f_1, \dots, f_r) \longto \bigoplus_{i=1}^r R(-d_i) \longto R
		\end{equation*}
		is zero. Since $\sheafu$ is an additive functor, the composition
		\begin{equation*}
			\sheafu(\Syz(f_1, \dots, f_r)) \longto \bigoplus_{i=1}^r \sheafu(-d_i) \longto \sheafu
		\end{equation*}
		is also zero. Hence, it factors through $\sheafu_{\Syz}(f_1, \dots, f_r)$, which is by definition the kernel of the right homomorphism. 
	\end{proof}
	
	Recall that the filtered morphism $\bigoplus_{i=1}^r R(-d_i) \to R$ is not strict in general. The coimage is equal to $I = (f_1, \dots, f_r)$ together with the quotient filtration
	\begin{equation*}
		Q_n = \sum_{i=1}^r \idm^{n-d_i} f_i \subseteq I.
	\end{equation*}
	The image is equal to $I$ together with the induced filtration 
	\begin{equation*}
		I_n = I \cap \idm^n \subseteq I.
	\end{equation*}
	We always have $Q_n \subseteq I_n$ and this gives a surjective homomorphism 
	\begin{equation*}
		\sheafu(I, \{Q_n\}) \longto \sheafu(I, \{I_n\}).
	\end{equation*}
	The kernel of this homomorphism is the sheaf associated to the graded $S$-module $\bigoplus_{n \in \Z} I_n / Q_n$ The next proposition shows that the difference between $\sheafu(\Syz(f_1, \dots, f_r))$ and $\sheafu_{\Syz}(f_1, \dots, f_r)$ is the same as the difference between the induced filtration and the quotient filtration on $I$.
	
	\begin{proposition}\label{proposition:USyzAndSyzU}
		Let $I = (f_1, \dots, f_r) \subseteq R$ be an ideal. Further, let $\sheafu(\Syz(f_1, \dots, f_r))$, and $\sheafu_{\Syz}(f_1, \dots, f_r)$ be the corresponding syzygy sheaves. Let $Q_n = \sum_{i=1}^r \idm^{n-d_i} f_i$ and $I_n = I \cap \idm^n$. Then 
		\begin{equation*}
			\sheafu_{\Syz}(f_1, \dots, f_r) / \sheafu(\Syz(f_1, \dots, f_r)) \cong \widetilde{\bigoplus_{n \in \Z} I_n / Q_n}.
		\end{equation*}
		In particular, this quotient is a coherent $\sheafo_X$-module with support on $E$.
	\end{proposition}
	\begin{proof}
		Both, $\{Q_n\}$ and $\{I_n\}$ are good $\idm$-filtrations on $I$. The containment $Q_n \subseteq I_n$ for every $n \in \Z$ gives a surjective homomorphism of graded $T$-modules $U(I, \{Q_n\}) \to U(I, \{I_n\})$ whose kernel is equal to $\bigoplus_{n \in \Z} I_n / Q_n$. Hence, we have a short exact sequence of quasi-coherent $\sheafo_X$-modules
		\begin{equation*}
			0 \longto \widetilde{\bigoplus_{n \in \Z} I_n / Q_n} \longto \sheafu(I, \{Q_n\}) \longto \sheafu(I, \{I_n\}) \longto 0.
		\end{equation*}
		Now, since $\Syz(f_1, \dots, f_r)$ is the kernel of the strict filtered epimorphism ${\bigoplus_{i=1}^r R(-d_i) \to (I, \{Q_n\})}$, the sequence
		\begin{equation*}
			0 \longto \sheafu(\Syz(f_1, \dots, f_r)) \longto \bigoplus_{i=1}^r \sheafu(-d_i) \longto \sheafu(I, \{Q_n\}) \longto 0
		\end{equation*}
		is exact. On the other hand, $\sheafu_{\Syz}(f_1, \dots, f_r)$ is by definition the kernel of the homomorphism $\bigoplus_{i=1}^r \sheafu(-d_i) \to \sheafu$. The image of this homomorphism is $\sheafu(I, \{I_n\})$ by Lemma \ref{lemma:imagesOfMorphismsUnderTAndU}. From this we get the following commutative diagram with exact rows
		\begin{equation*}
			\xymatrix{	& 0 \ar[d] & 0 \ar[d] & \widetilde{\bigoplus_{n \in \Z} I_n / Q_n} \ar[d] & \\
						0 \ar[r] & \sheafu(\Syz(f_1, \dots, f_r)) \ar[r] \ar[d] & \bigoplus_{i=1}^r \sheafu(-d_i) \ar[r] \ar[d]^-{\mathrm{id}} & \sheafu(I, \{Q_n\}) \ar[r] \ar[d] & 0 \\
						0 \ar[r] & \sheafu_{\Syz}(f_1, \dots, f_r) \ar[r] \ar[d] & \bigoplus_{i=1}^r \sheafu(-d_i) \ar[r] \ar[d] & \sheafu(I, \{I_n\}) \ar[r] \ar[d] & 0 \\
						& \sheafe & 0 & 0 & }
		\end{equation*}
		Hence, the quotient $\sheafe \cong \widetilde{\bigoplus_{n \in \Z} I_n / Q_n}$ by the snake lemma. It is coherent with support on $E$ because the filtrations $\{I_n\}$ and $\{Q_n\}$ are good $\idm$-filtrations.
	\end{proof}

	We get the following characterization for when $\sheafu(\Syz(f_1, \dots, f_r)) = \sheafu_{\Syz}(f_1, \dots, f_r)$.
	
	\begin{theorem}\label{theorem:USyzEqualsSyzU}
		Let $I = (f_1, \dots, f_r) \subseteq R$ be an ideal and $Q_n$ and $I_n$ as in Proposition \ref{proposition:USyzAndSyzU}. Then the following are equivalent:
		\begin{enumerate}
			\item $\sheafu(\Syz(f_1, \dots, f_r)) = \sheafu_{\Syz}(f_1, \dots, f_r)$.
			\item $Q_n = I_n$ for all $n \gg 0$.
			\item $\sheafgr(\Syz(f_1, \dots, f_r)) = \widetilde{\Syz(\form(f_1), \dots, \form(f_r))}$.
		\end{enumerate}
	\end{theorem}
	\begin{proof}
		The implication (1) $\Rightarrow$ (2) follows directly from Proposition \ref{proposition:USyzAndSyzU} and the fact that the $\sheafo_X$-module associated to $\bigoplus_{i=1}^r I_n / Q_n$ is zero if and only if $I_n / Q_n$ is zero for all $n \gg 0$. To show (2) $\Rightarrow$ (3), note that the equality $Q_n = I_n$ for all $n \gg 0$ implies that the sequence
		\begin{equation*}
			\Syz(f_1, \dots, f_r) \longto \bigoplus_{i=1}^r R(-d_i) \longto (I, \{I_n\})
		\end{equation*}
		is an asymptotically short exact sequence of filtered $R$-modules. Hence, the corresponding sequence 
		\begin{equation*}
			0 \longto \sheafgr(\Syz(f_1, \dots, f_r)) \longto \bigoplus_{i=1}^r \sheafo_E(-d_i) \longto \sheafgr(I, \{I_n\}) \longto 0
		\end{equation*}
		is short exact by Lemma \ref{lemma:exactnessOfFunctors}. But the map on the right of this sequence is the one defined by the initial forms $\form(f_1), \dots,\form(f_r)$. So we get the equality of (3). Finally, we show (3) $\Rightarrow$ (1). We always have the equality $\sheafgr(\Syz(f_1, \dots, f_r)) = K_{\sheafu(\Syz(f_1, \dots, f_r))}$, and the equality 
		\begin{equation*}
			\widetilde{\Syz(\form(f_1), \dots, \form(f_r))} = K_{\sheafu_{\Syz}(f_1, \dots, f_r)}
		\end{equation*} 
		is Lemma \ref{lemma:KOfSyzU}. Now, with $\sheafe = \widetilde{\bigoplus_{n \in \Z} I_n / Q_n}$, we have a commutative diagram with exact rows by Proposition \ref{proposition:USyzAndSyzU}:
		\begin{equation*}
			\xymatrix{	 & 0 \ar[d] & 0 \ar[d] & 0 \ar[d] & \\
						0 \ar[r] & K_{\sheafu(\Syz(f_1, \dots, f_r))} \ar[r]^-{\cong} \ar[d] & K_{\sheafu_{\Syz}(f_1, \dots, f_r)} \ar[r] \ar[d] & K_{\sheafe} \ar[d] \\
						0 \ar[r] & \sheafu(\Syz(f_1, \dots, f_r))(1) \ar[r] \ar[d] & \sheafu_{\Syz}(f_1, \dots, f_r)(1) \ar[r] \ar[d] & \sheafe(1) \ar[r] \ar[d] & 0 \\
						0 \ar[r] & \sheafu(\Syz(f_1, \dots, f_r)) \ar[r] \ar[d] & \sheafu_{\Syz}(f_1, \dots, f_r) \ar[r] \ar[d] & \sheafe \ar[r] \ar[d] & 0 \\
						 & 0 \ar[r] & Q_{\sheafu_{\Syz}(f_1, \dots, f_r)} \ar[r]^-{\cong} & Q_{\sheafe}. & }
		\end{equation*}
		We can conclude that $K_{\sheafe} = 0$ by the snake lemma. But then already $\sheafe = 0$ because it has support contained in $E$.
	\end{proof}

	Next, we specialize to the case where the ideal $I = (f_1, \dots, f_r)$ is $\idm$-primary.
	
	\begin{lemma}\label{lemma:homSurjectiveForU}
		Let $I = (f_1, \dots, f_r)$ be an $\idm$-primary ideal. Then the homomorphism of quasi-coherent $\sheafo_X$-modules
		\begin{equation*}
			\bigoplus_{i=1}^r \sheafu(-d_i) \longto \sheafu
		\end{equation*}
		defined by the $f_i$ is surjective.
	\end{lemma}
	\begin{proof}
		The image of the corresponding homomorphism of graded $T$-modules is equal to
		\begin{equation*}
			\bigoplus_{n \in \Z} I / (I \cap \idm^n) \subseteq \bigoplus_{n \in \Z} R/\idm^n = U.
		\end{equation*}
		The quotient is equal to $\bigoplus_{n \in \Z} R/(I + \idm^n)$ and this is $S_+$-torsion because $I$ is $\idm$-primary. Thus, the corresponding homomorphism of quasi-coherent sheaves is an isomorphism.
	\end{proof}
	
	Note that the surjectivity of the homomorphism in Lemma \ref{lemma:homSurjectiveForU} does not depend on the $f_i$ being a nice generating set. In contrast, the homomorphism 
	\begin{equation*}
		\bigoplus_{i=1}^r \sheafo_X(-d_i) \longto \sheafo_X
	\end{equation*}
	defined by the $f_i$ is surjective if and only if the ideal $(f_1 t^{d_1}, \dots, f_r t^{d_r})$ is $S_+$-primary. Similar to Theorem \ref{theorem:USyzEqualsSyzU}, we get the following if $I$ is $\idm$-primary.
	
	\begin{corollary}
		Let $I = (f_1, \dots, f_r) \subseteq R$ be an $\idm$-primary ideal. Then $\sheafu(\Syz(f_1, \dots, f_r)) = \sheafu_{\Syz}(f_1, \dots, f_r)$ if and only if the ideal $(f_1 t^{d_1}, \dots, f_rt^{d_r})$ is $S_+$-primary.
	\end{corollary}
	\begin{proof}
		This is just a specialization of Theorem \ref{theorem:USyzEqualsSyzU} and noting that if $I$ is $\idm$-primary, the equality $Q_n = I_n$ for $n \gg 0$ is the same condition as $(f_1t^{d_1}, \dots, f_rt^{d_r})$ being $S_+$-primary. 
	\end{proof}
	
	In the end of this section, we apply our results to get a better understanding of the $\sheafu$-versions of the filtered syzygy modules in the examples of Section \ref{section:filteredSyzygyModules}.
	
	\begin{example}\label{example:easyExampleUVersion}
		Let $R = k[[x, y]]$ and $I = (x, x+y^2)$. The ideal $I$ is $\idm$-primary, but the ideal $(xt, (x+y^2)t) \subseteq S$ is not $S_+$-primary. Equivalently, the quotient filtration
		\begin{equation*}
			Q_n = \bigl ( \idm^{n-1} \cdot x \bigr) + \bigl( \idm^{n-1} \cdot (x+y^2) \bigr) \subseteq I
		\end{equation*}
		is not equal to the image filtration $I_n = I \cap \idm^n$ for $n \gg 0$. The quotient $I_n / Q_n$ is a $k$-vector space generated by the element $[y^n]$ for $n \geq 2$. The filtered syzygy module is generated by the syzygy $\begin{pmatrix} x+y^2 \\ -x \end{pmatrix}$. The kernel of the graded homomorphism 
		\begin{equation*}
			U(-1) \oplus U(-1) \xrightarrow{\begin{pmatrix} x & x+y^2 \end{pmatrix}} U
		\end{equation*}
		can be described as follows: In the $n$-th graded component, there is the ``global'' syzygy $\begin{pmatrix} [x+y^2] \\ [-x] \end{pmatrix} \in R/\idm^{n-1} \oplus R/\idm^{n-1}$, but also the ``graded'' syzygy $\begin{pmatrix} [y^{n-2}] \\ [-y^{n-2}] \end{pmatrix} \in R/\idm^{n-1} \oplus R/\idm^{n-1}$. The isomorphism between $I_n / Q_n$ and $U_{\Syz} / U(\Syz)$ is given by sending $[y^n]$ to the graded syzygy $\begin{pmatrix} [y^{n-2}] \\ [-y^{n-2}] \end{pmatrix}$. In this example, the short exact sequence
		\begin{equation*}
			0 \longto \sheafu(\Syz(x, x+y^2)) \longto \sheafu_{\Syz}(x, x+y^2) \longto \widetilde{\bigoplus_{n \in \Z} I_n / Q_n} \longto 0
		\end{equation*}
		splits.
	\end{example}

 	\begin{example}\label{example:theExampleUVersion}
 		Let $R = k[[x, y]]$ and $I = (x^3, y^4, x^2 - y^3)$. Then the ideal $(x^3t^3, y^4t^4, (x^2 - y^3)t^2) \subseteq S$ is $S_+$-primary and hence we have an isomorphism 
 		\begin{equation*}
 			\sheafu(\Syz(x^3, y^4, x^2 - y^3)) \cong \sheafu_{\Syz}(x^3, y^4, x^2 - y^3).
 		\end{equation*}
 		In particular, we get that 
 		\begin{equation*}
 			\sheafgr(\Syz(x^3, y^4, x^2 - y^3)) \cong \widetilde{\Syz(\form(x^3), \form(y^4), \form(x^2-y^3))} = \widetilde{\Syz(x^3, y^4, x^2)}.
 		\end{equation*}
 		The latter one is isomorphic to $\sheafo_E(-3) \oplus \sheafo_E(-6)$. A basis is given by the graded syzygies $\begin{pmatrix} 1 \\ 0 \\ -x \end{pmatrix}$ and $\begin{pmatrix} 0 \\ x^2 \\ -y^4 \end{pmatrix}$. Although we have an isomorphism $\sheafgr(\Syz(x^3, y^4, x^2 - y^3)) \cong \sheafo_E(-3) \oplus \sheafo_E(-6)$, we have
 		\begin{equation*}
 			\sheafu(\Syz(x^3, y^4, x^2 - y^3)) \ncong \sheafu(-3) \oplus \sheafu(-6).
 		\end{equation*}
 		The graded syzygy $\sheafo_E(-3) \subset \sheafu(\Syz(x^3, y^4, x^2 - y^3))$, which is given by $\begin{pmatrix} 1 \\ 0 \\ -x \end{pmatrix}$, can not be lifted to a syzygy $\sheafu(-3) \subset \sheafu(\Syz(x^3, y^4, x^2 - y^3))$. On the other hand, the graded syzygy $\sheafo_E(-6) \subset \sheafu(\Syz(x^3, y^4, x^2 - y^3))$ can be lifted to a syzygy $\sheafu(-6) \subset \sheafu(\Syz(x^3, y^4, x^2 - y^3))$ by the assignment
 		\begin{align*}
 			R/\idm^{n-6} &\longto R/\idm^{n-3} \oplus R/\idm^{n-4} \oplus R/\idm^{n-2}, \\ 
 			[1] &\longmapsto \begin{pmatrix} [0], & [x^2 - y^3], & [-y^4] \end{pmatrix}.
 		\end{align*}
 		This gives rise to a short exact sequence of quasi-coherent $\sheafo_X$-modules
 		\begin{equation*}
 			0 \longto \sheafu(-6) \longto \sheafu(\Syz(x^3, y^4, x^2 - y^3)) \longto \sheafu(-3) \longto 0,
 		\end{equation*}
 		that does not split. If $\sheafu(\Syz(x^3, y^4, x^2 - y^3)) \to \sheafu(-6)$ was a map inducing the splitting of the sequence, then it would have to send $\begin{pmatrix} 0 \\ x^2 - y^3 \\ -y^4 \end{pmatrix} t^n$ to $[1]t^n \in R/\idm^{n-6}$. But we have
 		\begin{equation*}
 			\begin{pmatrix} 0 \\ x^2 - y^3 \\ -y^4 \end{pmatrix}t^n = x \begin{pmatrix} -y \\ x \\ xy \end{pmatrix}t^n - y \begin{pmatrix} -x \\ y^2 \\ x^2 + y^3 \end{pmatrix}t^n.
 		\end{equation*}
 		So the images $u$ of $\begin{pmatrix} -y \\ x \\ xy \end{pmatrix}t^n$ and $v$ of $\begin{pmatrix} -x \\ y^2 \\ x^2 + y^3 \end{pmatrix}t^n$ would have to satisfy 
 		\begin{equation*}
 			xu - yv = [1] \in R/\idm^{n-6},
 		\end{equation*}
 		which is not possible.
 	\end{example}

	\chapter{Hilbert Sheaves}\label{section:HilbertSheaves}
	
	For a filtered $R$-module $M$, the associated graded module $\gr(M)$ is the cokernel of the graded homomorphism $\mu: S(M)(1) \rightarrow S(M)$ induced by the inclusions $M_{n+1} \subseteq M_n$, or the kernel of the graded homomorphism $\pi: U(M)(1) \rightarrow U(M)$ induced by the projections $M/M_{n+1} \rightarrow M/M_n$. By Proposition \ref{prop: naturalHomForFiltered}, the corresponding homomorphisms of $\sheafo_X$-modules agree with the natural homomorphism in both cases. Hence, the natural homomorphisms of $\sheafs(M)$ and $\sheafu(M)$ fit into short exact sequences of quasi-coherent $\sheafo_X$-modules
	\begin{equation*}
		0 \longto \sheafs(M)(1) \longto \sheafs(M) \longto \sheafgr(M) \longto 0
	\end{equation*}
	and
	\begin{equation*}
		0 \longto \sheafgr(M) \longto \sheafu(M)(1) \longto \sheafu(M) \longto 0.
	\end{equation*}
	
	Suppose we want to generalize the Hilbert polynomial to a broader class of sheaves on $X$, other than the ones which are coherent on $E$. Of course, this Hilbert polynomial should be additive with respect to short exact sequences. Then the above short exact sequences tell us that we must have
	\begin{align*}
		h_{\sheafs(M)}(n+1) - h_{\sheafs(M)}(n) &= -h_{\sheafgr(M)}(n), \\
		h_{\sheafu(M)}(n+1) - h_{\sheafu(M)}(n) &= h_{\sheafgr(M)}(n).
	\end{align*}
	This gives a constraint on the first difference function that any such generalization must satisfy. If $\gr(M)$ is finitely generated, we can take the usual Hilbert polynomial on the right-hand side of these equations. This will then determine the difference function of $h_{\sheafs(M)}$ and $h_{\sheafu(M)}$ respectively. The idea now is to define just this first difference function. To do so, we have to find a class of sheaves for which the difference function can be defined in this way. This is the basis of our definition of a \emph{Hilbert sheaf}. A filtered module will belong to this class if its associated graded module $\gr(M)$ is finitely generated. 
	
	\section{The Category of Hilbert Sheaves}

	\begin{definition}
		A quasi-coherent $\sheafo_X$-module $\sheaff$ is a \emph{Hilbert sheaf} if the kernel $K_{\sheaff}$ and the cokernel $Q_{\sheaff}$ of the natural homomorphism $\sheaff(1) \rightarrow \sheaff$ are coherent on $E$. The full subcategory of $\mathrm{QCoh}_X$, whose objects are the Hilbert sheaves, is denoted by $\mathrm{Hilb}_X$.
	\end{definition}

	\begin{example}
		\begin{enumerate}
			\item Every coherent $\sheafo_X$-module is a Hilbert sheaf.
			\item If $M$ is a filtered $R$-module, such that $\gr(M)$ is finitely generated, then $\sheafgr(M), \sheafs(M)$ and $\sheafu(M)$ are Hilbert sheaves. For example, this condition is satisfied whenever $M$ is a finitely generated $R$-module with a good $\idm$-filtration.
		\end{enumerate}
	\end{example}

	\begin{lemma}
		Let $\sheaff$ be a quasi-coherent $\sheafo_X$-module. Then $\sheaff$ is a Hilbert sheaf if and only if $K_{\sheaff}^{(n)}$ and $Q_{\sheaff}^{(n)}$ are coherent for every $n \in \N$.
	\end{lemma}
	\begin{proof}
		If $K_{\sheaff}^{(n)}$ and $Q_{\sheaff}^{(n)}$ are coherent, then clearly $\sheaff$ is a Hilbert sheaf. So assume that $\sheaff$ is a Hilbert sheaf. This immediately implies that $K_{\sheaff}^{(1)}$ and $Q_{\sheaff}^{(1)}$ are coherent. We prove the statement by induction on $n$. Assume that $K_{\sheaff}^{(n)}$ and $Q_{\sheaff}^{(n)}$ are coherent. We want to show that $K_{\sheaff}^{(n+1)}$ and $Q_{\sheaff}^{(n+1)}$ are coherent, too. On an open affine subset of the form $D_+(xt)$, $K_{\sheaff}^{(n+1)}$ consists of all sections of $\sheaff$ which are annihilated by $x^{n+1}$. We clearly have an inclusion
		\begin{equation*}
			K_{\sheaff}^{(n)} \subseteq K_{\sheaff}^{(n+1)}.
		\end{equation*}
		Now multiplication with $x$ is an endomorphism of $K_{\sheaff}^{(n+1)}$ with kernel equal to $K_{\sheaff}^{(1)}$ and the image lies in $K_{\sheaff}^{(n)}$. Since these are finitely generated by the induction hypothesis, we see that also $K_{\sheaff}^{(n+1)}$ is coherent. For $Q_{\sheaff}^{(n+1)}$ we have a commutative diagram
		\begin{equation*}
			\xymatrix{	\sheaff \ar[r]^-{\cong} \ar[d] & \sheaff \ar[d] \\
						\sheaff(-n) \ar[r] \ar[d] & \sheaff(-n-1) \ar[d] \\
						Q_{\sheaff}^{(n)} \ar[r] & Q_{\sheaff}^{(n+1)}}
		\end{equation*}
		and hence a homomorphism $Q_{\sheaff}^{(n)} \to Q_{\sheaff}^{(n+1)}$. The cokernel of this is isomorphic to the cokernel of the homomorphism $\sheaff(-n) \to \sheaff(-n-1)$, which is $Q_{\sheaff}^{(1)}(-n)$ and hence coherent. But then $Q_{\sheaff}^{(n+1)}$ is also coherent.
	\end{proof}

	By similar arguments we can even see that $\sheaff$ is a Hilbert sheaf if $K_{\sheaff}^{(n)}$ and $Q_{\sheaff}^{(n)}$ are coherent for some $n \in \N$. Before we come to the main result of this section, we state the following lemma:
	
	\begin{lemma}\label{lemma:subsheafAndQuotientOfHilbertSheaf}
		Let $\sheaff$ be a Hilbert sheaf. If $\sheafg$ is any quasi-coherent subsheaf of $\sheaff$, then $K_{\sheafg}$ is coherent on $E$. Similarly, for any quasi-coherent quotient $\sheafh$ of $\sheaff$, $Q_{\sheafh}$ is coherent on $E$.
	\end{lemma}
	\begin{proof}
		If $\sheafg \subseteq \sheaff$ is a quasi-coherent subsheaf, then also $K_{\sheafg} \subseteq K_{\sheaff}$ is a quasi-coherent subsheaf. Since $K_{\sheaff}$ is coherent on $E$, $K_{\sheafg}$ is also coherent on $E$. Similarly, a surjective homomorphism $\sheaff \to \sheafh$ of quasi-coherent $\sheafo_X$-modules induces a surjective homomorphism $Q_{\sheaff} \to Q_{\sheafh}$, which shows that $Q_{\sheafh}$ is coherent on $E$.
	\end{proof}
	
	We now come to the main result of this section.
	
	\begin{proposition}\label{proposition:HilbXIsAbelian}
		The category $\mathrm{Hilb}_X$ is an abelian subcategory of $\mathrm{QCoh}_X$.
	\end{proposition}
	\begin{proof}
		Clearly, the zero sheaf is a Hilbert sheaf and for any two Hilbert sheaves $\sheaff$ and $\sheafg$, the direct sum $\sheaff \oplus \sheafg$ is again a Hilbert sheaf. Thus, it is left to show that for any homomorphism between Hilbert sheaves
		\begin{equation*}
			\varphi: \sheaff \longto \sheafg,
		\end{equation*}
		the kernel and cokernel are also Hilbert sheaves. First, the image $\sheafh = \im(\varphi)$ is a quotient of $\sheaff$ and a subsheaf of $\sheafg$. Hence, by Lemma \ref{lemma:subsheafAndQuotientOfHilbertSheaf}, $K_{\sheafh}$ and $Q_{\sheafh}$ are both coherent on $E$ and so $\sheafh$ is a Hilbert sheaf. Now, set $\sheafl := \ker(\varphi)$ and $\sheafe := \coker(\varphi)$. We already know that $K_{\sheafl}, Q_{\sheafl}, K_{\sheafe}$ and $Q_{\sheafe}$ are annihilated by $\widetilde{\idm S}$. Furthermore, $K_{\sheafl}$ and $Q_{\sheafe}$ are coherent on $E$ by Lemma \ref{lemma:subsheafAndQuotientOfHilbertSheaf}. Hence, it is left to show that $Q_{\sheafl}$ and $K_{\sheafe}$ are coherent. Consider the following commutative diagram with exact rows: 
		\begin{equation*}
			\xymatrix{	0 \ar[r] & K_{\sheafl} \ar[r] \ar[d] & K_{\sheaff} \ar[r] \ar[d] & K_{\sheafh} \ar[d] & \\
				0 \ar[r] & \sheafl(1) \ar[r] \ar[d] & \sheaff(1) \ar[r]^-{\varphi(1)} \ar[d] & \sheafh(1) \ar[r] \ar[d] & 0 \\
				0 \ar[r] & \sheafl \ar[r] \ar[d] & \sheaff \ar[r]^-{\varphi} \ar[d] & \sheafh \ar[r] \ar[d] & 0 \\
				& Q_{\sheafl} \ar[r] & Q_{\sheaff} \ar[r] & Q_{\sheafh} \ar[r] & 0.}
		\end{equation*}
		The snake lemma now gives a connecting homomorphism $K_{\sheafh} \rightarrow Q_{\sheafl}$ and we get an exact sequence
		\begin{equation*}
			K_{\sheafh} \longto Q_{\sheafl} \longto Q_{\sheaff}
		\end{equation*}
		where $K_{\sheafh}$ and $Q_{\sheaff}$ are coherent. Thus $Q_{\sheafl}$ is coherent as well.
		To see that $\sheafe$ is a Hilbert sheaf, consider the following commutative diagram with exact rows:
		\begin{equation*}
			\xymatrix{	0 \ar[r] & K_{\sheafh} \ar[r] \ar[d] & K_{\sheafg} \ar[r] \ar[d] & K_{\sheafe} \ar[d] & \\
				0 \ar[r] & \sheafh(1) \ar[r] \ar[d] & \sheafg(1) \ar[r] \ar[d] & \sheafe(1) \ar[r] \ar[d] & 0 \\
				0 \ar[r] & \sheafh \ar[r] \ar[d] & \sheafg \ar[r] \ar[d] & \sheafe \ar[r] \ar[d] & 0 \\
				& Q_{\sheafh} \ar[r] & Q_{\sheafg} \ar[r] & Q_{\sheafe} \ar[r] & 0.}
		\end{equation*}
		Similar as before, the snake lemma gives an exact sequence
		\begin{equation*}
			K_{\sheafg} \longto K_{\sheafe} \longto Q_{\sheafh}.
		\end{equation*}
		Since $K_{\sheafg}$ and $Q_{\sheafh}$ are coherent, so is $K_{\sheafe}$.
	\end{proof}

	\begin{example}
		Not every quasi-coherent subsheaf of a Hilbert sheaf is again a Hilbert sheaf, as the following example shows. For $R = k[[x,y]]$, we construct a quasi-coherent subsheaf of the Hilbert sheaf $\sheafu$ that is not a Hilbert sheaf. A subsheaf of $\sheafu$ can be realized by a graded submodule of $U$, which has the form
		\begin{equation*}
			\bigoplus_{n \geq 0} I_n / \idm^n \subseteq \bigoplus_{n \geq 0} R/\idm^n = U.
		\end{equation*}
		Thus, a graded submodule of $U$ is given by a (decreasing) sequence of ideals $I_0 \supseteq I_1 \supseteq \dots$ with the properties $\idm^n \subseteq I_n$ and $\idm I_k \subseteq I_{k+1}$ for every $k \in \N$. We denote this graded submodule by $U(I) \subseteq U$.
		We set $I_0 = R$ and define recursively
		\begin{equation*}
			I_n = \begin{cases}
				\idm I_{n-1} \quad &\text{if $n$ is odd,} \\
				\idm I_{n-1} + (x^{\frac{n}{2}}) \quad &\text{if $n$ is even.}
			\end{cases}
		\end{equation*}
		For the first values of $n$, we get the ideals
		\begin{align*}
			I_0 &= R \\
			I_1 &= \idm \\
			I_2 &= \idm^2 + (x) \\
			I_3 &= \idm^3 + \idm \cdot (x) \\
			I_4 &= \idm^4 + \idm^2 \cdot (x) + (x^2) \\
			I_5 &= \idm^5 + \idm^3 \cdot (x) + \idm \cdot (x^2) \\
			&\vdots
		\end{align*}
		In general, we have $I_n = \idm^n + J_n$ with 
		\begin{equation*}
			J_n = \begin{cases}
				(x^{\frac{n-2i}{2}}y^{2i} \ | \ 0 \leq i < \frac{n}{2}), \quad &\text{if $n$ is even} \\
				\idm \cdot J_{n-1}, \quad &\text{if $n$ is odd.}
			\end{cases}
		\end{equation*}
		Now, let $Q$ be the cokernel of the natural map $U(I)(1) \to U(I)$. We want to see that $\Gamma_{\ast}(\widetilde{Q})$ is not finitely generated. For $n$ even, we have the element $[x^{\frac{n}{2}}]$ in $Q_n$, which defines a non-zero global section of $\widetilde{Q}$ because it is not annihilated by any power of $yt \in S_+$. In particular, we see that $Q / H^0_{S_+}$ is not finitely generated and because $Q / H^0_{S_+}$ is a submodule of $\Gamma_{\ast}(\widetilde{Q})$, the latter can also not be finitely generated. Thus, we see that $\widetilde{Q}$ is not coherent.
	\end{example}

	The torsion theory defined by $\sheafo_X$-modules with support in $E$ also gives a torsion theory for Hilbert sheaves.
	
	\begin{lemma}
		Let $\sheaff$ be a Hilbert sheaf. Then $\sheaff_E$ and $\sheafg = \sheaff / \sheaff_E$ are also Hilbert sheaves.
	\end{lemma}
	\begin{proof}
		It is enough to see that $\sheafg \in \Hilb_X$. Then $\sheaff_E$ is a Hilbert sheaf because it is a kernel of a homomorphism between Hilbert sheaves. Since $\sheafg$ is $E$-torsion-free, Corollary \ref{corollary:E-torsionFreeChar} implies that $K_{\sheafg} = 0$. Furthermore, $Q_{\sheafg}$ is coherent because it is a quotient of $Q_{\sheaff}$.
	\end{proof}
	
	Furthermore, among all Hilbert sheaves with support in $E$, we can characterize the coherent ones.
	
	\begin{lemma}
		Let $\sheaff$ be a Hilbert sheaf with support in $E$. Then $\sheaff$ is coherent if and only if there exists $n \in \N$ such that the natural homomorphism $\sheaff \to \sheaff(-n)$ is zero.
	\end{lemma}
	\begin{proof}
		If $\sheaff$ is coherent with support in $E$, then $\sheaff \to \sheaff(-n)$ is zero for some $n$ by Lemma \ref{lemma:coherentSupportInE}. For the other implication, assume that $\sheaff \to \sheaff(-n)$ is zero for some $n \in \N$. Then this means that $Q_{\sheaff}^{(n)} \cong \sheaff(-n)$ is coherent because $\sheaff$ is a Hilbert sheaf.
	\end{proof}

	\section{Cohomology of Hilbert Sheaves}

	For any quasi-coherent $\sheafo_X$-module $\sheaff$, the natural map $\sheaff(1) \rightarrow \sheaff$ induces maps on the cohomology modules $H^i(X, \sheaff(n+1)) \rightarrow H^i(X, \sheaff(n))$ for every $n \in \Z$. For Hilbert sheaves, we get the following lemma:
	
	\begin{lemma}\label{lemma:cohomologyHilbertSheaves}
		Let $\sheaff$ be a Hilbert sheaf. Then for all $i \geq 1$ and all $n \gg 0$ the natural homomorphisms
		\begin{equation*}
			H^i(X, \sheaff(n+1)) \longto H^i(X, \sheaff(n))
		\end{equation*}
		are isomorphisms.
	\end{lemma}
	\begin{proof}
		Consider the exact sequence
		\begin{equation*}
			0 \longto K_{\sheaff}(n) \longto \sheaff(n+1) \longto \sheaff(n) \longto Q_{\sheaff}(n) \longto 0.
		\end{equation*}
		We denote the image of the natural homomorphism $\sheaff(1) \rightarrow \sheaff$ by $\sheafh$. Since ${\sheaff(n+1) \rightarrow \sheaff(n)}$ factors as ${\sheaff(n+1) \rightarrow \sheafh(n) \rightarrow \sheaff(n)}$, the induced homomorphisms $H^i(X, \sheaff(n+1)) \rightarrow H^i(X, \sheaff(n))$ factors as 
		\begin{equation*}
			H^i(X, \sheaff(n+1)) \longto H^i(X, \sheafh(n)) \longto H^i(X, \sheaff(n)).
		\end{equation*}
		It is thus enough to show that both of these homomorphisms are isomorphisms for $i \geq 1$ and $n \gg 0$. We split up the above exact complex into the two short exact sequences
		\begin{equation*}
			0 \longto K_{\sheaff}(n) \longto \sheaff(n+1) \longto \sheafh(n) \longto 0
		\end{equation*}
		and
		\begin{equation*}
			0 \longto \sheafh(n) \longto \sheaff(n) \longto Q_{\sheaff}(n) \longto 0.
		\end{equation*}
		Since $K_{\sheaff}$ is coherent, $H^i(X, K_{\sheaff}(n)) = 0$ for $i \geq 1$ and $n \gg 0$. From the long exact sequence in cohomology for the first exact sequence, we can conclude that $H^i(X, \sheaff(n+1)) \rightarrow H^i(X, \sheafh(n))$ is an isomorphism for $i \geq 1$ and $n \gg 0$. From the long exact cohomology sequence for the second exact sequence and the fact that ${H^i(X, Q_{\sheaff}(n)) = 0}$ for $i \geq 1$ and $n \gg 0$, we get that 
		\begin{equation*}
			H^i(X, \sheafh(n)) \longto H^i(X, \sheaff(n))
		\end{equation*}
		is an isomorphism for $i \geq 2$ and surjective for $i = 1$. By Lemma \ref{surjectiveGlobalSections}, we get that these maps are also injective for $i = 1$ and hence also isomorphisms. 
	\end{proof}

	\begin{lemma}\label{exactnessOnGlobalSections}
		Let $\sheaff$ be a Hilbert sheaf. Then for all $n \gg 0$, the sequence
		\begin{equation*}
			\xymatrix{ 0 \ar[r] & \Gamma(X, K_{\sheaff}(n)) \ar[r] & \Gamma(X, \sheaff(n+1)) \ar[d] & & & \\
						& &  \Gamma(X, \sheaff(n)) \ar[r] & \Gamma(X, Q_{\sheaff}(n)) \ar[r] & 0}
		\end{equation*}
		is exact.
	\end{lemma}
	\begin{proof}
		Again, we denote by $\sheafh$ the image of the homomorphism ${\sheaff(1) \rightarrow \sheaff}$. By the same arguments as in the proof of Lemma \ref{lemma:cohomologyHilbertSheaves}, we get exact sequences 
		\begin{equation*}
			0 \longto \Gamma(X, K_{\sheaff}(n)) \longto \Gamma(X, \sheaff(n+1)) \longto \Gamma(X, \sheafh(n)) \longto 0
		\end{equation*}
		and
		\begin{equation*} 
			0 \longto \Gamma(X, \sheafh(n)) \longto \Gamma(X, \sheaff(n)) \longto \Gamma(X, Q_{\sheaff}(n)) \longto 0. 
		\end{equation*}
		for all $n \gg 0$. Concatenating these two short exact sequences gives the assertion.
	\end{proof}

	\section{Hilbert Function and Hilbert Polynomial}
	
	\begin{definition}
		Let $\sheaff$ be a Hilbert sheaf. We define the \emph{Hilbert function} $H_{\sheaff}$ and the \emph{Hilbert polynomial} $h_{\sheaff}$ of $\sheaff$ in the following way:
		\begin{equation*}
			H_{\sheaff}(n) := H^E_{K_{\sheaff}}(n) - H^E_{Q_{\sheaff}}(n)
		\end{equation*}
		and
		\begin{equation*}
			h_{\sheaff}(n) := h^E_{K_{\sheaff}}(n) - h^E_{Q_{\sheaff}}(n),
		\end{equation*}
		where $H^E_{K_{\sheaff}}$ and $h^E_{K_{\sheaff}}$ denote the usual Hilbert function and Hilbert polynomial of coherent sheaves on $E$, see \ref{lemma:classicalHilbertPolynomial}.
	\end{definition}
	
	Since $K_{\sheaff}$ and $Q_{\sheaff}$ are coherent on $E$, their Hilbert function agrees with their Hilbert polynomial for $n \gg 0$. Hence, we also have
	\begin{equation*}
		H_{\sheaff}(n) = h_{\sheaff}(n)
	\end{equation*}
	for all $n \gg 0$.
	
	\begin{example}
		If $M$ is a filtered $R$-module, such that $\gr(M)$ is finitely generated, then both $\sheafs(M)$ and $\sheafu(M)$ are Hilbert sheaves and the exact sequences from the beginning of this chapter give
		\begin{align*}
			h_{\sheafs(M)}(n) &= -h_{\gr(M)}(n) \\
			h_{\sheafu(M)}(n) &= h_{\gr(M)}(n).
		\end{align*}
		Note in particular, that the Hilbert polynomial of $\sheafs(M)$ is negative in the sense, that the leading coefficient is negative. For example, the structure sheaf $\sheafo_X$ has a negative Hilbert polynomial.
	\end{example}

	\begin{proposition}
		Let  
		\begin{equation*}
			0 \longto \sheaff \longto \sheafg \longto \sheafh \longto 0
		\end{equation*}
		be a short exact sequence in $\mathrm{Hilb}_X$, then
		\begin{equation*}
			h_{\sheafg}(n) = h_{\sheaff}(n) + h_{\sheafh}(n).
		\end{equation*}
	\end{proposition}
	\begin{proof}
		Consider the diagram
		\begin{equation*}
			\xymatrix{	0 \ar[r] & K_{\sheaff}(n) \ar[r] \ar[d] & K_{\sheafg}(n) \ar[r] \ar[d] & K_{\sheafh}(n) \ar[d] & \\
				0 \ar[r] & \sheaff(n+1) \ar[r] \ar[d] & \sheafg(n+1) \ar[r] \ar[d] & \sheafh(n+1) \ar[r] \ar[d] & 0 \\
				0 \ar[r] & \sheaff(n) \ar[r] \ar[d] & \sheafg(n) \ar[r] \ar[d] & \sheafh(n) \ar[r] \ar[d] & 0 \\
				& Q_{\sheaff}(n) \ar[r] & Q_{\sheafg}(n) \ar[r] & Q_{\sheafh}(n) \ar[r] & 0.
			}
		\end{equation*}
		By the snake lemma, this gives an exact sequence
		\begin{equation*}
			\xymatrix{	0 \ar[r] & K_{\sheaff}(n) \ar[r] & K_{\sheafg}(n) \ar[r] & K_{\sheafh}(n) \ar[d] \\ 
						0 & Q_{\sheafh}(n) \ar[l] & Q_{\sheafg}(n) \ar[l] & Q_{\sheafh}(n). \ar[l]}
		\end{equation*}
		Now by additivity of the usual Hilbert polynomial, we have
		\begin{equation*}
			h^E_{Q_{\sheafh}}(n) - h^E_{Q_{\sheafg}}(n) + h^E_{Q_{\sheaff}}(n) - h^E_{K_{\sheafh}}(n) + h^E_{K_{\sheafg}}(n) - h^E_{K_{\sheaff}}(n) = 0.
		\end{equation*}
		Rearranging the terms in this equation gives the assertion.
	\end{proof}

	For a coherent sheaf $\sheaff$ on a projective scheme $Y$ over an artinian ring $k$, the classical Hilbert function is defined by the lengths $\len(\Gamma(Y, \sheaff(n)))$. For our Hilbert sheaves, it is not true in general that $\len(\Gamma(X, \sheaff(n)))$ is finite. Thus, the following definition needs this assumption.
	
	\begin{definition}
		Let $\sheaff$ be a Hilbert sheaf with the property that $\Gamma(X, \sheaff(n))$ is an $R$-module of finite length for every $n \in \N$. Then we define the \emph{Samuel function} of $\sheaff$ to be 
		\begin{equation*}
			L_{\sheaff}(n) = \len_R(\Gamma(X, \sheaff(n))).
		\end{equation*}
	\end{definition}
	
	The next lemma relates the Samuel function of a Hilbert sheaf with its Hilbert function.
	\begin{lemma}\label{lemma:samuelPolynomial}
		Let $\sheaff$ be a Hilbert sheaf such that $\len_R(\Gamma(X, \sheaff(n))) < \infty$ for every $n \in \Z$. Then for all $n \gg 0$ we have
		\begin{equation*}
			H_{\sheaff}(n) = \Delta L_{\sheaff}(n).
		\end{equation*}
		Furthermore, there exists a polynomial $l_{\sheaff}(n)$ with the property $\Delta l_{\sheaff}(n) = h_{\sheaff}(n)$ and such that for all $n \gg 0$ we have 
		\begin{equation*}
			L_{\sheaff}(n) = l_{\sheaff}(n).
		\end{equation*}
	\end{lemma}
	\begin{proof}
		By Lemma \ref{exactnessOnGlobalSections} and the additivity of length we have for $n \gg 0$
		\begin{align*}
			\Delta L_{\sheaff}(n) 	&= \len_R(\Gamma(X, \sheaff(n+1))) - \len_R(\Gamma(X, \sheaff(n))) \\
									&= \len_R(\Gamma(X, K_{\sheaff}(n))) - \len_R(\Gamma(X, Q_{\sheaff}(n))) \\
									&= H_{\sheaff}(n).
		\end{align*}
		The existence of the polynomial $l_{\sheaff}$ follows from the equality
		\begin{equation*}
			\Delta L_{\sheaff}(n) = H_{\sheaff}(n) = h_{\sheaff}(n)
		\end{equation*}
		for $n \gg 0$ and general facts about integer valued functions.
	\end{proof}

	Lemma \ref{lemma:samuelPolynomial} applies in particular if $\sheaff$ is coherent on $X$ and $\Supp(\sheaff) \subseteq E$. If we denote by $E^{(k)}$ the $k$-th neighborhood of $E$ in $X$, i.e. $E^{(k)}$ is the closed subscheme corresponding to the ideal sheaf $\idm^kS$, then this condition is equivalent to saying, that there exists $k \in \N$ such that $\sheaff$ is coherent on $E^{(k)}$. In this case, the polynomial $l_{\sheaff}$ of Lemma \ref{lemma:samuelPolynomial} coincides with the usual Hilbert polynomial $h^E_{\sheaff}$ of Lemma \ref{lemma:classicalHilbertPolynomial}. Hence, we get the following corollary:
	
	\begin{corollary}\label{corollary: positiveCoherent}
		If $\sheaff$ is a coherent $\sheafo_X$-module with $\Supp(\sheaff) \subseteq E$, then for all $n \gg 0$ we have
		\begin{equation*}
			h_{\sheaff}(n) = \Delta h_{\Gamma_{\ast}(\sheaff)}(n),
		\end{equation*}
		where $\Delta h_{\Gamma_{\ast}(\sheaff)}(n)$ denotes the first difference function of the Hilbert polynomial of the graded module $\Gamma_{\ast}(\sheaff)$.
	\end{corollary}

	\section{Support and Positivity of the Hilbert Polynomial}
	
	A feature of our Hilbert polynomial compared to the classical notion is that it can take negative values. For example, we have already seen that the structure sheaf $\sheafo_X$, or more generally sheaves of the form $\sheafs(M)$, have a negative Hilbert polynomial. Contrary to this, sheaves of the form $\sheafu(M)$ and $\sheafgr(M)$ clearly have non-negative Hilbert polynomials. In order to define a concept of semistability built on a Hilbert polynomial, it is necessary to have only nonnegative Hilbert polynomials. We will achieve this by defining a class of Hilbert sheaves that form an abelian subcategory of $\mathrm{Hilb}_X$ and have non-negative Hilbert polynomials. This class will also contain sheaves of the form $\sheafu(M)$ and $\sheafgr(M)$. The defining condition for this class will be on the support. Note that sheaves of the form $\sheafu(M)$ and $\sheafgr(M)$ both have their support contained in the exceptional fiber $E$. This support condition indeed defines an abelian subcategory $\mathrm{Hilb}_X^E$ of $\mathrm{Hilb}_X$. The main result of this section is then that objects in $\mathrm{Hilb}_X^E$ have nonnegative Hilbert polynomials.
	
	\begin{definition}
		We define the subcategory $\mathrm{Hilb}_X^E$ of $\mathrm{Hilb}_X$ to be the full subcategory, whose objects are those Hilbert sheaves $\sheaff$ with the property
		\begin{equation*}
			\Supp(\sheaff) \subseteq E.
		\end{equation*}
	\end{definition}
	
	\begin{lemma}
		The category $\mathrm{Hilb}_X^E$ is an abelian subcategory of $\mathrm{Hilb}_X$.
	\end{lemma}
	\begin{proof}
		We have $\Supp(\sheaff \oplus \sheafg) = \Supp(\sheaff) \cup \Supp(\sheafg)$. Hence, $\mathrm{Hilb}_X^E$ is closed under taking direct sums. Furthermore, if $\sheafg \subseteq \sheaff$ is a quasi-coherent subsheaf, then $\Supp(\sheafg) \subseteq \Supp(\sheaff)$ and if $\sheaff \twoheadrightarrow \sheafh$ is surjective, then ${\Supp(\sheafh) \subseteq \Supp(\sheaff)}$. This implies that the kernel and cokernel of any morphism in $\mathrm{Hilb}_X^E$ are also in $\mathrm{Hilb}_X^E$.
	\end{proof}

	\begin{example}
		Let $(M, \{M_n\}_{n \in \Z})$ be a filtered $R$-module such that $\gr(M)$ is finitely generated. For example, $M$ may be finitely generated with a good $\idm$-filtration. Then $\sheafu(M)$ and $\sheafgr(M)$ belong to $\mathrm{Hilb}_X^E$, while $\sheafs(M)$ belongs to $\mathrm{Hilb}_X^E$ if and only if $\sheafgr(M) = 0$. In particular, the structure sheaf $\sheafo_X$ does not belong to $\mathrm{Hilb}_X^E$.
	\end{example}

	For a polynomial $P \in \Q[x]$, we denote by $\alpha_d(P)$ the coefficient of $x^d$ in $P$. We consider the lexicographic order on $\Q[x]$. This means that $P > Q$, if $\alpha_d(P) > \alpha_d(Q)$ and $\alpha_e(P) = \alpha_e(Q)$ for all $e > d$. This is equivalent to $P(n) > Q(n)$ for all $n \gg 0$.

	\begin{definition}
		A Hilbert sheaf $\sheaff$ is \emph{positive} if for every Hilbert subsheaf $\sheafg \subseteq \sheaff$, the Hilbert polynomials of $\sheaff$ and $\sheafg$ satisfy the inequalities
		\begin{equation*}
			0 \leq h_{\sheafg} \leq h_{\sheaff}.
		\end{equation*}
	\end{definition}
	
	In particular, a positive Hilbert sheaf has a positive Hilbert polynomial.
	
	\begin{lemma}\label{positivityChar}
		A Hilbert sheaf $\sheaff$ is positive if and only if for every short exact sequence
		\begin{equation*}
			0 \longto \sheafg \longto \sheaff \longto \sheafh \longto 0
		\end{equation*}
		in $\Hilb_X$, we have $h_{\sheafg} \geq 0$ and $h_{\sheafh} \geq 0$.
	\end{lemma}
	\begin{proof}
		If $\sheaff$ is positive, then $0 \leq h_{\sheafg} \leq h_{\sheaff}$. But since $h_{\sheaff} = h_{\sheafg} + h_{\sheafh}$ we also must have $h_{\sheafh} \geq 0$. For the other implication, let $\sheafg \subseteq \sheaff$ be any Hilbert subsheaf, and set $\sheafh = \sheaff/\sheafg$. We consider the short exact sequence
		\begin{equation*}
			0 \longto \sheafg \longto \sheaff \longto \sheafh \longto 0.
		\end{equation*}
		Then $0 \leq h_{\sheafg} = h_{\sheaff} - h_{\sheafh} \leq h_{\sheaff}$. Hence $\sheaff$ is positive.
	\end{proof}

	Let $\sheafg \subseteq \sheafh \subseteq \sheaff$ be a sequence of Hilbert subsheaves of $\sheaff$. If $\sheaff$ is positive, we only know that $h_{\sheafg}$ and $h_{\sheafh}$ are both $\leq h_{\sheaff}$, but $h_{\sheafg} \geq h_{\sheafh}$ could still be possible. In other words, it is not clear from the definition that a Hilbert subsheaf of a positive Hilbert sheaf is again positive. Therefore, we make the following definition.
	
	\begin{definition}
		We say that $\sheaff$ is \emph{strictly positive} if $\sheaff$ is positive and every Hilbert subsheaf $\sheafg \subseteq \sheaff$ is also positive.
	\end{definition}

	The main result of this section will be that the strictly positive Hilbert sheaves are exactly the Hilbert sheaves with support in $E$. We begin with the following lemma, which deals with the case of coherent Hilbert sheaves.
	
	\begin{lemma}\label{coherentPositive}
		Every coherent $\sheafo_X$-module $\sheaff$ with $\Supp(\sheaff) \subseteq E$ is strictly positive.
	\end{lemma}
	\begin{proof}
		Since every quasi-coherent subsheaf of $\sheaff$ is again coherent with support contained in $E$, it is enough to show that $\sheaff$ is positive. If
		\begin{equation*}
			0 \longto \sheafg \longto \sheaff \longto \sheafh \longto 0
		\end{equation*}
		is a short exact sequence, then $\sheafg$ and $\sheafh$ are also coherent with support in $E$. But then $h_{\sheafg}$ and $h_{\sheafh}$ are $\geq 0$ by Corollary \ref{corollary: positiveCoherent}.
	\end{proof}

	\begin{theorem}\label{theorem: strictlyPositiveAndSupport}
		Let $\sheaff \in \mathrm{Hilb}_X$. Then the following are equivalent:
		\begin{enumerate}
			\item $\sheaff$ is strictly positive.
			\item $\Supp(\sheaff) \subseteq E$.
		\end{enumerate}
	\end{theorem}
	\begin{proof}
		First, assume that $\sheaff$ is strictly positive. If $\sheaff$ is $E$-torsion-free, then any non-zero coherent subsheaf of $\sheaff$ will also be $E$-torsion-free and hence has a negative Hilbert polynomial. Hence we can assume that $\sheaff$ is not $E$-torsion-free. Let $\sheafg \subseteq \sheaff$ be any coherent subsheaf. We consider the short exact sequence
		\begin{equation*}
			0 \longto \sheafg_E \longto \sheafg \longto \sheafg / \sheafg_E \longto 0.
		\end{equation*}
		Now, since $\sheaff$ is strictly positive, $\sheafg$ is positive and if $\sheafg / \sheafg_E$ would be non-zero, it would have a negative Hilbert polynomial because it is coherent and $E$-torsion-free. Hence we can conclude that $\sheafg_E = \sheafg$ and thus $\Supp(\sheafg) \subseteq E$ for any coherent subsheaf $\sheafg \subseteq \sheaff$. But then already $\Supp(\sheaff) \subseteq E$.  
		For the other direction, first note that $\Supp(\sheaff) \subseteq E$ implies that $\Supp(\sheafg) \subseteq E$ for any quasi-coherent subsheaf $\sheafg \subseteq \sheaff$. Hence, it is enough to show that $\sheaff$ is positive. Furthermore, in any exact sequence of Hilbert sheaves
		\begin{equation*}
			0 \longto \sheafg \longto \sheaff \longto \sheafh \longto 0,
		\end{equation*}
		if $\sheaff \in \mathrm{Hilb}_X^E$, then so are $\sheafg$ and $\sheafh$. In view of Lemma \ref{positivityChar}, it is enough to show that $h_{\sheaff} \geq 0$. By Lemma \ref{coherentSubsheaf}, there is a coherent subsheaf $\sheafe$ of $\sheaff$ such that 
		\begin{equation*}
			\sheafe \longrightarrow Q_{\sheaff}
		\end{equation*}
		is surjective. Set $\sheafl = \sheaff/\sheafe$ and consider the following commutative diagram with exact rows:
		\begin{equation*}
			\xymatrix{	0 \ar[r] & \sheafe(1) \ar[r] \ar[d] & \sheaff(1) \ar[r] \ar[d] & \sheafl(1) \ar[r] \ar[d] & 0 \\
						0 \ar[r] & \sheafe \ar[r] \ar[d] & \sheaff \ar[r] \ar[d] & \sheafl \ar[r] \ar[d] & 0 \\
								 & Q_{\sheafe} \ar[r] & Q_{\sheaff} \ar[r] & Q_{\sheafl} \ar[r] & 0.}
		\end{equation*}
		Since $\sheafe \rightarrow Q_{\sheaff}$ is surjective, the homomorphism $Q_{\sheafe} \rightarrow Q_{\sheaff}$ is also surjective and hence $Q_{\sheafl} = 0$. We conclude that $h_{\sheafl} \geq 0$. By Lemma \ref{coherentPositive}, we also have $h_{\sheafe} \geq 0$, and hence $h_{\sheaff} \geq 0$ by the additivity of the Hilbert polynomial.
	\end{proof}

	We do not know of an example of a positive Hilbert sheaf that is not strictly positive.
	
	\begin{corollary}
		Let $M$ be a good $\idm$-filtered $R$-module. Then $\sheafu(M)$ and $\sheafgr(M)$ are strictly positive.
	\end{corollary}

	We end this section with a characterization of the Hilbert sheaves $\sheaff$ in $\Hilb_X^E$ which satisfy $h_{\sheaff} = 0$.
	
	\begin{lemma}\label{lemma: vanishingHilbertPolynomial}
		Let $\sheaff$ be a Hilbert sheaf with support in $E$. Then $h_{\sheaff}(n) = 0$ if and only if $\sheaff$ is coherent and $\Supp(\sheaff) \subseteq E$ is zero-dimensional.
	\end{lemma}
	\begin{proof}
		If $\sheaff$ is coherent and zero-dimensional, then $h_{\sheaff} = 0$ by Corollary \ref{corollary: positiveCoherent} and Lemma \ref{lemma:hilbert(-samuel)Poly}. If $\sheaff$ is not zero-dimensional and coherent, then it is either not zero-dimensional or not coherent. If $\dim(\Supp(\sheaff)) \geq 1$, then there already exists a coherent subsheaf $\sheafg \subseteq \sheaff$ of dimension $\geq 1$. Then $h_{\sheafg} > 0$ by Corollary \ref{corollary: positiveCoherent} and Lemma \ref{lemma:hilbert(-samuel)Poly}, and because $\sheaff$ is strictly positive by Theorem \ref{theorem: strictlyPositiveAndSupport}, we get $h_{\sheaff} > 0$. If $\sheaff$ is zero-dimensional but not coherent, we choose a coherent subsheaf $\sheafg \subset \sheaff$ with the property that the map $Q_{\sheafg} \to Q_{\sheaff}$ is surjective. Such a subsheaf exists by Lemma \ref{coherentSubsheaf}. Now $\sheafg$ is coherent and $\dim(\sheafg) = 0$, so we have $h_{\sheafg} = 0$. But then the quotient $\sheafh = \sheaff / \sheafg$, which is non-zero, has the same Hilbert polynomial as $\sheaff$. But we also have $Q_{\sheafh} = 0$ by the choice of $\sheafg$, and hence we get $h_{\sheafh} = h_{\Gamma_{\ast}(K_{\sheafh})} > 0$, because $K_{\sheafh} \neq 0$. 
	\end{proof}
	
	\chapter[A Torsion Theory for Hilbert Sheaves]{A Torsion Theory for Hilbert \\ Sheaves}\label{section:ATorsionTheory}
	
	Now that we have an abelian category $\mathrm{Hilb}_X^E$ together with a notion of (nonnegative) Hilbert polynomials, we analyze what the procedure of \cite[Definition 2.2]{Rudakov} for defining a stability theory on such a category gives. The Hilbert polynomial in the category $\Hilb_X^E$ is additive in short exact sequences, has a non-negative leading coefficient, and it is integer valued. The condition $h_{\sheaff} = 0$ if and only if $\sheaff = 0$, compare to \cite[Definition 2.1]{Rudakov}, is not satisfied as Lemma \ref{lemma: vanishingHilbertPolynomial} shows. However, the Hilbert sheaves with support on $E$ satisfying $h_{\sheaff} = 0$ form a Serre subcategory of $\Hilb_X^E$ and hence we get a semistability structure on the corresponding quotient category. But with this semistability structure, no Hilbert sheaf of the form $\sheafu(M)$ is semistable. The problem is caused by the inclusion of coherent Hilbert sheaves in non-coherent ones. The archetypical example of this is the inclusion 
	\begin{equation*}
		\sheafgr(M) \subseteq \sheafu(M)(1)
	\end{equation*}
	for a filtered module $M$. The equality
	\begin{equation*}
		h_{\sheafgr(M)} = \Delta h_{\sheafu(M)}
	\end{equation*}
	implies that the degree of $h_{\sheafgr(M)}$ is one less than the degree of $h_{\sheafu(M)}$. In terms of the Hilbert polynomial, $\sheafgr(M)$ behaves like a lower dimensional subobject of $\sheafu(M)$ and this would imply that $\sheafu(M)$ is not semistable. Hence, no object of the form $\sheafu(M)$ is semistable. One idea to fix this would be to only consider a certain class of allowed subobjects in the definition of semistability. Coherent subsheaves would then not be allowed. The following example illustrates that it is not enough to just exclude coherent subobjects. Infinite increasing chains of subobjects can be constructed by adding larger and larger coherent subsheaves, leading to full-dimensional subsheaves with arbitrary large slope. 
	
	\begin{example}\label{example:unboundedSlopeChain}
		Let $R$ be a regular $2$-dimensional local ring. Then the associated graded ring is a polynomial ring and we have
		\begin{equation*}
			h_{\gr(R)}(n) = n + 1.
		\end{equation*}
		Now let $\sheaff = \sheafu \oplus \sheafu$ be a direct sum of two copies of $\sheafu$ and let $\sheafg = \sheafu \subset \sheaff$ be the first summand. We have
		\begin{align*}
			h_{\sheaff}(n) &= 2n + 2 \\
			h_{\sheafg}(n) &= n + 1.
		\end{align*}
		We denote by $\sheafu_l \subset \sheafu$ the subsheaf corresponding to the graded submodule $U_l \subset U$ generated by all elements of degree $\leq l$. Then we have 
		\begin{equation*}
			h_{\sheafu_l}(n) = l + 1.
		\end{equation*}
		We view $\sheafu_l$ as a subsheaf of $\sheaff$ in the second summand. Let $\sheafh = \sheafg \oplus \sheafu_l$. Then
		\begin{equation*}
			h_{\sheafh}(n) = n + 1 + l+  1 = n + l+2.
		\end{equation*}
		With this method of adding larger and larger coherent subsheaves, we can find subsheaves of arbitrary high ``degree'' (resp. reduced Hilbert polynomial).
	\end{example}
	
	Example \ref{example:unboundedSlopeChain} shows that the class of allowed subsheaves should satisfy the following condition: Whenever $\sheafg \subseteq \sheaff$ is an allowed subsheaf and $\sheafe \subset \sheaff$ is coherent, then $\sheafg + \sheafe \subseteq \sheaff$ is an allowed subsheaf if and only if $\sheafe \subset \sheafg$. This leads to the definition of \emph{thick} Hilbert sheaves, which will be studied in the next sections.

	\section{Thick $\sheafo_X$-Modules}
	
	We make the following definition of thick $\sheafo_X$-modules, which we will study first in the broader context of all quasi-coherent $\sheafo_X$-modules. Later we will specialize to the case of Hilbert sheaves.
	
	\begin{definition}
		A quasi-coherent sheaf $\sheaff$ on $X$ is \emph{thick} if whenever 
		\begin{equation*}
			\sheaff = \sheafg + \sheafh
		\end{equation*}
		with subsheaves $\sheafg, \sheafh \subseteq \sheaff$ and $\sheafh$ is coherent, then $\sheafg = \sheaff$.
	\end{definition} 

	The main examples for thick $\sheafo_X$-modules are the sheaves $\sheafu(M)$ for a good $\idm$-filtered $R$-modules $M$, see Example \ref{example:U(M)isThick}. We chose the name thick because of these examples. The support of $\sheafu$ is equal to $E$, but the restriction $j^{\ast} \sheafu$ to any thickening $E^{(n)}$ of the exceptional fiber is equal to zero because of Lemma \ref{lemma:vanishingTensorProduct}. Hence, $\sheafu$ is ``thicker'' than any infinitesimal neighborhood of $E$ in $X$ in some sense. We further show in Theorem \ref{theorem:thickHilbertSheavesAndFilteredModules} that all thick Hilbert sheaves with support in $E$ are of the form $\sheafu(M)$ for some filtered $R$-module $M$. In the broader context of all quasi-coherent $\sheafo_X$-modules a different name, such as \emph{anti-coherent}, might be more natural in view of the following characterization.
	
	\begin{proposition}\label{proposition:pureChar}
		Let $\sheaff$ be a quasi-coherent sheaf on $X$. Then the following are equivalent: 
		\begin{enumerate}
			\item $\sheaff$ is thick.
			\item For every subsheaf $\sheafg$, such that $\sheaff/\sheafg$ is coherent, we have $\sheafg = \sheaff$. 
			\item $\Hom(\sheaff, \sheafh) = 0$ for every coherent $\sheafo_X$-module $\sheafh$.
		\end{enumerate}
	\end{proposition}
	\begin{proof}
		Assume that $\sheaff$ is thick and let $\sheafg \subseteq \sheaff$ be a subsheaf, such that $\sheaff/\sheafg$ is coherent. By Lemma \ref{coherentSubsheaf} we can find a coherent subsheaf $\sheafh \subseteq \sheaff$, such that $\sheafh \rightarrow \sheaff/\sheafg$ is surjective. But then $\sheaff = \sheafg + \sheafh$, so $\sheafg = \sheaff$. This shows (1) $\Rightarrow$ (2). 
		
		Next, suppose $\sheaff$ has property (2) and let $\varphi: \sheaff \rightarrow \sheafh$ be a homomorphism into a coherent $\sheafo_X$-module $\sheafh$. Let $\sheafg = \ker(\varphi)$. Then $\sheaff / \sheafg$ is a subsheaf of $\sheafh$ and hence coherent. By (2) we must have $\sheafg = \sheaff$ and hence $\varphi = 0$.
		
		Finally, we show that (3) implies (1). Let $\sheaff = \sheafg + \sheafh$ with $\sheafh$ coherent. Then in particular, $\sheaff/\sheafg$ is coherent. But then (3) implies that the natural projection $\sheaff \rightarrow \sheaff / \sheafg$ is equal to $0$. Hence, $\sheafg = \sheaff$.
	\end{proof}
	
	The characterization (3) of Proposition \ref{proposition:pureChar} is the most useful. It says that the thick $\sheafo_X$-modules are the left orthogonal complement to the coherent $\sheafo_X$-modules in $\QCoh_X$.
	
	\begin{lemma}\label{lemma:quotientOfThickIsThick}
		Let $\varphi: \sheaff \rightarrow \sheafg$ be a surjective morphism of quasi-coherent $\sheafo_X$-modules. If $\sheaff$ is thick, then so is $\sheafg$.
	\end{lemma}
	\begin{proof}
		Let $\sheafh$ be any coherent $\sheafo_X$-module. Then by the left-exactness of the functor $\Hom(\rule{0.25cm}{0.4pt}, \sheafh)$, we get an inclusion $\Hom(\sheafg, \sheafh) \subseteq \Hom(\sheaff, \sheafh) = 0$. Thus, $\sheafg$ is thick by property (3) of Proposition \ref{proposition:pureChar}.
	\end{proof}

	As a direct corollary of Lemma \ref{lemma:quotientOfThickIsThick}, we get that a homomorphic image of a thick $\sheafo_X$-module is again thick. 
	\begin{corollary}\label{pureImage}
		Let $\varphi: \sheaff \rightarrow \sheafg$ be a homomorphism of quasi-coherent sheaves on $X$ and let $\sheafh \subseteq \sheaff$ be a thick subsheaf. Then $\varphi(\sheafh) \subseteq \sheafg$ is a thick subsheaf.
	\end{corollary}
	
	The next proposition shows that the (strictly) full subcategory of $\mathrm{QCoh}_X$, whose objects are the thick sheaves, is closed under extensions and hence is an exact category.
	\begin{proposition}
		Let 
		\begin{equation*}
			0 \longto \sheafe \longto \sheaff \longto \sheafg \longto 0
		\end{equation*}
		be a short exact sequence of quasi-coherent $\sheafo_X$-modules. If $\sheafe$ and $\sheafg$ are thick, then so is $\sheaff$.
	\end{proposition}
	\begin{proof}
		Let $\sheafh$ be any coherent $\sheafo_X$-module. Applying the functor $\Hom(\rule{0.25cm}{0.4pt}, \sheafh)$ to the exact sequence, we get an exact sequence
		\begin{equation*}
			0 \longto \Hom(\sheafg, \sheafh) \longto \Hom(\sheaff, \sheafh) \longto \Hom(\sheafe, \sheafh).
		\end{equation*}
		Now, thickness of $\sheafe$ and $\sheafg$ implies that $\Hom(\sheafe, \sheafh) = \Hom(\sheafg, \sheafh) = 0$, and hence we see that $\Hom(\sheaff, \sheafh) = 0$ for every coherent $\sheafo_X$-module $\sheafh$. This shows that $\sheaff$ is thick.
	\end{proof}

	\begin{lemma}\label{pureDirectSum}
		Let $\{\sheafg_i\}_{i \in I}$ be a family of thick quasi-coherent sheaves on $X$. Then $\bigoplus_{i \in I} \sheafg_i$ is thick.
	\end{lemma}
	\begin{proof}
		Let $\sheafh$ be a coherent $\sheafo_X$-module. Then 
		\begin{equation*}
			\Hom(\bigoplus_{i \in I} \sheafg_i, \sheafh) = \prod_{i \in I} \Hom(\sheafg_i, \sheafh) = 0.
		\end{equation*}
		Hence, the assertion follows form Proposition \ref{proposition:pureChar}.
	\end{proof}

	\begin{corollary}\label{corollary:maxPureSubsheaf}
		Every quasi-coherent sheaf $\sheaff$ has a unique maximal thick subsheaf.
	\end{corollary}
	\begin{proof}
		The sum over all thick subsheaves of $\sheaff$ is again thick by Lemma \ref{pureDirectSum} and Corollary \ref{pureImage}. This is obviously the unique maximal thick subsheaf of $\sheaff$.
	\end{proof}

	\begin{definition}
		Let $\sheaff$ be a quasi-coherent sheaf on $X$. Then we denote the maximal thick subsheaf of $\sheaff$ by $\hat{\sheaff}$. 
	\end{definition}

	Since images of thick subsheaves under homomorphisms are again thick, the assignment $\sheaff \mapsto \hat{\sheaff}$ defines a functor. In particular, for $\sheaff \subseteq \sheafg$, we get $\hat{\sheaff} \subseteq \hat{\sheafg}$. The category of thick $\sheafo_X$-modules is quasi-abelian.
	
	\begin{proposition}
		The full subcategory $\mathrm{Thick}_X$ of $\QCoh_X$, whose objects are the thick $\sheafo_X$-modules, is quasi-abelian.
	\end{proposition}
	\begin{proof}
		We have already seen that $\mathrm{Thick}_X$ is closed under extensions and direct sums. It is left to show the existence of kernels and cokernels, and that the exact structure on $\mathrm{Thick}_X$ is given by the kernel-cokernel sequences. The cokernel of a homomorphism $\varphi: \sheaff \to \sheafg$ of thick $\sheafo_X$-modules is the same as in $\QCoh_X$ because quotients of thick sheaves are again thick. If $K$ denotes the kernel of $\varphi$ in $\QCoh_X$, then the kernel of $\varphi$ in $\mathrm{Thick}_X$ is given by the maximal thick subsheaf $\hat{K} \subseteq K$. Now, if
		\begin{equation*}
			0 \longto \sheaff \xlongrightarrow{\varphi} \sheafg \xlongrightarrow{\psi} \sheafh \longto 0
		\end{equation*}
		is a kernel-cokernel sequence in $\mathrm{Thick}_X$, then we have to show that the sequence is also a kernel-cokernel sequence in $\QCoh_X$. Clearly $\psi = \coker(\varphi)$ in $\QCoh_X$ because cokernels are the same in $\mathrm{Thick}_X$ and $\QCoh_X$. Let $K$ be the kernel of $\psi$ in $\QCoh_X$. Then we have to see that $K = \sheaff$. In general, we only have $\sheaff = \hat{K}$. Now, since $\hat{K} \to K$ is a monomorphism in $\QCoh_X$, $\varphi$ is also a monomorphism in $\QCoh_X$. But then in $\QCoh_X$, $\varphi$ is the kernel of its cokernel because $\QCoh_X$ is abelian, i.e. $\varphi = \ker(\coker \varphi) = \ker(\psi)$ in $\QCoh_X$. Thus the sequence is also short exact in $\QCoh_X$. 
		On the other hand, if 
		\begin{equation*}
			0 \longto \sheaff \xlongrightarrow{\varphi} \sheafg \xlongrightarrow{\psi} \sheafh \longto 0
		\end{equation*}
		is a sequence of thick $\sheafo_X$-modules, which is short exact in $\QCoh_X$, then it is also a kernel-cokernel sequence in $\mathrm{Thick}_X$ because cokernels are the same and $\ker(\psi) = \sheaff$ is already thick.
	\end{proof}
	
	\begin{lemma}\label{lemma:maxPureCohZero}
		Let $\sheaff$ be a coherent sheaf on $X$. Then $\hat{\sheaff} = 0$.
	\end{lemma}
	\begin{proof}
		Since $\hat{\sheaff}$ is thick and $\sheaff$ coherent, the inclusion $\hat{\sheaff} \to \sheaff$ has to be zero by Proposition \ref{proposition:pureChar}, (3) 
	\end{proof}

	\begin{corollary}
		Let $\sheaff$ be a quasi-coherent sheaf on $X$. If $\sheaff$ is thick and coherent, then $\sheaff = 0$.
	\end{corollary}
	\begin{proof}
		If $\sheaff$ is both thick and coherent, then $\Hom(\sheaff, \sheaff) = 0$. In particular, the identity of $\sheaff$ is the zero morphism and hence $\sheaff = 0$.
	\end{proof}

	\section{Thick Hilbert Sheaves}

	Everything we said about thick sheaves so far is true for all quasi-coherent sheaves. For Hilbert sheaves, we can characterize thickness with the natural homomorphism $\sheaff(1) \rightarrow \sheaff$.
	
	\begin{proposition}\label{proposition:pureCharHilbert}
		Let $\sheaff$ be a Hilbert sheaf. Then the following are equivalent:
		\begin{enumerate}
			\item $\sheaff$ is thick.
			\item The natural homomorphism $\sheaff(1) \rightarrow \sheaff$ is surjective.
			\item The homomorphisms $\Gamma(X, \sheaff(n+1)) \rightarrow \Gamma(X, \sheaff(n))$ induced by the natural homomorphism are surjective for all $n \gg 0$.
		\end{enumerate}
	\end{proposition}
	
	\begin{proof}
		For the implication (1) $\Rightarrow$ (2), we use the characterization (3) of thickness in Proposition \ref{proposition:pureChar}. Then the assertion follows from the fact that $Q_{\sheaff}$ is coherent, because $\sheaff$ is a Hilbert sheaf.
		
		Next, we show that (2) implies (1). Let $\sheafh$ be any coherent $\sheafo_X$-module, and $\varphi: \sheaff \to \sheafh$ a homomorphism. We have to show that $\varphi$ is zero, which is true if $\im(\varphi) = 0$. Now $\im(\varphi) \subseteq \sheafh$ is also coherent, and thus we may assume that $\varphi$ is surjective. But if $\varphi$ is surjective, then also the induced homomorphism $Q_{\sheaff} \to Q_{\sheafh}$ is surjective. Since $Q_{\sheaff} = 0$ by assumption, we also have $Q_{\sheafh} = 0$. But then already $\sheafh = 0$ by Proposition \ref{proposition:coherentZeroIfQZero}, and hence $\varphi$ must have been $0$.
		
		The implication (2) $\Rightarrow$ (3) follows from the long exact sequence applied to the short exact sequence
		\begin{equation*}
			0 \longto K_{\sheaff}(n) \longto \sheaff(n+1) \longto \sheaff(n) \longto 0,
		\end{equation*}
		and using that $H^1(X, K_{\sheaff}(n)) = 0$ for $n \gg 0$ because $K_{\sheaff}$ is coherent.
		
		The implication (3) $\Rightarrow$ (2) follows from Lemma \ref{lemma:globalSurjectiveImpliesSurjective}.
	\end{proof}
	
	\begin{example}\label{example:U(M)isThick}
		Let $M$ be a good $\idm$-filtered $R$-module and $\sheafu(M)$ the corresponding Hilbert sheaf. Then the natural homomorphism $\sheafu(M)(1) \to \sheafu(M)$ is surjective, and hence $\sheafu(M)$ is thick by Proposition \ref{proposition:pureCharHilbert}.
	\end{example}

	\begin{remark}
		Note that it is not obvious whether the maximal thick subsheaf $\hat{\sheaff}$ of a Hilbert sheaf $\sheaff$ is again a Hilbert sheaf. While it is true that $K_{\hat{\sheaff}} \subseteq K_{\sheaff}$ is coherent, it is not clear that $Q_{\hat{\sheaff}}$ is coherent in general. However, it is true that a Hilbert sheaf always contains a maximal thick Hilbert subsheaf: If $\sheafg_i, i \in I$ is a family of thick Hilbert subsheaves of $\sheaff$, then their sum $\sheafg = \sum_{i \in I} \sheafg_i \subseteq \sheaff$ is also a thick Hilbert sheaf. It is clear that $K_{\sheafg}$ is coherent, and because of the surjective homomorphism of quasi-coherent $\sheafo_X$-modules
		\begin{equation*}
			\bigoplus_{i \in I} \sheafg_i \longto \sheafg
		\end{equation*}
		it is also true that $Q_{\sheafg} = 0$. We will usually denote the maximal thick Hilbert subsheaf of $\sheaff$ also by $\hat{\sheaff}$.
	\end{remark}

	We can characterize the maximal thick Hilbert subsheaf of a Hilbert sheaf $\sheaff$ also in terms of $\Gamma_{\ast}(\sheaff)$. The natural homomorphism $\sheaff(1) \to \sheaff$ induces a natural homomorphism $t^{-1}: \Gamma_{\ast}(\sheaff)(1) \to \Gamma_{\ast}(\sheaff)$.
	
	\begin{proposition}\label{proposition:maxPureSub}
		Let $\sheaff \in \mathrm{Hilb}_X$. Let $M \subseteq \Gamma_{\ast}(\sheaff)$ be the maximal graded submodule (over the extended Rees algebra $T$) with the property that the multiplication $t^{-1}: M \to M$ is surjective. Then $\widetilde{M}$ is the maximal thick Hilbert subsheaf of $\sheaff$.
	\end{proposition}
	\begin{proof}
		The natural homomorphism $\widetilde{M}(1) \to \widetilde{M}$ is the one induced by multiplication with $t^{-1}$ and hence surjective. So by Proposition \ref{proposition:pureCharHilbert} and exactness of the functor $\widetilde{(\rule{0.25cm}{0.4pt})}$, the sheaf $\widetilde{M}$ is thick. Hence, $\widetilde{M}$ is contained in the maximal thick Hilbert subsheaf $\sheafg \subseteq \sheaff$. For the other inclusion, consider the submodule $\Gamma_{\ast}(\sheafg) \subseteq \Gamma_{\ast}(\sheaff)$. Since $\sheafg$ is a thick Hilbert sheaf, we know that $t^{-1}: \Gamma(X, \sheafg(n+1)) \to \Gamma(X, \sheafg(n))$ is surjective for every $n \geq n_0$ for some $n_0 \in \N$. Hence, the submodule of $\Gamma_{\ast}(\sheaff)$ generated by $\Gamma_{\ast}(\sheafg)_{\geq n_0}$ has the property that multiplication with $t^{-1}$ is surjective. Hence, $\Gamma_{\ast}(\sheafg)_{\geq n_0} \subseteq M$ and this implies $\sheafg \subseteq \widetilde{M}$.
	\end{proof}
	
	With the additional assumption that the support is contained in $E$, we can give several more results about thick Hilbert sheaves. First, surjectivity of a homomorphism $\sheaff \to \sheafg$ between thick Hilbert sheaves with support in $E$ can be detected by the induced homomorphism $K_{\sheaff} \to K_{\sheafg}$.
	
	\begin{lemma}\label{lemma:surjectivityForPure}
		Let $\varphi: \sheaff \rightarrow \sheafg$ be a homomorphism of thick Hilbert sheaves with support in $E$. Suppose that the induced homomorphism $K_{\sheaff} \rightarrow K_{\sheafg}$ is surjective. Then $\varphi$ is surjective.
	\end{lemma}
	\begin{proof}
		Denote the image of $\varphi$ by $\sheafh$. Then $\sheafh$ is thick, because $\sheaff$ is thick. We have to show that $\sheafh = \sheafg$ or equivalently that $\sheafe = \sheafg / \sheafh$ is zero. The inclusion $\sheafh \subseteq \sheafg$ implies $K_{\sheafh} \subseteq K_{\sheafg}$. But the homomorphism $K_{\sheaff} \rightarrow K_{\sheafg}$ induced by $\varphi$ factors through $K_{\sheafh}$. Hence, we must have $K_{\sheafh} = K_{\sheafg}$. Now consider the following commutative diagram:
		\begin{equation*}
			\xymatrix{	0 \ar[r] & K_{\sheafh} \ar[r]^-{\cong} \ar[d] & K_{\sheafg} \ar[r] \ar[d] & K_{\sheafe} \ar[d] & \\
				0 \ar[r] & \sheafh(1) \ar[r] \ar[d] & \sheafg(1) \ar[r] \ar[d] & \sheafe(1) \ar[r] \ar[d] & 0 \\
				0 \ar[r] & \sheafh \ar[r] \ar[d] & \sheafg \ar[r] \ar[d] & \sheafe \ar[r] \ar[d] & 0 \\
				& 0 & 0 & 0. &}
		\end{equation*}
		The snake lemma together with the fact that $K_{\sheafh} \rightarrow K_{\sheafg}$ is an isomorphism implies that $K_{\sheafe} = 0$. Since $\Supp(\sheafe) \subseteq E$, Lemma \ref{lemma:sheafIsZero} then implies $\sheafe = 0$.
	\end{proof}
	
	Thick Hilbert sheaves with support in $E$ satisfy the ascending chain condition.

	\begin{proposition}
		Let $\sheaff \in \mathrm{Hilb}_X^E$. Then any ascending chain $\sheafg_1 \subseteq \sheafg_2 \subseteq \dots$ of thick subsheaves becomes stationary.
	\end{proposition}
	\begin{proof}
		The ascending chain $\sheafg_1 \subseteq \sheafg_2 \subseteq \dots$ induces an ascending chain 
		\begin{equation*}
			K_{\sheafg_1} \subseteq K_{\sheafg_2} \subseteq \dots
		\end{equation*}
		of subsheaves of $K_{\sheaff}$. Since $K_{\sheaff}$ is coherent, this chain becomes stationary, i.e. $K_{\sheafg_l} = K_{\sheafg_{l+1}}$ for all $l \geq l_0$. But then we already must have $\sheafg_{l+1} = \sheafg_l$ because of Lemma \ref{lemma:surjectivityForPure}.
	\end{proof}

	If $\sheaff$ is a coherent sheaf on a projective scheme $X$, then some $\sheaff(n)$ is generated by global sections, i.e. there is a surjective homomorphism of $\sheafo_X$-modules 
	\begin{equation*}
		\bigoplus_{i=1}^m \sheafo_X \longrightarrow \sheaff(n).
	\end{equation*}
	We want to prove a similar statement for thick Hilbert sheaves, where $\sheafu$ plays the role of $\sheafo_X$. The idea is to lift a surjective homomorphism
	\begin{equation*}
		\bigoplus_{i=1}^m \sheafo_E \longrightarrow K_{\sheaff}(n)
	\end{equation*}
	to a homomorphism $\bigoplus_{i=1}^m \sheafu \rightarrow \sheaff(n)$. This will then be surjective by Lemma \ref{lemma:surjectivityForPure}.

	\begin{lemma}\label{lemma:liftingToPure}
		Let $\sheaff$ be a thick Hilbert sheaf with support in $E$ and let $n \in \N$ be an integer such that $\Gamma(X, \sheaff(n+1)) \rightarrow \Gamma(X, \sheaff(n))$ is surjective. Let $s \in \Gamma(X, K_{\sheaff}(n))$ be a global section with the corresponding homomorphism $\sheafo_E \rightarrow K_{\sheaff}(n)$. Then there exists a homomorphism $\sheafu \rightarrow \sheaff(n)$ such that the following diagram commutes:
		\begin{equation*}
			\xymatrix{ \sheafo_E \ar[r] \ar[d] & K_{\sheaff}(n) \ar[d] \\
						\sheafu(1) \ar[r] \ar[d] & \sheaff(n+1) \ar[d] \\
						\sheafu \ar[r] & \sheaff(n)}
		\end{equation*}
	\end{lemma}

	\begin{proof}
		The homomorphism $\sheafo_E \rightarrow K_{\sheaff}(n)$ is induced by a homomorphism of graded $\gr(R)$-modules
		\begin{equation*}
			\gr(R) \longrightarrow \Gamma_{\ast}(K_{\sheaff}(n)), \quad 1 \longmapsto s.
		\end{equation*}
		We can extend this to a homomorphism of graded $S$-modules $U(1) \rightarrow \Gamma_{\ast}(\sheaff(n+1))$ in the following way: Set $s_1 = s$ and choose for every $k \geq 1$ a preimage $s_{k+1}$ of $s_k$ under $\Gamma(X, \sheaff(n+k+1)) \rightarrow \Gamma(X, \sheaff(n+k))$. Then a homomorphism with the desired properties is given by 
		\begin{equation*}
			U(1) \longrightarrow \sheaff(n+1), \quad [1]t^{k} \longmapsto s_k.
		\end{equation*}
	\end{proof}
	
	\begin{theorem}
		Let $\sheaff$ be a thick Hilbert sheaf with support in $E$. Then there exist integers $n, m \in \N$ and a surjective homomorphism of Hilbert sheaves
		\begin{equation*}
			\bigoplus_{i=1}^m \sheafu \longrightarrow \sheaff(n).
		\end{equation*}
		Furthermore, the kernel of this homomorphism is also thick.
	\end{theorem}
	\begin{proof}
		Let $n \in \N$ be an integer such that $\Gamma(X, \sheaff(l+1)) \rightarrow \Gamma(X, \sheaff(l))$ is surjective for every $l \geq n$ and such that $K_{\sheaff}(n)$ is generated by global sections. Then we get a surjective homomorphism of coherent $\sheafo_E$-modules
		\begin{equation*}
			\bigoplus_{i=1}^m \sheafo_E \longrightarrow K_{\sheaff}(n).
		\end{equation*}
		By Lemma \ref{lemma:liftingToPure}, we can lift this to a homomorphism 
		\begin{equation*}
			\bigoplus_{i=1}^m \sheafu(1) \longrightarrow \sheaff(n+1).
		\end{equation*}
		By Lemma \ref{lemma:surjectivityForPure}, this homomorphism is surjective. Tensoring with $\sheafo_X(-1)$ gives the desired homomorphism. The thickness of the kernel follows from the snake lemma applied to the usual diagram.
	\end{proof}

	\section{Thick Hilbert Sheaves and Filtered Modules}\label{subsection:ThickAndFiltered}
	
	In this section, we will argue that filtered modules and thick Hilbert sheaves are essentially the same. Recall that a filtered $R$-module $(M, \{M_n\})$ with the property that $\gr(M)$ is finitely generated, gives rise to the Hilbert sheaf $\sheafu(M)$. We also know that the category of filtered modules forms an exact category with the strict short exact sequences. The thick Hilbert sheaves also form an exact category. It is thus natural to ask whether these two categories are really the same. This is of course not true in the strong sense, because for an $\idm$-torsion module $M$, the sheaf $\sheafu(M)$ is equal to zero. The question is whether every thick Hilbert sheaf is isomorphic to one of the form $\sheafu(M)$ for some filtered $R$-module $M$. This is indeed the case as we will see in Theorem \ref{theorem:thickHilbertSheavesAndFilteredModules}. For technical reasons it is useful to relax the definition of a filtered module slightly.
	
	\begin{definition}\label{definition:filteredModNew}
		A filtered $R$-module is an $R$-module $M$ together with a decreasing chain of submodules $\{M_n\}_{n \in \Z}$, satisfying the following properties:
		\begin{enumerate}
			\item $\idm M_n \subseteq M_{n+1}$ for every $n \in \Z$.
			\item $\bigcup_{i \in \Z} M_n = M$.
			\item Some truncation of $\gr(M) = \bigoplus_{n \geq 0} M_n/M_{n+1}$ is a finitely generated graded $\gr(R)$-module.
		\end{enumerate}
	\end{definition}
	
	The last condition guarantees that $\sheafgr(M)$ is coherent on $E$, and hence $\sheafu(M)$ is a Hilbert sheaf. The main difference between Definition \ref{definition:filteredModNew} and Definition \ref{definition:filteredModOld} is condition (2), which replaces the stronger condition $M_n = M$ for all $n \ll 0$. For finitely generated modules, the two definitions agree. First, we prove the following lemma.
	
	\begin{lemma}\label{lemma:torsionQuotientsInFiltration}
		Let $M$ be an $R$-module and $\{M_n\}_{n \in \Z}$ a decreasing filtration of submodules of $M$. Assume that this filtration satisfies the following two conditions:
		\begin{enumerate}
			\item $\idm M_n \subseteq M_{n+1}$ for every $n \in \Z$.
			\item $\bigcup_{n \in \Z} M_n = M$.
		\end{enumerate}
		Then $M/M_n$ is $\idm$-torsion for every $n \in \Z$.
	\end{lemma}
	\begin{proof}
		In order to show that $M/M_n$ is $\idm$-torsion, we have to show that for every $u \in M$ and every $n \in \Z$ there exists $k \in \N$, such that $\idm^k u \subseteq M_n$. Let $u \in M$ and $n \in \Z$ be fixed. Because of the second property, there exists $l \in \Z$ such that $u \in M_l$. Now let $k = \max(n-l, 0)$. Then because of the first property, we have $\idm^k u \subseteq M_n$ and we are done.
	\end{proof}
	
	As before, we associate to a filtered $R$-module $M$ the graded $S$-module $U(M) = \bigoplus_{n \geq 0} M/M_n$. In terms of the image of the functor $\sheafu(\rule{0.25cm}{0.4pt})$, this more general definition of filtered modules gives nothing new.
	\begin{lemma}\label{lemma:oldFilteredModule}
		Let $(M, \{M_n\})$ be a filtered module and let $N = M_k$ for some $k \in \Z$. Let $(N, \{N_n\})$ be the filtered module with
		\begin{equation*}
			N_n = \begin{cases}
				N, \quad n \leq k \\
				M_n, \quad n > k.
			\end{cases}
		\end{equation*}
		Then $\sheafu(N) \cong \sheafu(M)$.
	\end{lemma}
	\begin{proof}
		The inclusion $N \subseteq M$ defines a filtered morphism and a corresponding injective homomorphism of graded $S$-modules $U(N) \rightarrow U(M)$ fitting into the short exact sequence
		\begin{equation*}
			0 \longto \bigoplus_{n \geq 0} N/N_n \longto \bigoplus_{n \geq 0} M/M_n \longto \bigoplus_{n \geq 0} M/N \longto 0.
		\end{equation*}
		Since $M/N$ is $\idm$-torsion, the graded $S$-module $\bigoplus_{n \geq 0} M/N$ is $S_+$-torsion and hence the corresponding quasi-coherent $\sheafo_X$-module is $0$. Hence, the induced homomorphism of Hilbert sheaves $\sheafu(N) \rightarrow \sheafu(M)$ is an isomorphism.
	\end{proof}
	
	We want to associate to a thick Hilbert sheaf $\sheaff$ a filtered $R$-module $(M, \{M_n\})$ with the property that $\sheaff = \sheafu(M)$.
	
	\begin{definition}\label{definition:filteredModuleOfHilbertSheaf}
		Let $\sheaff$ be a Hilbert sheaf with support in $E$. The \emph{filtered $R$-module associated to $\sheaff$} is defined as follows: The underlying $R$-module $M$ is defined to be the inverse limit of the inverse system
		\begin{equation*}
			\dots \longleftarrow \Gamma(X, \sheaff(n-1)) \longleftarrow \Gamma(X, \sheaff(n)) \longleftarrow \Gamma(X, \sheaff(n+1)) \longleftarrow \dots,
		\end{equation*}
		where the maps are the natural homomorphisms. Since $M$ is defined as an inverse limit, we have for every $n \in \Z$ a natural homomorphism $\varphi_n: M \rightarrow \Gamma(X, \sheaff(n))$ commuting with the natural homomorphisms, and we define the filtration on $M$ by setting
		\begin{equation*}
			M_n := \ker(\varphi_n).
		\end{equation*}
	\end{definition}
	
	\begin{example}
		Let $R$ be a regular local ring of dimension $\geq 2$. Then we know that 
		\begin{equation*}
			\Gamma(X, \sheafu(n)) = R/\idm^n
		\end{equation*}
		for every $n \geq 0$. Hence, in this case, the filtered module associated to $\sheafu$ is the $\idm$-adic completion $\hat{R}$ of $R$, and the filtration is given by the kernels of the natural maps $\hat{R} \rightarrow R/\idm^n$. Hence, the associated filtered $R$-module is $(\hat{R}, \{\hat{\idm}^n\})$. We see immediately that $\sheafu(\hat{R}) \cong \sheafu$, and also the associated graded rings coincide.
	\end{example}
	
	We now want to see that this really defines a filtered module in our sense.
	
	\begin{lemma}
		Let $\sheaff$ be a Hilbert sheaf with support in $E$. Then the filtered module associated to $\sheaff$ is a filtered module in the sense of Definition \ref{definition:filteredModNew}.
	\end{lemma}
	\begin{proof}
		It is clear that $M_{n+1} \subseteq M_n$, because of the commutativity of the following diagram
		\begin{equation*}
			\xymatrix{M \ar[r]^-{\varphi_n} \ar[rd]_-{\varphi_{n+1}} & \Gamma(X, \sheaff(n)) \\
				& \Gamma(X, \sheaff(n+1)). \ar[u]}
		\end{equation*}
		An element $u \in M$ is of the form $u = (\dots, u_{-1}, u_0, u_1, \dots)$ with $u_i \in \Gamma(X, \sheaff(i))$ and such that $u_i$ is the image of $u_{i+1}$ under the natural homomorphism. The homomorphism $\varphi_n$ is then just the projection on the $n$-th coordinate, i.e. $u \in M_n$ if and only if $u_n = 0$. Since $\sheaff$ is supported on $E$, for every $u \in M$ there exists an integer $k \in \Z$, such that $u_n = 0$ for every $n \leq k$. If $u_0 = 0$, we can take $k = 0$. Otherwise, there exists $k \in \N$ such that $u_0 \in \Gamma(X, \sheaff)$ maps to $0$ under the $k$-th iterate of the natural homomorphism. But then $u_{n} = 0$ for every $n \leq -k$. This shows that $M = \bigcup_n M_n$. Next, we want to show that $\idm M_n \subseteq M_{n+1}$. Let $u = (\dots, 0, u_{n+1}, u_{n+2}, \dots) \in M_n$. Multiplication in $M$ is done componentwise, so for $f \in \idm$ we have $fu = (\dots, 0, fu_{n+1}, fu_{n+2}, \dots)$. By definition of $M$ and $M_n$, we have $0 = u_n = \rho(u_{n+1})$, where $\rho$ denotes the natural homomorphism. But then $u_{n+1} \in \ker(\rho) = \Gamma(X, K_{\sheaff}(n))$, which is coherent on $E$, and hence is annihilated by $\idm S$. In particular, $\idm u_{n+1} = 0$. This shows that $fu \in M_{n+1}$ for every $f \in \idm$. We are left to show that $\sheafgr(M)$ is a coherent $\sheafo_X$-module. By definition of $M$, we have an injective homomorphism of graded $S$-modules
		\begin{equation*}
			U(M) = \bigoplus_{n \in \Z} M/M_n \longto \bigoplus_{n \in \Z} \Gamma(X, \sheaff(n)),
		\end{equation*}
		and hence $\sheafgr(M) = K_{\sheafu(M)}$ is a subsheaf of $K_{\sheaff}$ and hence coherent. This shows that $(M, \{ M_n \})$ is a filtered module.
	\end{proof}
	
	A Hilbert sheaf of the form $\sheafu(M)$ for some filtered $R$-module $M$ is always thick. Next, we want to see that for thick Hilbert sheaves $\sheaff$, we get a filtered module with $\sheafu(M) = \sheaff$.
	
	\begin{theorem}\label{theorem:thickHilbertSheavesAndFilteredModules}
		Let $\sheaff$ be a thick Hilbert sheaf with support in $E$ and let $M$ be the filtered module associated to $\sheaff$ according to Definition \ref{definition:filteredModuleOfHilbertSheaf}. Then $\sheafu(M) \cong \sheaff$.
	\end{theorem}
	\begin{proof}
		By definition of $M$ and its filtration $\{M_n\}$, we have an injective homomorphism of graded $S$-modules
		\begin{equation*}
			U(M) = \bigoplus_{i \in \Z} M/M_n \longto \bigoplus_{i \in \Z} \Gamma(X, \sheaff(n)).
		\end{equation*}
		If $\sheaff$ is thick, then the maps $\Gamma(X, \sheaff(n+1)) \to \Gamma(X, \sheaff(n))$ induced by the natural homomorphism are surjective for all $n \gg 0$, and hence the homomorphism $M/M_n \to \Gamma(X, \sheaff(n))$ is an isomorphism for $n \gg 0$. But then the induced homomorphism of quasi-coherent $\sheafo_X$-modules $\sheafu(M) \to \sheaff$ is an isomorphism.
	\end{proof}
	
	If $M$ is the filtered $R$-module associated to $\sheaff$ according to Definition \ref{definition:filteredModuleOfHilbertSheaf}, any filtered submodule of the form $M_k \subseteq M$ with $k \in \Z$ as in Lemma \ref{lemma:oldFilteredModule} defines a classical filtered $R$-module with the property $\sheafu(M_k) = \sheaff$. The only reason for introducing the new definition of a filtered module is to get rid of the choice of $k$.
	
	\begin{corollary}
		The functor $\sheafu(\rule{0.25cm}{0.4pt})$ from the category of filtered $R$-modules to the category of thick Hilbert sheaves with support in $E$ is essentially surjective.
	\end{corollary}

	The results of this section imply that it is not possible to get a unique Harder-Narasimhan filtration for thick Hilbert sheaves with support in $E$. The counterexample given in Example \ref{example:TheExample} also translates into a thick Hilbert sheaf with more than one maximal destabilizing thick subsheaf. 
	
	\section{The Torsion Pair}
	
	We have seen that every quasi-coherent $\sheafo_X$-module $\sheaff$ has a maximal thick subsheaf $\hat{\sheaff}$. It is a natural question to ask, what kind of $\sheafo_X$-modules can appear as quotients $\bar{\sheaff} = \sheaff / \hat{\sheaff}$. We will show in this section that in the case of Hilbert sheaves with support in $E$, $\bar{\sheaff}$ will always be coherent. In other words, we will establish the fact that thick Hilbert sheaves and coherent Hilbert sheaves form a torsion pair for the category $\mathrm{Hilb}_X^E$. The original definition of a torsion theory for abelian categories can be found in \cite{Dickson}.
	\begin{definition}
		Let $\mathcal{A}$ be an abelian category. A \emph{torsion theory} for $\mathcal{A}$ consists of a pair $(\mathcal{T}, \sheaff)$ of strictly full subcategories of $\mathcal{A}$ such that the following hold:
		\begin{enumerate}
			\item $\Hom(T, F) = 0$ for every $T \in \mathcal{T}$ and every $F \in \sheaff$.
			\item For each object $A \in \mathcal{A}$, there is a short exact sequence
			\begin{equation*}
				0 \longto T \longto A \longto F \longto 0
			\end{equation*} 
			with $T \in \mathcal{T}$ and $F \in \sheaff$, which is unique up to isomorphism of short exact sequences. $\mathcal{T}$ is called the \emph{torsion class} and $\sheaff$ the \emph{torsion-free class} of the torsion theory.
		\end{enumerate}
	\end{definition}
	For $\Hilb_X^E$, the thick Hilbert sheaves will be the torsion class and the coherent sheaves will be the torsion free class of this torsion pair. This means that every Hilbert sheaf $\sheaff \in \mathrm{Hilb}_X^E$ fits into a short exact sequence
	\begin{equation*}
		0 \longto \hat{\sheaff} \longto \sheaff \longto \bar{\sheaff} \longto 0
	\end{equation*}
	where $\hat{\sheaff}$ is thick and $\bar{\sheaff}$ is coherent. Furthermore, this exact sequence is unique up to isomorphism of short exact sequences. Clearly, the sheaf $\hat{\sheaff}$ in this sequence will be the maximal thick Hilbert subsheaf of $\sheaff$ from Corollary \ref{corollary:maxPureSubsheaf}. We have also already seen in Proposition \ref{proposition:pureChar} that $\Hom(\sheaff, \sheafg) = 0$, whenever $\sheaff$ is thick and $\sheafg$ is coherent, which is necessarily true for any torsion pair. The remaining thing to show is that the quotient $\bar{\sheaff} = \sheaff / \hat{\sheaff}$ of any Hilbert sheaf with support in $E$ by its maximal thick Hilbert subsheaf is indeed coherent. We will consider the inverse system 
	\begin{equation*}
		\{\sheaff(i)\} := \sheaff \leftarrow \sheaff(1) \leftarrow \sheaff(2) \leftarrow \dots
	\end{equation*}
	definded by the natural homomorphisms. We denote the inverse limit of this with $\mathfrak{L}(\sheaff)$, i.e.
	\begin{equation*}
		\mathfrak{L}(\sheaff) := \varprojlim \{\sheaff(i)\} = \varprojlim (\sheaff \longleftarrow \sheaff(1) \longleftarrow \sheaff(2) \longleftarrow \dots).
	\end{equation*}
	This defines an endofunctor of the category $\mathrm{QCoh}_X$. A homomorphism of quasi-coherent sheaves ${\sheaff \rightarrow \sheafg}$ defines a homomorphism of inverse systems $\{\sheaff(i)\} \rightarrow \{\sheafg(i)\}$, and hence a homomorphism $\mathfrak{L}(\sheaff) \rightarrow \mathfrak{L}(\sheafg)$. Furthermore, this functor is left-exact, so if
	\begin{equation*}
		0 \longto \sheaff \longto \sheafg \longto \sheafh \longto 0
	\end{equation*}
	is a short exact sequence of quasi-coherent $\sheafo_X$-modules, then the corresponding sequence of inverse systems
	\begin{equation*}
		0 \longto \{\sheaff(i)\} \longto \{\sheafg(i)\} \longto \{\sheafh(i)\} \longto 0
	\end{equation*}
	is also exact. Taking inverse limits gives a left-exact sequence
	\begin{equation*}
		0 \longto \mathfrak{L}(\sheaff) \longto \mathfrak{L}(\sheafg) \longto \mathfrak{L}(\sheafh).
	\end{equation*} 

	Beyond that, we note that inverse limits commute with taking global sections, so we have the equality
	\begin{equation*}
		\Gamma(X, \mathfrak{L}(\sheaff)) = \varprojlim \bigl ( \Gamma(X, \sheaff) \longleftarrow \Gamma(X, \sheaff(1)) \longleftarrow \Gamma(X, \sheaff(2)) \longleftarrow \dots \bigr ).
	\end{equation*}
	For any quasi-coherent $\sheaff$, we have a natural isomorphism $\mathfrak{L}(\sheaff(1)) \rightarrow \mathfrak{L}(\sheaff)$, which is induced by the homomorphism of inverse systems
	\begin{equation*}
		\xymatrix{ \sheaff(1) \ar[d] & \sheaff(2) \ar[d] \ar[l] & \sheaff(3) \ar[d] \ar[l] & \sheaff(4) \ar[d] \ar[l] & \dots \ar[d] \ar[l] \\
					\sheaff & \sheaff(1) \ar[l] & \sheaff(2) \ar[l] & \sheaff(3) \ar[l] & \dots \ . \ar[l]}
	\end{equation*}
	A little bit less clear is, whether $\mathfrak{L}(\sheaff)(1) = \mathfrak{L}(\sheaff(1))$. There is a natural homomorphism $\mathfrak{L}(\sheaff)(1) \rightarrow \mathfrak{L}(\sheaff(1))$, by tensoring the natural homomorphisms $\mathfrak{L}(\sheaff) \rightarrow \sheaff(n)$ with $\sheafo_X(1)$. This natural homomorphism is indeed an isomorphism.
	
	\begin{lemma}\label{lemma:isomorphism}
		The natural homomorphism $\mathfrak{L}(\sheaff)(1) \rightarrow \mathfrak{L}(\sheaff(1))$ is an isomorphism.
	\end{lemma}
	\begin{proof}
		This follows from the following more general fact: If $X$ is a scheme, 
		\begin{equation*}
			\{\sheaff_i\} = \xymatrix{\sheaff_0 & \sheaff_1 \ar[l]_-{\varphi_1} & \dots \ar[l]_-{\varphi_2}} 
		\end{equation*}
		an inverse system of quasi-coherent $\sheafo_X$-modules and $\sheafl$ an invertible sheaf on $X$, then the natural homomorphism
		\begin{equation*}
			\varprojlim \{\sheaff_i\} \otimes_{\sheafo_X} \sheafl \longto \varprojlim \{\sheaff_i \otimes_{\sheafo_X} \sheafl \}
		\end{equation*}
		is an isomorphism. We prove this more general statement. The lemma then follows by taking $\{\sheaff_i\} = \{\sheaff(i)\}$ and $\sheafl = \sheafo_X(1)$. The general statement is true because being an isomorphism is a local property. Hence, it is enough to consider open subsets $U \subseteq X$ such that $\sheafl|_U \cong \sheafo_X|_U$. But for the structure sheaf, the homomorphism
		\begin{equation*}
			\varprojlim \{\sheaff_i\}|_U \otimes_{\sheafo_X|_U} \sheafo_X|_U \longto \varprojlim \{ \sheaff_i|_U \otimes_{\sheafo_X|_U} \sheafo_X|_U \}
		\end{equation*}
		is clearly an isomorphism.
	\end{proof}
	
	Concatenating this natural isomorphism $\mathfrak{L}(\sheaff)(1) \to \mathfrak{L}(\sheaff(1))$ with the natural isomorphism $\mathfrak{L}(\sheaff(1)) \to \mathfrak{L}(\sheaff)$, we get an isomorphism $\mathfrak{L}(\sheaff)(1) \to \mathfrak{L}(\sheaff)$. This isomorphism is actually the natural homomorphism for $\mathfrak{L}(\sheaff)$.
	
	\begin{proposition}\label{proposition:limNatHomIsIsom}
		For any quasi-coherent $\sheafo_X$-module $\sheaff$, the natural homomorphism $\mathfrak{L}(\sheaff)(1) \to \mathfrak{L}(\sheaff)$ is an isomorphism.
	\end{proposition}

	\begin{proof}
		It is enough to see that the isomorphism of Lemma \ref{lemma:isomorphism} concatenated with the isomorphism $\mathfrak{L}(\sheaff(1)) \to \mathfrak{L}(\sheaff)$ is equal to the natural homomorphism. On an affine open subset $U = D_+(xt)$, these isomorphisms are given by
		\begin{equation*}
			(s_0, s_1, \dots) \otimes xt \longmapsto (s_0 \otimes xt, s_1 \otimes xt, \dots) \longmapsto (xs_0, xs_1, \dots) = x (s_0, s_1, \dots),
		\end{equation*}
		which is indeed the natural homomorphism.
	\end{proof}
	
	Next, we want to relate $\mathfrak{L}(\hat{\sheaff})$ and $\mathfrak{L}(\sheaff)$.

	\begin{lemma}\label{lemma:globalLimIsom}
		Let $\sheaff \in \mathrm{Hilb}_X$ be a Hilbert sheaf and $\hat{\sheaff}$ its maximal thick Hilbert subsheaf. Then we have the following equality of $R$-modules
		\begin{equation*}
			\Gamma(X, \mathfrak{L}(\hat{\sheaff})) = \Gamma(X, \mathfrak{L}(\sheaff)).
		\end{equation*}
	\end{lemma}
	\begin{proof}
		The inclusion $\Gamma(X, \mathfrak{L}(\hat{\sheaff})) \subseteq \Gamma(X, \mathfrak{L}(\sheaff))$ follows because the global section functor and the inverse limit are both left-exact. We have to show that this inclusion is an equality. Let 
		\begin{equation*}
			(s_0, s_1, \dots) \in \Gamma(X, \mathfrak{L}(\sheaff)) = \varprojlim \bigl ( \Gamma(X, \sheaff) \longleftarrow \Gamma(X, \sheaff(1)) \longleftarrow \dots \bigr).
		\end{equation*} 
		Consider the graded submodule $H = \langle s_i \ | \ i \in \N \rangle \subseteq \Gamma_{\ast}(\sheaff)$. This has the property that multiplication with $t^{-1}$ is surjective because each generator has a preimage. Hence, $\widetilde{H}$ is thick and therefore $\widetilde{H} \subseteq \hat{\sheaff}$. But then each of the global sections ${s_i \in \Gamma(X, \widetilde{H}(i))}$ is also a global section of $\hat{\sheaff}(i)$ and hence 
		\begin{equation*}
			(s_0, s_1, \dots) \in \varprojlim \bigl ( \Gamma(X, \hat{\sheaff}) \longleftarrow \Gamma(X, \hat{\sheaff}(1)) \longleftarrow \dots \bigr ) = \Gamma(X, \mathfrak{L}(\hat{\sheaff})).
		\end{equation*}
	\end{proof}

	\begin{corollary}\label{corollary:limIsom}
		For any $\sheaff \in \mathrm{Hilb}_X$, the natural homomorphism 
		\begin{equation*}
			\mathfrak{L}(\hat{\sheaff}) \longto \mathfrak{L}(\sheaff)
		\end{equation*}
		is an isomorphism, where $\hat{\sheaff}$ denotes the maximal thick Hilbert subsheaf of $\sheaff$.
	\end{corollary}
	\begin{proof}
		Consider the following commutative diagram, where the horizontal arrows are induced by the natural homomorphisms of $\mathfrak{L}(\sheaff)$ and $\mathfrak{L}(\hat{\sheaff})$ respectively.
		\begin{equation*}
			\xymatrix{ 	\Gamma(X, \mathfrak{L}(\sheaff)) & \Gamma(X, \mathfrak{L}(\sheaff)(1)) \ar[l] \\
						\Gamma(X, \mathfrak{L}(\hat{\sheaff})) \ar[u] & \Gamma(X, \mathfrak{L}(\hat{\sheaff})(1)). \ar[u] \ar[l]}
		\end{equation*}
		The left vertical arrow is an isomorphism by Lemma \ref{lemma:globalLimIsom}, and the horizontal arrows are isomorphisms by Proposition \ref{proposition:limNatHomIsIsom}. Hence, the right vertical arrow must also be an isomorphism. Inductively, it follows that 
		\begin{equation*}
			\Gamma(X, \mathfrak{L}(\hat{\sheaff})(n)) = \Gamma(X, \mathfrak{L}(\sheaff)(n))
		\end{equation*}
		for every $n \in \Z$. This shows the assertion.
	\end{proof}

	If $\sheaff$ is a Hilbert sheaf, we can apply the functor $\mathfrak{L}$ to the exact sequence
	\begin{equation*}
		0 \longto \hat{\sheaff} \longto \sheaff \longto \bar{\sheaff} \longto 0
	\end{equation*}
	and get a long exact sequence
	\begin{equation*}
		\xymatrix{	0 \ar[r] & \mathfrak{L}(\hat{\sheaff}) \ar[r] & \mathfrak{L}(\sheaff) \ar[r] & \mathfrak{L}(\bar{\sheaff}) \ar[d] \\
					& \dots & \varprojlim^1\{\sheaff(i)\} \ar[l] & \varprojlim^1\{\hat{\sheaff}(i)\}. \ar[l]}
	\end{equation*}
	The homomorphism $\mathfrak{L}(\hat{\sheaff}) \to \mathfrak{L}(\sheaff)$ is an isomorphism by Corollary \ref{corollary:limIsom}. Furthermore, the inverse system $\{\hat{\sheaff}(i)\}$ is surjective, because $\hat{\sheaff}$ is a thick Hilbert sheaf and we can apply \cite[Corollary 4.3]{DeRham} to see that $\varprojlim^1\{\hat{\sheaff}(i)\} = 0$. Hence, we get the following lemma:
	\begin{lemma}\label{lemma:limBarZero}
		Let $\sheaff \in \mathrm{Hilb}_X$, $\hat{\sheaff}$ its maximal thick Hilbert subsheaf and $\bar{\sheaff}$ the quotient $\sheaff / \hat{\sheaff}$. Then 
		\begin{equation*}
			\mathfrak{L}(\bar{\sheaff}) = 0.
		\end{equation*}
	\end{lemma}

	What is left to show now is that the Hilbert sheaves $\sheaff$ satisfying $\mathfrak{L}(\sheaff) = 0$ are exactly the coherent ones. The following example shows that this is not true in general.
	
	\begin{example}
		Let $R = k[x,y]_{(x,y)}$ be the polynomial ring localized at the maximal ideal $\idm = (x,y)$, and let $\hat{R} = k[[x,y]]$ be the power series ring, which is the $\idm$-adic completion of $R$. Let $X$ be the blow-up of $R$ at $\idm$, and consider the quasi-coherent $\sheafo_X$-module 
		\begin{equation*}
			\sheaff = \widetilde{\bigoplus_{n \in \Z} \hat{\idm}^n}.
		\end{equation*}
		defined by $\hat{R}$. Then $\sheaff$ is a Hilbert sheaf because $\gr(\hat{R}) = \gr(R)$, and $\sheaff$ satisfies $\mathfrak{L}(\sheaff) = 0$ because $\bigcap_{n \in \N} \hat{\idm}^n = 0$. But $\sheaff$ is not coherent because none of the $\hat{\idm}^n$ is a finitely generated $R$-module. 
	\end{example}

	The Hilbert sheaves $\sheaff$ with $\hat{\sheaff} = 0$ are exactly those with the property $\mathfrak{L}(\sheaff) = 0$.
	
	\begin{theorem}\label{theorem:charMaxThickIsZero}
		Let $\sheaff$ be a Hilbert sheaf and $\hat{\sheaff}$ its maximal thick Hilbert subsheaf. Then the following conditions are equivalent:
		\begin{enumerate}
			\item $\hat{\sheaff} = 0$.
			\item $\Gamma(X, \mathfrak{L}(\sheaff)) = 0$.
			\item $\mathfrak{L}(\sheaff) = 0$.
		\end{enumerate}
	\end{theorem} 
	\begin{proof}
		The implication (1) $\Rightarrow$ (2) is Lemma \ref{lemma:maxPureCohZero}. Condition (2) implies (3) and (4) by Lemma \ref{lemma:globalLimIsom} and Corollary \ref{corollary:limIsom}. Furthermore, (3) and (4) are equivalent by Proposition \ref{proposition:limNatHomIsIsom} and using that a quasi-coherent $\sheafo_X$-module $\sheafg$ with the property that $\Gamma(X, \sheafg(n)) = 0$ for every $n \in \Z$ is already zero.
		
		Next, we show the implication (3) $\Rightarrow$ (2). Assume that $\hat{\sheaff} \neq 0$. Then because of the isomorphism $\Gamma(X, \mathfrak{L}(\hat{\sheaff})) \cong \Gamma(X, \mathfrak{L}(\sheaff))$ of Lemma \ref{lemma:globalLimIsom}, it is enough to see that $\Gamma(X, \mathfrak{L}(\sheaff)) \neq 0$ if $\sheaff$ is thick and non-zero. In this case, we can find $n_0 \in \N$ such that $\Gamma(X, \sheaff(n_0)) \neq 0$ and such that the maps ${\Gamma(X, \sheaff(n+1)) \to \Gamma(X, \sheaff(n))}$ are surjective for every $n \geq n_0$. But then we can choose some $0 \neq s_{n_0} \in \Gamma(X, \sheaff(n_0))$, and successively choose preimages under the homomorphisms $\Gamma(X, \sheaff(n+1)) \to \Gamma(X, \sheaff(n))$ for $n \geq n_0$ to get a non-zero element in $\Gamma(X, \mathfrak{L}(\sheaff))$.
	\end{proof}
	
	This gives us a torsion theory which is valid for all Hilbert sheaves. 
	
	\begin{theorem}\label{theorem:torsionTheoryForAllHilbertSheaves}
		The thick Hilbert sheaves are the torsion class of a torsion theory for the category $\Hilb_X$. The torsion-free class of this torsion theory consists of all Hilbert sheaves $\sheafg$ with the property that $\mathfrak{L}(\sheafg) = 0$.	
	\end{theorem}
	\begin{proof}
		Every Hilbert sheaf $\sheaff$ has a unique maximal thick Hilbert subsheaf $\hat{\sheaff}$, and the quotient $\bar{\sheaff} = \sheaff / \hat{\sheaff}$ satisfies $\mathfrak{L}(\bar{\sheaff}) = 0$ by Lemma \ref{lemma:limBarZero}. It is left to show that $\Hom(\sheaff, \sheafg) = 0$ for every thick Hilbert sheaf $\sheaff$ and every $\sheafg$ with $\mathfrak{L}(\bar{\sheaff}) = 0$. If $\varphi: \sheaff \to \sheafg$ is such a homomorphism, then $\im(\varphi) = \sheafh \subseteq \sheafg$ is a thick Hilbert sheaf. By left-exactness of the functor $\mathfrak{L}(\rule{0.25cm}{0.4pt})$, we get that $\mathfrak{L}(\sheafh) \subseteq \mathfrak{L}(\sheafg) = 0$. But since $\sheafh$ is thick, this already implies $\sheafh = 0$ by Theorem \ref{theorem:charMaxThickIsZero}.
	\end{proof}

	By specializing to the category of Hilbert sheaves with support in $E$, the Hilbert sheaves for which $\mathfrak{L}(\rule{0.25cm}{0.4pt})$ vanishes become exactly the coherent Hilbert sheaves.

	\begin{theorem}\label{theorem:charCoherent}
		Let $\sheaff$ be a Hilbert sheaf with support in $E$ and $\hat{\sheaff}$ its maximal thick Hilbert subsheaf. Then the following conditions are equivalent:
		\begin{enumerate}
			\item $\sheaff$ is coherent.
			\item $\hat{\sheaff} = 0$.
			\item $\Gamma(X, \mathfrak{L}(\sheaff)) = 0$.
			\item $\mathfrak{L}(\sheaff) = 0$.
		\end{enumerate}
	\end{theorem} 
	\begin{proof}
		The equivalences of (2), (3), and (4) are true for all Hilbert sheaves by Theorem \ref{theorem:charMaxThickIsZero}.	The implication (1) $\Rightarrow$ (2) is Lemma \ref{lemma:maxPureCohZero}, which also holds for all Hilbert sheaves.
		
		Now we show that (4) implies (1). Suppose $\sheaff$ is not coherent. By Lemma \ref{coherentSubsheaf}, we can find a coherent subsheaf $\sheafe \subseteq \sheaff$ such that the homomorphism $Q_{\sheafe} \to Q_{\sheaff}$ is surjective. Hence, the quotient $\sheafh = \sheaff / \sheafe$ is non-zero and thick. We apply the functor $\mathfrak{L}$ to the short exact sequence
		\begin{equation*}
			0 \longto \sheafe \longto \sheaff \longto \sheafh \longto 0
		\end{equation*}
		to get an exact sequence
		\begin{equation*}
			0 \longto \mathfrak{L}(\sheafe) \longto \mathfrak{L}(\sheaff) \longto \mathfrak{L}(\sheafh) \longto {\varprojlim}^1 \{\sheafe(i)\}.
		\end{equation*}
		Since $\sheafe$ is coherent with support in $E$, there exists $n \in \N$ such that the natural homomorphism $\sheafe(n) \to \sheafe$ is zero by Lemma \ref{lemma:coherentSupportInE}. This implies that the inverse system $\{\sheafe(i)\}$ satisfies the Mittag-Leffler condition, and thus ${\varprojlim}^1 \{\sheafe(i)\} = 0$. Hence, $\mathfrak{L}(\sheaff) \to \mathfrak{L}(\sheafh)$ is surjective (it is also injective). Since $\sheafh$ is thick and non-zero, $\mathfrak{L}(\sheafh) \neq 0$, and so is $\mathfrak{L}(\sheaff)$.
	\end{proof}

	\begin{corollary}\label{corollary:TorsionTheory}
		The classes of thick Hilbert sheaves and of coherent Hilbert sheaves form a torsion pair for the category $\mathrm{Hilb}_X^E$.
	\end{corollary}
	\begin{proof}
		This follows directly from Lemma \ref{lemma:limBarZero} and Theorem \ref{theorem:charCoherent}.
	\end{proof}

	At least for Hilbert sheaves with support in $E$, we get that the maximal thick Hilbert subsheaf agrees with the maximal thick subsheaf.
	
	\begin{proposition}
		Let $\sheaff$ be a Hilbert sheaf with support in $E$. Then the maximal thick subsheaf $\hat{\sheaff}$ is a Hilbert sheaf.
	\end{proposition}
	\begin{proof}
		By Corollary \ref{corollary:TorsionTheory} we have a short exact sequence
		\begin{equation*}
			0 \longto \sheafg \longto \sheaff \longto \bar{\sheaff} \longto 0,
		\end{equation*}
		where $\sheafg$ is the maximal thick Hilbert subsheaf of $\sheaff$, and $\bar{\sheaff}$ is coherent. It is clear that $\sheafg \subseteq \hat{\sheaff}$ because $\sheafg$ is thick. Now the restriction of the homomorphism $\sheaff \to \bar{\sheaff}$ to $\hat{\sheaff}$ is zero because $\hat{\sheaff}$ is thick and $\bar{\sheaff}$ is coherent. But then $\hat{\sheaff}$ is contained in the kernel of this homomorphism, which is $\sheafg$.
	\end{proof}

	We can use the torsion pair property to get a better understanding of the functors $\hat{(\rule{0.25cm}{0.4pt})}$ and $\bar{(\rule{0.25cm}{0.4pt})}$.
	
	\begin{lemma}\label{lemma:hatOfEpiIsEpi}
		Let $\varphi: \sheaff \to \sheafg$ be a surjective homomorphism of Hilbert sheaves with support in $E$. Then the map $\hat{\varphi}: \hat{\sheaff} \to \hat{\sheafg}$ is also surjective.
	\end{lemma}
	\begin{proof}
		Consider the following commutative diagram.
		\begin{equation*}
			\xymatrix{	0 \ar[r] & \ker(\hat{\varphi}) \ar[r] \ar[d] & \ker(\varphi) \ar[r] \ar[d] & \ker(\bar{\varphi}) \ar[d] & \\
				0 \ar[r] & \hat{\sheaff} \ar[r] \ar[d]^-{\hat{\varphi}} & \sheaff \ar[r] \ar[d]^-{\varphi} & \bar{\sheaff} \ar[r] \ar[d]^-{\bar{\varphi}} & 0 \\
				0 \ar[r] & \hat{\sheafg} \ar[r] \ar[d] & \sheafg \ar[r] \ar[d] & \bar{\sheafg} \ar[r] \ar[d] & 0 \\
				& \coker(\hat{\varphi}) \ar[r] & 0 \ar[r] & 0 \ar[r] & 0}
		\end{equation*}
		The snake lemma gives a surjective connecting homomorphism $\ker(\bar{\varphi}) \rightarrow \coker(\hat{\varphi})$. But $\ker(\bar{\varphi})$ is coherent and hence $\coker(\hat{\varphi})$ is also coherent. On the other hand, $\coker(\hat{\varphi})$ is thick because it is a quotient of the thick Hilbert sheaf $\hat{\sheafg}$. But then $\coker(\hat{\varphi})$ is thick and coherent, so it is $0$.
	\end{proof}

	\begin{corollary}\label{corollary:maxPureExactness}
		Let
		\begin{equation*}
			0 \longto \sheaff \longto \sheafg \longto \sheafh \longto 0
		\end{equation*}
		be a short exact sequence of Hilbert sheaves with support in $E$. Then the corresponding complex
		\begin{equation*}
			0 \longto \hat{\sheaff} \longto \hat{\sheafg} \longto \hat{\sheafh} \longto 0
		\end{equation*}
		is exact at $\hat{\sheaff}$ and at $\hat{\sheafh}$.
	\end{corollary}
	\begin{proof}
		The homomorphism $\hat{\sheaff} \to \hat{\sheafg}$ is injective because it is the restriction of the injective homomorphism $\sheaff \to \sheafg$ to $\hat{\sheaff}$. The surjectivity of $\hat{\sheafg} \to \hat{\sheafh}$ is Lemma \ref{lemma:hatOfEpiIsEpi}.
	\end{proof}

	\begin{remark}
		The torsion theory given by thick and coherent Hilbert sheaves is not hereditary, i.e. the torsion functor $\hat{(\rule{0.25cm}{0.4pt})}$ is not left-exact.
	\end{remark}

	\begin{proposition}
		The functor $\bar{(\rule{0.25cm}{0.4pt})}$ is right-exact, i.e. for any short exact sequence
		\begin{equation*}
			0 \longto \sheaff \longto \sheafg \longto \sheafh \longto 0
		\end{equation*}
		of Hilbert sheaves with support in $E$, the sequence
		\begin{equation*}
			\bar{\sheaff} \longto \bar{\sheafg} \longto \bar{\sheafh} \longto 0
		\end{equation*} 
		is exact. Furthermore, the kernel of $\bar{\sheaff} \to \bar{\sheafg}$ is isomorphic to the homology of the sequence
		\begin{equation*}
			\hat{\sheaff} \longto \hat{\sheafg} \longto \hat{\sheafh}
		\end{equation*}
		in the middle. In particular, this homology is coherent.
	\end{proposition}
	\begin{proof}
		Consider the commutative diagram
		\begin{equation*}
			\xymatrix{	& & 0 \ar[d] & 0 \ar[d] & 0 \ar[d] & & \\
						\dots \ar[r] & 0 \ar[r] \ar[d] & \hat{\sheaff} \ar[r] \ar[d] & \hat{\sheafg} \ar[r] \ar[d] & \hat{\sheafh} \ar[r] \ar[d] & 0 \ar[d] \ar[r] & \dots \\
						\dots \ar[r] & 0 \ar[r] \ar[d] & \sheaff \ar[r] \ar[d] & \sheafg \ar[r] \ar[d] & \sheafh \ar[r] \ar[d] & 0 \ar[d] \ar[r] & \dots \\
						\dots \ar[r] & 0 \ar[r] & \bar{\sheaff} \ar[r] \ar[d] & \bar{\sheafg} \ar[r] \ar[d] & \bar{\sheafh} \ar[r] \ar[d] & 0 \ar[r] & \dots \\
						& & 0 & 0 & 0, & & }
		\end{equation*}
		which is a short exact sequence of chain complexes. (The columns are exact.) The assertion now follows from the corresponding long exact cohomology sequence and the fact that the middle row is exact. 
	\end{proof}

	We give an alternative description of the right-exact functor $\sheaff \mapsto \bar{\sheaff}$. The sheaves $\sheafo_E^{(n)}$ fit into an inverse system
	\begin{equation*}
		\sheafo_E^{(1)} \longleftarrow \sheafo_E^{(2)} \longleftarrow \sheafo_E^{(3)} \longleftarrow \dots.
	\end{equation*}
	On the level of graded $S$-modules, we have $\sheafo_E^{(n)} = \widetilde{S/\idm^n S}$ and the map $\sheafo_E^{(n)} \to \sheafo_E^{(n-1)}$ in the inverse system is given on the level of graded $S$-modules by the projection $S/\idm^n S \to S / \idm^{n-1} S$. The inverse system also reflects the chain of inclusions
	\begin{equation*}
		E = E^{(1)} \subset E^{(2)} \subset E^{(3)} \subset \dots \subset X
	\end{equation*}
	of the thickened exceptional fibers. For $\sheaff \in \Hilb_X^E$, we get an induced inverse system
	\begin{align*}
		\{\sheaff^{i}\} &:= \sheaff^{(1)} \longleftarrow \sheaff^{(2)} \longleftarrow \sheaff^{(3)} \longleftarrow \dots \\
						&:=\sheafo_E^{(1)} \otimes_{\sheafo_X} \sheaff \longleftarrow \sheafo_E^{(2)} \otimes_{\sheafo_X} \sheaff \longleftarrow \dots.
	\end{align*}
	By the same argument as in Lemma \ref{lemma:Q_FAsTensorProduct}, we have that $\sheaff^{(i)} = Q_{\sheaff}^{(i)}(i)$. The coherent part $\bar{\sheaff}$ of $\sheaff$ can be described as the inverse limit of this inverse system.
	
	\begin{proposition}
		Let $\sheaff$ be a Hilbert sheaf with support in $E$. Then
		\begin{equation*}
			\bar{\sheaff} \cong \varprojlim\{ \sheaff^{(i)} \}.
		\end{equation*}	
	\end{proposition}
	\begin{proof}
		Consider the short exact sequence
		\begin{equation*}
			0 \longto \hat{\sheaff} \longto \sheaff \longto \bar{\sheaff} \longto 0.
		\end{equation*}
		This gives a right exact sequence of inverse systems
		\begin{equation*}
			\{ \hat{\sheaff}^{(i)} \} \longto \{ \sheaff^{(i)} \} \longto \{ \bar{\sheaff}^{(i)} \} \longto 0.
		\end{equation*}
		But now Lemma \ref{lemma:vanishingTensorProduct} implies that $\hat{\sheaff}^{(i)} = \sheafo_E^{(n)} \otimes_{\sheafo_X} \sheaff = 0$ for every $i \in \N$ because $\sheaff$ is thick. Thus $\varprojlim \{ \hat{\sheaff}^{(i)} \} = 0$ and consequently
		\begin{equation*}
			\varprojlim\{  \sheaff^{(i)} \} = \varprojlim\{ \bar{\sheaff}^{(i)} \}.
		\end{equation*}
		It is left to show that $\varprojlim\{ \bar{\sheaff}^{(i)} \} = \bar{\sheaff}$. Now $\bar{\sheaff}$ is coherent with support on $E$ and hence it is coherent on $E^{(n)}$ for $n \gg 0$ by Lemma \ref{lemma:coherentWithSupp}. But then $\sheafo_E^{(n)} \otimes_{\sheafo_X} \bar{\sheaff} = \bar{\sheaff}$ for $n \gg 0$, so the inverse system $\{ \bar{\sheaff}^{(i)} \}$ becomes stationary and $\varprojlim \{ \bar{\sheaff}^{(i)} \} = \bar{\sheaff}$.
	\end{proof}

	\begin{example}\label{example:nonSplitTorsionPair}
		We want to give an example of a Hilbert sheaf $\sheaff$ for which the natural short exact sequence
		\begin{equation*}
			0 \longto \hat{\sheaff} \longto \sheaff \longto \bar{\sheaff} \longto 0
		\end{equation*}
		is not split, i.e. $\sheaff$ is not the direct sum of a thick and a coherent sheaf. In order to find such a Hilbert sheaf $\sheaff$, we fix a thick Hilbert sheaf $\sheafg$ and a coherent Hilbert sheaf $\sheafh$ and try to find a non-trivial extension in the category of quasi-coherent $\sheafo_X$-modules. Any such extension will then already be a Hilbert sheaf. If we choose $\sheafg = \sheafu(k)$ and $\sheafh = \sheafo_E(l)$, then the task is to compute $\Ext(\sheafo_E(l), \sheafu(k))$. If this is non-zero, we can find a Hilbert sheaf $\sheaff$ that fits into a short exact sequence
		\begin{equation*}
			0 \longto \sheafu(k) \longto \sheaff \longto \sheafo_E(l) \longto 0.
		\end{equation*}
		We consider the short exact sequence of quasi-coherent $\sheafo_X$-modules
		\begin{equation*}
			0 \longto \sheafo_X(l+1) \longto \sheafo_X(l) \longto \sheafo_E(l) \longto 0.
		\end{equation*}
		Applying $\Hom(\rule{0.25cm}{0.4pt}, \sheafu(k))$ we get the long exact sequence
		\begin{equation*}
			\xymatrix{0 \ar[r] & \Hom(\sheafo_E(l), \sheafu(k)) \ar[r] & \Hom(\sheafo_X(l), \sheafu(k)) \ar[d] \\
				\Ext(\sheafo_X(l), \sheafu(k)) \ar[d] & \Ext(\sheafo_E(l), \sheafu(k)) \ar[l] & \Hom(\sheafo_X(l+1), \sheafu(k)) \ar[l] \\
				\Ext(\sheafo_X(l+1), \sheafu(k)) \ar[r] & \dots }
		\end{equation*}
		Using the natural isomorphisms $\Hom(\sheafo_X(l), \sheafu(k)) \cong \Gamma(X, \sheafu(k-l))$ and $\Ext(\sheafo_X(l), \sheafu(k)) \cong H^1(X, \sheafu(k-l))$, we see that the long exact sequence is equivalent to the long exact sequence
		\begin{equation*}
			\xymatrix{	0 \ar[r] & \Gamma(X, \sheafo_E(k-l-1)) \ar[r] & \Gamma(X, \sheafu(k-l)) \ar[d] \\ 
				  	H^1(X, \sheafu(k-l)) \ar[d] & H^1(X, \sheafo_E(k-l-1)) \ar[l] & \Gamma(X, \sheafu(k-l-1)) \ar[l] \\ 
					H^1(X, \sheafu(k-l-1)) \ar[r] & \dots.}
		\end{equation*} 
		In particular, we get natural isomorphisms 
		\begin{equation*}
			\Hom_{\sheafo_X}(\sheafo_E(l), \sheafu(k)) \cong \Gamma(X, \sheafo_E(k-l-1)),
		\end{equation*} 
		and 
		\begin{equation*}
			\Ext(\sheafo_E(l), \sheafu(k)) \cong H^1(X, \sheafo_E(k-l-1)).
		\end{equation*}
		From this we can conclude that $\Ext(\sheafo_E(l), \sheafu(k)) = 0$ if and only if the homomorphism $\Gamma(X, \sheafu(l-k)) \to \Gamma(X, \sheafu(l-k-1))$ is surjective and the homomorphism $H^1(X, \sheafu(k-l)) \to H^1(X, \sheafu(k-l-1))$ is injective. If $R$ is $2$-dimensional and regular, then $H^1(X, \sheafo_E(k-l-1)) = 0$ for $k-l \geq 0$, but $H^1(X, \sheafo_E(-2)) \neq 0$. Hence, there must be a non-trivial extension of the form
		\begin{equation*}
			0 \longto \sheafu(-1) \longto \sheaff \longto \sheafo_E \longto 0.
		\end{equation*}
		The observation $\Ext(\sheafo_E, \sheafu(-1)) \cong H^1(X, \sheafo_E(-2)) \cong \Ext(\sheafo_E, \sheafo_E(-2))$ suggests that the non-trivial extension
		\begin{equation}\label{equation:nonTrivialExt}
			0 \longto \sheafo_E(-2) \longto \sheafo_E(-1) \oplus \sheafo_E(-1) \longto \sheafo_E \longto 0
		\end{equation}
		on $E = \proj^1$ can be lifted to an extension of $\sheafu(-1)$ by $\sheafo_E$. Indeed, if $(x,y)$ is a regular system of parameters for $R$ and we set
		\begin{equation*}
			M := \bigoplus_{n \geq 0} \bigl( (\idm^{n-1}/\idm^n) \oplus (\idm^{n-1}/\idm^n) \bigr) + (xt^n, yt^n) \subset U \oplus U,
		\end{equation*}
		then $\sheaff = \widetilde{M}$ fits into the short exact sequence
		\begin{equation*}
			0 \longto \sheafu(-1) \xlongrightarrow{\begin{pmatrix} xt \\ yt \end{pmatrix}} \sheaff \xlongrightarrow{\begin{pmatrix} yt, -xt \end{pmatrix}} \sheafo_E \longto 0.
		\end{equation*}
		The sequence induced on the kernels of the natural homomorphisms is then the non-trivial extension \ref{equation:nonTrivialExt}.
	\end{example}

	With the same reasoning as in Example \ref{example:nonSplitTorsionPair}, we get the following corollary.
	
	\begin{corollary}
		Let $R$ be a regular local ring of dimension $\geq 3$. Then $\Ext(\sheafo_E(l), \sheafu(k)) = 0$ for every $l,k \in \Z$.
	\end{corollary}
	\begin{proof}
		This follows by the same arguments as in Example \ref{example:nonSplitTorsionPair} using the fact that $H^1(X, \sheafo_{\proj^n}(l)) = 0$ for every $l \in \Z$ if $n \geq 2$.
	\end{proof}

	\begin{remark}
		For elements $f_1, \dots, f_r \in R$ we have seen in Proposition \ref{proposition:USyzAndSyzU} that $\sheafu(\Syz(f_1, \dots, f_r))$ is the maximal thick subsheaf of $\sheafu_{\Syz}(f_1, \dots, f_r)$. As a consequence, we see that $\sheafu_{\Syz}(f_1, \dots, f_r)$ is thick if and only if one of the equivalent conditions of Theorem \ref{theorem:USyzEqualsSyzU} holds.
	\end{remark}

	\section{Locally-$\sheafu$ Sheaves}
	
	\begin{definition}
		Let $\sheaff$ be a quasi-coherent sheaf on the blow-up $X$. Then $\sheaff$ is \emph{locally}-$\sheafu$, if there exists a finite open affine cover $X = \bigcup_{j=1}^l U_j$, such that $\sheaff|_{U_j} \cong \bigoplus_{i=1}^r \sheafu|_{U_j}$ for some $r \in \N$.
	\end{definition}
	
	It is an easy observation that every locally-$\sheafu$ sheaf is also a Hilbert sheaf with support in $E$. A first class of examples is given by the next lemma.
	
	\begin{lemma}
		Let $\sheaff$ be a locally free sheaf on $X$. Then the sheaf $\sheaff \otimes_{\sheafo_X} \sheafu$ is locally-$\sheafu$.
	\end{lemma}
	\begin{proof}
		Let $X = \bigcup U_j$ be a finite open affine cover such that for each $j$, we have an isomorphism $\sheaff|_{U_j} \cong \bigoplus_{i=1}^r \sheafo_X|_{U_j}$. Then for the tensor product we have
		\begin{equation*}
			(\sheaff \otimes_{\sheafo_X} \sheafu)|_{U_j} \cong \bigoplus_{i=1}^r \sheafu|_{U_j}.
		\end{equation*} 
	\end{proof}
	
	\begin{example}
		Let $0 \longto \sheaff \longto \sheafg \longto \sheafh \longto 0$ be a short exact sequence of locally free sheaves on $X$. Then we get a short exact sequence of locally-$\sheafu$ sheaves
		\begin{equation*}
			0 \longto \sheaff \otimes_{\sheafo_X} \sheafu \longto \sheafg \otimes_{\sheafo_X} \sheafu \longto \sheafh \otimes_{\sheafo_X} \sheafu \longto 0.
		\end{equation*}
		We can apply this in particular to sheaves coming from filtered syzygy modules. If $(f_1, \dots, f_r) \in R$ are elements such that the ideal $(f_1t^{d_1}, \dots, f_rt^{d_r}) \subseteq S$ is $S_+$-primary, then we get a short exact sequence of locally free $\sheafo_X$-modules
		\begin{equation*}
			0 \longto \sheafs(\Syz(f_1, \dots, f_r)) \longto \bigoplus_{i=1}^r \sheafo_X(-d_i) \longto \sheafo_X \longto 0.
		\end{equation*}
		Tensoring this sequence with $\sheafu$ we get that $\sheafu(\Syz(f_1, \dots, f_r))$ is locally-$\sheafu$.
	\end{example}
	
	The next theorem gives a nice characterization of locally-$\sheafu$ sheaves in terms of the kernel of the natural homomorphism $\sheaff(1) \to \sheaff$. Before we state the theorem, note that since $\sheafu = \bigcup_{k=1}^{\infty} \sheafo_E^{(k)}(-k+1) = \varinjlim \sheafo_E^{(k)}(-k+1)$, we have
	\begin{equation*}
		\Hom(\sheafu, \sheaff) = \varprojlim \Hom(\sheafo_E^{(k)}(-k+1), \sheaff)
	\end{equation*}
	for any quasi-coherent $\sheafo_X$-module $\sheaff$. Thus, in order to give a homomorphism $\sheafu \to \sheaff$ into any quasi-coherent $\sheafo_X$-module $\sheaff$, we can give one for each $\sheafo_E^{(k)}(-k+1)$ such that every square
	\begin{equation*}
		\xymatrix{\sheafo_E^{(k-1)}(-k+2) \ar[r] \ar[d] & \sheaff \ar[d]^-{\mathrm{id}} \\
			\sheafo_E^{(k)}(-k+1) \ar[r] & \sheaff }
	\end{equation*}
	commutes. 
	
	\begin{theorem}\label{theorem:charLocallyU}
		Let $\sheaff$ be a Hilbert sheaf with support in $E$.Then the following are equivalent:
		\begin{enumerate}
			\item $\sheaff$ is locally-$\sheafu$.
			\item $\sheaff$ is thick and $K_{\sheaff}^{(n)}$ is locally free on $E^{(n)}$ for every $n \geq 1$.
			\item $\sheaff$ is thick and $K_{\sheaff}^{(1)}$ is locally free on $E$.
		\end{enumerate}
	\end{theorem}
	\begin{proof}
		Let $\sheaff$ be locally-$\sheafu$, i.e. there is covering $X = \bigcup_{j=1}^l U_j$ of $X$ by open subsets $U_j$, such that $\sheaff|_{U_j} \cong \bigoplus_{i=1}^r \sheafu|_{U_j}$ for some $r \in \N$. Over each $U_j$, we get a commutative diagram
		\begin{equation*}
			\xymatrix{ \sheaff(1)|_{U_j} \ar[r]^-{\cong} \ar[d] & \bigoplus_{i=1}^r \sheafu(1)|_{U_j} \ar[d] \\
						\sheaff|_{U_j} \ar[r]^-{\cong} & \bigoplus_{i=1}^r \sheafu|_{U_j}}
		\end{equation*}
		where the vertical arrows are the natural homomorphisms of $\sheaff$ and $\sheafu$ respectively. By the characterization of pure Hilbert sheaves in Proposition \ref{proposition:pureCharHilbert}, the natural homomorphism is surjective for the direct sum of $\sheafu$. But then also the natural homomorphism $\sheaff(1)|_{U_j} \to \sheaff|_{U_j}$ is surjective for every $U_j$. Hence, the natural homomorphism $\sheaff(1) \to \sheaff$ is surjective and so $\sheaff$ is thick. Furthermore, if $\sheaff$ is locally-$\sheafu$, then $K_{\sheaff}^{(n)}$ is locally isomorphic to $\bigoplus_{i=1}^r \sheafo_E^{(n)}$ because $K_{\sheafu}^{(n)} = \sheafo_E^{(n)}$. Thus, $K_{\sheaff}^{(n)}$ is locally free on $E^{(n)}$ for every $n \geq 1$. The implication (2) $\Rightarrow$ (3) is trivial. We are left to show that (3) implies (1). Suppose that $\sheaff$ is thick and let $X = \bigcup U_j$ be an open affine cover such that $K_{\sheaff}^{(1)}|_{U_j} \cong \bigoplus_{i=1}^r \sheafo_E|_{U_j}$. Let $\idm = (x_1, \dots, x_k)$ be a generating set of $\idm$. Then the open sets $D_+(x_mt)$ cover $X$ and by intersecting each $U_j$, we get a refinement $X = \bigcup_{j,m}U_{j,m}$ with
		\begin{equation*}
			U_{j,m} = U_j \cap D_+(x_mt).
		\end{equation*}
		This refined cover then has the following properties:
		\begin{enumerate}
			\item We still have $K_{\sheaff}^{(1)}|_{U_{j,m}} \cong \bigoplus_{i=1}^r \sheafo_E|_{U_{j,m}}$.
			\item We have $\sheafo_X(1)|_{U_{j,m}} \cong \sheafo_X|_{U_{j,m}}$. The isomorphism is given by multiplication with $\frac{1}{x_mt}$.
			\item Using the isomorphism in (2) to identify $\sheaff(1)$ with $\sheaff$ over $U_{j,m}$, the natural homomorphism $\sheaff(1) \to \sheaff$ is given by multiplication with $x_m$.
		\end{enumerate}
		The following diagram describes the setting over $U_{j,m}$:
		\begin{equation*}
			\xymatrix{ 	0 \ar[d] & 0 \ar[d] \\
				\bigoplus_{i=1}^r \sheafo_E(-1)|_{U_{j,m}} \ar[r]^-{\cong} \ar[d] & K_{\sheaff}^{(1)}(-1)|_{U_{j,m}} \ar[d] \\
				\bigoplus_{i=1}^r \sheafu|_{U_{j,m}} \ar[d]_-{\cdot x_j} \ar@{.>}[r] & \sheaff|_{U_{j,m}} \ar[d]_-{\cdot x_j} \\
				\bigoplus_{i=1}^r \sheafu|_{U_{j,m}} & \sheaff|_{U_{j,m}}.}
		\end{equation*}
		We need to construct the dotted homomorphism that makes this diagram commute. In order to do so, we can consider each direct summand separately and hence may assume that $r=1$. Because $\Supp(\sheafu) \subseteq E$, $\sheafu$ is equal to the union $\bigcup_{n \in \N}K_{\sheafu}^{(n)} = \bigcup_{n \in \N} \sheafo_E^{(n)}(-n)$. Thus, to give a homomorphism $\varphi: \sheafu|_{U_{j,m}} \to \sheaff|_{U_{j,m}}$ is the same as giving for each $n \in \N$ a homomorphism $\varphi_n: \sheafo_E^{(n)}(-n)|_{U_{j,m}} \to \sheaff|_{U_{j,m}}$ such that the restriction of $\varphi_n$ to $\sheafo_E^{(n-1)}(-(n-1))$ is equal to $\varphi_{n-1}$. We set $\varphi_1$ to be the isomorphism $\sheafo_E(-1)|_{U_{j.m}} \to K_{\sheaff}^{(1)}|_{U_{j,m}}$. This isomorphism is determined by the image $u_1 \in \sheaff(U_{j,m})$ of the element $\frac{[1]t}{x_mt}$. We construct the $\varphi_n$ inductively. Each of the $\sheafo_E^{(n)}(-n)|_{U_{j,m}}$ is generated by a single element, namely by $\frac{[1]t^n}{x_mt^n}$ and the annihilator of $\frac{[1]t^n}{x_mt^n}$ is equal to $x_m^n$. Furthermore, we have the relation $x_m \frac{[1]t^n}{x_mt^n} = \frac{[1]t^{n-1}}{x_mt^{n-1}}$. Suppose $\varphi_{n-1}$ is already constructed. Then it is determined by the image $u_{n-1} \in \sheaff(U_{j,m})$ of $\frac{[1]t^{n-1}}{x_mt^{n-1}}$. Since $\sheaff$ is thick, we can find an element $s_n \in \sheaff(U_{j,m})$ with $s_{n-1} = x_m s_n$. By setting $\varphi_n(\frac{[1]t^n}{x_mt^n}) = s_n$, we get a homomorphism $\varphi_n: \sheafo_E^{(n)}(-n)|_{U_{j,m}} \to \sheaff|_{U_{j,m}}$ compatible with $\varphi_{n-1}$. The $\varphi_n$ define a homomorphism $\varphi: \sheafu|_{U_{j,m}} \to \sheaff|_{U_{j,m}}$. We are left to show that this homomorphism is an isomorphism. The kernel $L = \ker(\varphi)$ is an $x_m$-torsion module. Hence, if it was non-zero, it would have a non-trivial intersection with $\sheafo_E(-1)(U_{j,m}) = (0 \colon x_m) \subseteq \sheafu(U_{j,m})$. But $\varphi$ restricted to $\sheafo_E(-1)(U_{j,m})$ is injective because it is the isomorphism $\sheafo_E(-1)(U_{j,m}) \to K_{\sheaff}^{(1)}(U_{j,m})$ we started with. This shows that $L = 0$ and hence $\varphi$ is injective. To see that it is surjective, we consider the following commutative diagram:
		\begin{equation*}
			\xymatrix{	& 0 \ar[d] & 0 \ar[d] & 0 \ar[d] & \\
				0 \ar[r] & \sheafo_E(-1)|_{U_{j,m}} \ar[r]^-{\cong} \ar[d] & K_{\sheaff}^{(1)}(-1)|_{U_{j,m}} \ar[r] \ar[d] & K_{\sheaff/\sheafu}^{(1)}(-1)|_{U_{j,m}} \ar[r] \ar[d] & 0 \\
				0 \ar[r] & \sheafu|_{U_{j,m}} \ar[r]^-{\varphi} \ar[d]^-{\cdot x_m} & \sheaff|_{U_{j,m}} \ar[r] \ar[d]^-{\cdot x_m} & \sheaff / \sheafu |_{U_{j,m}} \ar[r] \ar[d]^-{\cdot x_m} & 0 \\
				0 \ar[r] & \sheafu|_{U_{j,m}} \ar[r] \ar[d] & \sheaff|_{U_{j,m}} \ar[r] \ar[d] & \sheaff / \sheafu |_{U_{j,m}} \ar[r] \ar[d] & 0 \\
				& 0 & 0 & 0. & }
		\end{equation*}
		The snake lemma implies $K_{\sheaff/\sheafu}^{(1)}(-1)|_{U_{j,m}} = 0$. But then already $\sheaff / \sheafu |_{U_{j,m}} = 0$ because its support is contained in $E$.
	\end{proof}

	For a good $\idm$-filtered module $M$, the Hilbert sheaf $\sheafu(M)$ is always thick, and we have the following corollary.
	
	\begin{corollary}
		Let $M$ be a finitely generated good $\idm$-filtered $R$-module. Then $\sheafu(M)$ is locally-$\sheafu$ if and only if $\sheafgr(M)$ is locally free on $E$. 
	\end{corollary}

	For filtered syzygy modules, we get the following result.
	
	\begin{corollary}
		Let $I = (f_1, \dots, f_r) \subseteq R$ be an $\idm$-primary ideal. Then $\sheafu_{\Syz}(f_1, \dots, f_r)$ is locally-$\sheafu$ if and only if it is thick.
	\end{corollary}
	\begin{proof}
		If $\sheafu_{\Syz}(f_1, \dots, f_r)$ is not thick, then it is also not locally-$\sheafu$. On the other hand, if it is thick, then we get the following commutative diagram with exact rows
		\begin{equation*}
			\xymatrix{ 	0 \ar[r] & K_{\sheafu_{\Syz}(f_1, \dots, f_r)} \ar[r] \ar[d] & \bigoplus_{i=1}^r \sheafo_E(-d_i) \ar[r] \ar[d] & \sheafo_E \ar[d] & \\
						0 \ar[r] & \sheafu_{\Syz}(f_1, \dots, f_r)(1) \ar[r] \ar[d] & \bigoplus_{i=1}^r \sheafu(-d_i+1) \ar[r] \ar[d] & \sheafu(1) \ar[r] \ar[d] & 0 \\
						0 \ar[r] & \sheafu_{\Syz}(f_1, \dots, f_r) \ar[r] \ar[d] & \bigoplus_{i=1}^r \sheafu(-d_i) \ar[r] \ar[d] & \sheafu \ar[r] \ar[d] & 0 \\
								& 0 & 0 & 0.}
		\end{equation*}
		If $\sheafu_{\Syz}(f_1, \dots, f_r)$ is thick, then the snake lemma implies that the homomorphism $\bigoplus_{i=1}^r \sheafo_E(-d_i) \to \sheafo_E$ is surjective. Hence, the kernel $K_{\sheafu_{\Syz}(f_1, \dots, f_r)}$ is locally free on $E$, and so $\sheafu_{\Syz}(f_1, \dots, f_r)$ is locally-$\sheafu$ by Theorem \ref{theorem:charLocallyU}.
	\end{proof}

	\begin{remark}
		It can happen that $\sheafu(\Syz(f_1, \dots, f_r))$ is locally-$\sheafu$ even though it is not equal to $\sheafu_{\Syz}(f_1, \dots, f_r)$. For example, if $R$ is a regular two dimensional ring, then $\sheafu(\Syz(f_1, \dots, f_r))$ is always locally-$\sheafu$: Since $K_{\sheafu(\Syz(f_1, \dots, f_r))}$ is a subsheaf of $\bigoplus_{i=1}^r \sheafo_E(-d_i)$, it is torsion-free and hence locally free because $E$ is a smooth curve. However, $\sheafu_{\Syz}(f_1, \dots, f_r)$ does not need to be locally-$\sheafu$ as Example \ref{example:easyExampleUVersion} shows.
	\end{remark}

	\chapter{Global Section Modules of Finite Length}\label{section:FiniteLength}
	
	In this section, we study the global section modules $\Gamma(X, \sheafu(M)(n))$, and more generally the cohomology modules $H^i(X, \sheafu(M)(n))$ in more detail. The main goal is to understand the property of $H^i(X, \sheafu(M)(n))$ being an $R$-module of finite length.
	
	\section{General Observations}
	
	We begin with some general observations. First we see that it is enough to understand whether $H^i(X, \sheafu(M)(n))$ has finite length for some $n \in \Z$ in order to know it for every $n \in \Z$.
	
	\begin{lemma}\label{lemma: finiteLenIndOfTwist}
		Let $\sheaff \in \mathrm{Hilb}_X$ be a Hilbert sheaf and $i \geq 0$ an integer. Then the following conditions are equivalent:
		\begin{enumerate}
			\item There exists $n \in \Z$ such that $\len_R \bigl( H^i(X, \sheaff(n)) \bigr) < \infty$.
			\item $\len_R \bigl( H^i(X, \sheaff(n)) \bigr) < \infty$ for every $n \in \Z$.
		\end{enumerate}
	\end{lemma}
	\begin{proof}
		One implication is trivial. Let $n \in \Z$ be an integer, such that $H^i(X, \sheaff(n))$ has finite length as an $A$-module. Denote the image of the natural homomorphism $\sheaff(1) \rightarrow \sheaff$ by $\sheafh$. Note that $H^i(X, K_{\sheaff}(l))$ and $H^i(X, Q_{\sheaff}(l))$ have finite length for every $i \geq 0$ and every $l \in \Z$, because $K_{\sheaff}$ and $Q_{\sheaff}$ are coherent on $E$. We prove the statement inductively. For every $l \in \Z$, we have short exact sequences
		\begin{equation*}
			0 \longto K_{\sheaff}(l) \longto \sheaff(l+1) \longto \sheafh(l) \longto 0
		\end{equation*}
		and
		\begin{equation*}
			0 \longto \sheafh(l) \longto \sheaff(l) \longto Q_{\sheaff}(l) \longto 0.
		\end{equation*}
		First we consider these two short exact sequences in the case $l = n$. If $H^i(X, \sheaff(n))$ has finite length, we consider the following part of the long exact sequence of the second exact sequence:
		\begin{equation*}
			\dots \longto H^{i-1}(X, Q_{\sheaff}(n)) \longto H^i(X, \sheafh(n)) \longto H^i(X, \sheaff(n)) \longto \dots
		\end{equation*} 
		Since the outer terms in this sequence have finite length, the middle term $H^i(X, \sheafh(n))$ has also finite length. Next, we consider the long exact cohomology sequence of the first short exact sequence.
		\begin{equation*}
			\dots \longto H^i(X, K_{\sheaff}(n)) \longto H^i(X, \sheaff(n+1)) \longto H^i(X, \sheafh(n)) \longto \dots.
		\end{equation*}
		Again, since the outer terms have finitel length, so does $H^i(X, \sheaff(n+1))$. Inductively, it follows that $H^i(X, \sheaff(k))$ has finite length for every $k \geq n$. For $k < n$ we consider the first short exact sequence for $l = n-1$. The long exact cohomology sequence reads
		\begin{equation*}
			\dots \longto H^i(X, \sheaff(n)) \longto H^i(X, \sheafh(n-1)) \longto H^{i+1}(X, K_{\sheaff}(n-1)) \longto \dots.
		\end{equation*}
		The same argument as before gives $\len_R \bigl( H^i(X, \sheafh(n-1)) \bigr) < \infty$. Applying this same argument to the long exact sequence of the second short exact sequence for $l = n-1$ shows that $H^i(X, \sheaff(n-1))$ has finite length. Inductively, it follows that $H^i(X, \sheaff(k))$ has finite length for every $k < n$ and hence for every $k \in \Z$.
	\end{proof}

	As a second general result, we can give the following characterization of the property that $\Gamma(X, \sheafu(M))$ has finite length.
	
	\begin{lemma}
		Let $M$ be a finitely generated good $\idm$-filtered $R$-module. Then $\Gamma(X, \sheafu(M))$ has finite length if and only if the sequence of submodules of $\Gamma(X, \sheafu(M))$
		\begin{equation*}
			\Gamma(X, K_{\sheafu(M)}^{(1)}) \subseteq \Gamma(X, K_{\sheafu(M)}^{(2)}) \subseteq \dots
		\end{equation*}
		becomes stationary.
	\end{lemma}
	\begin{proof}
		Since all the $K_{\sheafu(M)}^{(k)}$ are coherent with support on $E$, all of the modules $\Gamma(X, K_{\sheafu(M)}^{(k)})$ have finite length. Now if the sequence $\Gamma(X, K_{\sheafu(M)}^{(1)}) \subseteq \Gamma(X, K_{\sheafu(M)}^{(2)}) \subseteq \dots$ does not become stationary, then the lengths in this sequence are unbounded and in particular $\len(\Gamma(X, \sheafu(M))) = \infty$. On the other hand, since $\sheafu(M) = \bigcup_{i=1}^{\infty} K_{\sheafu(M)}^{(i)}$, we also have
		\begin{equation*}
			\Gamma(X, \sheafu(M)) = \bigcup_{i=1}^{\infty} \Gamma(X, K_{\sheafu(M)}^{(i)}).
		\end{equation*}
		In particular, if the sequence becomes stationary, then for some $i \in \N$ we have $\Gamma(X, \sheafu(M)) = \Gamma(X, K_{\sheafu(M)}^{(i)})$. Thus, $\Gamma(X, \sheafu(M))$ has finite length in this case.
	\end{proof}
	
	\section{A Short Exact Sequence Connecting $\sheafs(M)$ and $\sheafu(M)$}
	
	The main tool for understanding the finite length property of $H^i(X, \sheafu(M))$ will be a short exact sequence
	\begin{equation}\label{eq:sesForSheafu}
		0 \longto \sheafs(M) \longto j_{\ast}\widetilde{M} \longto \sheafu(M) \longto 0
	\end{equation}
	connecting $\sheafs(M)$ and $\sheafu(M)$. Here, $j: U \to X$ is the inclusion of the open subset $U = \spec(R) \setminus \{ \idm \} \cong X \setminus E$ and $\widetilde{M}$ is the quasi-coherent sheaf on $\spec(R)$ corresponding to the $R$-module $M$. Note that this sheaf does not depend on the filtration on $M$, but the outer terms in the sequence above do depend on the filtration. For an open set $V \subseteq X$ we have
	\begin{equation*}
		\Gamma(V, j_{\ast}\widetilde{M}) = \Gamma(V \cap U, \widetilde{M})
	\end{equation*}
 	and hence for an open affine subset $D_+(xt)$ of $X$ we have
 	\begin{equation*}
 		\Gamma(D_+(xt), j_{\ast}\widetilde{M}) = \Gamma(D(x), \widetilde{M}) = M_x.
 	\end{equation*}
 	This is equipped with an $S_{(xt)}$-module structure via $\frac{ft^n}{x^nt^n} \cdot \frac{u}{x^m} = \frac{fu}{x^{n+m}}$. The natural homomorphism $j_{\ast}\widetilde{M}(1) \to j_{\ast}\widetilde{M}$ is an isomorphism, because over $D_+(xt)$ it is given by multiplication with $x$. An $\idm$-filtration $\{M_n\}$ of $M$ now gives rise to surjective homomorphism of $\sheafo_X$-modules $j_{\ast}\widetilde{M} \to \sheafu(M)$ in the following way.
 
	\begin{proposition}
		Let $(M, \{M_n\})$ be an $R$-module with an $\idm$-filtration. Then there is a surjective homomorphism of $\sheafo_X$-modules $j_{\ast}\widetilde{M} \to \sheafu(M)$. The kernel of this homomorphism is $\sheafs(M)$. Over an open affine subset $D_+(xt) \subseteq X$, this homomorphism is given by 
		\begin{equation*}
			M_x \longto \Gamma(D_+(xt), \sheafu(M)) = U(M)_{(xt)}, \quad \frac{u}{x^n} \longmapsto \frac{[u]t^n}{x^nt^n}
		\end{equation*}
	\end{proposition}
	\begin{proof}
		It is easily verified that the rule $\frac{u}{x^n} \mapsto \frac{[u]t^n}{x^nt^n}$ really defines a homomorphism of $S_{(xt)}$-modules and this is clearly surjective. Thus, it is enough to show that for open sets $D_+(xt)$ and $D_+(yt)$, these maps agree on the intersection $D_+(xt) \cap D_+(yt) = D_+(xyt^2)$. Under the isomorphism $D_+(xt) \cong \spec(S_{(xt)})$, the subset $D_+(xyt^2)$ corresponds to $D(\frac{yt}{xt})$. Hence, the homomorphism $D_+(xt) \to U(M)_{(xt)}$ induces the following homomorphism on $D_+(xyt^2)$.
		\begin{equation*}
			M_{xy} \longto U(M){(xyt^2)}, \quad \frac{u}{x^ny^n} = \frac{x^nt^n}{y^nt^n} \cdot \frac{u}{x^{2n}} \longmapsto \frac{x^nt^n}{y^nt^n} \cdot \frac{[u]t^{2n}}{x^{2n}t^{2n}} = \frac{[u]t^{2n}}{x^ny^nt^{2n}}.
		\end{equation*}
		Similarly, the homomorphism over $D_+(yt)$ acts as follows:
		\begin{equation*}
			\frac{u}{x^ny^n} = \frac{y^nt^n}{x^nt^n} \cdot \frac{u}{y^{2n}} \longmapsto \frac{y^nt^n}{x^nt^n} \cdot \frac{[u]t^{2n}}{y^{2n}t^{2n}} = \frac{[u]t^{2n}}{x^ny^nt^{2n}}.
		\end{equation*}
		This shows that we have a surjective homomorphism of $\sheafo_X$-modules $j_{\ast}\widetilde{M} \to \sheafu(M)$ An element $\frac{u}{x^n} \in M_x$ maps to $0$ if and only if $\frac{[u]t^n}{x^nt^n} = 0$ in $U(M)_{(xt)}$. This translates to the existence of some $k \in \N$ such that $x^ku \in M_{n+k}$. But then the element $\frac{u}{x^n} = \frac{x^ku}{x^{n+k}}$ was already in the submodule
		\begin{equation*}
			\bigl \{ \frac{u}{x^n} \ | \ u \in M_n \bigr \} = S(M)_{(xt)} \subseteq M_x. 
		\end{equation*}
	\end{proof}

	\begin{remark}\label{rmk:gradedVersionOfSeS}
		The short exact sequence (\ref{eq:sesForSheafu}) can also be stated in terms of graded $S$-modules. With $T(M) = \bigoplus_{n \in \Z} M_n t^n$ and $P(M) = \bigoplus_{n \in \Z} M t^n$, we have a short exact sequence of graded $S$-modules
		\begin{equation*}
			0 \longto T(M) \longto P(M) \longto U(M) \longto 0.
		\end{equation*}
		The corresponding short exact sequence of quasi-coherent $\sheafo_X$-modules is exactly the sequence \ref{eq:sesForSheafu}. In particular, $\widetilde{P(M)} \cong j_{\ast}\widetilde{M}$.
	\end{remark}

	We can now study the cohomology of $\sheafu(M)$ with the long exact sequence corresponding to the short exact sequence (\ref{eq:sesForSheafu}). First, we have to understand the $H^i(X, j_{\ast}\widetilde{M})$.
	
	\begin{lemma}\label{lemma:cohomologyOfjM}
		Let $M$ be an $R$-module. Then
		\begin{equation*}
			\Gamma(X, j_{\ast}\widetilde{M}) = \Gamma(U, \widetilde{M}) = \varinjlim \Hom(\idm^n, M)
		\end{equation*}
		and
		\begin{equation*}
			H^i(X, j_{\ast}\widetilde{M}) = H^i(U, \widetilde{M}) \cong H^{i+1}_{\idm}(M)
		\end{equation*}
		for $i \geq 1$.
	\end{lemma}
	\begin{proof}
		Since the inclusion $j: U \to X$ is an affine morphism, we have $H^i(X, j_{\ast}\widetilde{M}) = H^i(U, \widetilde{M})$ for every $i \geq 0$. For $i = 0$, we get the equality
		\begin{equation*}
			\Gamma(X, j_{\ast}\widetilde{M}) = \Gamma(U, \widetilde{M}) = \varinjlim \Hom(\idm^n, M),
		\end{equation*}
		where the last equality is a well-known formula of Deligne, see \cite[Exercise III.3.7]{Hart}. Since this formula holds for any $R$-module $M$, we can apply it to an injective resolution of $M$ to get the equality
		\begin{equation*}
			H^i(U, \widetilde{M}) \cong R^i \varinjlim \Hom(\idm^n, M).
		\end{equation*}
		Another well-known result, see e.g. \cite[Theorem 2.2.6]{BrodmannSharp}, states that 
		\begin{equation*}
			R^i \varinjlim \Hom(\idm^n, M) \cong H^{i+1}_{\idm}(M),
		\end{equation*}
		which shows the assertion.
	\end{proof}
	
	This result together with the short exact sequence (\ref{eq:sesForSheafu}) gives a connection between the cohomology of $\sheafu(M)$ and the local cohomology modules $H^i_{\idm}(M)$. We want to use this connection to characterize those filtered modules with $\len \bigl( H^i(X, \sheafu(M)) \bigr) < \infty$. The following theorem describes the behavior of $H^i(X, \sheafu(M)(n))$ for large $n$.
	
	\begin{theorem}\label{theorem:globalSectionsOfU(M)}
		Let $M$ be a finitely generated good $\idm$-filtered $R$-module. Then for all $n \gg 0$ and $i \geq 1$, we have
		\begin{equation*}
			H^i(X, \sheafu(M)(n)) = H^{i+1}_{\idm}(M).
		\end{equation*}
		Furthermore, for the global section modules of $\sheafu(M)(n)$ we have
		\begin{equation*}
			\Gamma(X, \sheafu(M)(n)) = \Gamma(U, \widetilde{M}) / M_n
		\end{equation*}
		for $n \gg 0$.
	\end{theorem}
	\begin{proof}
		Since $\sheafs(M)$ is a coherent $\sheafo_X$-module, we have $H^i(X, \sheafs(M)(n)) = 0$ for $i \geq 1$ and $n \gg 0$, and $\Gamma(X, \sheafs(M)(n)) = M_n$ for $n \gg 0$ by Lemma \ref{lemma:globalSectionsOfCoherent}. The long exact cohomology sequence of the short exact sequence (\ref{eq:sesForSheafu}) and the vanishing of $H^i(X, \sheafs(M)(n))$ then implies
		\begin{equation*}
			H^i(X, j_{\ast}\widetilde{M}(n)) \cong H^i(X, \sheafu(M)(n))
		\end{equation*}
		for $i \geq 1$ and $n \gg 0$. Now the assertion follows from Lemma \ref{lemma:cohomologyOfjM}. Furthermore, the beginning of the long exact cohomology sequence for $n \gg 0$ is
		\begin{equation*}
			0 \longto M_n \longto \Gamma(U, \widetilde{M}) \longto \Gamma(X, \sheafu(M)(n)) \longto 0,
		\end{equation*}
		which shows the assertion.
	\end{proof}

	Theorem \ref{theorem:globalSectionsOfU(M)} gives a complete answer to the question when the modules $H^i(X, \sheafu(M))$ have finite length.

	\begin{theorem}\label{theorem:finiteLengthCohomology}
			Let $M$ be a finitely generated good $\idm$-filtered $R$-module. Then $H^i(X, \sheafu(M))$ has finite length if and only if $H^{i+1}_{\idm}(M)$ has finite length.
	\end{theorem}
	\begin{proof}
		$H^i(X, \sheafu(M))$ has finite length if and only if $H^i(X, \sheafu(M)(n))$ has finite length for every $n \in \Z$. But for $i \geq 1$ and $n \gg 0$, we have 
		\begin{equation*}
			H^i(X, \sheafu(M)(n)) = H^{i+1}_{\idm}(M)
		\end{equation*}
		by Theorem \ref{theorem:globalSectionsOfU(M)}. This shows the assertion for $i \geq 1$. For the case $i=0$, we have ${\Gamma(X, \sheafu(M)(n)) = \Gamma(U, \widetilde{M})/M_n}$ for $n \gg 0$. Thus, $\Gamma(X, \sheafu(M)(n))$ is finitely generated and hence has finite length, if and only if $\Gamma(U, \widetilde{M})$ is finitely generated. But $\Gamma(U, \widetilde{M})$ fits into an exact sequence
		\begin{equation*}
			0 \longto H^0_{\idm}(M) \longto M \longto \Gamma(U, \widetilde{M}) \longto H^1_{\idm}(M) \longto 0.
		\end{equation*}
		Hence, $\Gamma(U, \widetilde{M})$ is finitely generated if and only if $H^1_{\idm}(M)$ is finitely generated.
	\end{proof}

	We can now derive some corollaries from Theorem \ref{theorem:finiteLengthCohomology}. The first one gives a new explanation for why $\Gamma(X, \sheafu)$ does not have finite length in the one-dimensional case even if $R$ is regular, i.e. a discrete valuation ring.
	
	\begin{corollary}
		Let $M$ be a finitely generated good $\idm$-filtered $R$-module. Then $H^{d-1}(X, \sheafu(M))$ does not have finite length. 
	\end{corollary}
	\begin{proof}
		This follows from Theorem \ref{theorem:finiteLengthCohomology} together with the fact that the highest local cohomology $H^d_{\idm}(M)$ is never finitely generated, see \cite[Exercise 6.1.7]{BrodmannSharp}.
	\end{proof}
	
	The following definition goes back to P. Schenzel, see \cite{Schenzel}.
	\begin{definition}
		A finitely generated $R$-module is called a \emph{generalized Cohen-Macaulay module} if $H^i_{\idm}(M)$ is finitely generated for every $i \leq d-1$.
	\end{definition}
	
	The generalized Cohen-Macaulay modules are those that behave best in the sense that all possibly finite length cohomology modules of $\sheafu(M)$ really do have finite length.
	
	\begin{theorem}
		Let $M$ be a finitely generated good $\idm$-filtered $R$-module. Then $H^i(X, \sheafu(M))$ has finite length for every $i \leq d-2$ if and only if $M$ is a generalized Cohen-Macaulay module.
	\end{theorem}
	\begin{proof}
		This is an immediate consequence of Theorem \ref{theorem:finiteLengthCohomology}.
	\end{proof}

	Next, we want to understand the global section modules of $\sheafu(M)(n)$ in more detail under some additional hypotheses on $M$. The first result gives a nice description of $\Gamma(X, \sheafu(M)(n))$ for $n \gg 0$ if $\depth(M) \geq 2$.
	
	\begin{corollary}\label{corollary:globalSectionsOfsheafu(M)(n)}
		Let $M$ be a finitely generated good $\idm$-filtered $R$-module with $\depth(M) \geq 2$. Then for $n \gg 0$, we have
		\begin{equation*}
			\Gamma(X, \sheafu(M)(n)) = M/M_n.
		\end{equation*}	
	\end{corollary}
	\begin{proof}
		If $\depth(M) \geq 2$, then $H^i_{\idm}(M) = 0$ for $i = 0,1$ and hence we have $\Gamma(U, \widetilde{M}) = M$. Now the claim follows from Theorem \ref{theorem:globalSectionsOfU(M)}.
	\end{proof}
	
	If $M$ is a finitely generated good $\idm$-filtered $R$-module, then there is a natural homomorphism $U(M) \to \Gamma_{\ast}(\sheafu(M))$. The kernel of this homomorphism is $H^0_{S_+}(U(M))$, and hence there is an injective homomorphism
	\begin{equation*}
		0 \longto U(M)/H^0_{S_+}(U(M)) \longto \Gamma_{\ast}(\sheafu(M)).
	\end{equation*}
	Hence, in order to get a better understanding of $\Gamma(X, \sheafu(M)(n))$, a first natural step is to understand the local cohomology $H^0_{S_+}(U(M))$. A homogeneous element $[u]t^n \in U(M)_n = M/M_n t^n$ is annihilated by some power $S_+^k$ of the irrelevant ideal if and only if $\idm^k \cdot u \subseteq M_{n+k}$. This gives rise to the following definition.
	
	\begin{definition}
		Let $M$ be an $\idm$-filtered $R$-module and $u \in M$ an element. We define the \emph{asymptotic order} of $u$ to be
		\begin{equation*}
			\nu_{\infty}(u) := \sup\{n \in \N \cup \{\infty \} \ | \ \exists k \in \N : \ \idm^k \cdot u \subseteq M_{n+k}\}.
		\end{equation*}
	\end{definition}

	\begin{remark}
		The asymptotic order of an element $u \in M$ is bounded from below by the order of $u$ with respect to the filtration $\{M_n\}$, i.e.
		\begin{equation*}
			\nu_{\infty}(u) \geq \nu(u) = \sup\{n \in \N \cup \{\infty\} \ | \ u \in M_n\}.
		\end{equation*}
		Indeed, if $u \in M_n$, then for $k = 0$ we have $\idm^k \cdot u = R \cdot u \subseteq M_n = M_{n+k}$ and hence $\nu_{\infty}(u) \geq n$. \\
		We also note here, that if $\idm^k \cdot u \subseteq M_{n+k}$ for some $k \in \N$, then also $\idm^l \cdot u \subseteq M_{n+l}$ for every $l \geq k$. Hence $\nu_{\infty}(u) \geq n$ if and only if $\idm^k \cdot u \subseteq M_{n+k}$ for all $k \gg 0$.
	\end{remark}

	\begin{lemma}
		Let $M$ be an $\idm$-filtered $R$-module. Then the set of elements with asymptotic order at least $n$
		\begin{equation*}
			M_{n, \infty} := \{u \in M \ | \ \nu_{\infty}(u) \geq n \}
		\end{equation*}
		is a submodule of $M$.
	\end{lemma}
	\begin{proof}
		If $u, v \in M_{n, \infty}$ are elements with asymptotic order $\geq n$, then there exists $k \in \N$ such that $\idm^k \cdot u$ and $\idm^k \cdot v$ are both contained in $M_{n+k}$. But then also $\idm^k \cdot (u+v) \subseteq (\idm^k \cdot u) + (\idm^k \cdot v) \subseteq M_{n+k}$. Also, if $\idm^k \cdot u \subseteq M_{n+k}$, then clearly $\idm^k \cdot ru \subseteq M_{n+k}$ for every $r \in R$.
	\end{proof}

	\begin{remark}
		We have an inclusion $H^0_{\idm}(M) \subseteq \cap_{n \in \N} M_{n, \infty}$, because if $u \in H^0_{\idm}(M)$, then $\idm^k \cdot u = \{0\} \subseteq M_{n+k}$ for every $n \in \N$.
	\end{remark}

	\begin{proposition}\label{proposition:H^0(U(M))}
		Let $M$ be an $\idm$-filtered $R$-module, then
		\begin{equation*}
			H^0_{S_+}(U(M)) = \bigoplus_{n \geq 0} (M_{n, \infty} / M_n) t^n.
		\end{equation*}
		In particular, we have an injective homomorphism of graded $S$-modules
		\begin{equation*}
			0 \longto \bigoplus_{n \geq 0} (M / M_{n, \infty}) t^n \longto \Gamma_{\ast}(\sheafu(M)).
		\end{equation*}
	\end{proposition}
	\begin{proof}
		A homogeneous element $[u]t^n \in U(M)_n$ belongs to $H^0_{S_+}(U(M))$ if and only if $\idm^k \cdot u \subseteq M_{n+k}$ for some $k \in \N$. This is equivalent to $u$ having asymptotic order $\geq n$, i.e. $u \in M_{n, \infty}$. This shows the equality for $H^0_{S_+}(U(M))$. The second statement follows from the first one and the exact sequence
		\begin{equation*}
			0 \longto H^0_{S_+}(U(M)) \longto U(M) \longto \Gamma_{\ast}(\sheafu(M)) \longto H^1_{S_+}(U(M)) \longto 0.
		\end{equation*}
	\end{proof}

	Now let $M$ be a finitely generated $\idm$-filtered $R$-module. Then $\sheafs(M)$ is coherent and $\Gamma(X, \sheafs(M)(n)) = M_n$ for $n \gg 0$. In particular, we have $H^1_{S_+}(S(M))_n = 0$ for $n \gg 0$. We can use this to obtain the following result.
	
	\begin{lemma}
		Let $M$ be a finitely generated good $\idm$-filtered $R$-module with $\depth(M) \geq 1$. Then $M_{n, \infty} = M_n$ for all $n \gg 0$. 
	\end{lemma} 
	\begin{proof}
		For all $n \gg 0$, we have $H^1_{S_+}(S(M))_n = 0$, and hence the cohomology sequence of the short exact sequence
		\begin{equation*}
			0 \longto T(M) \longto P(M) \longto U(M) \longto 0
		\end{equation*}
		together with the fact that $H^0_{S_+}(P(M)) = 0$ gives $H^0_{S_+}(U(M))_n = 0$ for every $n \gg 0$. But by Proposition \ref{proposition:H^0(U(M))}, this means $M_{n, \infty} = M_n$.
	\end{proof}

	By imposing the depth condition on the associated graded module, we even get equality for every $n \in \Z$.
	
	\begin{lemma}\label{lemma:asymptoticOrderAgreesWithOrder}
		Let $M$ be a finitely generated good $\idm$-filtered $R$-module such that $\depth(\gr(M)) \geq 1$. Then
		\begin{equation*}
			M_{n, \infty} = M_n
		\end{equation*}
		for every $n \in \Z$.
	\end{lemma}
	\begin{proof}
		If $\depth(\gr(M)) \geq 1$, then there exists a homogeneous non-zero divisor $[f] \in \gr(R)_d$ of $\gr(M)$ with positive degree $d \geq 1$. Now let $u \in M_{n, \infty}$, and $u \in M_{l} \setminus M_{l+1}$. We want to show that $n = l$. By definition of $M_{n, \infty}$, we have $\idm^k \cdot u \subseteq M_{n+k}$ for all $k \gg 0$. In particular, for $k \gg 0$ we get
		\begin{equation*}
			f^k \cdot u \in M_{n+dk}.
		\end{equation*}
		In the associated graded module, this becomes
		\begin{equation*}
			0 \neq [f]^k \cdot [u] = [f^k \cdot u] \in M_{l+dk} / M_{l+1+dk}.
		\end{equation*}
		So we see that $f^k \cdot u \notin M_{l+1+dk}$. Hence, we conclude that $n = l$.
	\end{proof}

	If $\depth(M) \geq 2$, then the $M_{n, \infty}$ give exactly the global section modules of $\sheafs(M)(n)$.
	\begin{proposition}\label{proposition:globalSectionsOfS(M)}
		Let $M$ be a finitely generated good $\idm$-filtered $R$-module with $\depth(M) \geq 2$. Then 
		\begin{equation*}
			\Gamma(X, \sheafs(M)(n)) = M_{n, \infty}
		\end{equation*}
		for every $n \in \Z$.
	\end{proposition}
	\begin{proof}
		In this situation, we have the long exact cohomology sequence
		\begin{equation*}
			0 \longto H^0_{S_+}(U(M)) \longto H^1_{S_+}(T(M)) \longto H^1_{S_+}(P(M)) \longto \dots
		\end{equation*}
		and $H^1_{S_+}(P(M)) = 0$, hence 
		\begin{equation*}
			H^1_{S_+}(T(M)) = H^0_{S_+}(U(M)) = \bigoplus_{n \in \N} M_{n, \infty} / M_n.
		\end{equation*}
		But in view of the short exact sequence
		\begin{equation*}
			0 \longto T(M) \longto \Gamma_{\ast}(\sheafs(M)) \longto H^1_{S_+}(T(M)) \longto 0,
		\end{equation*}
		this shows the assertion.
	\end{proof}

	\begin{example}
		We consider the sequence \ref{eq:sesForSheafu} and its corresponding long exact sequence for the ring $R = k[[x,y,z]]/(xy - z^3)$, which is normal. The associated graded ring is equal to $\gr(R) = k[x,y,z]/(xy)$. The elements $[z], [x+y] \in \gr(R)$ form a regular sequence for $\gr(R)$, and in particular the open affine subsets $D_+(zt)$ and $D_+((x+y)t)$ cover the blow-up $X$. Since $[z]$ (and $[x+y]$) are non-zero divisors of $\gr(R)$, we can apply Lemma \ref{lemma:asymptoticOrderAgreesWithOrder} and Proposition \ref{proposition:globalSectionsOfS(M)} to see that $\Gamma(X, \sheafo_X(n)) = \idm^n$ for every $n \in \Z$. Using Lemma \ref{lemma:cohomologyOfjM}, the long exact cohomology sequence of \ref{eq:sesForSheafu} begins with
		\begin{equation*}
			0 \longto \idm^n \longto R \longto \Gamma(X, \sheafu(n)) \longto H^1(X, \sheafo_X(n)).
		\end{equation*}
		From this we get an inclusion $R/\idm^n \subseteq \Gamma(X, \sheafu(n))$ for every $n \in \Z$. In order to show that this is an equality, we have to see that the homomorphism $\Gamma(X, \sheafu(n)) \to H^1(X, \sheafo_X(n))$ is zero. We may use the covering of $X$ by $D_+(zt)$ and $D_+((x+y)t)$, and the corresponding \v{C}ech complex, to see what this map does. For brevity, set $f = x+y$. Then a global section of $\sheafu(n)$ is represented by sections 
		\begin{equation*}
			\frac{[u]t^{k+n}}{z^kt^k} \in \Gamma(D_+(zt), \sheafu(n)),
		\end{equation*}
		and
		\begin{equation*}
			\frac{[v]t^{k+n}}{f^kt^k} \in \Gamma(D_+(ft), \sheafu(n))
		\end{equation*}
		which agree on $D_+(zft^2)$. This section is sent to the element of $H^1(X, \sheafo_X(n))$ which is represented by the difference 
		\begin{equation*}
			\omega := \frac{ut^{k+n}}{z^kt^k} - \frac{vt^{k+n}}{f^kt^k} = \frac{(f^ku - z^kv)t^{2k+n}}{f^kz^kt^{2k}}.
		\end{equation*}
		The condition that these sections agree on $D_+(fzt^2)$ means that there exists $m \in \N$ such that
		\begin{equation*}
			f^mz^m \bigl( (f^ku - z^kv) \bigr) \in \idm^{2(k+m) + n}.
		\end{equation*}
		Since both, $[f]$ and $[z]$ are non-zero divisors of $\gr(R)$, this already implies that $(f^ku - z^kv) \in \idm^{2k+n}$. Since $[f], [z]$ is a regular sequence of $\gr(R)$ this already implies that $u \in \idm^{k+n}$ and $v \in \idm^{k+n}$, and hence this shows that the element $\omega \in H^1(X, \sheafo_X(n))$ is zero because it is the difference of the sections $\frac{ut^{n+k}}{z^kt^k} \in \Gamma(D_+(zt), \sheafo_X(n))$ and $\frac{vt^{n+k}}{f^kt^k} \in \Gamma(D_+(ft), \sheafo_X(n))$.
	\end{example}

	\section{Geometric Properties of $E$}\label{section:geometricProperties}
	
	We recall Serre's conditions $S_k$.
	\begin{definition}
		Let $R$ be a local ring and $M$ an $R$-module. $M$ satisfies Serre's condition $S_k$, if for every $\idp \in \spec(R)$ we have
		\begin{equation*}
			\depth(M_{\idp}) \geq \inf \{ k, \h(\idp) \}.
		\end{equation*}
		A noetherian scheme $X$ is $S_k$ if for every $x \in X$ the local ring $\sheafo_{X,x}$ satisfies $S_k$. 
	\end{definition}

	We have already seen that $\Gamma(X, \sheafu)$ has finite length if and only if $H^1_{\idm}(R)$ has finite length. In particular, this condition is satisfied if $R$ is $S_2$, because then $H^1_{\idm}(R) = 0$. We want to give another sufficient condition for $\len_R \bigl( \Gamma(X, \sheafu(n)) \bigr) < \infty$. In view of Lemma \ref{lemma: finiteLenIndOfTwist}, a sufficient condition for $\Gamma(X, \sheafu(M))$ having finite length would be that $\Gamma(X, \sheafu(M)(l)) = 0$ for $l \ll 0$. This condition can be translated into a geometric condition on the exceptional fiber $E = \Proj(\gr(R))$.
	
	\begin{lemma}
		Let $(R, \idm)$ be a local ring and $X = \Proj(S)$ the blow-up at $\idm$. Then $\Gamma(X, \sheafo_E(l)) = 0$ for all $l \ll 0$ if and only if $\Gamma(X, \sheafu(l)) = 0$ for all $l \ll 0$.
	\end{lemma}
	
	\begin{proof}
		This follows from Corollary \ref{corollary:noGlobalSectionsCriterion} and the fact that $K_{\sheafu(l)}^{(1)} = K_{\sheafu}^{(1)}(l)$.
	\end{proof}

	We prove the following characterization of the property $\Gamma(X, \sheafo_E(l)) = 0$ for $l \ll 0$. The proof is obtained by adjusting the proof of \cite[Theorem III.7.6]{Hart}.
	
	\begin{theorem}\label{theorem:noGlobalSectionsInNegTwists}
		Let $X$ be a projective scheme over a field $k$ of dimension $\geq 1$. Then the following conditions are equivalent:
		\begin{enumerate}
			\item For every closed point $x \in X$, $\depth(\sheafo_{X,x}) \geq 1$.
			\item $\Gamma(X, \sheaff(l)) = 0$ for every locally free $\sheafo_X$-module $\sheaff$ and all $l \ll 0$.
			\item $\Gamma(X, \sheafo_X(l)) = 0$ for all $l \ll 0$.
		\end{enumerate}
	\end{theorem}
	\begin{proof}
		Suppose that $X$ satisfies (1) and let $\sheaff$ be a locally free sheaf on $X$. Let $x \in X$ be a closed point and $U = \spec(R)$ be an open affine subset of $X$ containing $x$. Embed $X$ into some projective space $\proj^N_k$. Then $A = \sheafo_{\proj^N_k, x}$ is a regular local ring of dimension $N$ and by the assumption on $X$ we have $\depth_A(\sheaff_x) \geq 1$. By the Auslander-Buchsbaum formula this implies that
		\begin{equation*}
			\pdim_A(\sheaff_x) \leq N - 1.
		\end{equation*}
		This in turn implies that $\Ext_A^N(\sheaff_x, M) = 0$ for every $A$-module $M$. Because of the equality $\bigl( \sheafext_{\proj^N_k}^N(\sheaff, \sheafg) \bigr)_x = \Ext_A^N(\sheaff_x, \sheafg_x)$, we see that 
		\begin{equation*}
			\sheafext_{\proj^N_k}^N(\sheaff, \sheafg) = 0
		\end{equation*}
		for every quasi-coherent $\sheafo_X$-module $\sheafg$. Now let $\omega_{\proj^N}$ be the canonical sheaf on $\proj^N_k$. Then we have for $l \gg 0$
		\begin{equation*}
			0 = \Gamma \bigl( \proj^N_k, \sheafext_{\proj^N_k}^N(\sheaff, \omega_{\proj^N}(l)) \bigr) = \Ext_{\proj^N_k}^N(\sheaff, \omega_{\proj^N}(l))
		\end{equation*}
		and by the duality theorem for projective space $\Ext_{\proj^N_k}^N(\sheaff, \omega_{\proj^N}(l))$ is dual to $H^0(X, \sheaff(-l)) = \Gamma(X, \sheaff(-l))$. The implication (2) $\Rightarrow$ (3) being trivial, we show that (3) implies (1). If $H^0(X, \sheafo_X(-l)) = 0$ for $l \gg 0$, then by duality also $\Ext_{\proj^N_k}^N(\sheafo_X, \omega_{\proj^N}(l)) = 0$ for $l \gg 0$. Now again, this is isomorphic to $\Gamma \bigl( \proj^N_k, \sheafext_{\proj^N_k}^N(\sheafo_X, \omega_{\proj^N}(l)) \bigr)$, and because of the equality
		\begin{equation*}
			\sheafext_{\proj^N_k}^N(\sheafo_X, \omega_{\proj^N}(l)) = \sheafext_{\proj^N_k}^N(\sheafo_X, \omega_{\proj^N})(l),
		\end{equation*}
		this already implies that $\sheafext_{\proj^N_k}^N(\sheafo_X, \omega_{\proj^N}) = 0$. Since $\omega_{\proj^N}$ is locally free, this implies that for a closed point $x \in X$ and $A = \sheafo_{\proj^N_k, x}$ as before, we have ${\Ext^N_A(\sheafo_{X,x}, A) = 0}$. By \cite[Exercise III.6.6]{Hart}, this implies that $\pdim_A(\sheafo_{X,x}) \leq N-1$, and using the Auslander-Buchsbaum formula we can conclude that ${\depth_A(\sheafo_{X,x}) \geq 1}$.
	\end{proof}

	\begin{remark}
		The condition $\depth(\sheafo_{X,x}) \geq 1$ for every closed point $x \in X$ is in general weaker than the $S_1$ property. If however $X$ is equidimensional with $\dim(X) = 1$ this condition is equivalent to $X$ being $S_1$. 
	\end{remark}

	The following result is a direct consequence of Theorem \ref{theorem:noGlobalSectionsInNegTwists} and the characterization of locally-$\sheafu$ sheaves.
	
	\begin{corollary}
		Let $(R, \idm)$ be a local ring of dimension $\geq 2$, $X = \Proj(S)$ the blow-up and $E = \Proj(\gr(R))$ the exceptional fiber. Then the following are equivalent:
		\begin{enumerate}
			\item For every closed point $x \in E$, $\depth(\sheafo_{E,x}) \geq 1$.
			\item $\Gamma(X, \sheaff(l)) = 0$ for every locally-$\sheafu$ sheaf $\sheaff$ and all $l \ll 0$.
			\item $\Gamma(X, \sheafu(l)) = 0$ for all $l \ll 0$.
		\end{enumerate}
	\end{corollary}
	\begin{proof}
		This follows directly from Theorem \ref{theorem:charLocallyU} and Theorem \ref{theorem:noGlobalSectionsInNegTwists}.
	\end{proof}

	In particular, we get the following result, which can be seen as a generalization of the result that $\Gamma(X, \sheafu(l)) = 0$ for all $l \leq 0$ if $E$ is reduced.
	
	\begin{corollary}
		Let $(R, \idm)$ be a local ring of dimension $\geq 2$. If $E$ is locally $S_1$, then $\Gamma(X, \sheafu(l)) = 0$ for all $l \ll 0$.
	\end{corollary}
	
	\clearpage
	\addcontentsline{toc}{chapter}{Bibliography}
	\printbibliography
	
\end{document}